\documentclass[11pt,a4paper]{amsart}
\usepackage[T1]{fontenc}
\usepackage[utf8]{inputenc}
\usepackage{lmodern}
\usepackage{amsmath,amssymb,amsthm}
\usepackage{enumitem}
\usepackage{etoolbox}
\usepackage{array}
\usepackage{longtable}
\usepackage{booktabs}
\usepackage{graphicx}
\usepackage{tikz}
\usetikzlibrary{arrows.meta}
\usepackage[a4paper,margin=27mm]{geometry}
\usepackage[colorlinks=true,linkcolor=blue!50!black,citecolor=green!35!black,urlcolor=blue!50!black]{hyperref}

\newtheorem{theorem}{Theorem}[section]
\newtheorem{lemma}[theorem]{Lemma}
\newtheorem{proposition}[theorem]{Proposition}
\newtheorem{corollary}[theorem]{Corollary}

\newtheorem{maintheorem}{Theorem}

\newtheorem*{mainresults}{Main Theorem}
\theoremstyle{definition}
\newtheorem{definition}[theorem]{Definition}
\newtheorem{example}[theorem]{Example}
\newtheorem{problem}[theorem]{Problem}
\theoremstyle{remark}
\newtheorem{remark}[theorem]{Remark}
\numberwithin{equation}{section}

\newcommand{\C}{\mathbb{C}}
\newcommand{\Chat}{\widehat{\mathbb{C}}}
\newcommand{\D}{\mathbb{D}}
\newcommand{\Dstar}{\mathbb{D}^{*}}
\newcommand{\T}{\mathbb{T}}
\newcommand{\R}{\mathbb{R}}
\newcommand{\Z}{\mathbb{Z}}
\newcommand{\Crit}{\mathrm{Crit}}
\newcommand{\Ray}{\mathcal{R}}
\newcommand{\IRay}{\mathcal{I}}

\newcolumntype{H}[1]{>{\raggedright\arraybackslash\hangindent=1em\hangafter=1}p{#1}}
\newcommand{\tabsep}{\addlinespace[5pt]}
\makeatletter
\def\LT@makecaption#1#2#3{\LT@mcol\LT@cols c{\hbox to\z@{\hss\parbox[t]\LTcapwidth{\centering\normalsize
  #1{{\normalfont\scshape #2.}\ \ }\normalfont#3\endgraf\vskip\baselineskip}\hss}}}
\makeatother
\newcommand{\ix}{\operatorname{ind}}
\newcounter{proofno}
\newcounter{block}

\AtBeginEnvironment{proof}{\stepcounter{proofno}\setcounter{block}{0}}
\newenvironment{block}[1]{\refstepcounter{block}\par\medskip\noindent\textbf{Block~\theblock\ (#1).}\ \itshape\ignorespaces}{\par}
\newcommand{\why}{\par\smallskip\noindent\emph{Why.}\ }
\newcommand{\eob}{{\renewcommand{\qedsymbol}{$\triangleleft$}\qed}\par\medskip}

\begin{document}

\title[Generalized Sierpi\'nski gasket Julia sets: the general case]{Rational maps with generalized Sierpi\'nski gasket
Julia sets: the general case}

\author{Stefan Siegmund}
\address{Institut f\"ur Analysis, Fakult\"at Mathematik, Technische Universit\"at Dresden, 01062 Dresden, Germany}
\email{stefan.siegmund@tu-dresden.de}

\dedicatory{Dedicated to the memory of Robert L.~Devaney}


\begin{abstract}
In 2007, R.~L.~Devaney, M.~Moreno Rocha and the author showed that the Julia set of a map $z^2+\lambda/z^2$ whose free
critical points are strictly preperiodic and lie on the boundary of the basin of infinity is a generalized Sierpi\'nski
gasket. In the last section of that paper the corresponding statements for the maps $z^n+\lambda/z^m$ were formulated
without proof. We prove the following for all $n\ge2$ and $m\ge1$ and every map $z^n+\lambda/z^m$ whose free critical points have the same property. The basin of infinity and the trap door, the Fatou component of the pole, are Jordan domains which
touch exactly in the $n+m$ free critical points. Every component of an iterated preimage of the trap door is a curvilinear $(n+m)$-gon, and exactly
$m$ of its corners lie on one edge of a single $(n+m)$-gon obtained one step earlier. The Julia set is a generalized Sierpi\'nski gasket. We show further that for these
maps the exponents $n$ and $m$ are topological invariants of the Julia set, that for given exponents two such Julia sets
are homeomorphic if and only if the parameters are related by the symmetries of the parameter plane, and that for given exponents there is exactly one such map with a real
parameter if $n$ is even and none if $n$ is odd. For every $N\ge3$ which is not divisible by $4$, the Julia set of one of
these real maps is quasisymmetrically homeomorphic to the polygasket built from a regular $N$-gon, by a homeomorphism
which conjugates the map to an explicit piecewise linear map; the existence of such a conjugacy was conjectured recently by Silvestri.
\end{abstract}

\maketitle

\section{Introduction}\label{sec:intro}

\subsection{The last page of a paper from 2007}
In 2007 Robert L.~Devaney, M\'onica Moreno Rocha and the author published the paper \cite{DRS07} on the rational maps
\[
    R_{\lambda,n,m}(z)=z^n+\frac{\lambda}{z^m},\qquad n\ge2,\ m\ge1,\ \lambda\in\C\setminus\{0\},
\]
whose Julia sets look like Sierpi\'nski gaskets. For such a map $\infty$ is a \emph{superattracting} fixed point, that is, a fixed point which is also a critical point. The map has a pole of order
$m$ at the origin and $N=n+m$ further critical points, the \emph{free} critical points. The rotation
$z\mapsto \omega z$, where $\omega=e^{2\pi i/N}$, permutes them, and $R_{\lambda,n,m}^k(\omega c)=\omega^{n^k}R_{\lambda,n,m}^k(c)$ for every free critical point $c$ and all $k\ge1$. Let $B$ be the immediate basin of
$\infty$ and $T$ the Fatou component which contains the pole, the \emph{trap door}. We write $\beta=\partial B$ and
$\tau=\partial T$. 

This paper is about the following maps. The map $R_{\lambda,n,m}$ is called a \emph{Misiurewicz--Sierpi\'nski map}, or \emph{MS map}, if every free critical point $c$ lies on $\beta$ and is strictly preperiodic, that is, its orbit is finite and $c$ is not periodic. In other words, the free critical points lie on the boundary of the basin of infinity, and their orbits end in cycles which do not contain them. Misiurewicz stands for the finite critical orbits, Sierpi\'nski for the shape of the Julia sets.

\begin{figure}[t]
\centering
\includegraphics[width=0.43\textwidth]{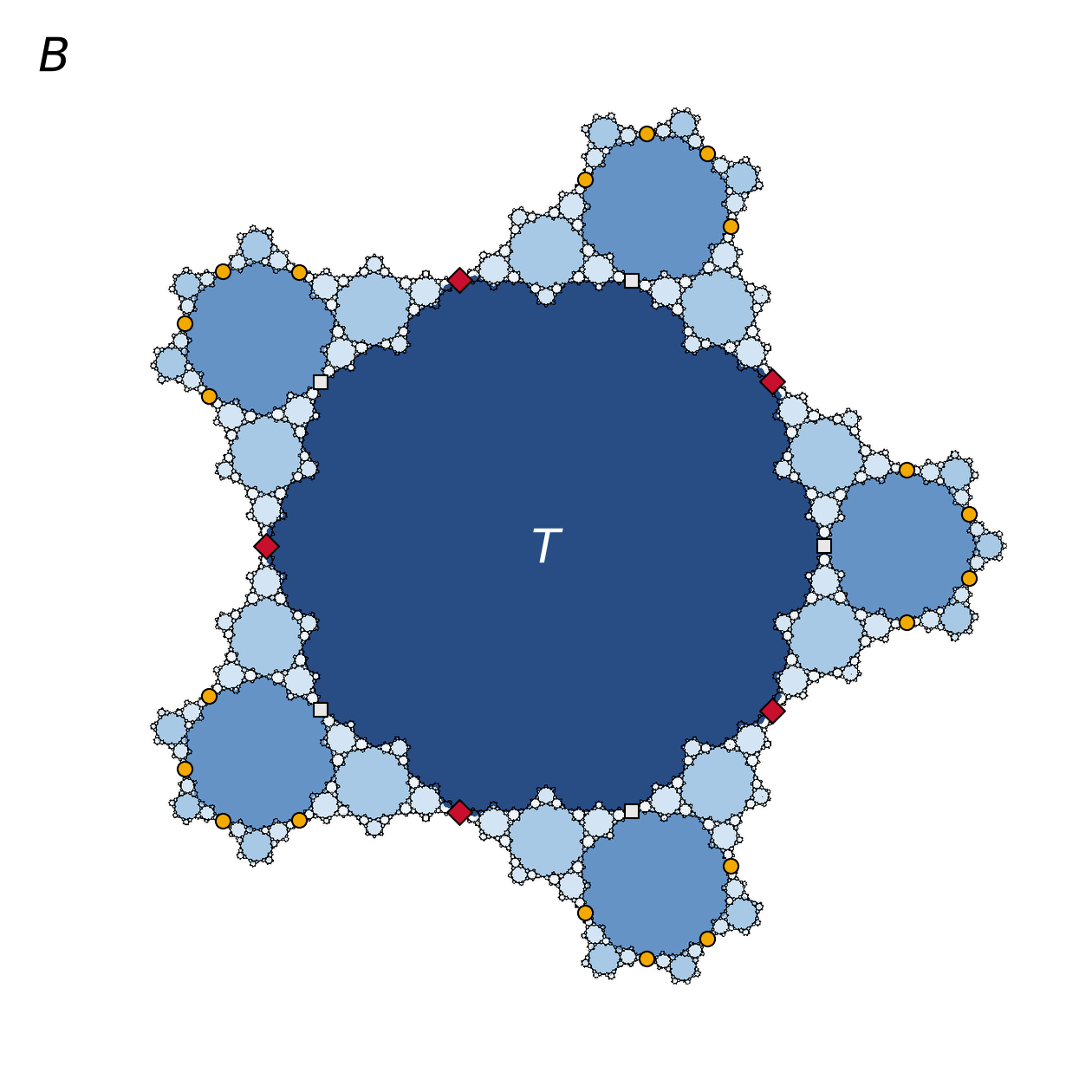}\hfill
\includegraphics[width=0.43\textwidth]{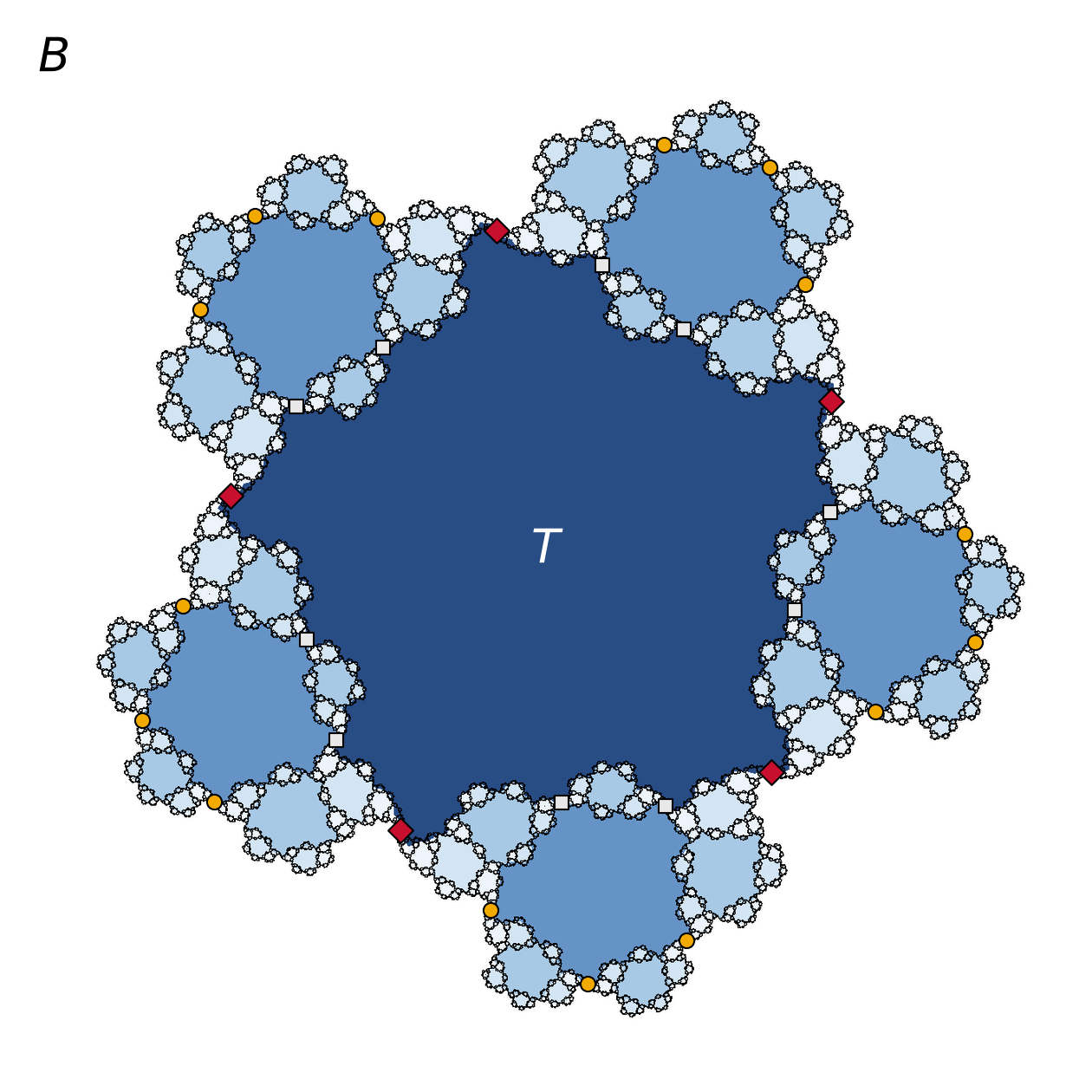}\\[4pt]
\includegraphics[width=0.43\textwidth]{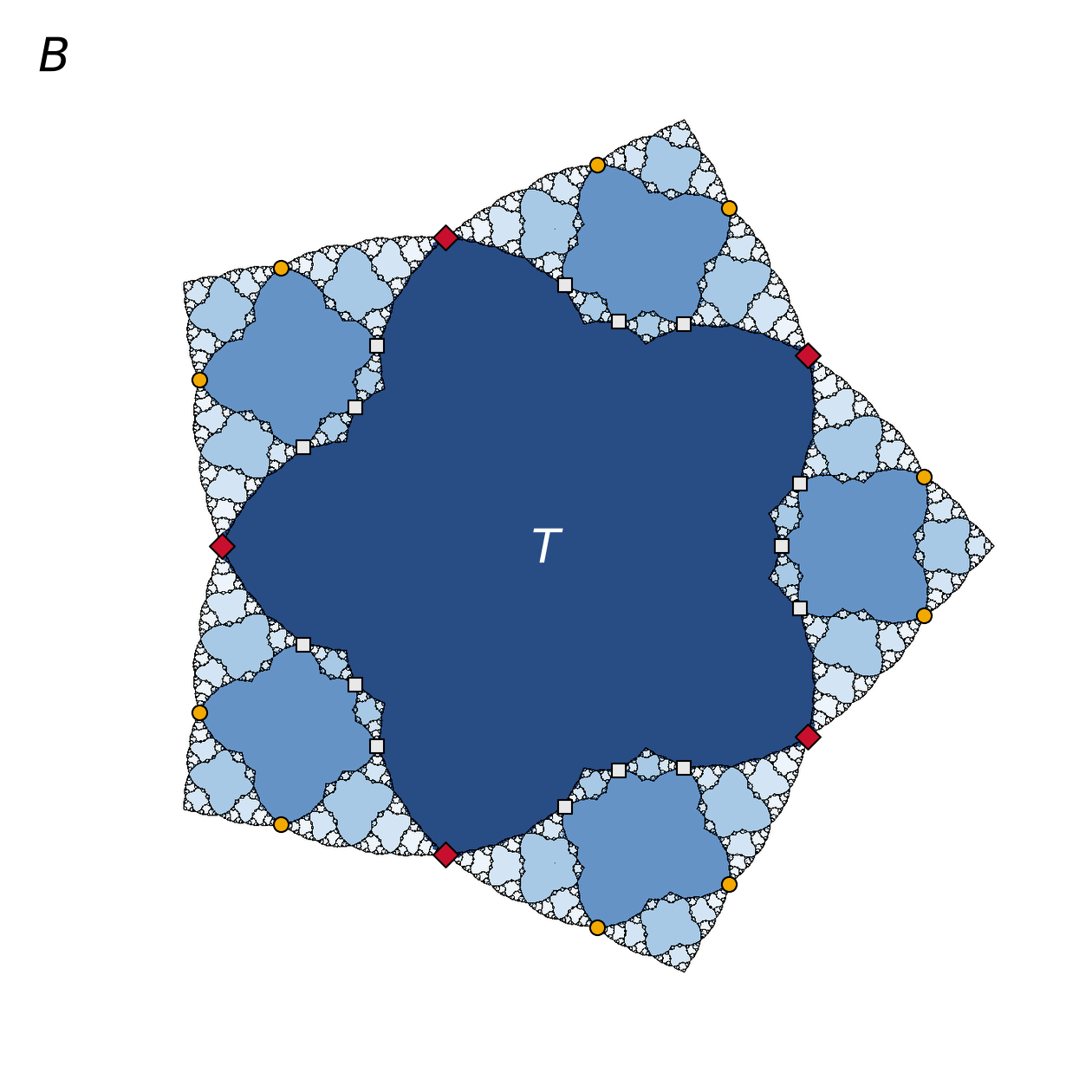}\hfill
\includegraphics[width=0.43\textwidth]{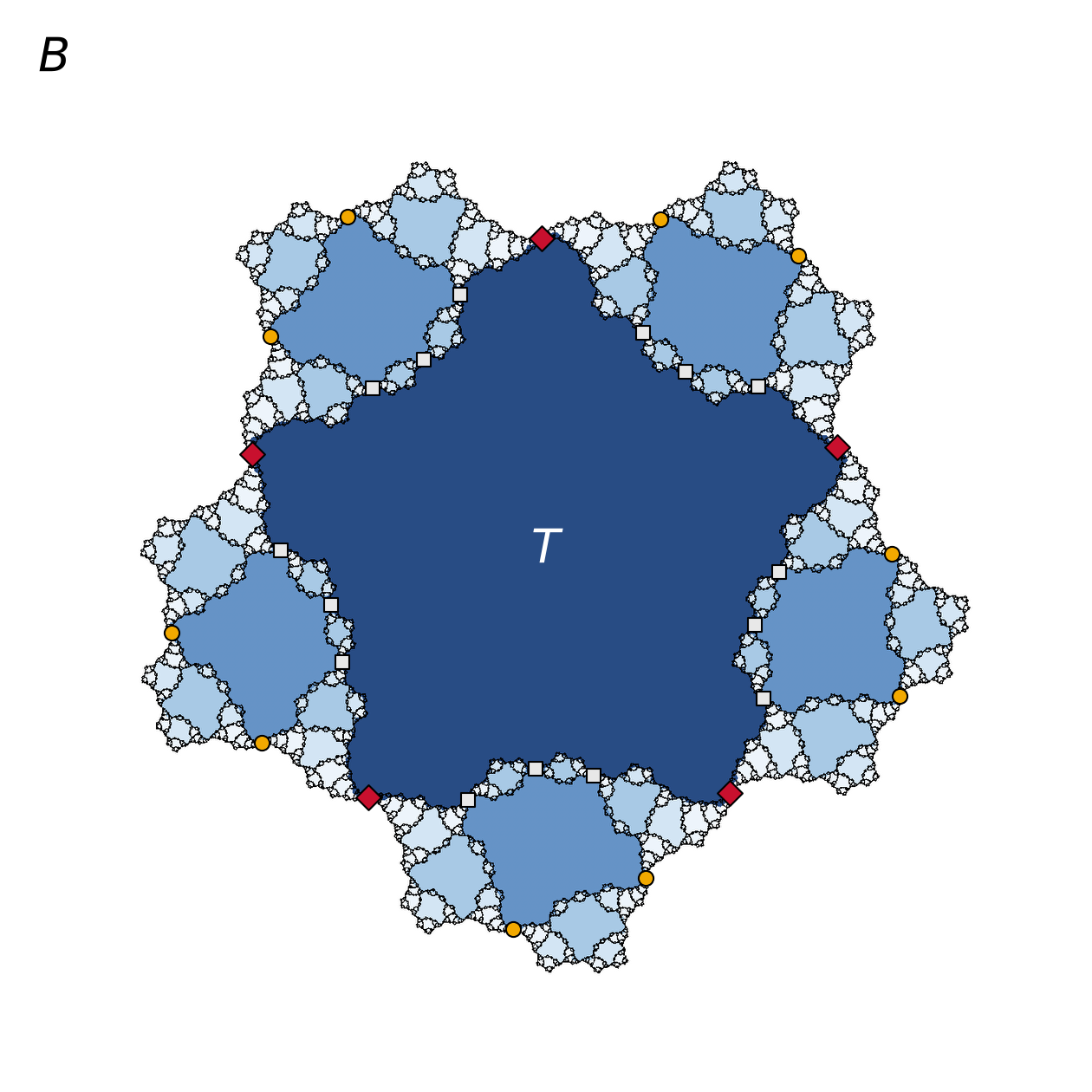}
\caption{Four gaskets of degree five, the Julia sets of four MS maps (every free critical point lies on $\partial B$ and is strictly preperiodic). Top: $z^4+\lambda/z$ (left) and $z^3+\lambda/z^2$ (right). Bottom: two maps $z^2+\lambda/z^3$. The two maps on the left have real parameters (Proposition~\ref{prop:real}). The parameters on the right, $\lambda\approx-0.21950+0.22335\,i$ and $\lambda\approx-0.01295+0.20415\,i$, were computed numerically,
and that these two maps are MS maps was checked only numerically (Section~\ref{subsec:pictures}). The basin $B$ is white, the trap door $T$ is dark, and the Fatou components of depth $1,2,3,\dots$ are drawn in successively lighter shades. The depth of a component other than $B$ is the least $k\ge0$ such that $R^k$ maps it onto $T$, and its corners are the points of its boundary which $R^k$ maps to free critical points. Diamonds
mark the free critical points, in which $B$ and $T$ touch. Each pentagon of depth one has $n$ corners on $\beta$ (discs) and
$m$ corners on $\tau$ (squares). Every component of depth $k\ge2$ has $m$ corners on one component of depth $k-1$, its \emph{parent}, and $n$ corners on other components (Theorem~\ref{thm:B}). Compare \cite[Fig.~8]{DRS07}. Julia sets of MS maps with different exponents are never
homeomorphic (Theorem~\ref{thm:D}). The set at the top left is homeomorphic to the pentagasket
(Theorem~\ref{thm:polygasket}).}
\label{fig:deg5}
\end{figure}

The best known example is $z^2-\tfrac{16}{27}z^{-1}$, whose Julia set is
homeomorphic to the Sierpi\'nski gasket (the Sierpi\'nski triangle). Figure~\ref{fig:deg5} shows four further examples. For the two on the right it was checked only numerically that they are MS maps.

The paper \cite{DRS07} treats the family $z^2+\lambda/z^2$ in detail. For an MS map in this family the Julia set is a
\emph{generalized Sierpi\'nski gasket}: it is obtained from a closed disc by removing an open curvilinear quadrilateral which
touches the boundary of the disc in its four corners, then removing a quadrilateral from each of the four remaining discs,
and so on. The last section of \cite{DRS07}, entitled ``The general case'', is one page long. It indicates how the analysis
extends to all exponents $n$ and $m$. Three of the statements made there are the subject of the present paper. We write $R=R_{\lambda,n,m}$ and $\tau^k=R^{-k}(\tau)$ for $k\ge0$. Each component $A$ of $\tau^k$ is mapped by $R^k$ onto $\tau$. The points of $A$ which $R^k$ maps to free critical points are the \emph{corners} of $A$, and the arcs into which the corners divide $A$ are its \emph{edges}. The three statements are:
\begin{enumerate}[label=\textup{(\roman*)},leftmargin=2.4em]
\item $\beta$, $\tau$ and all components of the sets $\tau^k$ are simple closed curves. For this the text
refers to \cite{DLU05} and \cite{DevaneyLook06}, which treat escaping critical orbits and the family $z^2+\lambda/z^2$,
respectively.
\item Lemma~5.1, which is stated there without proof: \emph{if $A$ is a component of $\tau^k$ with $k\ge1$, then exactly $m$
of the $n+m$ corners of $A$ lie in an edge of a single component of $\tau^{k-1}$.}
\item The final sentence: ``a generalization of the algorithm described for the family $F_\lambda(z)=z^2+\lambda/z^2$ in
Section~4 can be performed to distinguish when two Julia sets of MS maps in the family $R_{\lambda,n,m}$ are not
homeomorphic.''
\end{enumerate}
These statements have been quoted, and in part used, since then: for general exponents in
\cite[Section~2]{CHQSS21}, in the introduction of \cite{HXY25} and in the survey \cite[Section~3]{Silvestri26}, and for $n=m$ in \cite[Section~8]{Devaney13}. The purpose
of the present paper is to prove them for all $n\ge2$ and $m\ge1$, and to derive consequences for the topology of the Julia sets. A fourth
statement of that section, the existence of MS maps in every family, is proved here only for even $n$ (Proposition~\ref{prop:real}). For odd $n$ see Section~\ref{sec:problems}.

\subsection{The question and the results}
How much of the map can be recovered from its Julia set, if the Julia set is regarded only as a topological space? There is a reason for doubt: some of these
Julia sets have homeomorphisms onto themselves which map $\beta$ onto a curve that is not the boundary of any Fatou component (Example~\ref{ex:flip}). Nevertheless the Julia set determines the exponents $n$ and $m$ and, for MS maps, also the parameter $\lambda$ up to the symmetries of the parameter plane.

Most of our results do not need finite critical orbits. They hold for every map $R=R_{\lambda,n,m}$ which satisfies the following hypothesis:
\begin{itemize}[leftmargin=2.4em]
\item[\textup{(G)}] \emph{all free critical points lie on $\beta$, and $\beta$ is locally connected.}
\end{itemize}
Every MS map satisfies (G) by Lemma~\ref{lem:MS}.

\begin{mainresults}
Let $n\ge2$, $m\ge1$ and $N=n+m$, and let $R=R_{\lambda,n,m}$ satisfy \textup{(G)}. Let $J$ be its Julia set.
\begin{enumerate}[label=\textup{(\Alph*)},leftmargin=2.4em]
\item \textup{(Jordan curves.)} The curves $\beta$ and $\tau$ are Jordan curves, and they meet exactly in the $N$ free critical
points. Every component of $\tau^k$, $k\ge0$, is a Jordan curve with exactly $N$ corners.
\item \textup{(Corners lemma \cite[Lemma~5.1]{DRS07}.)} If $A$ is a component of $\tau^k$ with $k\ge1$, then exactly $m$ of the
$N$ corners of $A$ lie in $\tau^{k-1}$, and they lie in the interior of one edge of a single component of $\tau^{k-1}$.
The other $n$ corners of $A$ lie in $\beta\cup\tau^0\cup\dots\cup\tau^{k-2}$ (in $\beta$ if $k=1$).
\item \textup{(Gasket structure.)} $J$ is a generalized Sierpi\'nski gasket in the constructive sense of \cite{DRS07}: it is obtained by removing curvilinear $N$-gons step by step, and from the second step on, exactly $m$ corners of each removed $N$-gon lie on one edge of an $N$-gon removed one step earlier. If $J$ is locally connected, as for every MS map, it is also a generalized Sierpi\'nski gasket in the axiomatic sense of \cite{HXY25}. The boundaries of $B$ and $T$ have $N$ common points, those of any other pair of Fatou components at most $\max\{n,m\}$, and no point lies on the boundaries of three Fatou components. The set of free critical points
is the only set of $N$ points of $J$ whose removal leaves $N$ components.
\item \textup{(Invariants.)} The exponents are topological invariants: if $R_{\mu,n',m'}$ satisfies \textup{(G)} and its Julia set is homeomorphic to $J$, then $(n',m')=(n,m)$.
\end{enumerate}
For MS maps we have in addition:
\begin{enumerate}[label=\textup{(\Alph*)},leftmargin=2.4em,resume]
\item \textup{(Decision procedure.)} Let two MS maps be given by their exponents and by the external angle of one free
critical point each. These data determine the maps \textup{(}Proposition~\ref{prop:rigidity}\textup{)}, and a finite computation with
rational numbers decides whether the Julia sets are homeomorphic.
\item \textup{(Classification.)} The Julia sets of two MS maps $R_{\lambda,n,m}$ and $R_{\mu,n,m}$ with the same exponents are homeomorphic if and only if $\mu^{\,n-1}=\lambda^{n-1}$ or
$\mu^{\,n-1}=\bar\lambda^{\,n-1}$.
\end{enumerate}
\end{mainresults}

The six parts are Theorems~\ref{thm:A}--\ref{thm:F}. The statement of (A) on the sets $\tau^k$ belongs to Theorem~\ref{thm:B}, and the last sentence of (C) is Proposition~\ref{prop:cut}. The two senses of the word gasket are explained in Definitions~\ref{def:DRS} and~\ref{def:HXY}, and external angles in Section~\ref{sec:setting}.

Part~(A) proves statement~(i) of the last page of \cite{DRS07}, part~(B) proves statement~(ii), and (C) follows from (A) and (B). Part~(D) answers a question which is implicit in \cite[Fig.~8]{DRS07}, where Julia sets with the exponents $(3,2)$ and $(2,3)$ are compared (see Figure~\ref{fig:deg5}). Part~(E) is the algorithm announced in statement~(iii). For $n=m=2$ it adds a stopping criterion to the algorithm of \cite[Section~4]{DRS07}. Part~(F) is \cite[Theorem~4.3]{DRS07} for all exponents.

We also prove the following.
\begin{itemize}[leftmargin=2em]
\item \emph{Homeomorphisms which do not extend.} For even $n=m$ the Julia set of the real MS map has uncountably many homeomorphisms onto itself which do not extend to the
sphere (Example~\ref{ex:flip}). This is why Section~\ref{sec:invariants} works with cut sets and not with Fatou components. If $n\ne m$, or if the invariant $\kappa$ of Section~\ref{subsec:kappa} is not $\tfrac12$, then $J$ has only the obvious symmetries (Corollary~\ref{cor:homeo}).
\item \emph{The Julia set determines the map.} If two maps $R_{\lambda,n,m}$ and $R_{\mu,n',m'}$ which satisfy (G) have the
same Julia set, then $(n,m,\lambda)=(n',m',\mu)$ (Corollary~\ref{cor:determined}).
\item \emph{Real parameters.} If $n$ is even, the family $R_{\lambda,n,m}$ contains exactly one map with a real parameter $\lambda_*$ which satisfies
(G), and it is an MS map. For $(n,m)=(2,1)$, $(2,2)$ and $(4,2)$ one obtains $\lambda_*=-\tfrac{16}{27}$, $-\tfrac{3+2\sqrt2}{16}$ and $-\tfrac49$. If $n$ is odd, there is none (Proposition~\ref{prop:real}).
\item \emph{Polygaskets.} For every $N\ge3$ which is not divisible by $4$, the \emph{polygasket} generated by a regular $N$-gon (the
Sierpi\'nski gasket for $N=3$, the pentagasket, the hexagasket, and so on) is homeomorphic to the Julia set of the real MS
map with exponents $n=2\lfloor N/4\rfloor+2$ and $m=N-n$. The homeomorphism is a quasisymmetric conjugacy onto a
piecewise linear map (Theorem~\ref{thm:polygasket}). This was known for $N=3$ and essentially for $N=6$ \cite{Kameyama00,ERS10}, and it was conjectured for general $N$ in \cite{Silvestri26}.
\end{itemize}
Table~\ref{tab:dictionary} relates the statements of \cite{DRS07} to the results of this paper. The numbered theorems, propositions, lemmas, corollaries and examples have also been proved in the proof assistant Lean. The paper as a whole is not formalised. Appendix~\ref{sec:lean} lists for each of these statements in which form it has been proved.

\begin{table}[t]
\centering
\caption{The statements of \cite{DRS07} and the corresponding results of this paper. In \cite{DRS07} the proofs are given
for $n=m=2$; for Theorem~4.3 see Remark~\ref{rem:classification}. The results in the right-hand column hold for $n\ge2$, $m\ge1$.}\label{tab:dictionary}
\smallskip
{\small
\begin{tabular}{@{}H{0.27\textwidth}H{0.37\textwidth}H{0.29\textwidth}@{}}
\toprule
\cite{DRS07} & statement & this paper\\
\midrule
Section~3.1 and Section~5 (with references) & $\beta$, $\tau$ and the components of $\tau^k$ are simple closed curves &
Theorem~\ref{thm:A}, Lemma~\ref{lem:pieces}\\\tabsep
Lemma~3.2; Lemma~5.1 (without proof) & $m$ of the $n+m$ corners lie in one edge of a component of $\tau^{k-1}$ &
Theorem~\ref{thm:B}\\\tabsep
Theorem~3.1; Introduction, Sections~2.2 and~5 & $J$ is a generalized Sierpi\'nski gasket & Theorem~\ref{thm:C}\\\tabsep
Theorem~3.3, Propositions~3.9--3.11 & $\Crit$ is the only set of $N$ points whose removal leaves $N$ components &
Proposition~\ref{prop:cut}\\\tabsep
Proposition~3.6 & the cells shrink & Proposition~\ref{prop:shrink}\\\tabsep
Proposition~3.12 & homeomorphisms respect corners and components & Lemma~\ref{lem:canonical} (corners and pieces; for components see Example~\ref{ex:flip})\\\tabsep
Section~4 & symbolic model; comparison of two parameters & Lemma~\ref{lem:coding}, Theorem~\ref{thm:E}\\\tabsep
Theorem~4.3 & parameters with $\kappa(\mu)\ne\pm\kappa(\lambda)$ give non-homeomorphic Julia sets & Section~\ref{subsec:kappa},
Theorem~\ref{thm:F}\\\tabsep
Section~5, text on Fig.~8 & exponents $(3,2)$ and $(2,3)$ can be told apart & Theorem~\ref{thm:D}\\\tabsep
Section~5, last sentence & the algorithm generalizes & Theorem~\ref{thm:E}\\
\bottomrule
\end{tabular}}
\end{table}

\subsection{Methods}
The proofs use only classical tools and three ideas.

\emph{Rays and rotations.} The \emph{external rays} are the curves in $B$ which correspond to the radii under a conformal map of $B$ onto the exterior of a disc. They start at $\infty$, are numbered by angles in $\R/\Z$, and land on $\beta$ if $\beta$ is locally connected. Suppose that two of them land at the same point $p$. Together with $p$ and $\infty$ they form a Jordan curve. The rotation
by $e^{2\pi i/N}$ maps them to two rays which land at a different point. So the rotated rays are different from the first two, and together with their common landing point, which is not on the curve, they lie on one side of it. If the angles of the first two rays had a distance of at least $\tfrac1N$ on the circle, then a rotated ray would coincide with one of them, or the two rotated rays would lie on different sides of the curve. Hence the angles of two rays which land together
have a distance $d<\tfrac1N$ on the circle. The map $R$ multiplies the angles by $n$, and the image rays land together again. Their distance is $nd$ or $1-nd$, and it is less than $\tfrac1N$ as well. Because of the pole, $1-nd>1-\tfrac nN=\tfrac mN\ge\tfrac1N$, so the new distance is $nd$. By repetition $n^kd<\tfrac1N$ for all $k$, which is impossible for $d>0$. So different rays land at different points, and $\beta$ is a Jordan curve (Theorem~\ref{thm:A}). The argument uses no finiteness of critical orbits and no involution. For $n=m$ the involution $z\mapsto\lambda^{1/n}/z$, which exchanges $B$ and $T$, is an important tool, but for $n\ne m$ it has no counterpart (Remark~\ref{rem:noinvolution}).

\emph{Counting angles.} The map $R$ multiplies external angles of $B$ by $n$ and the corresponding \emph{internal} angles of $T$ by $m$. The
complement of $\overline B\cup\overline T$ consists of $N$ sectors, each bounded by an arc of $\beta$ of angular length $\tfrac1N$
and an arc of $\tau$ of angular length $\tfrac1N$. Hence the boundary of a sector is mapped onto $\beta$ exactly once, the two
arcs covering $\beta$ in the proportion $n:m$. Of the $N$ equally spaced critical points on $\beta$ exactly $n$ lie on the first part and exactly $m$ on the second, because the common endpoints of the two parts are critical values and hence not critical points (Lemma~\ref{lem:norel}). Pulling back by the inverse branches gives the corners lemma at all levels
(Theorem~\ref{thm:B}) and the structure of the Julia set (Theorem~\ref{thm:C}).

\emph{Cut sets.} A homeomorphism between two Julia sets need not extend to the sphere (Example~\ref{ex:flip}), so it need not map boundaries of Fatou components to boundaries of Fatou components. But it maps finite sets which disconnect one Julia set to finite sets which disconnect the other. If the free critical points are removed from $J$, then $N$ components are left, and no other $N$ points have this property. The closure of each of these components, a \emph{piece} of the first level, is homeomorphic to the whole Julia set, so the same decomposition applies to it. By induction, every homeomorphism maps pieces to pieces and corners to corners at all levels (Lemma~\ref{lem:canonical}). The unordered pair of the exponents can then be read off by counting pieces (Theorem~\ref{thm:D}(a)), and
for MS maps a homeomorphism can be constructed level by level, with finitely many cases to distinguish because the
critical orbits are finite (Theorem~\ref{thm:E}). It also carries the orbits of the critical values along, and these determine the ordered pair of the exponents and the parameter up to symmetries (Theorem~\ref{thm:F}).

\subsection{Background and related work}

The maps $z^n+\lambda/z^m$ are singular perturbations of $z\mapsto z^n$ and are often called McMullen maps
\cite{McMullen88,Steinmetz06}. Devaney and his coauthors studied them in a long series of papers. The survey
\cite{Devaney13} gives an overview. If the free critical orbits tend to $\infty$, the escape trichotomy of Devaney, Look
and Uminsky \cite{DLU05} applies: the Julia set is a Cantor set, a Cantor set of simple closed curves or a Sierpi\'nski
curve, that is, a set homeomorphic to the Sierpi\'nski carpet. The complementary domains of such a set have pairwise disjoint closures. For MS maps the critical orbits do not escape. Their Julia sets are
connected, but they are not Sierpi\'nski curves, since $B$ and $T$ touch. The map
$z^2-\tfrac{16}{27}z^{-1}$ was first found by Ushiki \cite{Ushiki91}, see \cite[Section~1 and Section~2, Example~1]{Kameyama00}; see also \cite{Devaney04}. MS maps and
their gaskets were introduced in \cite{BDLMSSU06,DRS07}.

The question whether $\beta$ is a Jordan curve has a history of its own. For $z^2+\lambda/z^2$ Devaney and Look
\cite{DevaneyLook06} proved it in several cases (Remark~\ref{rem:jordanlit}(i)). For $n=m\ge3$, Qiu, Wang and Yin \cite{QWY12} proved that $\beta$ is a Jordan curve whenever the Julia
set is not a Cantor set, and Qiu, Roesch, Wang and Yin \cite{QRWY15} proved that the boundaries of the hyperbolic components in
the parameter plane are Jordan curves. Both papers answer questions which Devaney had posed at the Snowbird conference on
the 25th anniversary of the Mandelbrot set. In \cite{QRWY15} it is also shown that the boundary of the unbounded hyperbolic
component $\mathcal H_0$ (the set of parameters for which the Julia set is a Cantor set) consists of the parameters for which $\beta$ contains the free critical points or a parabolic
cycle. In particular, it contains the parameters of all MS maps with these exponents. Building on this, He, Xiao and Yang \cite{HXY25} proved that for $n=m\ge3$ and every parameter on
$\partial\mathcal H_0$ the Julia set is a generalized Sierpi\'nski gasket in the sense of an axiomatic definition which they
introduce, and they guess the result to be true for $n\ne m$ as well. Their paper also contains a general
criterion for gasket Julia sets, from which the Jordan curve property of $\beta$ and $\tau$ for MS maps with arbitrary
exponents can be derived indirectly, by passing to a quotient map (Remark~\ref{rem:jordanlit}).

For postcritically finite maps with $n=m\ge2$, Gao, Yang and Zeng \cite{GYZ26} recently determined the quasisymmetries of
the Julia sets, that is, in their terminology, the quasisymmetric maps which extend to orientation preserving
homeomorphisms of the sphere, and classified these Julia sets up to quasisymmetric equivalence. Quasisymmetries in the
metric sense are studied for finitely ramified Julia sets by Belk and Forrest \cite{BelkForrest25}. Conjugacies between
rational maps on their Julia sets and expanding maps on self-similar sets go back to Kameyama \cite{Kameyama00}; Ero\u{g}lu,
Rohde and Solomyak \cite{ERS10} proved that such conjugacies are quasisymmetric under natural conditions, and the survey
\cite{Silvestri26} describes the connection with the maps studied here. The Julia sets of MS maps have also been studied as spaces on which one can do
analysis: diffusions \cite{CHQSS21} and, for the family $z^2+\lambda/z^2$ under combinatorial assumptions,
removability for Sobolev functions \cite{Ntalampekos20}. For gasket Julia sets in which two complementary domains touch in at
most one point, a class which does not contain the Julia sets of MS maps, there are results on uniformisation by round gaskets
\cite{LN24} and on quasiconformal non-equivalence with limit sets of Kleinian groups \cite{LuoZhang25}.

What is new here? For $n=m=2$, parts (A)--(C) are
essentially results of \cite{DevaneyLook06,DRS07}. For $n=m\ge3$ the Jordan curve property and the gasket property in the
axiomatic sense are known \cite{QWY12,HXY25,GYZ26}. The corners lemma (B) is stated in \cite[Lemma~5.1]{DRS07}, and
its level-one case is observed in \cite[Section~2]{CHQSS21}. For $n=m$ the proof of \cite[Lemma~7.2]{GYZ26} shows that
$\{B,T\}$ is the only pair of Fatou components with $2n$ common boundary points, and \cite[Lemma~2.6]{HXY25} gives the bound
$2n$ for all pairs. We do not know of a published proof of (B) at all levels, or of the bound $\max\{n,m\}$ in
(C). For $n\ne m$ and critical points on $\beta$ we do not know of a published proof of (A), (B) or (C), apart from the
indirect derivation of (A) and of the gasket property in the axiomatic sense for MS maps mentioned above. Part (F) is stated for $n=m=2$ in \cite{DRS07} and for $n=m$ in \cite{Devaney13}. For $n=m$ and homeomorphisms which extend to the sphere it follows from \cite{GYZ26} (Remark~\ref{rem:classification}). Parts (D) and (E), the proof of part (F) for all exponents and for arbitrary homeomorphisms, the theorem on polygaskets for $N\ne3,6$ and the examples of
homeomorphisms which do not extend to the sphere are new, as far as we know. The description of the real parameters is modelled on
\cite[Section~8]{Devaney13} and \cite[Section~4]{BDLMSSU06}, where the parameters $-\tfrac{16}{27}$ and
$-\tfrac{3+2\sqrt2}{16}$ are described. For $n=m\ge3$ compare the parametrisation of $\partial\mathcal H_0$ in
\cite{QRWY15}. Details are given in Remarks~\ref{rem:jordanlit}, \ref{rem:Cknown} and~\ref{rem:classification}.

\subsection{How to read this paper}
Section~\ref{sec:setting} contains the coordinates on $B$ and $T$ and the
definitions of MS maps and of (G). Section~\ref{sec:jordan} proves Theorem~\ref{thm:A},
Section~\ref{sec:sectors} Theorem~\ref{thm:B}, and
Section~\ref{sec:gasket} Theorem~\ref{thm:C}. Section~\ref{sec:invariants} deals with cut sets, with
the decomposition of $J$ into pieces and with the unordered pair of the exponents (Theorem~\ref{thm:D}(a)). Section~\ref{sec:model} contains the symbolic model, Theorem~\ref{thm:E}, the symmetries of the parameter plane, rigidity, Theorem~\ref{thm:F} and the rest of Theorem~\ref{thm:D}. Section~\ref{sec:examples} treats the real
parameters and the polygaskets, and
Section~\ref{sec:problems} contains open problems. Appendix~\ref{sec:tools} explains the methods and the quoted theorems for readers who do not work with external rays every day. Finite critical orbits are used in Sections~\ref{sec:setting}--\ref{sec:gasket} only for Lemma~\ref{lem:MS}, which shows that MS maps satisfy~(G), and for Proposition~\ref{prop:shrink}.

\emph{How the proofs are written.} A proof which rests on one idea is written as running text. A proof with two or more ideas is divided into \emph{blocks}, one for each idea. A block has a statement and a short reason, which begins with the word \emph{Why} and ends with the sign $\triangleleft$. A reader who believes a statement can skip its reason. If a theorem or lemma has several parts and each part needs one idea, the parts take the place of the blocks. The blocks are numbered anew in every proof and are cited only there. What is needed elsewhere is stated as a lemma. Appendix~\ref{sec:lean} relates the blocks to the proofs in Lean.

\emph{Shorter routes.} The statements (i) and (ii) of \cite{DRS07} and the gasket structure are proved completely by the end of Section~\ref{sec:gasket}. A reader who wants the
ideas with few proofs can read Section~\ref{sec:intro}, the proof of Theorem~\ref{thm:A}, Section~\ref{sec:sectors} up to Lemma~\ref{lem:level1}, Example~\ref{ex:flip} and Section~\ref{subsec:classification}, taking for granted Theorem~\ref{thm:C}, the notation for cells and pieces, Lemmas~\ref{lem:JminusCrit} and~\ref{lem:canonical}, and Section~\ref{subsec:kappa}. For the examples, Section~\ref{sec:examples} can be read after Section~\ref{sec:setting}, taking Theorems~\ref{thm:A}--\ref{thm:C},
Lemma~\ref{lem:coding} and Section~\ref{subsec:kappa} for granted.

Table~\ref{tab:notation} lists the notation which is used throughout the paper.

\begin{table}[t]
\centering
\caption{Notation.}\label{tab:notation}
\smallskip
{\small
\begin{tabular}{@{}lll@{}}
\toprule
symbol & meaning & introduced in\\
\midrule
$N$, $\omega$, $\rho$ & $N=n+m$, $\ \omega=e^{2\pi i/N}$, $\ \rho(z)=\omega z$ & Section~\ref{sec:setting}\\[2pt]
$B$, $T$, $\beta$, $\tau$ & immediate basin of $\infty$, trap door, $\beta=\partial B$, $\tau=\partial T$ & Section~\ref{sec:setting}\\[2pt]
$\Crit$ & the set of the $N$ free critical points & Section~\ref{sec:setting}\\[2pt]
$\gamma(\theta)$, $\delta(t)$ & the points of $\beta$ and $\tau$ with external angle $\theta$ and internal angle $t$ & Section~\ref{sec:setting}\\[2pt]
(G) & $\Crit\subset\beta$, and $\beta$ is locally connected & Definition~\ref{def:G}\\[2pt]
$\theta_j$, $c_j$, $v_j$ & $\theta_j=\theta_0+\tfrac jN$, $\ c_j=\gamma(\theta_j)\in\Crit$, $\ v_j=R(c_j)$ & Section~\ref{sec:sectors}\\[2pt]
$\Omega$, $S_j$, $g_j$ & $\Omega=\Chat\setminus\overline B$, the $N$ sectors, $R^{-1}(\Omega)=\bigcup_jS_j$, $\ g_j=(R|_{\overline{S_j}})^{-1}$ & Section~\ref{sec:sectors}\\[2pt]
$G_w$, $S_w$, $U_w$, $K_w$ & $G_w=g_{j_0}\circ\dots\circ g_{j_{k-1}}$; $\ G_w(\Omega)$, $G_w(T)$, $G_w(\Crit)$ & Section~\ref{sec:sectors}\\[2pt]
$a_j$, $e_j$ & the arcs $\overline{S_j}\cap\beta$ and $\overline{S_j}\cap\tau$ of $\partial S_j$ & Section~\ref{sec:sectors}\\[2pt]
$\tau^k$ & $R^{-k}(\tau)$ & Section~\ref{sec:intro}\\[2pt]
$c(E,E')$ & the number of common boundary points of two Fatou components & Section~\ref{sec:gasket}\\[2pt]
$J_w$, $X_j$ & the pieces $J_w=J\cap\overline{S_w}=G_w(J)$; $\ X_j=J_j\setminus\{c_j,c_{j+1}\}$ & Section~\ref{sec:invariants}\\[2pt]
$\Sigma_N$, $\pi$, $\xi_j$ & sequences in $\Z/N$, coding map $\Sigma_N\to J$, address of $v_j$ & Lemma~\ref{lem:coding}\\[2pt]
$\ix(y)$, $\varepsilon(h)$ & index $l$ of the set $X_l$ which contains $y$; sign of a homeomorphism & Section~\ref{sec:invariants}\\[2pt]
$\kappa$ & $N(n-1)\,\theta_0\in\T$ & Section~\ref{subsec:kappa}\\
\bottomrule
\end{tabular}}
\end{table}

\section{The family, its two special Fatou components, and their coordinates}\label{sec:setting}

This section provides coordinates on $B$ and $T$ in which $R$ is a power map. If $\beta$ is locally connected, they extend to the boundary (Lemma~\ref{lem:rays}), and questions about $\beta$ and $\tau$ become questions about angles.

\subsection{Notation}

Throughout, $n\ge 2$ and $m\ge 1$ are integers, $N=n+m\ge 3$, $\lambda\in\C\setminus\{0\}$, and
\[
  R(z)=R_{\lambda,n,m}(z)=z^n+\frac{\lambda}{z^m}
\]
is regarded as a rational map of degree $N$ of the Riemann sphere $\Chat$.
We write $\omega=e^{2\pi i/N}$ and $\rho(z)=\omega z$, and we denote by $\T=\R/\Z$ the circle of angles.
Multiplication by an integer $q$ is a well defined map $\T\to\T$.
The open unit disc is $\D$, and $\Dstar=\Chat\setminus\overline{\D}$.

A \emph{Jordan curve} is a homeomorphic image of a circle in $\Chat$, an \emph{arc} is a homeomorphic image of $[0,1]$, and a
\emph{Jordan domain} is one of the two components of the complement of a Jordan curve.
We shall use two classical facts about a Jordan domain $D$ with boundary curve $C$. First,
$\overline D=D\cup C$. Second, every conformal isomorphism $h\colon\D\to D$ extends to a homeomorphism
$\overline\D\to\overline D$ (Carath\'eodory, see \cite[Theorem~2.6]{Pommerenke92}). The theorems of \cite{Pommerenke92}
which we quote are stated for bounded domains in $\C$. They apply to the domains considered here after a M\"obius
change of coordinates, because the complements of these domains have interior points.

\subsection{Symmetry and critical points}
Since $\omega^{-m}=\omega^{n}$, the map $R$ satisfies
\begin{equation}\label{eq:sym}
  R\circ\rho=\rho^{\,n}\circ R ,\qquad\text{hence}\qquad R^k\circ\rho=\rho^{\,n^k}\circ R^k\quad(k\ge 1).
\end{equation}
Consequently $\rho$ maps the Fatou set $F=F(R)$ and the Julia set $J=J(R)$ onto themselves: the family $(R^k)$ is normal
near $\rho(z)$ if and only if it is normal near $z$, because the maps $\rho^{\,j}$ are finitely many rotations.

Near $\infty$ the map $R$ behaves like $z\mapsto z^n$: it fixes $\infty$ and takes every value close to $\infty$ exactly $n$ times there. So $\infty$ is a fixed point of \emph{local degree} $n$. As $n\ge2$, it is a critical point, and a fixed point which is a critical point is called \emph{superattracting}. In the same way $0$ is a pole of order $m$, that is, $R$ has local degree $m$ there.
The remaining critical points are the $N$ solutions of
\begin{equation}\label{eq:crit}
   c^{N}=\frac{m\lambda}{n}.
\end{equation}
They are simple, because $R''(c)=nN\,c^{\,n-2}\neq 0$ at each of them. We call them the \emph{free critical points} and write
$\Crit$ for the set they form. Clearly $\rho(\Crit)=\Crit$, and the critical values are $R(c)=\tfrac{N}{m}\,c^{\,n}$.
Together with $\infty$ (multiplicity $n-1$) and $0$ (multiplicity $m-1$) these are all $2N-2$ critical points of $R$.

We denote by $B$ the immediate basin of $\infty$, that is, the component of $F$ containing $\infty$, and by $T$ the
component of $F$ containing~$0$. As in \cite{DRS07} we write
\[
   \beta=\partial B,\qquad \tau=\partial T ,
\]
and we call $T$ the \emph{trap door} whenever $T\neq B$. Both $B$ and $T$ are invariant under $\rho$, because $\rho$ permutes the
components of $F$ and fixes $0$ and $\infty$.

\subsection{Coordinates on \texorpdfstring{$B$}{B} and \texorpdfstring{$T$}{T}}
The content of the following lemma is well known. For the symmetries and the
B\"ottcher coordinate on $B$ see \cite{DLU05}. We include the short proof because we need the precise form of the
symmetries, also on $T$.

\begin{lemma}[Two coordinates]\label{lem:coord}
Suppose that no free critical value lies in $B$. Then:
\begin{enumerate}[label=\textup{(\alph*)}]
\item $B$ is simply connected, $0\notin B$, and there is a unique conformal isomorphism $\varphi\colon B\to\Dstar$ with
$\varphi(\infty)=\infty$, $\varphi(z)/z\to 1$ as $z\to\infty$, and
\[
   \varphi\circ R=\varphi^{\,n},\qquad \varphi\circ\rho=\rho\circ\varphi .
\]
\item $T\cap B=\emptyset$, $R^{-1}(B)=B\cup T$, the map $R\colon T\to B$ is proper (preimages of compact sets are compact) of degree $m$ and has no critical point other than $0$, and there
is a conformal isomorphism $\chi\colon T\to\Dstar$ with $\chi(0)=\infty$ and
\[
   \chi^{\,m}=\varphi\circ R,\qquad \chi\circ\rho=\rho^{-1}\circ\chi .
\]
\end{enumerate}
\end{lemma}

\begin{proof}
The classical theorem on the B\"ottcher coordinate at $\infty$ gives $\varphi$, and we pull $\varphi$ back by $R\colon T\to B$ to obtain $\chi$. The proof has three blocks. How to read them is explained in Section~\ref{sec:intro}.

\begin{block}{The coordinate of $B$}\label{blk:coordB}
Part \textup{(a)} of the lemma holds, and $\infty$ is the only preimage of $\infty$ in $B$.
\end{block}
\why Near $\infty$ we have $R(z)=z^n(1+\lambda z^{-N})$. So there is a B\"ottcher coordinate $\varphi$ with $\varphi\circ R=\varphi^{\,n}$ and $\varphi(z)/z\to1$, defined near $\infty$. By \cite[Theorem~9.3]{Milnor06} there are two cases. Either $\varphi^{-1}$ extends to a conformal
isomorphism $\Dstar\to B$. Or it extends only to a domain $\{|w|>r\}$ with some $r>1$, and there is a critical point $x\in B$ on the boundary of the image of this domain. We show that the second case is impossible. Here $x\ne\infty$, because $x$ is a boundary point of a domain which contains $\infty$. As $x$ is a limit of points $\varphi^{-1}(w)$ with $|w|\to r$, its image $R(x)$ is a limit of points $\varphi^{-1}(w^n)$ with $|w^n|\to r^n<\infty$. So $R(x)\ne\infty$, and hence $x\ne0$. Then $x$ is a free critical point, and its critical value lies in $B$, against the assumption.

So the first case holds, and $R$ on $B$ is conjugate to $w\mapsto w^n$ on $\Dstar$. Hence $\infty$ is the only preimage of $\infty$ in $B$, and $0\notin B$.
If $\varphi_1$ is another conformal isomorphism with the same normalisation, then $\varphi_1\circ\varphi^{-1}$ is an automorphism of $\Dstar$ which fixes $\infty$, that is, a rotation, and by the normalisation it is the identity. The map $\varphi_1=\rho^{-1}\circ\varphi\circ\rho$ is of this kind, because $\rho(B)=B$ and $\varphi_1(z)/z=\varphi(\omega z)/(\omega z)\to1$. This gives $\varphi\circ\rho=\rho\circ\varphi$.
\eob

\begin{block}{The preimage of $B$}\label{blk:twopre}
$T\cap B=\emptyset$ and $R^{-1}(B)=B\cup T$. The map $R\colon T\to B$ is proper of degree $m$, and $T$ contains no critical point other than~$0$.
\end{block}
\why By Block~\ref{blk:coordB}, $0\notin B$, so $T\neq B$. Since $R(0)=\infty$, $T$ is a component of $R^{-1}(B)$. Every component of $R^{-1}(B)$ is mapped onto $B$, so it contains a preimage of $\infty$, that is, $\infty$ or $0$. Hence $R^{-1}(B)=B\cup T$. The restriction of $R$ to a component of $R^{-1}(B)$ is proper. Of the $N$ preimages of a point of $B$, counted with multiplicity, $n$ lie in $B$, because $\varphi\circ R=\varphi^{\,n}$ there. So $m$ lie in $T$. If a free critical point were in $T$, its critical value would lie in $B$, against the hypothesis of the lemma.
\eob

\begin{block}{The coordinate of $T$}\label{blk:coordT}
There is a conformal isomorphism $\chi\colon T\to\Dstar$ with $\chi(0)=\infty$, $\chi^{\,m}=\varphi\circ R$ and $\chi\circ\rho=\rho^{-1}\circ\chi$.
\end{block}
\why By Blocks~\ref{blk:coordB} and~\ref{blk:twopre}, $\varphi\circ R\colon T\setminus\{0\}\to\C\setminus\overline\D$ is a covering of degree $m$, and $T\setminus\{0\}$ is connected. The same is true for $w\mapsto w^m$ on $\C\setminus\overline\D$. Since the
fundamental group of $\C\setminus\overline\D$ is $\Z$, the two coverings are isomorphic \cite[Section~1.3]{Hatcher02}: there is a homeomorphism
$\chi\colon T\setminus\{0\}\to\C\setminus\overline\D$ with $\chi^m=\varphi\circ R$. It is holomorphic, being locally a branch of
$(\varphi\circ R)^{1/m}$, and it extends to $0$ with $\chi(0)=\infty$.

For the last equation, $(\chi\circ\rho)^m=\varphi\circ\rho^{\,n}\circ R=\omega^{n}\chi^m$ by~\eqref{eq:sym}. Hence $\chi\circ\rho=u\,\chi$
with a constant $u$, because $T\setminus\{0\}$ is connected. As $z\to0$, we have $\chi(z)^m=\varphi(R(z))=\lambda z^{-m}(1+o(1))$, that is, $(z\chi(z))^m\to\lambda$. So the holomorphic function $z\chi(z)$ is bounded near $0$. Hence it has a limit $a$, and $a^m=\lambda\ne0$. Therefore
\[
   u=\lim_{z\to0}\frac{\chi(\omega z)}{\chi(z)}=\lim_{z\to0}\frac{\omega z\,\chi(\omega z)}{\omega\, z\chi(z)}=\omega^{-1}. \tag*{$\triangleleft$}
\]

\medskip
Part~(a) is Block~\ref{blk:coordB}, and (b) is contained in Blocks~\ref{blk:twopre} and~\ref{blk:coordT}.
\end{proof}

\begin{remark}\label{rem:orientation}
The coordinate $\chi$ behaves like $a/z$ near the origin. This is the reason for the sign in $\chi\circ\rho=\rho^{-1}\circ\chi$:
a positive rotation of the plane corresponds to a \emph{negative} rotation of the internal angle of $T$.
The coordinate $\chi$ is unique up to multiplication by an $m$-th root of unity. We fix one choice. A different one shifts all internal angles by the same multiple of $\tfrac1m$ (compare Remark~\ref{rem:explicit}).
\end{remark}

\subsection{Extension to the boundary}
The next lemma will be used twice: for the trap door (Lemma~\ref{lem:rays}) and for the sectors (Proposition~\ref{prop:sectors}).

\begin{lemma}[Boundary extension]\label{lem:ext}
Let $\psi\colon\D\to V$ be a conformal isomorphism onto a domain $V\subset\Chat$, and let $Q$ be a rational map of degree at least one
such that $Q\circ\psi$ extends continuously to $\overline\D$. Then $\psi$ extends continuously to $\overline\D$.
If, moreover, the extension of $Q\circ\psi$ is injective on $\overline\D$, then $\psi$ extends to a homeomorphism
$\overline\D\to\overline V$, the domain $V$ is a Jordan domain, and $Q$ maps $\overline V$ homeomorphically onto
$Q(\overline V)$.
\end{lemma}

\begin{proof}
The possible boundary values of $\psi$ at a point form a connected set, and $Q$ maps this set to one point. As $Q$ has finite fibres, there is only one boundary value.

Let $\Psi$ be the continuous extension of $Q\circ\psi$. For $\zeta\in\partial\D$ and $\varepsilon>0$ put
$\D_\varepsilon(\zeta)=\{w\in\D:|w-\zeta|<\varepsilon\}$ and
\[
   C(\zeta)=\bigcap_{\varepsilon>0}\overline{\psi(\D_\varepsilon(\zeta))} .
\]
This is the set of all limits of sequences $\psi(w_k)$ with $w_k\in\D$ and $w_k\to\zeta$.

\begin{block}{$C(\zeta)$ is connected}\label{blk:cluster}
For every $\zeta\in\partial\D$ the set $C(\zeta)$ is non-empty, compact and connected.
\end{block}
\why The sets $\D_\varepsilon(\zeta)$ are connected, so $C(\zeta)$ is a decreasing intersection of non-empty compact connected sets.
\eob

\begin{block}{$C(\zeta)$ is a point}\label{blk:clusterpoint}
For every $\zeta\in\partial\D$ the set $C(\zeta)$ consists of one point. We call it $\psi(\zeta)$.
\end{block}
\why By continuity of $Q$ and $\Psi$,
\[
   Q(C(\zeta))\subset\bigcap_{\varepsilon>0}\overline{\Psi(\D_\varepsilon(\zeta))}=\{\Psi(\zeta)\} .
\]
So $C(\zeta)$ is a subset of the finite set $Q^{-1}(\Psi(\zeta))$. By Block~\ref{blk:cluster} it is connected and not empty, hence a single point.
\eob

\begin{block}{The extension is continuous}\label{blk:extcont}
The extended map $\psi\colon\overline\D\to\Chat$ is continuous, and $Q\circ\psi=\Psi$ on $\overline\D$.
\end{block}
\why Let $w_k\to\zeta\in\partial\D$ in $\overline\D$, and let $\varepsilon>0$. For all large $k$
the point $\psi(w_k)$ lies in $\overline{\psi(\D_\varepsilon(\zeta))}$. For $w_k\in\D$ this is clear, and for $w_k\in\partial\D$ it holds because
$\D_{\varepsilon'}(w_k)\subset\D_\varepsilon(\zeta)$ for small $\varepsilon'$. So every limit point of $(\psi(w_k))$ belongs to $C(\zeta)=\{\psi(\zeta)\}$. The equation extends from $\D$ to $\overline\D$ by continuity.
\eob

\begin{block}{The injective case}\label{blk:extinj}
If the extension $\Psi$ of $Q\circ\psi$ is injective on $\overline\D$, then $\psi\colon\overline\D\to\overline V$ is a homeomorphism, $V$ is a Jordan domain, and $Q$ maps $\overline V$ homeomorphically onto $Q(\overline V)$.
\end{block}
\why Since $Q\circ\psi=\Psi$ is injective, so is $\psi$, and $\psi\colon\overline\D\to\psi(\overline\D)$ is a
homeomorphism. The compact set $\psi(\overline\D)$ contains $V$ and is contained in $\overline V$, hence equals $\overline V$.
As $V$ is open and $\psi$ is injective, $\partial V=\overline V\setminus V=\psi(\partial\D)$, and this is a Jordan curve. Since $V$ is connected, and open and closed in the complement of $\partial V$, it is one
of the two complementary components. Finally $Q|_{\overline V}=\Psi\circ\psi^{-1}$ is a homeomorphism onto its image.
\eob

Blocks~\ref{blk:extcont} and~\ref{blk:extinj} are the two statements of the lemma.
\end{proof}

A compact set $K$ is \emph{locally connected} if every neighbourhood of a point $x\in K$ contains a connected neighbourhood of $x$ in $K$.

\begin{lemma}[Rays]\label{lem:rays}
Suppose that no free critical value lies in $B$ and that $\beta$ is locally connected. Then the inverse maps
$\varphi^{-1}\colon\Dstar\to B$ and $\chi^{-1}\colon\Dstar\to T$ extend continuously to $\overline{\Dstar}$. The maps
\[
   \gamma(\theta)=\varphi^{-1}(e^{2\pi i\theta}),\qquad \delta(t)=\chi^{-1}(e^{2\pi i t})\qquad(\theta,t\in\T)
\]
are continuous surjections $\gamma\colon\T\to\beta$ and $\delta\colon\T\to\tau$, and for all $\theta,t\in\T$
\begin{align}
  R(\gamma(\theta))&=\gamma(n\theta), & \omega\,\gamma(\theta)&=\gamma\bigl(\theta+\tfrac1N\bigr),\label{eq:gamma}\\
  R(\delta(t))&=\gamma(mt), & \omega\,\delta(t)&=\delta\bigl(t-\tfrac1N\bigr).\label{eq:delta}
\end{align}
\end{lemma}

\begin{proof}
We extend the equations of Lemma~\ref{lem:coord} to the boundary by continuity.
For $w\in\Dstar$ that lemma gives $R(\varphi^{-1}(w))=\varphi^{-1}(w^n)$, $\omega\varphi^{-1}(w)=\varphi^{-1}(\omega w)$, $R(\chi^{-1}(w))=\varphi^{-1}(w^m)$ and $\omega\chi^{-1}(w)=\chi^{-1}(\omega^{-1}w)$.
The map $\varphi^{-1}$ extends continuously to $\overline{\Dstar}$ by Carath\'eodory's theorem \cite[Theorem~2.1]{Pommerenke92}. So $R\circ\chi^{-1}(w)=\varphi^{-1}(w^m)$ also extends, and Lemma~\ref{lem:ext} with $Q=R$ gives the extension of $\chi^{-1}$, after the change of variable $w\mapsto1/w$. Now the four equations hold on $\overline{\Dstar}$, and for $|w|=1$ they are \eqref{eq:gamma} and \eqref{eq:delta}. The images of the unit circle are $\beta$ and $\tau$, because a continuous extension of a conformal isomorphism of
$\Dstar$ onto a domain maps $\partial\Dstar$ onto the boundary of that domain.
\end{proof}

We call $\gamma(\theta)$ the landing point of the \emph{external ray} $\Ray(\theta)=\varphi^{-1}(\{re^{2\pi i\theta}:r>1\})$ and
$\delta(t)$ the landing point of the \emph{internal ray} $\IRay(t)=\chi^{-1}(\{re^{2\pi i t}:r>1\})$ of the trap door. An external
ray joins $\infty$ to a point of $\beta$, and an internal ray joins $0$ to a point of $\tau$. We call $\theta$ an \emph{external angle} of the point $\gamma(\theta)$ and $t$ an \emph{internal angle} of $\delta(t)$. If $\gamma$ is injective on an interval $I$ of length less than $1$, the \emph{angular length} of the arc $\gamma(I)$ is the length of $I$, and similarly for $\delta$.

\subsection{Misiurewicz--Sierpi\'nski maps}

\begin{definition}[\cite{DRS07}]\label{def:MS}
The map $R=R_{\lambda,n,m}$ is a \emph{Misiurewicz--Sierpi\'nski map} (\emph{MS map}) if every free critical point lies in $\beta$ and is
strictly preperiodic.
\end{definition}

By the symmetry \eqref{eq:sym} it suffices to require this for one free critical point $c$: then every $\omega^ac$ lies in
$\beta=\rho(\beta)$ and has a finite orbit, and it cannot be periodic, since a periodic critical point lies in the Fatou set.
The eventual periods of the $N$ critical points need not agree. For $z^2-\tfrac{16}{27}z^{-1}$ one critical value is a
fixed point and the other two form a cycle of period two (Proposition~\ref{prop:real}).
Most of what follows uses only the hypothesis~(G) of Section~\ref{sec:intro}.

\begin{definition}\label{def:G}
We say that $R$ satisfies \emph{hypothesis} \textup{(G)} if all free critical points lie in $\beta$ and $\beta$ is locally connected.
\end{definition}

\begin{lemma}[MS maps satisfy \textup{(G)}]\label{lem:MS}
Let $R$ be an MS map. Then the Fatou set of $R$ is the basin of $\infty$, that is $F=\bigcup_{k\ge0}R^{-k}(B)$, the Julia set $J$ is
connected and locally connected, and $R$ satisfies hypothesis \textup{(G)}.
\end{lemma}

\begin{proof}
All critical orbits are finite. So the general theory leaves only one kind of Fatou component and shows that $J$ is locally connected.
In the two blocks we use only that every free critical point has a finite orbit and lies in $J$. For MS maps this is true: the orbits are finite by definition, and $\Crit\subset\beta\subset J$.

\begin{block}{The Fatou set is the basin of $\infty$}\label{blk:onebasin}
$F=\bigcup_{k\ge0}R^{-k}(B)$.
\end{block}
\why All critical orbits of $R$ are finite, and $\infty$ is the only periodic critical point, because a periodic critical point lies in the Fatou set. A parabolic cycle, a rotation domain, or an attracting cycle which is not superattracting requires an infinite critical orbit \cite[Section~8, Theorems~10.15 and~11.17 and Lemma~15.7]{Milnor06}. So $R$ has none of these. By Sullivan's theorem and the classification of periodic Fatou components \cite[Section~16]{Milnor06}, every Fatou component is eventually mapped into the immediate basin of a superattracting cycle. Such a cycle contains a critical point, so it is $\{\infty\}$.
\eob

\begin{block}{Local connectivity}\label{blk:Jloc}
$J$ and $\beta$ are connected and locally connected, and no free critical value lies in $B$.
\end{block}
\why As $\Crit\subset J$ and $R(J)=J$, no free critical value lies in $B$. So $B$ and $T$ are simply connected by Lemma~\ref{lem:coord}. Let $U$ be a Fatou component different from $B$ and $T$. By Block~\ref{blk:onebasin} there is a least $j\ge1$ with
$R^j(U)=B$. Then $R^{j-1}(U)$ is a component of $R^{-1}(B)=B\cup T$ and different from $B$, so it is $T$. In particular $j\ge2$, since $U\ne T$. None of the
components $U,R(U),\dots,R^{j-2}(U)$ is $B$ or $T$. So they contain no critical point, because $\Crit\subset J$, and
$R^{j-1}\colon U\to T$ is a covering of a simply connected domain, hence a conformal isomorphism. Thus all Fatou components are simply
connected. Therefore $J$ is connected: otherwise a Jordan curve in the Fatou set would separate two parts of $J$, and the Fatou component which contains the curve would not be simply connected.

A map with finite critical orbits is subhyperbolic, and a connected Julia set of a subhyperbolic map is locally connected \cite[Theorems~19.6 and~19.7]{Milnor06}. The boundary of a
complementary component of a locally connected continuum (compact connected set) is a locally connected continuum by Torhorst's theorem
\cite[Chapter~VI, Theorem~2.2]{Whyburn42}. So this holds for $\beta$.
\eob

The first two statements of the lemma are Blocks~\ref{blk:onebasin} and~\ref{blk:Jloc}. As $\Crit\subset\beta$ and $\beta$ is locally connected, $R$ satisfies (G).
\end{proof}

In Section~\ref{sec:examples} we shall use this proof once more, for maps of which we only know that every free critical point has a finite orbit and lies in $J$. As we have seen, for such maps no free critical value lies in $B$, and $\beta$ is locally connected.

The next lemma shows that no iterate of $R$ maps a free critical point to a free critical point if $\Crit\subset J$. It is implicit in \cite{DRS07} (see the sentence before
equation~(4.1) there), and it appears for $n=m$ in the proof of \cite[Lemma~2.6]{HXY25}.

\begin{lemma}[No critical relations]\label{lem:norel}
Suppose that $\Crit\subset J$. Then $R^k(c)\notin\Crit$ for all $c\in\Crit$ and all $k\ge1$. In particular the sets
$R^{-k}(\Crit)$, $k\ge0$, are pairwise disjoint.
\end{lemma}

\begin{proof}
Suppose that $R^k(c)=c'$ with $c,c'\in\Crit$ and $k\ge1$. Every free critical point has the form $\omega^a c$, and by
\eqref{eq:sym}
\[
   R^k(\omega^a c)=\omega^{a n^k}R^k(c)=\omega^{a n^k}c'\in\Crit .
\]
Hence $R^k$ maps the finite set $\Crit$ into itself and has a periodic point there. A periodic critical point lies in the Fatou set, contradicting $\Crit\subset J$.
If $x\in R^{-k}(\Crit)\cap R^{-l}(\Crit)$ with $k<l$, then the critical point $R^k(x)$ is mapped to a critical point by $R^{\,l-k}$,
which we have just excluded.
\end{proof}

\section{Jordan curves}\label{sec:jordan}

Throughout this section we assume:
\begin{equation*}\label{eq:J}\tag{L}
  \text{\emph{no free critical value lies in $B$, and $\beta=\partial B$ is locally connected.}}
\end{equation*}
By Lemma~\ref{lem:rays} we then have the parametrisations $\gamma\colon\T\to\beta$ and $\delta\colon\T\to\tau$ and the
relations \eqref{eq:gamma} and \eqref{eq:delta}. Hypothesis (G) implies \eqref{eq:J}, because a free critical point in $\beta\subset J$ has its critical value in $R(J)=J$. In particular \eqref{eq:J} holds for every MS map (Lemma~\ref{lem:MS}).

We show that two different rays of $B$ never land at the same point, and the same for $T$. The proof follows the sketch ``Rays and rotations'' in Section~\ref{sec:intro}. Then we determine the common points of $\beta$ and $\tau$ by comparing the roots of a polynomial.

\subsection{Three lemmas on angles}
For $a,b\in\T$ let $|a-b|_\T=\min_{k\in\Z}|\tilde a-\tilde b+k|\in[0,\tfrac12]$ denote the circular distance, where
$\tilde a,\tilde b\in\R$ are representatives. If $a\neq b$, the set $\T\setminus\{a,b\}$ consists of two open arcs. Two pairs
$\{a,b\}$ and $\{a',b'\}$ of points of $\T$ are \emph{linked} if the four points are distinct and $a'$ and $b'$ lie in different
arcs of $\T\setminus\{a,b\}$.

\begin{lemma}[No rotational coincidences]\label{lem:rot}
Let $k\in\Z$ with $N\nmid k$. Then $\gamma(\theta+\tfrac kN)\neq\gamma(\theta)$ and $\delta(t+\tfrac kN)\neq\delta(t)$ for all
$\theta,t\in\T$.
\end{lemma}

\begin{proof}
By \eqref{eq:gamma} and \eqref{eq:delta}, $\gamma(\theta+\tfrac kN)=\omega^k\gamma(\theta)$ and
$\delta(t+\tfrac kN)=\omega^{-k}\delta(t)$, and $\omega^{k}\neq1$. It remains to note that
$\beta$ and $\tau$ contain neither $0$ nor $\infty$: we have $0\in T$ and $\infty\in B$, and since $B$ and $T$ are disjoint open sets, neither of them meets
$\beta=\partial B$ or $\tau=\partial T$.
\end{proof}

\begin{lemma}[Rays do not cross]\label{lem:unlinked}
Let $a\neq b$ and $a'\neq b'$ be angles with $\gamma(a)=\gamma(b)$, $\gamma(a')=\gamma(b')$ and $\gamma(a)\neq\gamma(a')$.
Then the pairs $\{a,b\}$ and $\{a',b'\}$ are not linked. The same statement holds for $\delta$ in place of $\gamma$.
\end{lemma}

\begin{proof}
We prove the statement for $\gamma$. The two rays with the angles $a$ and $b$ divide $B$ into two parts, and rays in different parts land on different sides.

Put $p=\gamma(a)$. The closed rays $\Ray(a)\cup\{p,\infty\}$ and $\Ray(b)\cup\{p,\infty\}$ are arcs from $p$ to $\infty$ which
have only their endpoints in common, so their union $\Gamma$ is a Jordan curve. Let $W_1,W_2$ be the two components of
$\Chat\setminus\Gamma$, let $I_1,I_2$ be the two arcs of $\T\setminus\{a,b\}$, and let
\[
   V_i=\varphi^{-1}\bigl(\{re^{2\pi i\theta}:1<r<\infty,\ \theta\in I_i\}\bigr),\qquad i=1,2 .
\]

\begin{block}{Rays on different sides of $\Gamma$}\label{blk:sidesrays}
The components $W_1,W_2$ of $\Chat\setminus\Gamma$ can be numbered such that $V_1\subset W_1$ and $V_2\subset W_2$.
\end{block}
\why The open sets $V_i$ are connected and disjoint from $\Gamma$, and $B\setminus\Gamma=V_1\cup V_2$. Hence each $V_i$ lies in one of the
domains $W_1,W_2$. They lie in different ones: a point $x\in\Ray(a)$ has a neighbourhood $D\subset B\setminus\{\infty\}$, so that
$D\setminus\Gamma\subset V_1\cup V_2$, and by the Jordan curve theorem $x$ is a boundary point of both $W_1$ and $W_2$. So $D$ meets both $W_1$ and $W_2$, which would be impossible if $V_1\cup V_2$ were contained in one of them.
\eob

\begin{block}{Landing points on different sides of $\Gamma$}\label{blk:sidespoints}
If $\theta\in I_i$, then $\gamma(\theta)=p$ or $\gamma(\theta)\in W_i$.
\end{block}
\why By Block~\ref{blk:sidesrays}, $\Ray(\theta)\subset V_i\subset W_i$, so the landing point $\gamma(\theta)$ lies in
$\overline{W_i}=W_i\cup\Gamma$. Moreover $\gamma(\theta)\in\beta$ and $\Gamma\cap\beta=\{p\}$.
\eob

Now let $p'=\gamma(a')=\gamma(b')\neq p$. Then $a',b'\notin\{a,b\}$. If $a'$ and $b'$ were in different arcs, say $a'\in I_1$ and $b'\in I_2$, then Block~\ref{blk:sidespoints}
would give $p'\in W_1\cap W_2=\emptyset$. Hence $a'$ and $b'$ lie in the same arc $I_i$.

For $\delta$ the proof is the same, with internal rays in place of external rays, with $T$, $\tau$, $0$ and $\chi$ in place of $B$, $\beta$,
$\infty$ and $\varphi$.
\end{proof}

\begin{lemma}[Co-landing angles are close]\label{lem:close}
If $\gamma(a)=\gamma(b)$, then $|a-b|_\T<\tfrac1N$. If $\delta(s)=\delta(t)$, then $|s-t|_\T<\tfrac1N$.
\end{lemma}

\begin{figure}[t]
\centering
\begin{tikzpicture}[scale=1.55,>=Stealth]
  \begin{scope}
    \draw[thick] (0,0) circle (1);
    \foreach \ang/\lab/\col in {20/a/black,200/b/black,92/{a'}/red!75!black,272/{b'}/red!75!black}{
      \fill[\col] (\ang:1) circle (1.4pt);
      \node[\col] at (\ang:1.24) {$\lab$};
    }
    \draw[black,thick] (20:1) .. controls (20:0.35) and (200:0.35) .. (200:1);
    \draw[red!75!black,thick,densely dashed] (92:1) .. controls (92:0.35) and (272:0.35) .. (272:1);
    \draw[->,gray] (26:1.42) arc (26:86:1.42);
    \node[gray] at (56:1.66) {$+\tfrac1N$};
    \draw[->,gray] (206:1.42) arc (206:266:1.42);
    \node[gray] at (236:1.68) {$+\tfrac1N$};
    \node at (0,-1.62) {angles in $\T$};
  \end{scope}
  \begin{scope}[xshift=4.4cm]
    \draw[fill=gray!12,thick] plot[smooth cycle,tension=0.8] coordinates {(0.95,0.05) (0.55,0.75) (-0.25,0.95) (-0.95,0.35) (-0.85,-0.55) (-0.1,-0.95) (0.7,-0.7)};
    \node at (-0.1,-0.05) {$\Chat\setminus B$};
    \fill (0.95,0.05) circle (1.3pt) node[right=1pt] {$p$};
    \draw[thick] (0.95,0.05) .. controls (1.5,0.7) and (1.9,0.9) .. (2.2,1.55);
    \draw[thick] (0.95,0.05) .. controls (1.5,-0.6) and (1.9,-0.9) .. (2.2,-1.55);
    \node at (2.52,1.55) {$\Ray(a)$};
    \node at (2.52,-1.55) {$\Ray(b)$};
    \fill[red!75!black] (-0.25,0.95) circle (1.3pt) node[above left=0pt] {$\omega p$};
    \draw[red!75!black,thick,densely dashed] (-0.25,0.95) .. controls (0.6,1.5) and (1.3,1.2) .. (1.75,0.55) .. controls (1.95,0.25) and (2.3,0.15) .. (2.75,0.3);
    \draw[red!75!black,thick,densely dashed] (-0.25,0.95) .. controls (-0.6,1.5) and (-0.2,1.9) .. (0.6,1.95);
    \node[red!75!black] at (1.0,2.0) {$\Ray(a')$};
    \node[red!75!black] at (3.0,0.02) {$\Ray(b')$};
    \node at (1.0,-1.62) {a forbidden crossing};
  \end{scope}
\end{tikzpicture}
\caption{The proof of Lemma~\ref{lem:close}. If two rays land at a common point $p$ and their angles $a,b$ are more than
$\tfrac1N$ apart (distance exactly $\tfrac1N$ is excluded by Lemma~\ref{lem:rot}), then rotating by $\tfrac1N$ produces a
second pair of rays, landing at $\omega p\neq p$, whose angles are linked with $\{a,b\}$. One of the rotated rays would have to cross $\Ray(a)\cup\Ray(b)$.}
\label{fig:linked}
\end{figure}
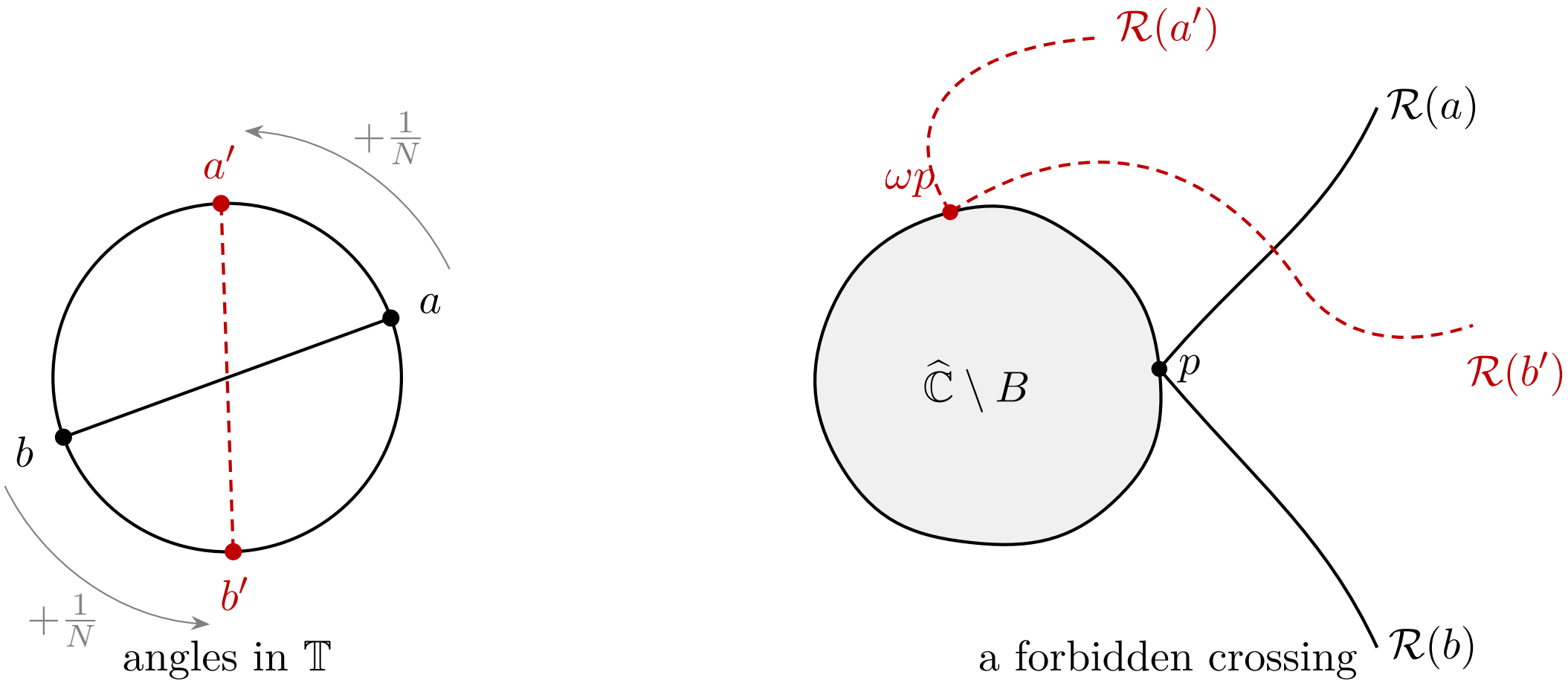

\begin{proof}
Let $\gamma(a)=\gamma(b)$ and suppose that $|a-b|_\T\ge\tfrac1N$. By Lemma~\ref{lem:rot}, $a-b$ is not a multiple of $\tfrac1N$,
so we can write $b=a+s$ with $\tfrac1N<s<1-\tfrac1N$. Put $a'=a+\tfrac1N$ and $b'=b+\tfrac1N$. By \eqref{eq:gamma},
\[
   \gamma(a')=\omega\gamma(a)=\omega\gamma(b)=\gamma(b'),
\]
and $\gamma(a')\neq\gamma(a)$ by Lemma~\ref{lem:rot}. But $a'=a+\tfrac1N$ lies in the arc from $a$ to $a+s$, while
$b'=a+s+\tfrac1N$ lies in the arc from $a+s$ to $a+1$. So $\{a,b\}$ and $\{a',b'\}$ are linked, in contradiction to
Lemma~\ref{lem:unlinked}; see Figure~\ref{fig:linked}. The proof for $\delta$ is word for word the same, since
$\delta(t+\tfrac1N)=\omega^{-1}\delta(t)$ by \eqref{eq:delta}.
\end{proof}

\subsection{The basin and the trap door are Jordan domains}

\begin{maintheorem}[Jordan curves]\label{thm:A}
Let $n\ge2$, $m\ge1$, and suppose that no free critical value of $R=R_{\lambda,n,m}$ lies in $B$ and that $\beta$ is locally
connected. Then:
\begin{enumerate}[label=\textup{(\alph*)}]
\item $\gamma\colon\T\to\beta$ and $\delta\colon\T\to\tau$ are homeomorphisms. In particular $\beta$ and $\tau$ are Jordan curves,
and $B$ and $T$ are Jordan domains.
\item The maps $\varphi^{-1}$ and $\chi^{-1}$ extend to homeomorphisms $\overline{\Dstar}\to\overline B$ and
$\overline{\Dstar}\to\overline T$, and
\[
   R\bigl(\varphi^{-1}(w)\bigr)=\varphi^{-1}(w^n),\qquad R\bigl(\chi^{-1}(w)\bigr)=\varphi^{-1}(w^m)\qquad(w\in\overline{\Dstar}).
\]
\item $\beta\cap\tau=\{c\in\Crit: R(c)\in\beta\}$, and this set is either empty or equal to $\Crit$.
\end{enumerate}
\end{maintheorem}

\begin{proof}[Proof of Theorem~\textup{\ref{thm:A}(a), (b)}]
If two rays of $B$ land together, then their angles are close by Lemma~\ref{lem:close}. But multiplication by $n$ makes small distances $n$ times larger. The result for $T$ follows from the one for $B$.

\begin{block}{Rays of $B$ do not land together}\label{blk:gap}
$\gamma$ is injective.
\end{block}
\why If $\gamma(a)=\gamma(b)$, we call the distance $d=|a-b|_\T$ a \emph{gap}. By Lemma~\ref{lem:close} every gap $d$ is less than $\frac1N$. By~\eqref{eq:gamma}, $\gamma(na)=\gamma(nb)$. The distance of $na$ and $nb$ is $nd$ or $1-nd$, because $nd<1$. The second is impossible. Here we use that $R$ has a pole at $0$, that is, $m\ge1$, and get
\begin{equation}\label{eq:pole}
    1-nd\;>\;1-\frac nN\;=\;\frac mN\;\ge\;\frac1N ,
\end{equation}
which is too much for two angles with the same landing point. So if $d$ is a gap, then $nd$ is a gap as well. Now let $d^*\le\frac1N$ be the supremum of all gaps. Then $nd\le d^*$ for every gap $d$, hence $nd^*\le d^*$, and since $n\ge2$, $d^*=0$.
\eob

\begin{block}{Rays of $T$ do not land together}\label{blk:follows}
$\delta$ is injective.
\end{block}
\why If $\delta(s)=\delta(t)$, then $\gamma(ms)=\gamma(mt)$ by~\eqref{eq:delta}, so $ms=mt$ by Block~\ref{blk:gap}. Hence $s-t$ is a multiple of $\frac1m$. If it were not $0$ in $\T$, then $|s-t|_\T\ge\frac1m>\frac1N$, against Lemma~\ref{lem:close}.
\eob

A continuous bijection of the compact space $\T$ onto a Hausdorff space is a homeomorphism. So by Blocks~\ref{blk:gap} and~\ref{blk:follows}, $\gamma$ and $\delta$ are homeomorphisms, and $\beta$ and $\tau$ are Jordan
curves. The domain $B$ is connected, open, and closed in $\Chat\setminus\beta$ (because $\partial B=\beta$), hence it is a
component of $\Chat\setminus\beta$, and likewise for $T$. This proves (a). The continuous extensions of $\varphi^{-1}$ and
$\chi^{-1}$ from Lemma~\ref{lem:rays} are injective on $\Dstar$ and on $\partial\Dstar$ and map these two sets to the disjoint sets
$B$ and $\beta$, respectively $T$ and $\tau$. So they are injective, hence homeomorphisms onto $\overline B$ and
$\overline T$, and the two formulas in (b) extend from $\Dstar$ by continuity.
\end{proof}

\begin{proof}[Proof of Theorem~\textup{\ref{thm:A}(c)}]
Every point $\gamma(\alpha)$ of $\beta$ has $N$ preimages, counted with multiplicity. We can write them down, $n$ on $\beta$ and $m$ on $\tau$, and a common point of the two curves is counted twice.

\begin{block}{The preimages of a point of $\beta$}\label{blk:oneeq}
For every angle $\alpha\in\T$ and all $z\in\C$,
\begin{equation}\label{eq:oneequation}
 z^N-\gamma(\alpha)\,z^m+\lambda\;=\;\prod_{n\theta=\alpha}\bigl(z-\gamma(\theta)\bigr)\,\prod_{mt=\alpha}\bigl(z-\delta(t)\bigr).
\end{equation}
\end{block}
\why The left-hand side is $z^m\bigl(R(z)-\gamma(\alpha)\bigr)$, and it is $\lambda\ne0$ at $z=0$. So its zeros are the preimages of $\gamma(\alpha)$. A preimage $x$ lies on $\beta\cup\tau$: it does not lie in $R^{-1}(B)=B\cup T$, but as $R$ is open, it is a limit of points of this set. If $x=\gamma(\theta)$, then $\gamma(n\theta)=\gamma(\alpha)$ and hence $n\theta=\alpha$, because $\gamma$ is injective. If $x=\delta(t)$, then in the same way $mt=\alpha$. So each zero occurs among the $n$ points $\gamma(\theta)$ and the $m$ points $\delta(t)$ on the right. If $\gamma(\alpha)$ is not a critical value, there are $N$ different zeros for these $n+m$ places. So every place is taken by a different zero, and \eqref{eq:oneequation} holds. This settles all but finitely many $\alpha$. For the others \eqref{eq:oneequation} follows because both sides are continuous in $\alpha$: near a given angle the solutions of $n\theta=\alpha$ and of $mt=\alpha$ are $n$ and $m$ continuous functions of $\alpha$.
\eob

\begin{block}{Common points are critical points}\label{blk:double}
$\beta\cap\tau=\{c\in\Crit:R(c)\in\beta\}$.
\end{block}
\why Both sets consist of points $x$ with $R(x)\in\beta$, since $R(\beta)=\beta$. Let $R(x)=\gamma(\alpha)$. If $x=\gamma(\theta)$, then $n\theta=\alpha$, and if $x=\delta(t)$, then $mt=\alpha$. So $x$ occurs in the first product of \eqref{eq:oneequation} exactly if $x\in\beta$, and in the second exactly if $x\in\tau$. It occurs at most once in each, because $\gamma$ and $\delta$ are injective. Hence $x$ is a double zero exactly if it lies on both curves.
On the other hand the left-hand side is $z^m\bigl(R(z)-\gamma(\alpha)\bigr)$, and $x\ne0,\infty$, because $R(x)\in\beta$ is finite. So $x$ is a multiple zero exactly if it is a critical point of $R$, that is, if $x\in\Crit$. So, among the points $x$ with $R(x)\in\beta$, those on both curves are the free critical points.
\eob

Block~\ref{blk:double} is the first statement of (c). If $R(c)\in\beta$, then $R(\omega c)=\omega^nR(c)\in\rho^{\,n}(\beta)=\beta$ by \eqref{eq:sym}. Hence the set
$\{c\in\Crit:R(c)\in\beta\}$ is invariant under $\rho$, which permutes $\Crit$ cyclically. So it is empty or all of $\Crit$.
\end{proof}

The inclusion of $\beta\cap\tau$ in $\Crit$ is also proved in \cite[Proposition~4.3]{DLU05} and \cite[Corollary~5.5]{DevaneyLook06}.
The following picture shows equation~\eqref{eq:oneequation} for the simplest map.

\begin{center}
\includegraphics[width=.8\textwidth]{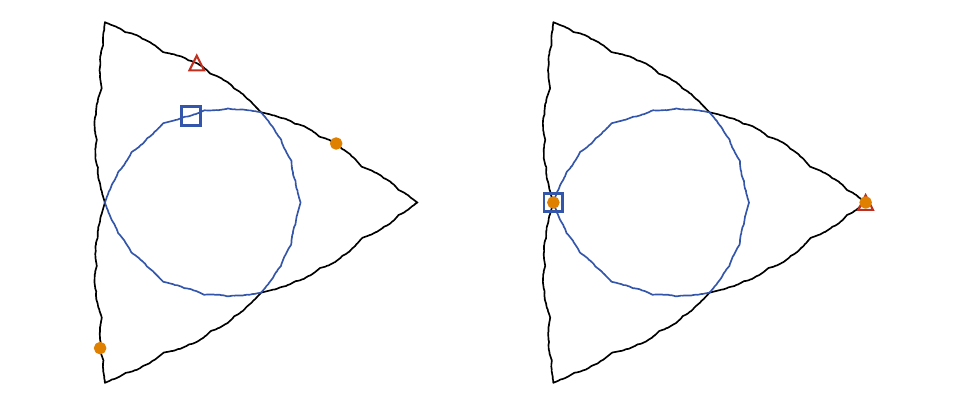}

{\small The map $z^2-\frac{16}{27}z^{-1}$. Black: $\beta$, blue: $\tau$. The triangle is $\gamma(\alpha)$. Its three preimages are two points on $\beta$ (discs) and one on
$\tau$ (square). On the right $\alpha=0$, and the triangle is the fixed point $\frac43$. It is its own preimage, so one disc lies on it, and the other disc coincides with the square.}
\end{center}

On the right, equation~\eqref{eq:oneequation} is $z^3-\frac43z+\lambda=(z-\frac43)(z+\frac23)^2$ with $\lambda=-\frac{16}{27}$. The double root $-\frac23$ is a free critical point, and there $\beta$ and $\tau$ touch.

\begin{corollary}[Common points of $\beta$ and $\tau$]\label{cor:G}
Assume \textup{(G)}, for instance let $R$ be an MS map. Then $\beta$ and $\tau$ are Jordan curves and
\[
   \beta\cap\tau=\Crit .
\]
So $B$ and $T$ have exactly $N$ common boundary points.
\end{corollary}

\begin{proof}
As noted above, \eqref{eq:J} holds, so
Theorem~\ref{thm:A} applies. The set in part~(c) is all of $\Crit$, because $R(\beta)\subset\beta$.
\end{proof}

\begin{remark}[Where the pole is used]\label{rem:basilica}
Apart from the fact that $0\in T$, so that $0\notin\beta$, which is used in Lemma~\ref{lem:rot}, the inequality
\eqref{eq:pole} is the only place in the proof that $\gamma$ is injective where $m\ge1$ enters.
For $m=0$ the statement is false: for the polynomial $z^2-1$, which is $z^n+\lambda/z^m$ with $n=2$, $m=0$, $\lambda=-1$ and $N=2$,
the rays of angles $\tfrac13$ and $\tfrac23$ land at the same fixed point, and the boundary of the basin of $\infty$ is not a
Jordan curve. The statements about $\gamma$ in Lemmas~\ref{lem:rot}--\ref{lem:close} remain true in this example (indeed $|\tfrac13-\tfrac23|_\T=\tfrac13<\tfrac12$),
but \eqref{eq:pole} fails: the two angles are exchanged by doubling, so that their distance is always $\tfrac13$.
\end{remark}

\begin{remark}[Related results]\label{rem:jordanlit}
The Jordan curve property of $\beta$ is known in many cases, by different methods.
\begin{enumerate}[label=\textup{(\roman*)},leftmargin=2.2em]
\item For $n=m=2$, Devaney and Look \cite[Theorem~1.4]{DevaneyLook06} proved it in three cases: for $|\lambda|<\tfrac1{16}$, when the critical
orbits lie on $\beta$ and are preperiodic (the Misiurewicz case), and when the critical orbits do not accumulate on $\beta$, as in the
escape case. In the last two cases they first show that $\Chat\setminus\overline B$ is connected, using the involution $z\mapsto\sqrt\lambda/z$,
and then exclude co-landing rays by an expansion argument. This is the result quoted in \cite[Section~3]{DRS07}.
\item For general $n,m$ with escaping critical orbits (the Sierpi\'nski curve case) the statement is
\cite[Proposition~4.3]{DLU05}. In that case no critical point lies on $\beta\cup\tau$, and $\tau$ is a Jordan curve because
$R\colon\tau\to\beta$ is a covering. For general exponents and small $|\lambda|$, Steinmetz \cite[Theorem~8]{Steinmetz06}
proved that $\beta$ is a quasicircle, and for the parameters in the cardioid-shaped hyperbolic components $M_j$ of
\cite{BCCDLR13} all Fatou components are Jordan domains \cite[Proposition~1]{BCCDLR13}.
\item For $n=m\ge3$, Qiu, Wang and Yin \cite[Theorem~1.1]{QWY12} proved, with Yoccoz puzzles, that $\beta$ is a Jordan curve whenever
the Julia set is not a Cantor set. In \cite[Section~7]{QWY12} the Jordan property is derived from local connectivity by an
argument of Devaney, again by means of the involution. For postcritically finite maps with $n=m\ge2$, Gao, Yang and Zeng \cite[Lemmas~2.5 and~2.6]{GYZ26} gave a short
proof by counting preimages and fixed points, and they also proved part~(c) in that setting.
\item For MS maps with arbitrary $n,m$ there is an indirect route. The map $R$ is semiconjugate, by $z\mapsto z^N$, to
\begin{equation}\label{eq:quotient}
    Q_\lambda(u)=\frac{(u+\lambda)^N}{u^m},
\end{equation}
whose critical points are $\infty$, $0$ (if $m\ge2$), the point $-\lambda$, which is mapped to $0$ and then to $\infty$,
and the simple critical point $u=m\lambda/n$, the image of the free critical points of $R$. One checks that $Q_\lambda$
satisfies the hypotheses of the criterion \cite[Theorem~1.3]{HXY25} of He, Xiao and Yang (with $U$ and $V$ the Fatou
components of $\infty$ and $0$, where the unique component of $Q_\lambda^{-1}(V)$ contains $-\lambda$ and is mapped with degree
$N>n$, and $u=m\lambda/n$ is the only critical point on $\partial U$). Its proof shows that all Fatou components of
$Q_\lambda$ are Jordan domains \cite[Lemma~4.1]{HXY25}. This lifts to $B$ and $T$: the curves $\partial U$ and
$\partial V$ separate $0$ from $\infty$, and the preimage of such a Jordan curve under $z\mapsto z^N$ is a single Jordan
curve.
\end{enumerate}
Like the proof of Devaney and Look, the proof of Theorem~\ref{thm:A} excludes co-landing rays by an expansion argument. The
involution is replaced by the rotational symmetry and the pole, so that all $n\ge2$, $m\ge1$ are treated at once.
Postcritical finiteness is not used, and the trap door is obtained together with the basin.
For $n\ne m$ and critical points on $\beta$ we do not know of a proof in the literature other than the indirect route (iv),
which is restricted to postcritically finite maps.
\end{remark}

\begin{remark}[No involution for $n\neq m$]\label{rem:noinvolution}
For $n=m$ the M\"obius involutions $H(z)=a/z$ with $a^n=\lambda$ satisfy $R\circ H=R$. They exchange $B$ and $T$ and are used in
an essential way in \cite{DevaneyLook06,DRS07} and in parts of \cite{QWY12}. For $n\neq m$ there is no such symmetry: if $H$ is a M\"obius transformation with
$R\circ H=R$, then $H$ permutes $R^{-1}(\infty)=\{0,\infty\}$ and preserves local degrees, which are $m$ at $0$ and $n$ at $\infty$.
So $H$ fixes both points, $H(z)=az$, and comparing coefficients in $R(az)=R(z)$ gives $a^n=1=a^{-m}$. So $H$ does not exchange $B$ and $T$.
\end{remark}

\section{Sectors and the corners lemma}\label{sec:sectors}

From now on we assume hypothesis~(G) of Definition~\ref{def:G}: \emph{all free critical points lie in $\beta$, and $\beta$ is
locally connected.} By Lemma~\ref{lem:MS} this covers all MS maps. By Theorem~\ref{thm:A} and Corollary~\ref{cor:G}, $\beta$ and $\tau$ are Jordan curves
with $\beta\cap\tau=\Crit$, and the parametrisations $\gamma$ and $\delta$ of Lemma~\ref{lem:rays} are homeomorphisms.
By Lemma~\ref{lem:norel} no iterate of a free critical point is a free critical point. Such an iterate lies in $J$, so it is not $0$ or $\infty$ either. We put
\[
    \Omega=\Chat\setminus\overline B ,
\]
the Jordan domain bounded by $\beta$ which contains the origin. Thus $\overline\Omega=\Omega\cup\beta$, the trap door $T$ is
contained in $\Omega$, and $\overline T\cap\beta=\Crit$.

\subsection{Two \texorpdfstring{$N$}{N}-gons}\label{subsec:ngons}
Fix an angle $\theta_0$ with $\gamma(\theta_0)\in\Crit$. It is unique up to adding multiples of $\tfrac1N$. For $j\in\Z/N$ put
\[
   \theta_j=\theta_0+\frac jN,\qquad c_j=\gamma(\theta_j)=\omega^jc_0 .
\]
We call the $\theta_j$ the \emph{critical angles}. Since $c_0\in\tau$, there is a unique $t_0$ with $\delta(t_0)=c_0$, and by \eqref{eq:delta},
\[
   c_j=\delta(t_j),\qquad t_j=t_0-\frac jN .
\]
So the critical points occur in the same cyclic order on $\beta$ and on $\tau$, but with increasing external angle and
\emph{decreasing} internal angle (compare Remark~\ref{rem:orientation}). They cut the two curves into the closed arcs
\[
   a_j=\gamma\bigl([\theta_j,\theta_{j+1}]\bigr)\subset\beta,\qquad e_j=\delta\bigl([t_{j+1},t_j]\bigr)\subset\tau ,
\]
each joining $c_j$ and $c_{j+1}$. We write $a_j^\circ$ and $e_j^\circ$ for the arcs without their endpoints and call the $e_j$ the
\emph{edges} of the trap door and the points $c_j$ its \emph{corners}. Evaluating $R$ at $c_j=\gamma(\theta_j)=\delta(t_j)$ and using
the injectivity of $\gamma$ gives the basic relation between the two parametrisations:
\begin{equation}\label{eq:angles}
     n\,\theta_j=m\,t_j\quad\text{in }\T ,\qquad v_j:=R(c_j)=\gamma(n\theta_j).
\end{equation}

\begin{lemma}[Images of the arcs]\label{lem:arcs}
For each $j\in\Z/N$, the map $R$ is injective on $a_j$ and on $e_j$. It maps $a_j$ onto the arc of $\beta$ which runs in the direction of increasing external angles from $v_j$ to $v_{j+1}$ and has angular length $\tfrac nN$, and it maps $e_j$ onto the complementary arc from $v_{j+1}$ to
$v_j$, of angular length $\tfrac mN$. In particular $R$ maps the Jordan curve $a_j\cup e_j$ bijectively onto $\beta$.
\end{lemma}

\begin{proof}
By \eqref{eq:gamma}, $R(\gamma(\theta))=\gamma(n\theta)$, and as $\theta$ runs through $[\theta_j,\theta_j+\tfrac1N]$ the angle
$n\theta$ runs once through an interval of length $\tfrac nN<1$ starting at $n\theta_j$. By \eqref{eq:delta},
$R(\delta(t))=\gamma(mt)$, and as $t$ runs through $[t_j-\tfrac1N,t_j]$ the angle $mt$ runs through the interval
$[mt_j-\tfrac mN,mt_j]$ of length $\tfrac mN<1$. By \eqref{eq:angles}, $mt_j=n\theta_j$ and $mt_j-\tfrac mN=n\theta_j+\tfrac nN$ in $\T$,
since $\tfrac nN+\tfrac mN=1$. So the second interval is complementary to the first. As $\gamma$ is injective, $R$ is injective on $a_j$ and on $e_j$, and the two image arcs have only $v_j$ and $v_{j+1}$ in common. These are the images of the common endpoints $c_j$ and $c_{j+1}$. Finally, $a_j\cup e_j$ is a Jordan curve: the arcs $a_j$ and $e_j$ have the endpoints $c_j$ and $c_{j+1}$ in common and no other point, because $a_j\cap e_j\subset\beta\cap\tau=\Crit$ and $a_j\cap\Crit=\{c_j,c_{j+1}\}$.
\end{proof}

\subsection{The sectors}
The following proposition replaces the dynamical partition of \cite[Section~3]{DRS07}, which was constructed with the
help of the involution. For $n=m$ the same decomposition appears in the proof of \cite[Lemma~2.6]{HXY25}.

\begin{proposition}[Sectors]\label{prop:sectors}
Assume \textup{(G)}. Then:
\begin{enumerate}[label=\textup{(\alph*)}]
\item $R^{-1}(\overline B)=\overline B\cup\overline T$ and $R^{-1}(\Omega)=\Omega\setminus\overline T$.
\item $R^{-1}(\Omega)$ has exactly $N$ components $S_0,\dots,S_{N-1}$. Each $S_j$ is a Jordan domain, and $R$ maps
$\overline{S_j}$ homeomorphically onto $\overline\Omega$ and $S_j$ conformally onto $\Omega$.
\item With a suitable numbering, $\partial S_j=a_j\cup e_j$, $\ \overline{S_j}\cap\beta=a_j$, $\ \overline{S_j}\cap\tau=e_j$ and
$\rho(S_j)=S_{j+1}$ for all $j\in\Z/N$.
\item For $i\neq j$, $\ \overline{S_i}\cap\overline{S_j}=\{c_i,c_{i+1}\}\cap\{c_j,c_{j+1}\}$, and
$\ \overline\Omega\setminus T=\bigcup_j\overline{S_j}$.
\end{enumerate}
\end{proposition}

\begin{figure}[t]
\centering
\begin{tikzpicture}[scale=1.0,>=Stealth,font=\small]
  \begin{scope}
    \coordinate (cR) at (2.6,0);
    \coordinate (cL) at (-2.6,0);
    \draw[very thick] (cR) .. controls (1.6,2.6) and (-1.6,2.6) .. (cL)
        coordinate[pos=0.27] (b1) coordinate[pos=0.5] (b2) coordinate[pos=0.73] (b3);
    \draw[very thick,blue!60!black] (cL) .. controls (-1.4,-1.9) and (1.4,-1.9) .. (cR)
        coordinate[pos=0.36] (t1) coordinate[pos=0.64] (t2);
    \filldraw[fill=blue!12,draw=blue!60!black,thick,line join=round]
      (b1) .. controls +(-0.25,-0.55) and +(0.3,-0.75) .. (b2)
           .. controls +(-0.3,-0.75) and +(0.25,-0.55) .. (b3)
           .. controls +(0.25,-1.0) and +(-0.45,0.9) .. (t1)
           .. controls +(0.25,0.7) and +(-0.25,0.7) .. (t2)
           .. controls +(0.45,0.9) and +(-0.25,-1.0) .. (b1) -- cycle;
    \node at (0,0.2) {$U_j$};
    \foreach \p in {b1,b2,b3} \fill[orange!90!black] (\p) circle (2pt);
    \foreach \p in {t1,t2} \fill[gray!70!black] (\p) +(-2pt,-2pt) rectangle +(2pt,2pt);
    \fill[red!80!black] (cR) circle (2.2pt) node[right] {$c_j$};
    \fill[red!80!black] (cL) circle (2.2pt) node[left] {$c_{j+1}$};
    \node at (2.15,1.7) {$a_j\subset\beta$};
    \node[blue!60!black] at (2.1,-1.35) {$e_j\subset\tau$};
    \node at (0,2.75) {$B$};
    \node[blue!60!black] at (0,-2.35) {$T$};
    \node at (-1.9,0.2) {$S_j$};
    \node[orange!90!black] at (0,2.3) {\scriptsize $n$ corners};
    \node[gray!70!black] at (0,-1.75) {\scriptsize $m$ corners};
  \end{scope}
  \draw[->,thick] (3.5,0.4) -- node[above] {$R$} node[below] {\scriptsize conformal} (4.9,0.4);
  \begin{scope}[xshift=8.0cm,yshift=0.35cm]
    \draw[very thick] (0,0) circle (2.1);
    \filldraw[fill=blue!12,draw=blue!60!black,thick]
       (90:2.1) .. controls (60:0.9) and (48:0.9) .. (18:2.1)
                .. controls (-10:0.9) and (-24:0.9) .. (-54:2.1)
                .. controls (-80:0.9) and (-100:0.9) .. (-126:2.1)
                .. controls (-156:0.9) and (-170:0.9) .. (162:2.1)
                .. controls (132:0.9) and (120:0.9) .. (90:2.1);
    \node[blue!60!black] at (0,0) {$T$};
    \foreach \a in {90,162,234} \fill[orange!90!black] (\a:2.1) circle (2pt);
    \foreach \a in {306,18} \fill[gray!70!black] (\a:2.1) +(-2pt,-2pt) rectangle +(2pt,2pt);
    \fill[red!80!black] (54:2.1) circle (2.2pt) node[above right=-1pt] {$v_j$};
    \fill[red!80!black] (270:2.1) circle (2.2pt) node[below=7pt] {$v_{j+1}$};
    \draw[->] (60:2.45) arc (60:264:2.45);
    \node at (160:3.1) {$R(a_j)$};
    \draw[->,blue!60!black] (276:2.45) arc (276:408:2.45);
    \node[blue!60!black] at (-18:3.15) {$R(e_j)$};
  \end{scope}
\end{tikzpicture}
\caption{A sector $S_j$ and its image, drawn for $(n,m)=(3,2)$. The boundary of $S_j$ consists of the arc $a_j$ of $\beta$ and the
edge $e_j$ of the trap door. The map $R$ sends the sector conformally onto the Jordan domain $\Omega$, the disc on the right: it sends $a_j$ to the arc from
$v_j$ to $v_{j+1}$ of angular length $\tfrac nN$ and $e_j$ to the complementary arc. The $N$ critical points on $\beta$ (the
corners of $T$ in the picture on the right) are equally spaced in angle, so $n$ of them lie on $R(a_j)$ and $m$ on $R(e_j)$.
Pulling back, the preimage $U_j$ of the trap door in $S_j$ has $n$ corners on $\beta$ and $m$ corners on the edge $e_j$.}
\label{fig:sector}
\end{figure}
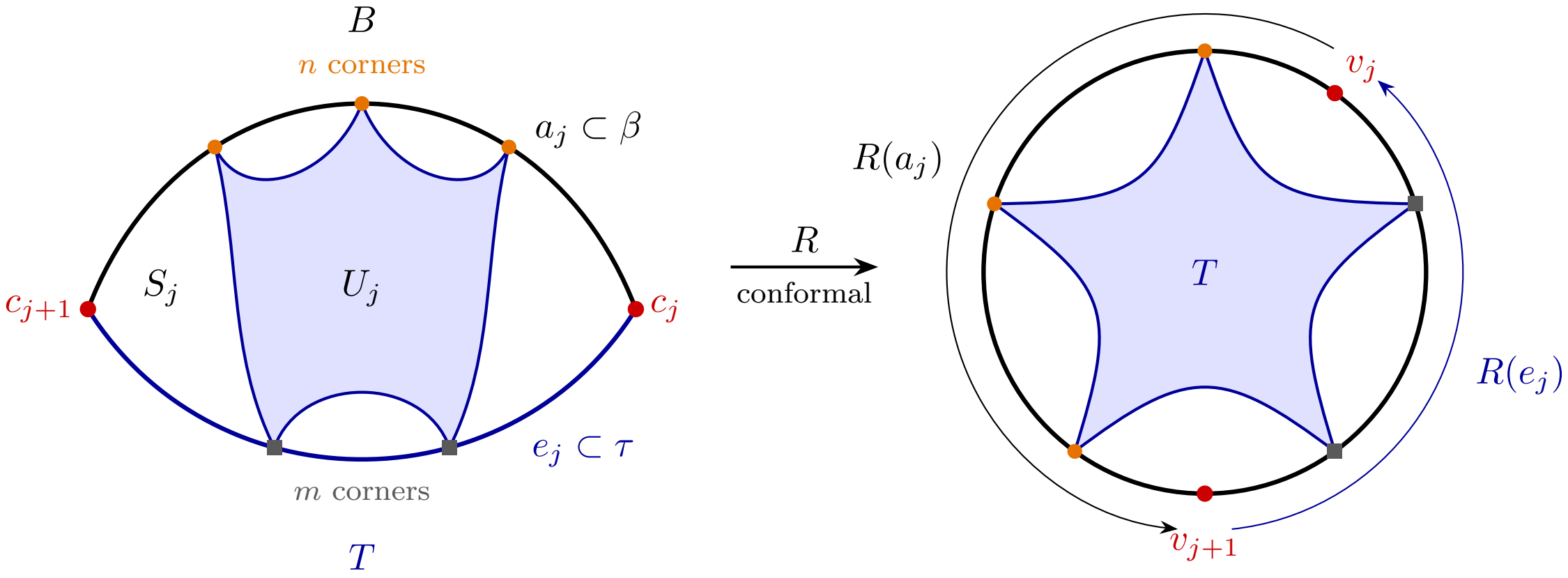

We call $S_j$ the $j$-th \emph{sector} and denote by
\[
    g_j=\bigl(R|_{\overline{S_j}}\bigr)^{-1}\colon\overline\Omega\longrightarrow\overline{S_j}
\]
the corresponding inverse branch; see Figure~\ref{fig:sector}.

\begin{proof}
We identify the components of $R^{-1}(\Omega)$ by
the zeros of $R$ which they contain, and we find their common points by comparing the roots of a polynomial. Until the proof is complete, we call every component of $R^{-1}(\Omega)$ a sector.

\begin{block}{Preimages of $\overline B$, $\beta$ and $\Omega$}\label{blk:preimages}
$R^{-1}(\overline B)=\overline B\cup\overline T$, $\ R^{-1}(\beta)=\beta\cup\tau$ and $R^{-1}(\Omega)=\Omega\setminus\overline T$.
\end{block}
\why Let $R(x)\in\beta$. Then $x\notin B\cup T$. Since $R$ is open, every neighbourhood of $x$ contains points which are mapped into $B$, that is, points of $B\cup T$. So $x\in\beta\cup\tau$. Together with $R(\beta\cup\tau)\subset\beta$ this gives the second formula. The first formula follows with $R^{-1}(B)=B\cup T$ (Lemma~\ref{lem:coord}(b)), and the third by taking complements.
\eob

\begin{block}{Inverse branches}\label{blk:branches}
There are exactly $N$ sectors. Every sector $S$ is a Jordan domain, and $R$ maps $\overline S$ homeomorphically onto $\overline\Omega$ and $S$ conformally onto $\Omega$. We write $g_S\colon\overline\Omega\to\overline S$ for the inverse map.
\end{block}
\why $R^{-1}(\Omega)$ contains no critical point: $\infty\in B$, $0\in T$ and $\Crit\subset\beta$. So $R\colon R^{-1}(\Omega)\to\Omega$ is a covering map of degree $N$. Since $\Omega$ is simply connected, it is trivial, and this gives $N$ conformal inverse branches on $\Omega$. Let $h\colon\mathbb D\to\Omega$ be a conformal isomorphism. Since $\Omega$ is a Jordan domain, $h$ extends to a homeomorphism of the closures (Carath\'eodory's theorem). If $g$ is an inverse branch, then $R\circ(g\circ h)=h$, and Lemma~\ref{lem:ext} with $\psi=g\circ h$ and $Q=R$ gives the rest.
\eob

\begin{block}{One zero in each sector}\label{blk:onezero}
Every closed sector $\overline S$ contains exactly one zero of $R$, and this zero lies in $S$. The rotation $\rho$ permutes the sectors in one cycle: they are $S,\rho(S),\dots,\rho^{N-1}(S)$ for any sector $S$.
\end{block}
\why Since $0\in\Omega$, the only zero of $R$ in $\overline S$ is $g_S(0)\in S$. The zeros of $R$ are the $N$ solutions of $z^N=-\lambda$, and $\rho$ permutes them in one cycle. By \eqref{eq:sym} we have $R(\omega z)=\omega^nR(z)$. Since $\rho(\Omega)=\Omega$, the rotation maps sectors onto sectors. So it permutes them in the same way as their zeros.
\eob

\begin{block}{The closed sectors which contain a given point}\label{blk:roots}
For every $y\in\overline\Omega$ we have $\ z^N-yz^m+\lambda=\prod_S\bigl(z-g_S(y)\bigr)$. Consequently the closed sectors cover $R^{-1}(\overline\Omega)=\overline\Omega\setminus T$. A point of this set lies in exactly two closed sectors if it belongs to $\Crit$, and in exactly one otherwise.
\end{block}
\why Let $y\in\Omega$. The $N$ points $g_S(y)$ are distinct solutions of $R(z)=y$, that is, of $P_y(z)=z^m\bigl(R(z)-y\bigr)=z^N-yz^m+\lambda=0$. So the formula holds for $y\in\Omega$, and by continuity for $y\in\overline\Omega$. The equality $R^{-1}(\overline\Omega)=\overline\Omega\setminus T$ follows from $R^{-1}(B)=B\cup T$ (Lemma~\ref{lem:coord}(b)) by taking complements. Now let $R(x)=y\in\overline\Omega$. Then $x$ is a root of $P_y$. It lies in $\overline S$ if and only if $x=g_S(y)$. So the number of closed sectors which contain $x$ is the multiplicity of this root. We have $x\ne0,\infty$, because $0\in T$ and $\infty\in B$. Since $P_y=z^m(R-y)$, the multiplicity is $1$ if $R'(x)\ne0$. If $x\in\Crit$, then it is $2$: the zeros of $z^{m+1}R'(z)=nz^N-m\lambda$ are simple, so $R''(x)\ne0$.
\eob

\begin{block}{$\overline{S_j}$ meets $\beta$ in $a_j$}\label{blk:onearc}
The sectors can be numbered so that $\rho(S_j)=S_{j+1}$ and $\overline{S_j}\cap\beta=a_j$ for all $j\in\Z/N$. The point $c_j$ lies in $\overline{S_{j-1}}$ and $\overline{S_j}$ and in no other closed sector.
\end{block}
\why The arc $a_0^\circ\subset\overline\Omega\setminus T$ contains no critical point, so by Block~\ref{blk:roots} every point of it lies in exactly one closed sector. Hence the connected set $a_0^\circ$ is the disjoint union of its intersections with the finitely many closed sectors, which are relatively closed. Therefore only one of them is not empty, and $a_0^\circ$ lies in one closed sector $\overline{S_0}$. Put $S_j=\rho^j(S_0)$. By Block~\ref{blk:onezero} these are all sectors, and $S_{j+N}=S_j$. Then $a_j=\rho^j(a_0)\subset\overline{S_j}$ by~\eqref{eq:gamma}. The points of $a_j^\circ$ lie in no other closed sector. The point $c_j$ lies in $a_{j-1}$ and in $a_j$, hence in $\overline{S_{j-1}}$ and $\overline{S_j}$, and by Block~\ref{blk:roots} in no third one. Therefore $\overline{S_j}\cap\beta=a_j$.
\eob

\begin{block}{$\overline{S_j}$ meets $\tau$ in $e_j$}\label{blk:oneedge}
$\partial S_j=a_j\cup e_j$ and $\overline{S_j}\cap\tau=e_j$.
\end{block}
\why Recall that $\beta\cap\tau=\Crit$ (Corollary~\ref{cor:G}). By Block~\ref{blk:branches} the Jordan curve $\partial S_j$ is mapped onto $\partial\Omega=\beta$, so $\partial S_j\subset\beta\cup\tau$ by Block~\ref{blk:preimages}. As $S_j\subset\Omega$, Block~\ref{blk:onearc} gives $\partial S_j\cap\beta=a_j$. As $a_j$ is an arc, it is not the whole curve, and the rest $\partial S_j\setminus a_j$ is an open arc which joins $c_{j+1}$ and $c_j$. It lies in $\tau\setminus\beta=\tau\setminus\Crit$, hence in one of the $e_i^\circ$. So $c_j$ and $c_{j+1}$ are the endpoints $c_i$ and $c_{i+1}$ of $e_i$. As $N\ge3$, different edges have different pairs of endpoints. Hence $i=j$, and the open arc is $e_j^\circ$. Finally $S_j\cap\overline T=\emptyset$, so $\overline{S_j}\cap\tau=\partial S_j\cap\tau=e_j$.
\eob

\begin{block}{Common points of two closed sectors}\label{blk:common}
For $i\ne j$ we have $\overline{S_i}\cap\overline{S_j}=\{c_i,c_{i+1}\}\cap\{c_j,c_{j+1}\}$. Moreover $\overline\Omega\setminus T=\bigcup_j\overline{S_j}$.
\end{block}
\why A common point of two closed sectors is critical (Block~\ref{blk:roots}), and the critical points in $\overline{S_j}$ are $c_j$ and $c_{j+1}$ (Block~\ref{blk:onearc}). The second formula is part of Block~\ref{blk:roots}.
\eob

Part~(a) is Block~\ref{blk:preimages}, (b) is Block~\ref{blk:branches}, (c) is contained in Blocks~\ref{blk:onearc} and~\ref{blk:oneedge}, and (d) is Block~\ref{blk:common}.
\end{proof}

\subsection{Corners at level one}
Let $U_j=g_j(T)\subset S_j$. Since $T\subset\Omega$ and $R^{-1}(\Omega)=\bigcup_jS_j$, we have
\[
    R^{-1}(T)=U_0\cup\dots\cup U_{N-1},
\]
and each $U_j$ is a Jordan domain with boundary $g_j(\tau)$, mapped conformally onto $T$ by $R$. The points of
\[
   g_j(\Crit)=\partial U_j\cap R^{-1}(\Crit)
\]
are called the \emph{corners} of $U_j$. Since $g_j$ is a homeomorphism of $\overline\Omega$ onto $\overline{S_j}$ which maps $\beta$
onto $\partial S_j$ and $\overline T$ onto $\overline{U_j}$, and since $\overline T\cap\beta=\Crit$,
\begin{equation}\label{eq:touch}
     \overline{U_j}\cap\partial S_j=g_j(\Crit) .
\end{equation}
So $U_j$ touches the boundary of its sector exactly in its $N$ corners.

\begin{lemma}[Level one]\label{lem:level1}
Assume \textup{(G)}. For every $j$, exactly $n$ corners of $U_j$ lie in the open arc $a_j^\circ\subset\beta$, namely the points of
$a_j\cap R^{-1}(\Crit)$, and exactly $m$ corners lie in the open edge $e_j^\circ\subset\tau$, namely the points of
$e_j\cap R^{-1}(\Crit)$. None of them is a critical point.
\end{lemma}

\begin{proof}
By Lemma~\ref{lem:arcs}, $R$ maps $a_j$ bijectively onto the closed arc of $\beta$ from $v_j$ to $v_{j+1}$, whose angles fill an
interval $I$ of length $\tfrac nN$. The critical points are the points of $\beta$ with angles in the set
$\Theta=\theta_0+\tfrac1N\Z$. The endpoints of $I$ are the angles of the critical values $v_j$ and $v_{j+1}$. By
Lemma~\ref{lem:norel} these are not critical points, so the endpoints of $I$ do not belong to $\Theta$. An interval of length
$\tfrac nN$ whose endpoints avoid $\Theta$ contains exactly $n$ points of $\Theta$. Hence $a_j\cap R^{-1}(\Crit)$ consists of
exactly $n$ points, none of which is an endpoint of $a_j$. In the same way $e_j\cap R^{-1}(\Crit)$ consists of exactly $m$ points
of $e_j^\circ$. These $n+m=N$ points of $\partial S_j\cap R^{-1}(\Crit)$ are the points of $g_j(\Crit)$, because $R$ maps
$\partial S_j$ bijectively onto $\beta$. They lie in $a_j^\circ\cup e_j^\circ$, which contains no critical point.
\end{proof}

\begin{remark}[Explicit angles]\label{rem:explicit}
The proof gives the corners explicitly. The corners of $U_j$ on $\beta$ are the points $\gamma(\theta)$ with
$\theta\in(\theta_j,\theta_{j+1})$ and $n\theta\in\theta_0+\tfrac1N\Z$, and those on $\tau$ are the points $\delta(t)$ with
$t\in(t_{j+1},t_j)$ and $mt\in\theta_0+\tfrac1N\Z$. So the corners of all domains $U_j$ are determined by $n$, $m$ and the single
angle $\theta_0$. The internal angle $t_0$ is determined by \eqref{eq:angles} up to a multiple of $\tfrac1m$, which corresponds
to the normalisation of $\chi$. For $n=m=2$ this is the model of \cite[Section~4]{DRS07}. For the level-one count in general compare
\cite[Section~2]{CHQSS21}.
\end{remark}

\subsection{Cells of all levels}
A \emph{word} of length $k\ge0$ is a finite sequence $w=j_0j_1\cdots j_{k-1}$ of elements of $\Z/N$, which we call \emph{letters}. We write $|w|=k$ and denote
the empty word by $\emptyset$. For such a word let
\[
    G_w=g_{j_0}\circ g_{j_1}\circ\dots\circ g_{j_{k-1}}\colon\overline\Omega\to\overline\Omega,\qquad G_\emptyset=\mathrm{id},
\]
which is well defined because $\overline{S_j}\subset\overline\Omega$, and put
\[
    S_w=G_w(\Omega),\qquad U_w=G_w(T),\qquad K_w=G_w(\Crit).
\]
Thus $S_\emptyset=\Omega$, $U_\emptyset=T$, $K_\emptyset=\Crit$, and for words of length one we recover the sectors $S_j$ and
the domains $U_j$. We call $S_w$ a \emph{cell} of level $|w|$ and the points of $K_w$ the \emph{corners} of $U_w$.

\begin{lemma}[Cells]\label{lem:pieces}
Assume \textup{(G)} and let $k\ge0$.
\begin{enumerate}[label=\textup{(\alph*)}]
\item For $|w|=k$, $G_w$ is a homeomorphism of $\overline\Omega$ onto $\overline{S_w}$, conformal in $\Omega$, and
$R^k\circ G_w=\mathrm{id}$. In particular $S_w$ and $U_w$ are Jordan domains, $\partial S_w=G_w(\beta)$ and
$\partial U_w=G_w(\tau)$.
\item The cells $S_w$, $|w|=k$, are pairwise disjoint, and they are the $N^k$ components of $R^{-k}(\Omega)$. For every set
$Y\subset\overline\Omega$ we have $R^{-k}(Y)=\bigcup_{|w|=k}G_w(Y)$.
\item $K_w=\overline{U_w}\cap\partial S_w=\partial U_w\cap R^{-k}(\Crit)$, and $K_w$ has exactly $N$ points.
\item For every letter $l$: $S_{wl}\subset S_w\setminus\overline{U_w}$ and
\[
    \partial S_{wl}=a_{wl}\cup e_{wl},\qquad
    a_{wl}:=G_w(a_l)\subset\partial S_w,\qquad e_{wl}:=G_w(e_l)\subset\partial U_w .
\]
Moreover $\overline{S_w}\setminus U_w=\bigcup_l\overline{S_{wl}}$.
\item $\partial S_w\subset R^{-k}(\beta)=\beta\cup\tau^0\cup\dots\cup\tau^{k-1}$, where $\tau^i=R^{-i}(\tau)$, and
$\partial S_w\cap\tau^k\subset R^{-k}(\Crit)$.
\end{enumerate}
\end{lemma}

\begin{proof}
(a) follows by induction from Proposition~\ref{prop:sectors}(b), since $R\circ g_j=\mathrm{id}$.

(b) For $k=1$ this is Proposition~\ref{prop:sectors}, together with the observation that $R^{-1}(\overline\Omega)=\bigcup_j\overline{S_j}$
and that $R$ maps each $\overline{S_j}$ bijectively onto $\overline\Omega$. Hence $R^{-1}(y)=\{g_j(y):j\in\Z/N\}$ for
$y\in\overline\Omega$. The general case follows by induction: $R^{-(k+1)}(Y)=R^{-1}\bigl(\bigcup_{|w|=k}G_w(Y)\bigr)=
\bigcup_{j}\bigcup_{|w|=k}g_j(G_w(Y))$. For $Y=\Omega$ and $k\ge1$ the sets $g_j(S_w)$ are open, connected and pairwise disjoint
(for different $j$ they lie in different sectors, and for equal $j$ and different $w$ we use the induction hypothesis and the
injectivity of $g_j$). So they are the components of $R^{-(k+1)}(\Omega)$.

(c) Applying the homeomorphism $G_w$ to $\overline T\cap\beta=\Crit$ gives $\overline{U_w}\cap\partial S_w=K_w$. For the second
equality note that $R^k\circ G_w=\mathrm{id}$, so that a point $G_w(y)$ with $y\in\tau$ lies in $R^{-k}(\Crit)$ if and only if
$y\in\Crit$.

(d) Apply $G_w$ to Proposition~\ref{prop:sectors}(a), (c) and (d), noting that $S_l\subset\Omega\setminus\overline T$.

(e) The first inclusion holds because $R^k(\partial S_w)=\beta$. The formula for $R^{-k}(\beta)$ follows by induction from
$R^{-1}(\beta)=\beta\cup\tau$. If $x\in\partial S_w\cap\tau^k$, then $R^k(x)\in\beta\cap\tau=\Crit$.
\end{proof}

\begin{lemma}[Same level]\label{lem:samelevel}
Assume \textup{(G)}. If $w\neq w'$ are words of the same length, then $\overline{U_w}\cap\overline{U_{w'}}=\emptyset$.
\end{lemma}

\begin{proof}
Let $x\in\overline{U_w}\cap\overline{U_{w'}}$, where $|w|=|w'|=k\ge1$. Since $S_w$ and $S_{w'}$ are disjoint open sets,
$x\in\partial S_w\cap\partial S_{w'}$, and so $x\in K_w\cap K_{w'}$ by Lemma~\ref{lem:pieces}(c). Thus $x=G_w(c)=G_{w'}(c')$ with
$c,c'\in\Crit$, and applying $R^k$ gives $c=c'$. Write $w=u\,l\,v$ and $w'=u\,l'\,v'$ with a common prefix $u$ and letters $l\neq l'$.
As $G_u$ is injective,
\[
   y:=g_l\bigl(G_v(c)\bigr)=g_{l'}\bigl(G_{v'}(c)\bigr)\in\overline{S_l}\cap\overline{S_{l'}}\subset\Crit
\]
by Proposition~\ref{prop:sectors}(d). But $R^{|v|+1}(y)=c$ is a critical point as well, and $|v|+1\ge1$. This contradicts
Lemma~\ref{lem:norel}.
\end{proof}

\subsection{The corners lemma}
Recall that $\tau^k=R^{-k}(\tau)$. By Lemma~\ref{lem:pieces}(b) and Lemma~\ref{lem:samelevel}, $\tau^k$ is the disjoint union of
the $N^k$ Jordan curves $\partial U_w$, $|w|=k$. These are therefore the components of $\tau^k$. Each of them carries $N$ corners,
which divide it into the $N$ \emph{edges} $G_w(e_i)$, $i\in\Z/N$. The following theorem is Lemma~5.1 of \cite{DRS07}, which was
stated there without proof. For $n=m=2$ it is \cite[Lemma~3.2]{DRS07}.

\begin{maintheorem}[Corners lemma]\label{thm:B}
Assume \textup{(G)}, for instance let $R=R_{\lambda,n,m}$ be an MS map. Let $k\ge1$, let $A$ be a
component of $\tau^k$, and write $A=\partial U_w$ with $w=w'l$, $|w'|=k-1$. Then:
\begin{enumerate}[label=\textup{(\alph*)}]
\item $A$ is a Jordan curve, $R^k$ maps $A$ homeomorphically onto $\tau$, and $A$ has exactly $N=n+m$ corners.
\item Exactly $m$ of the corners of $A$ lie in $\tau^{k-1}$. They lie in the interior of a single edge of the single
component $\partial U_{w'}$ of $\tau^{k-1}$, namely in the edge $e_w=G_{w'}(e_l)$.
\item The other $n$ corners of $A$ lie in $\beta\cup\tau^0\cup\dots\cup\tau^{k-2}$ (in $\beta$ if $k=1$). More precisely, they lie
in the interior of the arc $a_w=G_{w'}(a_l)$ of $\partial S_{w'}$.
\item $A$ meets $\beta\cup\tau^0\cup\dots\cup\tau^{k-1}$ exactly in its $N$ corners.
\end{enumerate}
\end{maintheorem}

\begin{proof}
(a) is contained in Lemma~\ref{lem:pieces}(a) and (c).

(b) and (c). We have $K_w=G_{w'}\bigl(g_l(\Crit)\bigr)$, and by Lemma~\ref{lem:level1} the set $g_l(\Crit)$ has exactly $m$ points
in $e_l^\circ$ and exactly $n$ points in $a_l^\circ$. Applying the homeomorphism $G_{w'}$, we see that $K_w$ has exactly $m$
points in the interior of $e_w\subset\partial U_{w'}$ and exactly $n$ points in the interior of
$a_w\subset\partial S_{w'}$. The curve $\partial U_{w'}$ is a component of $\tau^{k-1}$, and $e_w$ is one of its
edges. The $n$ corners in $a_w$ do not lie in $\tau^{k-1}$: by Lemma~\ref{lem:pieces}(e),
$\partial S_{w'}\cap\tau^{k-1}\subset R^{-(k-1)}(\Crit)$, whereas $K_w\subset R^{-k}(\Crit)$, and these two sets are disjoint by
Lemma~\ref{lem:norel}. On the other hand they lie in $\partial S_{w'}\subset\beta\cup\tau^0\cup\dots\cup\tau^{k-2}$, again by
Lemma~\ref{lem:pieces}(e).

(d) Since $R^k(S_w)=\Omega$, the cell $S_w$ is disjoint from $R^{-k}(\beta)=\beta\cup\tau^0\cup\dots\cup\tau^{k-1}$, while
$\partial S_w\subset R^{-k}(\beta)$. As $A\subset\overline{S_w}$, we get $A\cap R^{-k}(\beta)=A\cap\partial S_w=K_w$ by
Lemma~\ref{lem:pieces}(c).
\end{proof}

\begin{remark}[The counting argument in the literature]\label{rem:mechanism}
For the Sierpi\'nski triangle map $z^2-\tfrac{16}{27}z^{-1}$ the argument of Lemma~\ref{lem:level1} is
given in \cite[Section~8]{Devaney13}, where the map is called $H_\lambda$ and the parameter $\gamma$: of the three corners of
a component $U_j$ ``two of these points lie in $\partial B_\gamma$ and one lies in $\partial T_\gamma$ since
$H_\lambda\,|\,B_\lambda$ is two-to-one while $H_\lambda\,|\,T_\lambda$ is one-to-one.''
\end{remark}

\begin{remark}[The number $m$ is the order of the pole]\label{rem:whichm}
In \cite[Section~5]{DRS07} the origin is called a pole of order $n+m$. It should read: a pole of order $m$ (the degree of the map is $n+m$). The $m$ in the
$m$-corners condition of \cite[Definition~2.1]{DRS07} is exactly this pole order, and the text accompanying \cite[Fig.~8]{DRS07}
is in accordance with Theorem~\ref{thm:B}: for $R_{\lambda,3,2}$ two corners of each component $U_j$ lie on the boundary of
the trap door, and for $R_{\lambda,2,3}$ three of them do (see also Figure~\ref{fig:deg5}).
\end{remark}

\section{The gasket structure}\label{sec:gasket}

We keep hypothesis \textup{(G)} and the notation of Section~\ref{sec:sectors}.

\subsection{The Fatou components}

\begin{lemma}[Fatou set]\label{lem:fatou}
Assume \textup{(G)}. Then the Fatou set of $R$ is the basin of $\infty$, and its components are $B$ and the domains $U_w$, where
$w$ runs through all finite words. Different words give different components. All Fatou components are Jordan domains, the
Julia set $J$ is connected, and
\begin{equation}\label{eq:Jnested}
     J=\overline\Omega\setminus\bigcup_wU_w=\bigcap_{k\ge0}\ \bigcup_{|w|=k}\overline{S_w}.
\end{equation}
\end{lemma}

\begin{proof}
First we exclude all periodic Fatou components except $B$. Then every Fatou component is mapped onto $B$ by some iterate, and Lemma~\ref{lem:pieces} describes the components and what remains of the sphere.

\begin{block}{The Fatou set is the basin of $\infty$}\label{blk:basinG}
The Fatou set is the basin of $\infty$.
\end{block}
\why The critical orbits may be infinite, so the argument for MS maps (Lemma~\ref{lem:MS}) does not apply. By Sullivan's theorem every Fatou component is eventually periodic, and a periodic component belongs to an attracting or
parabolic basin or is a rotation domain \cite[Section~16]{Milnor06}. The immediate basin of an attracting or parabolic cycle
contains a critical point \cite[Section~8 and Theorem~10.15]{Milnor06}. The only critical points in the Fatou set are $\infty$ and
possibly $0$, and $R(0)=\infty$. So $B$ is the only periodic component of this kind. It remains to exclude a rotation domain $V$. Its boundary lies in $J$ and in the closure of the critical orbits \cite[Theorem~11.17 and Lemma~15.7]{Milnor06}. This closure is contained in $\beta\cup\{0,\infty\}$, because $\beta$ is
closed, contains $\Crit$ and satisfies $R(\beta)\subset\beta$. So $\partial V\subset\beta$. As $V$ is open and disjoint from $B$, it is disjoint from $\overline B$, that is, $V\subset\Omega$. Since $\partial V$ does not meet $\Omega$, the set $V$ is open and closed in $\Omega$, so $V=\Omega$. This is impossible, since $\Omega$ contains the points of $\tau\setminus\Crit$, which lie in $J$.
\eob

\begin{block}{One component for each word}\label{blk:names}
The Fatou components are $B$ and the domains $U_w$, where $w$ runs through all finite words. Different words give different components. All Fatou components are Jordan domains.
\end{block}
\why Let $E\ne B$ be a Fatou component and $k\ge0$ the least integer with $R^{k+1}(E)=B$ (Block~\ref{blk:basinG}). Then $R^k(E)$ is a component of
$R^{-1}(B)=B\cup T$ (Lemma~\ref{lem:coord}(b)) different from $B$, so it is $T$, and $E$ is a component of $R^{-k}(T)$. By Lemma~\ref{lem:pieces}(b),
$R^{-k}(T)$ is the disjoint union of the connected open sets $U_w$ with $|w|=k$. So $E$ is one of them. Conversely, every component of $R^{-k}(T)$ is a Fatou component. The number $|w|$ is determined by $U_w$ as the only $k\ge0$ with $R^k(U_w)=T$, because $R^i(T)=B\ne T$ for
$i\ge1$. For given $k$ the $U_w$ are disjoint. $B$ is a Jordan domain by Theorem~\ref{thm:A}, and the $U_w$ are Jordan domains by
Lemma~\ref{lem:pieces}(a).
\eob

\begin{block}{Two formulas for $J$}\label{blk:remains}
Let $Y_k=\bigcup_{|w|=k}\overline{S_w}$. Then $J=\overline\Omega\setminus\bigcup_wU_w=\bigcap_{k\ge0}Y_k$, and $J$ is connected.
\end{block}
\why The first equality is Block~\ref{blk:names}, because $\overline\Omega=\Chat\setminus B$. For the second one, $\overline{S_w}\setminus U_w=\bigcup_l\overline{S_{wl}}$ by Lemma~\ref{lem:pieces}(d), and $U_{w'}\subset S_{w'}$ is disjoint from $\overline{S_w}$ for $w'\ne w$ of the same
length (Lemma~\ref{lem:pieces}(b)). So $Y_{k+1}=Y_k\setminus\bigcup_{|w|=k}U_w$. By induction $Y_k=\overline\Omega\setminus\bigcup_{|u|<k}U_u$, and this gives the second equality.

We show by induction that the compact sets $Y_k$ are connected. This is clear for $Y_0=\overline\Omega$. The set $Y_k$ is the union of
finitely many closed discs $\overline{S_w}$, two of which can only meet in boundary points. In $Y_{k+1}$ every disc is replaced by $\overline{S_w}\setminus U_w=G_w\bigl(\bigcup_j\overline{S_j}\bigr)$. This set is connected, because $\overline{S_j}$ and $\overline{S_{j+1}}$ have the point $c_{j+1}$ in common. It still contains $\partial S_w$. As $Y_k$ is connected, any two of its discs are joined by a chain of discs in which neighbours meet. The new sets still meet whenever the discs did, so $Y_{k+1}$ is connected. Finally, a decreasing intersection of compact connected sets is connected.
\eob

The three blocks contain all statements of the lemma.
\end{proof}

We call $|w|$ the \emph{depth} of the Fatou component $U_w$. It agrees with the level of $S_w$. We assign depth $-1$ to $B$. For $w=w'l$ we call $U_{w'}$ the
\emph{parent} of $U_w$. The trap door $T=U_\emptyset$ has depth $0$, and by convention its parent is $B$.

\subsection{Two definitions of a generalized gasket}
There are two definitions in the literature. The first definition describes how the set is constructed, the second one which properties it has.

\begin{definition}[after {\cite[Definition~2.1]{DRS07}}]\label{def:DRS}
Let $N\ge3$ and $1\le m<N$. A compact set $X\subset\Chat$ is a \emph{generalized Sierpi\'nski gasket in the constructive sense} (with the numbers $N$ and $m$) if it is obtained as follows:
\begin{enumerate}[label=\textup{(C\arabic*)},leftmargin=3em]
\item \textup{(Start.)} Start with a closed topological disc $\Lambda$.
\item \textup{(Removal.)} Remove from $\Lambda$ an open Jordan domain $P$ whose closure meets $\partial\Lambda$ in exactly $N$ points, the \emph{corners} of $P$. What remains is the
union of $N$ closed discs $\Lambda_1,\dots,\Lambda_N$.
\item \textup{(Repetition.)} Treat each of the $N$ discs in the same way, then each of the $N^2$ discs which remain, and so on. The set $X$ consists of the points of $\Lambda$ which are never removed.
\item \textup{(Symmetry.)} $X$ has $N$-fold symmetry.
\item \textup{($m$-corners condition.)} From the second stage on, $m$ corners of each removed domain lie on the boundary of one of the domains removed at
the previous stage.
\end{enumerate}
\end{definition}

\begin{definition}[{\cite[Section~1.1]{HXY25}}]\label{def:HXY}
A compact set $X\subset\Chat$ is a \emph{generalized Sierpi\'nski gasket in the axiomatic sense} if it is connected and locally connected, has empty interior, and has the following properties:
\begin{enumerate}[label=\textup{(A\arabic*)},leftmargin=3em]
\item \textup{(Domains.)} Each component of $\Chat\setminus X$ is a Jordan domain.
\item \textup{(Bounded contact.)} There is $M\ge1$ such that the boundaries of any two components of $\Chat\setminus X$ share at most $M$ points.
\item \textup{(No triple points.)} No three components of $\Chat\setminus X$ have a common boundary point.
\item \textup{(Contact graph.)} The \emph{contact graph} of $X$, which has a vertex for each component of $\Chat\setminus X$ and an edge whenever the boundaries of two of them meet,
is connected.
\end{enumerate}
\end{definition}

\begin{figure}[t]
\centering
\includegraphics[width=0.44\textwidth]{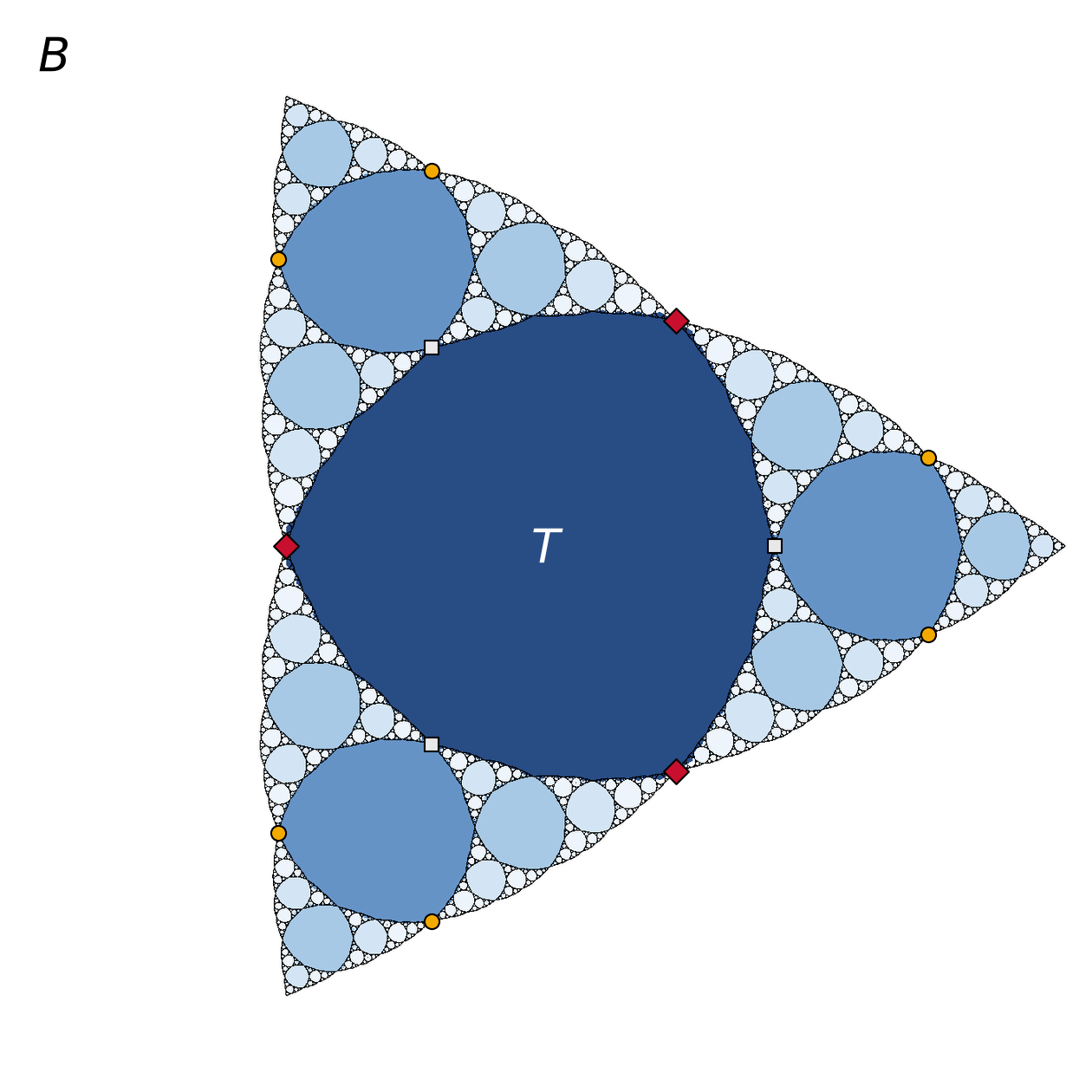}\hfill
\includegraphics[width=0.44\textwidth]{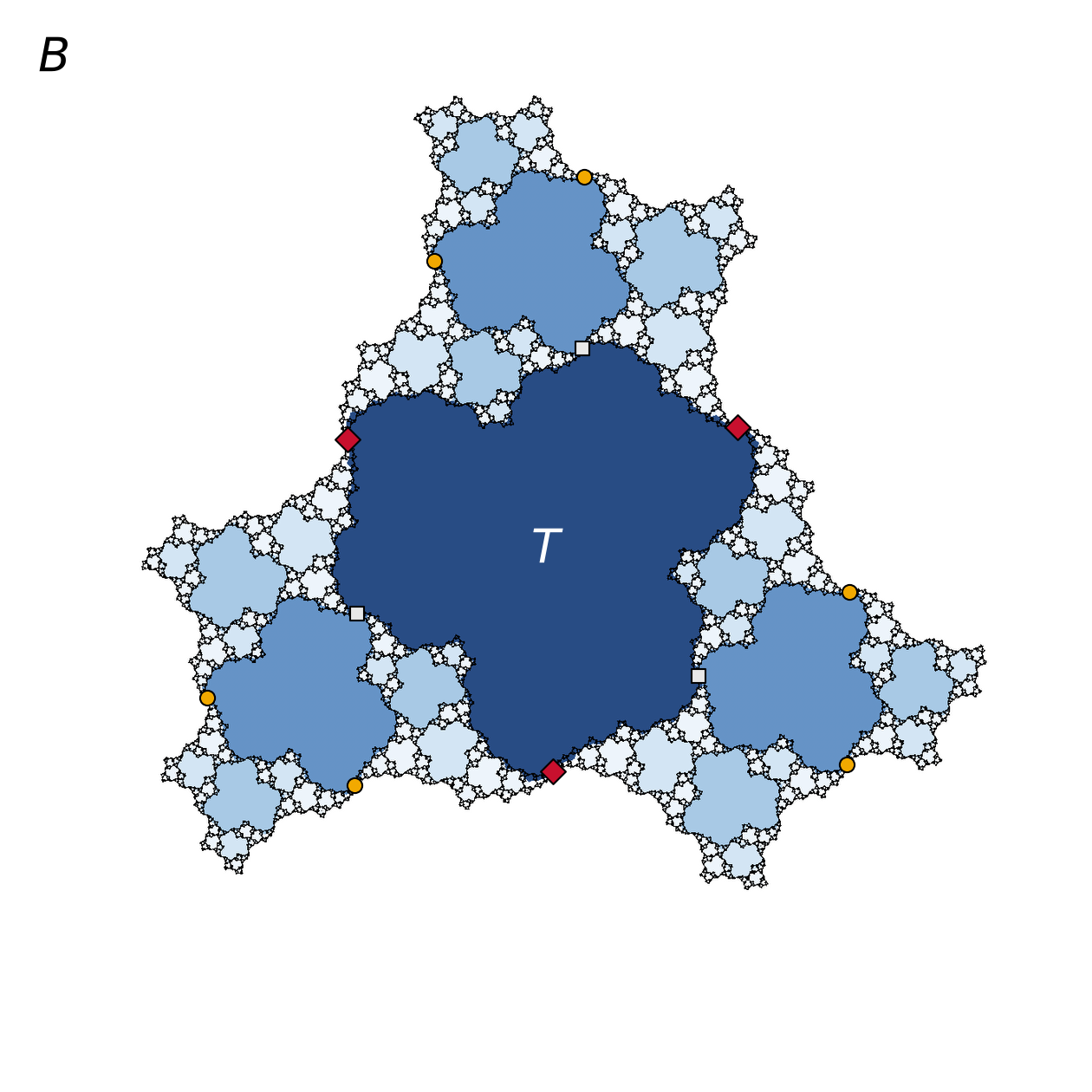}
\caption{Julia sets of $z^2+\lambda/z$ for $\lambda=-\tfrac{16}{27}$ (left) and
$\lambda\approx-0.03804+0.42623\,i$ (right); compare \cite[Fig.~1]{DRS07}. Here $(n,m)=(2,1)$: every component of depth
$k\ge1$ is a triangle with one corner on its parent and two corners on the boundaries of components of depth at most $k-2$ ($B$ has depth $-1$). The Julia set on the left is homeomorphic to the Sierpi\'nski gasket. Colours and marks are as in Figure~\ref{fig:deg5}. The parameter on the right was found numerically (Section~\ref{subsec:pictures}).}
\label{fig:ushiki}
\end{figure}

The classical Sierpi\'nski triangle is a gasket in the constructive sense with $N=3$ and $m=1$. It is not the only one:
the Julia sets of all MS maps $z^2+\lambda/z$ are gaskets in this sense with the same numbers (Theorem~\ref{thm:C}), but they need not be homeomorphic. For the two maps of Figure~\ref{fig:ushiki} the critical angles $\tfrac16$ and $\tfrac1{12}$ give $\kappa=\tfrac12$ and $\kappa=\tfrac14$, so by Theorem~\ref{thm:F} their Julia sets are not homeomorphic. (That the map on the right is an MS map with the critical angle $\tfrac1{12}$ was found numerically.) Conditions (C4) and (C5) are not made more precise in \cite{DRS07}. We shall prove them in the strongest
reading, namely that the whole construction is invariant under a rotation of order $N$, and that exactly $m$ corners lie on the
boundary of a domain removed one stage earlier, in a single edge. The axiomatic definition is modelled on the definition of
gaskets in \cite{LN24}, where $M=1$.

\subsection{The structure theorem}

For two distinct Fatou components $E,E'$ we call $c(E,E')=\#\bigl(\overline E\cap\overline{E'}\bigr)$ their
\emph{contact number}. Since $E$ and $E'$ are open and disjoint, $\overline E\cap\overline{E'}=\partial E\cap\partial E'$.

\begin{maintheorem}[Gasket structure]\label{thm:C}
Assume \textup{(G)}, for instance let $R=R_{\lambda,n,m}$ be an MS map. Then:
\begin{enumerate}[label=\textup{(\alph*)}]
\item \textup{(Construction.)} $J$ is obtained from the closed disc $\overline\Omega$ by the recursive process of
Definition~\textup{\ref{def:DRS}}: at stage $k+1$ one removes from each of the $N^k$ closed discs $\overline{S_w}$, $|w|=k$, the Jordan
domain $U_w$, whose closure meets $\partial S_w$ exactly in its $N$ corners, and $N$ closed discs $\overline{S_{wl}}$ remain. The
construction is invariant under the rotation $\rho$ of order $N$, and it satisfies the $m$-corners condition, where $m$ is the
order of the pole: for $|w|\ge1$, exactly $m$ corners of $U_w$ lie on the boundary of its parent, in a single edge.
\item \textup{(Contacts are corners.)} Let $E\ne E'$ be Fatou components with $\operatorname{depth}(E)\le\operatorname{depth}(E')$. Then
$\overline E\cap\overline{E'}$ consists of corners of $E'$, and it is empty if the depths are equal.
\item \textup{(Double points.)} No point lies on the boundary of three Fatou components. A point lies on the boundary of two
Fatou components if and only if it belongs to $\bigcup_{k\ge0}R^{-k}(\Crit)$.
\item \textup{(Contact numbers.)} $c(B,T)=N$. If $w=w'l$, then $c(U_w,U_{w'})=m$, and each of the remaining $n$ corners of $U_w$
lies on the boundary of exactly one further Fatou component, which is $B$ or has depth at most $|w|-2$. In particular
\[
     c(E,E')\le\max\{n,m\}<N\qquad\text{for every pair }\{E,E'\}\neq\{B,T\}.
\]
\item \textup{(Contact graph.)} The contact graph of $J$ is connected.
\end{enumerate}
Consequently $J$ is a generalized Sierpi\'nski gasket in the constructive sense, with $N=n+m$ and with
$m$ equal to the order of the pole. If $J$ is locally connected, in particular for every MS map, then $J$ is also a generalized
Sierpi\'nski gasket in the axiomatic sense, and the smallest constant in \textup{(A2)} is $M=n+m$.
\end{maintheorem}

We order the Fatou components by their depth. Of two components with different depths, the one with the smaller depth is called \emph{older} and the other one \emph{younger}. So $B$, of depth $-1$, is the oldest one. For a point $x\in\Chat$ there is at most one $k\ge0$ with $R^k(x)\in\Crit$, by Lemma~\ref{lem:norel}. If it exists, we call it the \emph{critical time} of $x$.

\begin{proof}
Part~(a) collects what we know about the cells. For the other parts the main step is Block~\ref{blk:younger}: if the boundaries of two components meet at $x$, then the critical time of $x$ is the depth of the younger component. Recall that the Fatou components are $B$ and the domains $U_w$ (Lemma~\ref{lem:fatou}).

\begin{block}{Contacts are corners of the younger component}\label{blk:younger}
Let $x$ lie on the boundaries of two different Fatou components. Then the two have different depths, the critical time of $x$ is the depth of the younger one, and $x$ is a corner of the younger one.
\end{block}
\why By Lemma~\ref{lem:samelevel} the depths are different. Let $U_w$ be the younger component, and apply $R^k$ with $k=|w|$. This maps $\partial U_w$ onto $\tau$. The boundary of the older component is $\beta$, or an iterate $R^i$ with $i<k$ maps it onto $\tau$. Since $R(\tau)=\beta=R(\beta)$, the map $R^k$ sends it onto $\beta$. So $R^k(x)\in\beta\cap\tau=\Crit$. Hence $x\in\partial U_w\cap R^{-k}(\Crit)=K_w$.
\eob

\begin{block}{No point on three boundaries}\label{blk:three}
No point lies on the boundaries of three Fatou components. Every point which has a critical time lies on the boundaries of exactly two.
\end{block}
\why Suppose that $x$ lies on three boundaries. By Block~\ref{blk:younger} the three depths are different. The oldest and the middle component meet in $x$, so the critical time of $x$ is the depth of the middle one. The oldest and the youngest component meet in $x$ as well, so the critical time is also the depth of the youngest one, a contradiction.
Now let $R^k(x)\in\Crit$. Then $x\in G_w(\Crit)=K_w$ for a word $w$ of length $k$, so $x$ is a corner of $U_w$. It also lies on the boundary of an older component: on $\beta$ if $k=0$, and by Theorem~\ref{thm:B}(b), (c) if $k\ge1$.
\eob

\begin{block}{Contact numbers}\label{blk:numbers}
$c(B,T)=N$. If $U_{w'}$ is the parent of $U_w$ and $|w|\ge1$, then $c(U_w,U_{w'})=m$, and each of the other $n$ corners of $U_w$ lies on the boundary of exactly one further Fatou component, which is $B$ or has depth at most $|w|-2$. Any other two components have contact number at most $n$.
\end{block}
\why The first number is Corollary~\ref{cor:G}. Let $|w|\ge1$. By Block~\ref{blk:younger} every contact of $U_w$ with an older component is one of the $N$ corners of $U_w$. By Theorem~\ref{thm:B}, $m$ of the corners lie on $\partial U_{w'}$, and each of the other $n$ lies on $\beta$ or on the boundary of a component of depth at most $|w|-2$. By Block~\ref{blk:three} a corner of $U_w$ lies on only one further boundary. So the $n$ corners do not lie on $\partial U_{w'}$, and for every older component other than $U_{w'}$ only these $n$ corners are left. Two components of the same depth do not touch at all.
\eob

\begin{block}{The contact graph is connected}\label{blk:chain}
From every Fatou component there is a chain of components to $B$ in which the boundaries of neighbours meet.
\end{block}
\why Every component $U_w$ with $|w|\ge1$ has $m\ge1$ common boundary points with its parent, by Block~\ref{blk:numbers}. Going from parent to parent we reach $T$, and $T$ has common boundary points with $B$.
\eob

Now we prove the parts of the theorem.

(a) By Lemma~\ref{lem:pieces}, $U_w\subset S_w$, $\overline{U_w}\cap\partial S_w=K_w$ has $N$ points, and
$\overline{S_w}\setminus U_w=\bigcup_l\overline{S_{wl}}$, where the $\overline{S_{wl}}$ are closed Jordan discs. The set of the points which are never removed is $J$
by \eqref{eq:Jnested}. The symmetry holds because $\rho(\Omega)=\Omega$ and $\rho(T)=T$, so that by \eqref{eq:sym} the rotation
$\rho$ maps $R^{-k}(\Omega)$ and $R^{-k}(T)$ onto themselves and permutes their components, that is, the cells $S_w$ and the
domains $U_w$ with $|w|=k$. The $m$-corners condition is Theorem~\ref{thm:B}(b).

(b) is Block~\ref{blk:younger}. (c) The points of $\bigcup_kR^{-k}(\Crit)$ are the points which have a critical time. A point on two boundaries has one by Block~\ref{blk:younger}, and the rest is Block~\ref{blk:three}. (d) is Block~\ref{blk:numbers}, and (e) is Block~\ref{blk:chain}.

So $J$ is a gasket in the constructive sense by (a). It is connected and satisfies (A1) by Lemma~\ref{lem:fatou}, and it has the properties (A2)--(A4) by (d), (c) and (e). The
Julia set has empty interior because $F\neq\emptyset$ \cite[Section~4]{Milnor06}, and it is locally connected for MS maps by Lemma~\ref{lem:MS}.
\end{proof}

\begin{remark}[What was known]\label{rem:Cknown}
For $n=m=2$, Theorem~\ref{thm:C}(a) is \cite[Theorem~3.1]{DRS07}. For general $n,m$ it is stated without proof in
\cite[Section~5]{DRS07} and has been quoted in this generality, for example in \cite{HXY25,CHQSS21}; in \cite{HXY25} it is
also remarked that the gaskets of \cite{DRS07} are gaskets in the axiomatic sense. For $n=m\ge3$, He, Xiao and
Yang \cite[Theorem~1.1]{HXY25} proved that $J$ is a gasket in the axiomatic sense for every parameter on the
boundary of the unbounded hyperbolic component, relying on the results of \cite{QWY12,QRWY15}. The nested structure of
Lemma~\ref{lem:pieces} appears, for $n=m$, in the proof of their Lemma~2.6. They write that they guess that the result is also
true for unequal exponents. Theorem~\ref{thm:C} gives this conclusion for all parameters with $\Crit\subset\beta$ for which $J$ is locally
connected. Indeed, then $J$ has only finitely many components. Hence it is connected, because a disconnected Julia set has uncountably many
components \cite[Section~4]{Milnor06}. So $\beta$ is locally connected by Torhorst's theorem \cite[Chapter~VI, Theorem~2.2]{Whyburn42}, and
(G) holds. Parameters with a parabolic cycle on $\beta$, which are treated separately in
\cite{HXY25} for $n=m$, are not covered by hypothesis~(G). For MS maps a second proof of properties (A1)--(A4) can be obtained from \cite[Theorem~1.3]{HXY25} applied to the
quotient map \eqref{eq:quotient}. That route does not give the numbers in (d).
\end{remark}

\begin{remark}[Reading the theorem in a picture]\label{rem:reading}
In Figure~\ref{fig:deg5} and in Figures~\ref{fig:ushiki}, \ref{fig:F} and~\ref{fig:deg8} the Fatou components are coloured by depth. By Theorem~\ref{thm:C}(d), the pair $(n,m)$ can be read off from any single component other than $B$ and $T$, once
its corners and its parent are identified. 
\end{remark}

\subsection{The cells shrink}
The next proposition is \cite[Proposition~3.6]{DRS07} for general $n$ and $m$. It is not needed for
Theorems~\ref{thm:A}--\ref{thm:D} and~\ref{thm:F}(a). Example~\ref{ex:flip} and the symbolic model of Section~\ref{sec:model} rest on it. It is also used
in \cite{Ntalampekos20} for $n=m=2$ and in \cite{CHQSS21} for general exponents.

\begin{proposition}[Shrinking]\label{prop:shrink}
Let $R$ be an MS map. Then
\[
     \max_{|w|=k}\operatorname{diam}\overline{S_w}\longrightarrow0\qquad(k\to\infty).
\]
In particular the diameters of the Fatou components $U_w$ tend to $0$ as $|w|\to\infty$, and the set
$\beta\cup\bigcup_{k\ge0}\tau^k$ of all Fatou boundaries is dense in $J$.
\end{proposition}

\begin{proof}
By Ma\~n\'e's theorem small sets have small preimages under $R^k$. We cover the curve $\beta$ by finitely many small arcs. Then each curve $\partial S_w$ consists of the same number of preimages.

All sets $\overline{S_w}$ are contained in the bounded set $\overline\Omega\subset\C$, and we use Euclidean diameters for them.
On $\overline\Omega$ the Euclidean metric is at most $C_0$ times the spherical one, for a suitable constant $C_0$.

\begin{block}{Small preimages}\label{blk:mane}
Every $x\in J$ has a neighbourhood $V_x$ such
that
\[
    \eta_k(x):=\sup\bigl\{\operatorname{diam}_{\mathrm{sph}}C:\ C\text{ a component of }R^{-k}(V_x)\bigr\}\longrightarrow0\qquad(k\to\infty),
\]
where $\operatorname{diam}_{\mathrm{sph}}$ is the diameter in the spherical metric.
\end{block}
\why This is Ma\~n\'e's theorem \cite[Theorem~II]{Mane93} (see also \cite{ShishikuraTan00}). It has two hypotheses. First, $x$ is not a parabolic periodic point. An MS map has none, since its Fatou set is the basin of $\infty$ (Lemma~\ref{lem:fatou}). Second, $x$ does not lie in the $\omega$-limit set of a recurrent critical point. Here the $\omega$-limit set of a point $y$ is the set of all limits of sequences $R^{k_i}(y)$ with $k_i\to\infty$, and $y$ is recurrent if it belongs to this set. The free critical points are strictly preperiodic, hence not recurrent. The origin is mapped to $\infty$, and the
$\omega$-limit set of $\infty$ is $\{\infty\}$, which does not meet $J$.
\eob

\begin{block}{Small cells}\label{blk:smallcells}
There are a number $q$ and a sequence $\eta_k\to0$ such that $\operatorname{diam}\overline{S_w}\le q\,\eta_k$ for all words $w$ of length $k$.
\end{block}
\why The diameter of a
compact subset of the plane is attained at boundary points, so $\operatorname{diam}\overline{S_w}=
\operatorname{diam}\partial S_w$. By compactness we can cover the Jordan curve $\beta$ by finitely many open arcs $\beta_1,\dots,\beta_{q}$ of $\beta$ such that
each $\beta_i$ is contained in one of the sets $V_{x_i}$ of Block~\ref{blk:mane}. Put $\eta_k=C_0\max_i\eta_k(x_i)$, with the constant $C_0$ from above. For $|w|=k$ the set
$G_w(\beta_i)\subset\overline\Omega$ is connected and is contained in $R^{-k}(V_{x_i})$, hence in one component of this set. So
its Euclidean diameter is at most $\eta_k$. The Jordan curve $\partial S_w=G_w(\beta)$ is the
union of the $q$ relatively open connected sets $G_w(\beta_i)$. Since it is connected, any two of its points can be joined by a
chain of at most $q$ of these sets in which consecutive sets intersect. Hence $\operatorname{diam}\partial S_w\le q\,\eta_k$.
\eob

Block~\ref{blk:smallcells} is the first statement. Since $U_w\subset S_w$, the diameters of the $U_w$ tend to $0$. Finally, for every $k$ every $x\in J$ lies in some $\overline{S_w}$ with
$|w|=k$, by \eqref{eq:Jnested}, and $\partial S_w\subset\beta\cup\tau^0\cup\dots\cup\tau^{k-1}$. This proves the density.
\end{proof}

\section{Topological invariants}\label{sec:invariants}

In \cite[Section~5]{DRS07} it is observed, with a view to \cite[Fig.~8]{DRS07}, that the Julia sets of $R_{\lambda,3,2}$ and
$R_{\lambda,2,3}$ can be told apart by the way the corners of the first preimages of the trap door are distributed. In this
section and the next we turn this observation into a theorem for arbitrary exponents (Theorem~\ref{thm:D}). Here we consider only the topological space $J$, without the map and without the plane, and ask what it still tells us about $n$ and $m$. First we look at the finite sets whose removal disconnects $J$. In this way we recognise the critical points, which generalises \cite[Theorem~3.3]{DRS07}. The critical points divide $J$ into $N$ pieces, which are arranged in a cycle, and each piece is homeomorphic to $J$. The position of the critical values in this cycle gives the unordered pair $\{n,m\}$. In Section~\ref{subsec:classification} we repeat the argument at every level and obtain the ordered pair.

\subsection{Finite cut sets}
A point $x$ of a connected space $X$ is a \emph{cut point} if $X\setminus\{x\}$ is not connected, and a pair of distinct points
$x,y$ is a \emph{cut pair} if $X\setminus\{x,y\}$ is not connected. The following lemma is plane topology and does not
involve the dynamics. Together with Theorem~\ref{thm:C} it gives \cite[Theorem~3.3]{DRS07} for all exponents (Proposition~\ref{prop:cut}(c)).

\begin{lemma}[Separation by finite sets]\label{lem:sep}
Let $K\subset\Chat$ be a compact set such that every component of $\Chat\setminus K$ is a Jordan domain. Let $P\subset K$ be a
finite set with $p\ge1$ elements, none of which lies on the boundary of three components of $\Chat\setminus K$, and let $p_2$
be the number of points of $P$ which lie on the boundary of two components. Suppose that
\[
     K\setminus P=M_1\cup\dots\cup M_r
\]
with pairwise disjoint non-empty sets $M_i$ which are relatively open in $K\setminus P$. Then
\[
      r\le\max\{1,p_2\}\le p .
\]
If $r=p\ge2$, then there are two distinct components $D,D'$ of $\Chat\setminus K$ with $P\subset\partial D\cap\partial D'$.
\end{lemma}

\begin{proof}
We give each of the sets $M_i$ its own colour. Different colours can only meet at the points of $P$. We determine how many colours meet at such a point, and then we count.

\emph{Notation.} We call the components of $\Chat\setminus K$ \emph{holes}. A point of $M_i$ has the \emph{colour} $i$. The colour $i$ \emph{occurs} on a set $A$ if $A\cap M_i\ne\emptyset$, and it \emph{accumulates} at $x$ along $A$ if $x\in\overline{A\cap M_i}$. We omit $A$ if $A=K$. A class of colours occurs or accumulates if one of its colours does.

The boundary of a hole $F$ is a Jordan curve in $K$. If at most one point of $P$ lies on it, then $\partial F\setminus P$ is connected and has only one colour. Otherwise the points of $P$ cut it into finitely many open arcs, each of which has only one colour. There are only finitely many holes with points of $P$ on their boundaries, at most $2p$.

\begin{block}{A criterion for a single class}\label{blk:colours}
Let the colours be divided into two classes. Let $\Delta\subset\Chat$ be open and let $W\subset\Delta\setminus P$ be non-empty, open and connected. Suppose that for every hole $F$ which meets $W$ the set $(\partial F\setminus P)\cap\Delta$ is not empty and contains colours of only one class. Then all points of $K\setminus P$ in $\Delta\cap\overline W$ belong to the same class.
\end{block}
\why We extend the classes to all points of $W$: a point of $W\cap K$ keeps its class, and a point of $W$ in a hole $F$ gets the class of $(\partial F\setminus P)\cap\Delta$. Let $z\in K\setminus P$ be a point in $\Delta\cap\overline W$. It has an open connected neighbourhood $V\subset\Delta\setminus P$ in which all points of $K$ have the colour of $z$. If a hole $F$ meets $V$, then $V$ meets $\partial F$, because $z\notin F$, and there $\partial F$ has the colour of $z$. So all points of $V\cap W$ have the class of $z$. For $z\in W$ this shows that the extended class is locally constant at the points of $W\cap K$. At the points of the open holes this is clear. As $W$ is connected, the class is constant on $W$. As every such $V$ meets $W$, all points $z$ have this class.
\eob

\begin{block}{A boundary with both classes}\label{blk:twoclasses}
Let the colours be divided into two non-empty classes. Then there is a hole on whose boundary colours of both classes occur.
\end{block}
\why Otherwise Block~\ref{blk:colours} applies to $\Delta=\Chat$ and $W=\Chat\setminus P$, and all of $K\setminus P$ belongs to one class.
\eob

\begin{block}{Colours along one boundary}\label{blk:oncearound}
Let $F$ be a hole.
\textup{(a)} Let the colours be divided into two classes which both occur on $\partial F$. Then there are two different points of $P$ on $\partial F$ at which both classes accumulate along $\partial F$.
\textup{(b)} At a point of $P$ on $\partial F$ at most two colours accumulate along $\partial F$.
\end{block}
\why We go once around $\partial F$. The class can only change at points of $P$. It does change, and at the end it is the same as at the beginning. So it changes at least at two points. This is (a). At a given point at most two ends of arcs of $\partial F\setminus P$ come together, and this is (b).
\eob

\begin{block}{Exactly two colours at a point of $P$}\label{blk:atpoint}
Let $x\in P$ be a point at which at least two colours accumulate. Then $x$ lies on the boundaries of exactly two holes $F_1,F_2$. There are exactly two colours which accumulate at $x$, and both do so along $\partial F_1$ and along $\partial F_2$.
\end{block}
\why \emph{Claim. Let $D$ be empty or a hole with $x\in\partial D$, and let the colours $i\ne j$ accumulate at $x$. Then there is a hole $F\ne D$ with $x\in\partial F$ such that $i$ and some other colour accumulate at $x$ along $\partial F$.} Suppose not. We divide the colours into $i$ and all others. In a sufficiently small neighbourhood of $x$ there is no other point of $P$, and the boundary of every hole $F\ne D$ shows only one class there. This is clear for the holes without points of $P$ on their boundaries, because they have only one colour. The others are finite in number. If $x\notin\partial F$, then $\partial F$ stays away from $x$, and if $x\in\partial F$, then by assumption one of the two classes does not accumulate at $x$ along $\partial F$. By the Schoenflies theorem we can choose the neighbourhood $\Delta$ open and connected such that $W=\Delta\setminus\overline D$ is connected and $\Delta\setminus D\subset\overline W$. For $D=\emptyset$ we take a disc $\Delta$ and $W=\Delta\setminus\{x\}$. Let $F$ be a hole which meets $W$. Then $F\ne D$, because $W\cap D=\emptyset$. The connected set $\Delta$ contains $x\notin F$, so it meets $\partial F$, and also $\partial F\setminus P$, because a Jordan curve has no isolated points. So Block~\ref{blk:colours} applies. As $K\cap D=\emptyset$, all points of $K\setminus P$ in $\Delta$ lie in $\overline W$, and so they belong to one class. But $i$ and $j$ accumulate at $x$, a contradiction.

The claim with $D=\emptyset$ gives a hole $F_1$, and with $D=F_1$ a hole $F_2\neq F_1$. By assumption $x$ lies on the boundary of no third hole. Let $k$ be any colour which accumulates at $x$. The claim for $k$ and another accumulating colour, with $D=F_2$, gives a hole different from $F_2$, that is $F_1$, along whose boundary $k$ accumulates at $x$. In the same way $k$ accumulates along $\partial F_2$. By Block~\ref{blk:oncearound}(b) there are at most two such colours.
\eob

\begin{block}{The bound $r\le p_2$}\label{blk:counting}
Let $r\ge2$, and let $Q$ be the set of the points of $P$ at which at least two colours accumulate. Every colour accumulates at at least two different points of $Q$. Hence $r\le\#Q\le p_2$.
\end{block}
\why Let $i$ be a colour. By Block~\ref{blk:twoclasses}, for the class of $i$ and the class of all others, there is a hole on whose boundary $i$ and some other colour occur, and Block~\ref{blk:oncearound}(a) gives the two points. Now we count the pairs $(i,x)$ of a colour $i$ and a point $x\in Q$ at which $i$ accumulates. Every colour belongs to at least two pairs, every point to exactly two (Block~\ref{blk:atpoint}). So $2r\le2\,\#Q$. By Block~\ref{blk:atpoint}, $\#Q\le p_2$.
\eob

\begin{block}{The case $r=p$}\label{blk:equality}
If $r=p\ge2$, then there are two distinct holes $F_1,F_2$ with $P\subset\partial F_1\cap\partial F_2$.
\end{block}
\why In Block~\ref{blk:counting} we now have equality everywhere: $Q=P$, every colour accumulates at exactly two points of $P$, and at every point of $P$ exactly two colours accumulate. Take any $x\in P$ and the holes $F_1,F_2$ from Block~\ref{blk:atpoint}. Let $F$ be one of them, and let $I$ be the set of the colours which occur on $\partial F$. By Block~\ref{blk:atpoint} there are at least two.

Let $k\in I$. By Block~\ref{blk:oncearound}(a) there are two points of $P$ on $\partial F$ at which $k$ and some other colour accumulate along $\partial F$. By equality these are the only points of $P$ at which $k$ accumulates, and no third colour accumulates there. So we have shown: \emph{if a colour of $I$ accumulates at a point of $P$, then this point lies on $\partial F$, and both its colours belong to $I$.}

If $I$ did not contain all colours, Blocks~\ref{blk:twoclasses} and~\ref{blk:oncearound}(a) would give a point of $P$ at which a colour of $I$ and a colour outside $I$ accumulate, a contradiction. So $I$ contains all colours. At every point of $P$ some colour accumulates, hence all points of $P$ lie on $\partial F$. This holds for $F=F_1$ and for $F=F_2$.
\eob

For $r=1$ the bound is trivial, and for $r\ge2$ it is Block~\ref{blk:counting}. We have $\max\{1,p_2\}\le p$, because $p\ge1$ and $p_2\le p$. The last statement is Block~\ref{blk:equality}.
\end{proof}

\begin{proposition}[Finite cut sets of $J$]\label{prop:cut}
Assume \textup{(G)}, and let $P\subset J$ be a finite set with $p\ge1$ elements, $p_2$ of which belong to
$\bigcup_{k\ge0}R^{-k}(\Crit)$.
\begin{enumerate}[label=\textup{(\alph*)}]
\item $J\setminus P$ has at most $\max\{1,p_2\}$ components. In particular $J$ has no cut points, and a finite set which
contains at most one point of $\bigcup_{k}R^{-k}(\Crit)$ does not disconnect $J$.
\item Let $p\ge2$. Then $J\setminus P$ has exactly $p$ components if and only if there are two distinct Fatou components
$E,E'$ with $P\subset\partial E\cap\partial E'$. In particular, two distinct points $x,y\in J$ form a cut pair of $J$ if and
only if they lie on the boundaries of two common Fatou components.
\item The set $\Crit$ of free critical points is the only subset $P$ of $J$ with $N$ elements such that $J\setminus P$ has
$N$ components. Every other set of $N$ points leaves at most $N-1$ components. Moreover $\Crit$ is the only subset of $J$
with $N$ elements any two of which form a cut pair, and no subset of $J$ with more than $N$ elements has this property.
\end{enumerate}
\end{proposition}

\begin{proof}
All Fatou components are Jordan domains (Lemma~\ref{lem:fatou}), no point lies on the boundary of three of them, and the
points on the boundary of two of them are the points of $\bigcup_kR^{-k}(\Crit)$ (Theorem~\ref{thm:C}(c)). So
Lemma~\ref{lem:sep} applies to $K=J$, with the same number $p_2$. It gives the upper bounds for the number of components. For the lower bounds we need the following fact.

\begin{block}{Two common boundary points separate $J$}\label{blk:separate}
Let $E\ne E'$ be Fatou components, let $x\ne y$ be points of $\partial E\cap\partial E'$, and let $I_1,I_2$ be the two open arcs of $\partial E\setminus\{x,y\}$. Then no connected subset of $J\setminus\{x,y\}$ meets both $I_1$ and $I_2$.
\end{block}
\why Let $\psi\colon\overline\D\to\overline E$ be a homeomorphism and $\ell\subset E$ the image of the open
chord between $\psi^{-1}(x)$ and $\psi^{-1}(y)$. It divides $E$ into two domains $D_1,D_2$, which we number so that $I_i\subset\partial D_i$. Choose $\ell'\subset E'$ in the same way. Then
$\Lambda=\ell\cup\ell'\cup\{x,y\}$ is a Jordan curve with $\Lambda\cap J=\{x,y\}$. Let $W_1,W_2$ be the two components of
$\Chat\setminus\Lambda$. The domains $D_1$ and $D_2$ lie in different components, say $D_i\subset W_i$, because every point of
$\ell$ is a boundary point of both $W_1$ and $W_2$ and has a neighbourhood whose points off $\Lambda$ lie in $D_1\cup D_2$.
Since $I_i$ is disjoint from $\Lambda$ and contained in $\overline{D_i}$, we get $I_i\subset W_i$. Thus $J\setminus\{x,y\}$ is the
union of the two disjoint relatively open sets $J\cap W_1\supset I_1$ and $J\cap W_2\supset I_2$.
\eob

(a) By Lemma~\ref{lem:sep}, a partition of $J\setminus P$ into non-empty relatively open sets has at most $\max\{1,p_2\}$
members. Take such a partition with the largest possible number of members. None of its members can be split into two
non-empty relatively open subsets. So they are connected, and they are the components of $J\setminus P$.

(b) Let $J\setminus P$ have exactly $p$ components. Being finite in number, they are relatively open, and
Lemma~\ref{lem:sep} gives the two Fatou components. Conversely, let $P\subset\partial E\cap\partial E'$. Let $x_1,\dots,x_p$ be the points of $P$ in their cyclic order on the Jordan curve $\partial E$, and let $\alpha_i$ be the
open arc of $\partial E$ from $x_i$ to $x_{i+1}$ (indices modulo $p$). For $i\neq j$ the arcs $\alpha_i$ and $\alpha_j$ lie in
different arcs of $\partial E\setminus\{x_{i+1},x_{j+1}\}$. By Block~\ref{blk:separate} no component of $J\setminus P$ meets both of them. So $J\setminus P$ has at least $p$ components, and exactly $p$ by (a). The statement on cut pairs is the case
$p=2$.

(c) By (b), $J\setminus\Crit$ has $N$ components, because $\Crit=\partial B\cap\partial T$ (Corollary~\ref{cor:G}). Conversely,
if $\#P=N$ and $J\setminus P$ has $N$ components, then (b) provides Fatou components $E\ne E'$ with contact number
$c(E,E')\ge N$, and Theorem~\ref{thm:C}(d) gives $\{E,E'\}=\{B,T\}$ and $P=\Crit$. By (a), any other set of $N$ points
leaves at most $N-1$ components. Any two points of $\Crit$ form a cut pair by (b). Finally, let $P\subset J$ be a set with at
least three elements any two of which form a cut pair, and fix $x\in P$. For every $y\in P\setminus\{x\}$, part (b) provides
two Fatou components whose boundaries contain $x$ and $y$. By Theorem~\ref{thm:C}(c) the point $x$ lies on the boundary of at
most two Fatou components $E,E'$. So these are the same for all $y$, and $P\subset\overline E\cap\overline{E'}$. By
Theorem~\ref{thm:C}(d), $\#P\le c(E,E')\le N$, with equality only if $\{E,E'\}=\{B,T\}$ and $P=\Crit$.
\end{proof}

\begin{remark}\label{rem:DRS33}
For $n=m=2$, the first statement of Proposition~\ref{prop:cut}(c) is \cite[Theorem~3.3]{DRS07}: the four corners of the trap
door are the only set of four points whose removal disconnects the Julia set into exactly four components, and any other
set of four points leaves at most three. For all $n,m$ it is stated in \cite[Proposition~2.1]{CHQSS21}, with the remark that
the proof of \cite{DRS07} carries over. The proof given here is different. Part (a) contains
\cite[Proposition~3.9]{DRS07}, that a finite set of points which are not corners does not disconnect $J$. The components of
$J\setminus\Crit$ are identified in Lemma~\ref{lem:JminusCrit}.
\end{remark}

\subsection{The cyclic decomposition into pieces}
For a word $w$ of length $k$ let
\[
    J_w=J\cap\overline{S_w}=G_w(J),
\]
where the second equality holds because $R^{-k}(J)=J$ and $R^k\circ G_w=\mathrm{id}$. Thus $R^k$ maps $J_w$ homeomorphically onto $J$. We call $J_w$ the \emph{piece} of $J$ belonging to the word $w$, and $k$ its level. It is a part of $J$, whereas the cell $S_w$ is a domain. For words of length one we put
\[
    X_j=J_j\setminus\{c_j,c_{j+1}\}\qquad(j\in\Z/N).
\]

\begin{lemma}[The cycle of pieces]\label{lem:JminusCrit}
Assume \textup{(G)}. The sets $X_0,\dots,X_{N-1}$ are the components of $J\setminus\Crit$. The closure of $X_j$ is
$J_j=X_j\cup\{c_j,c_{j+1}\}$, and $R$ maps $J_j$ homeomorphically onto $J$. Neighbouring pieces $J_j$ and $J_{j+1}$ have exactly the point $c_{j+1}$ in common, and pieces which are not neighbours are disjoint.
\end{lemma}

\begin{proof}
By Proposition~\ref{prop:sectors}(d) and \eqref{eq:Jnested}, $J\subset\bigcup_j\overline{S_j}$ and
$\overline{S_i}\cap\overline{S_j}=\{c_i,c_{i+1}\}\cap\{c_j,c_{j+1}\}$ for $i\neq j$. Moreover
$\overline{S_j}\cap\Crit=a_j\cap\Crit=\{c_j,c_{j+1}\}$ by Proposition~\ref{prop:sectors}(c). Hence the $X_j$ are pairwise disjoint, they cover $J\setminus\Crit$, and each of
them is closed in $J\setminus\Crit$. Being finite in number, they are also open in $J\setminus\Crit$. The statement about common points follows as well, since $N\ge3$. The map $R$ is a homeomorphism of
$\overline{S_j}$ onto $\overline\Omega$, and $R^{-1}(J)=J\subset\overline\Omega$. So $R$ maps $J_j$ homeomorphically onto $J$,
and it maps $X_j$ onto $J\setminus\{v_j,v_{j+1}\}$. The critical values do not belong to $\bigcup_kR^{-k}(\Crit)$, by
Lemma~\ref{lem:norel}. So $J\setminus\{v_j,v_{j+1}\}$ is connected by Proposition~\ref{prop:cut}(a), and hence $X_j$ is
connected. Finally $c_j$ and $c_{j+1}$
are limits of points of $a_j^\circ\subset X_j$.
\end{proof}

Thus the pieces $J_0,\dots,J_{N-1}$ are arranged in a cycle. For $y\in J\setminus\Crit$ we write $\ix(y)=l$ if $y\in X_l$, and we call $\ix(y)\in\Z/N$ the \emph{index} of $y$. A critical value is not a critical point (Lemma~\ref{lem:norel}), so every $v_j$ has an index. Since $v_{j+1}=R(\omega c_j)=\omega^nv_j$ by \eqref{eq:sym}, and $\rho(X_l)=X_{l+1}$ by
Proposition~\ref{prop:sectors}(c),
\begin{equation}\label{eq:shift}
     \ix(v_{j+1})=\ix(v_j)+n\qquad(j\in\Z/N).
\end{equation}
So the pieces which contain $v_j$ and $v_{j+1}$ are $n$ steps apart in one direction of the cycle and $m$ steps apart in the other. This will give the pair $\{n,m\}$. A homeomorphism may reverse the direction, and this is why the ordered pair needs more work.

\begin{center}
\begin{tikzpicture}[scale=.62,every node/.style={font=\small}]
\foreach \k/\l in {0/l,1/l+1,2/l+2,3/l+3,4/l+4}{\draw[thick] ({90-72*\k}:1.6) circle (.94); \node[gray] at ({90-72*\k}:3.4) {$X_{\l}$};}
\fill[blue!60!black] (90:1.5) circle (.09) node[above] {$v_j$};
\fill[blue!60!black] ({90-144}:1.75) circle (.09) node[above=1pt] {$v_{j+1}$};
\draw[->,>=Stealth,blue!60!black] (84:4.2) arc[start angle=84,end angle=-48,radius=4.2]; \node at (18:5.2) {$n=2$};
\draw[->,>=Stealth,orange!80!black] (96:4.2) arc[start angle=96,end angle=300,radius=4.2]; \node at (198:5.2) {$m=3$};
\end{tikzpicture}

{\small The cycle of pieces for $(n,m)=(2,3)$, as a scheme. From $v_j$ to $v_{j+1}$ it is $n$ steps in one direction and $m$ steps in the other.}
\end{center}

The next lemma says that every homeomorphism between the Julia sets of two maps which satisfy (G) maps pieces onto pieces and corner sets onto corner sets, at all levels. The objects belonging to the second map $R'=R_{\mu,n',m'}$ are denoted by a prime, here and in the rest of the paper.

\begin{lemma}[Homeomorphisms respect the pieces]\label{lem:canonical}
Let $R=R_{\lambda,n,m}$ and $R'=R_{\mu,n',m'}$ satisfy \textup{(G)}, with Julia sets $J$ and $J'$, and let $h\colon J\to J'$ be a
homeomorphism. 
\begin{enumerate}[label=\textup{(\alph*)}]
\item $N=N'$ and $h(\Crit)=\Crit'$. There are unique $\varepsilon(h)\in\{1,-1\}$ and $r\in\Z/N$ such that
\[
   h(X_l)=X'_{\varepsilon(h)l+r}\quad\text{and}\quad h(J_l)=J'_{\varepsilon(h)l+r}\qquad\text{for all }l\in\Z/N .
\]
We call $\varepsilon(h)$ the \emph{sign} of $h$.
\item For every letter $l$ the map $h_l:=R'\circ h\circ g_l$ is a homeomorphism $J\to J'$, and $h_l(R(y))=R'(h(y))$ for all $y\in J_l$. If $h(J_l)=J'_i$, then $h_l$ maps $v_l,v_{l+1}$ to $v'_i,v'_{i+1}$ if $\varepsilon(h)=1$, and to $v'_{i+1},v'_i$ if $\varepsilon(h)=-1$, in this order.
\item For every word $w$ there is a unique word $\tilde w$ of the same length with $h(J_w)=J'_{\tilde w}$. Moreover $h(K_w)=K'_{\tilde w}$, and
\[
    h_w:=(R')^{|w|}\circ h\circ G_w|_J\colon\ J\longrightarrow J'
\]
is a homeomorphism with $h\circ G_w=G'_{\tilde w}\circ h_w$ on $J$. For every letter $l$ we have $h_{wl}=(h_w)_l$, and $\widetilde{wl}=\tilde w\,i$ with $h_w(J_l)=J'_i$.
\end{enumerate}
\end{lemma}

For $n=m=2$ the statement about the corners is the first part of
\cite[Proposition~3.12]{DRS07}, which is stated for orientation preserving homeomorphisms. The second part of that proposition, that a homeomorphism between two such Julia sets maps the components of $R^{-k}(\tau)$ onto
the corresponding curves for the other map, can fail for homeomorphisms which are not restrictions of homeomorphisms of the sphere (Example~\ref{ex:flip}).

\begin{proof}
Part~(a) follows from the topological description of $\Crit$. Applied to the homeomorphisms $h_l$, it gives the next level, and so on.

\begin{block}{$h$ maps $\Crit$ onto $\Crit'$}\label{blk:critcrit}
$N=N'$ and $h(\Crit)=\Crit'$.
\end{block}
\why ``Cut pair'' is a topological notion. By Proposition~\ref{prop:cut}(c), $N\ge3$ is the largest number of points of $J$ any two of which form a cut pair, and $\Crit$ is the only set of $N$ such points. The same holds for $J'$.
\eob

\begin{block}{The cyclic order of the pieces}\label{blk:turn}
There are unique $\varepsilon\in\{1,-1\}$ and $r\in\Z/N$ such that $h(X_l)=X'_{\varepsilon l+r}$ and $h(J_l)=J'_{\varepsilon l+r}$ for all $l$.
\end{block}
\why By Block~\ref{blk:critcrit}, $h$ maps the components of $J\setminus\Crit$ onto those of $J'\setminus\Crit'$. These are the sets $X_l$ and $X'_l$, and their closures are the pieces (Lemma~\ref{lem:JminusCrit}). So there is a bijection $\sigma$ of $\Z/N$ with $h(X_l)=X'_{\sigma(l)}$ and $h(J_l)=J'_{\sigma(l)}$. Neighbouring pieces have a common point and other pieces are disjoint. Hence $\sigma$ maps neighbours to neighbours, that is, $\sigma(l+1)-\sigma(l)=\pm1$ for all $l$. Two consecutive steps have the same sign, because otherwise $\sigma(l+2)=\sigma(l)$, against the injectivity of $\sigma$ and $N\ge3$. So $\sigma(l)=\varepsilon l+r$. Here $r=\sigma(0)$ and $\varepsilon=\sigma(1)-\sigma(0)$ are determined by $\sigma$, because $1\ne-1$ in $\Z/N$.
\eob

This proves (a).

\begin{block}{The homeomorphisms $h_l$}\label{blk:again}
Part~\textup{(b)} holds.
\end{block}
\why The map $g_l$ maps $J$ onto the piece $J_l$, $h$ maps $J_l$ onto $J'_i$ with $i=\varepsilon l+r$, and $R'$ maps this piece homeomorphically onto $J'$. So $h_l$ is a homeomorphism. For $y\in J_l$ we have $g_l(R(y))=y$, hence $h_l(R(y))=R'(h(y))$. In particular $h_l(v_l)=R'(h(c_l))$ and $h_l(v_{l+1})=R'(h(c_{l+1}))$. The point $c_l$ is the common point of $J_{l-1}$ and $J_l$. So $h(c_l)$ is the common point of $J'_{i-\varepsilon}$ and $J'_i$, which is $c'_i$ if $\varepsilon=1$ and $c'_{i+1}$ if $\varepsilon=-1$. In the same way $h(c_{l+1})$ is $c'_{i+1}$ if $\varepsilon=1$ and $c'_i$ if $\varepsilon=-1$.
\eob

\begin{block}{Pieces of all levels}\label{blk:levels}
For every word $w$ there is a word $\tilde w$ of the same length such that $h_w$ is a homeomorphism $J\to J'$ and $h\circ G_w=G'_{\tilde w}\circ h_w$ on $J$. For every letter $l$ we have $h_{wl}=(h_w)_l$, and we can take $\widetilde{wl}=\tilde w\,i$ with $h_w(J_l)=J'_i$.
\end{block}
\why We use induction on $|w|$. For the empty word $h_\emptyset=h$, and there is nothing to show. Let the statement be true for $w$, let $l$ be a letter and $h_w(J_l)=J'_i$. As $G_{wl}=G_w\circ g_l$,
\[
   h_{wl}=(R')^{|w|+1}\circ h\circ G_w\circ g_l=R'\circ h_w\circ g_l=(h_w)_l ,
\]
and this is a homeomorphism by Block~\ref{blk:again} for $h_w$. Since $h_w(g_l(J))=J'_i$, we have $h_w\circ g_l=g'_i\circ R'\circ h_w\circ g_l=g'_i\circ h_{wl}$ on $J$. Hence $h\circ G_{wl}=G'_{\tilde w}\circ h_w\circ g_l=G'_{\tilde w}\circ g'_i\circ h_{wl}=G'_{\tilde wi}\circ h_{wl}$.
\eob

We apply both sides of $h\circ G_w=G'_{\tilde w}\circ h_w$ to $J$ and to $\Crit$. This gives $h(J_w)=J'_{\tilde w}$ and, since $h_w(\Crit)=\Crit'$ by Block~\ref{blk:critcrit}, $h(K_w)=K'_{\tilde w}$. It remains to see that $\tilde w$ is unique. Two different pieces $J'_u$, $J'_v$ of the same level have at most one point in common: after removing
the common prefix of $u$ and $v$ this follows from Proposition~\ref{prop:sectors}(d). As $J'_{\tilde w}$ is infinite, the word $\tilde w$
is determined by $h(J_w)=J'_{\tilde w}$.
\end{proof}

We use the lemma mostly in the form of two formulas for the index. Let $h\colon J\to J'$ be a homeomorphism. By part~(a),
\begin{equation}\label{eq:index}
    \ix'(h(y))-\ix'(h(z))=\varepsilon(h)\bigl(\ix(y)-\ix(z)\bigr)\qquad\text{for all }y,z\in J\setminus\Crit .
\end{equation}
Now let $l$ be a letter. We apply \eqref{eq:index} to the homeomorphism $h_l$ and the points $v_{l+1},v_l$. By \eqref{eq:shift} the right-hand side is $\varepsilon(h_l)n$. By part~(b) and \eqref{eq:shift} for $R'$ the left-hand side is $\varepsilon(h)n'$. Hence
\begin{equation}\label{eq:nprime}
    n'\equiv\varepsilon(h)\,\varepsilon(h_l)\,n\pmod N\qquad\text{for every letter }l .
\end{equation}

\subsection{The exponents: the theorem, and the unordered pair}

\begin{maintheorem}[Invariants]\label{thm:D}
Let $R=R_{\lambda,n,m}$ and $R'=R_{\mu,n',m'}$ satisfy \textup{(G)}, and let $J,J'$ be their Julia sets.
\begin{enumerate}[label=\textup{(\alph*)}]
\item If $h\colon J\to J'$ is a homeomorphism, then $h$ maps the free critical points of $R$ onto those of $R'$, and
$\{n,m\}=\{n',m'\}$. In particular the two maps have the same degree.
\item If $J$ and $J'$ are homeomorphic, then $(n,m)=(n',m')$.
\item If there is a homeomorphism $\Phi\colon\Chat\to\Chat$ with $\Phi(J)=J'$, then $(n,m)=(n',m')$. If, moreover, $n\neq m$,
then $\Phi$ maps the immediate basin of $\infty$ and the trap door of $R$ onto the immediate basin of $\infty$ and the trap
door of $R'$, respectively.
\end{enumerate}
\end{maintheorem}

In particular, the Julia set of an MS map in the family $R_{\lambda,3,2}$ is never homeomorphic to the Julia set of an MS map
in the family $R_{\mu,2,3}$, although both families have degree five and both Julia sets are built from pentagons. This is the situation of \cite[Fig.~8]{DRS07}. Parts (a) and (b) concern the Julia sets as abstract topological spaces, part (c) concerns
their position in the sphere.

Here we prove (a). Parts (b) and (c) are proved in Section~\ref{subsec:sphere} with the help of Theorem~\ref{thm:F}(a). The proof of Theorem~\ref{thm:F}(a) does not use Theorem~\ref{thm:D}.

\begin{proof}[Proof of Theorem~\textup{\ref{thm:D}(a)}]
By Lemma~\ref{lem:canonical}(a), $h(\Crit)=\Crit'$ and $N=N'$, and $N$ is the degree of $R$. By \eqref{eq:nprime}, $n'\equiv\pm n$ modulo $N$. As $0<n,n'<N$, either $n'=n$ or $n'=N-n=m$. In both cases $\{n',m'\}=\{n,m\}$.
\end{proof}

\subsection{Homeomorphisms which do not extend to the sphere}
A homeomorphism $h\colon J\to J'$ need not map the boundaries of the Fatou components of $R$ onto boundaries of Fatou components
of $R'$. This is why we have worked with cut sets and pieces, and not with the Fatou components themselves.

\begin{figure}[t]
\centering
\includegraphics[width=0.44\textwidth]{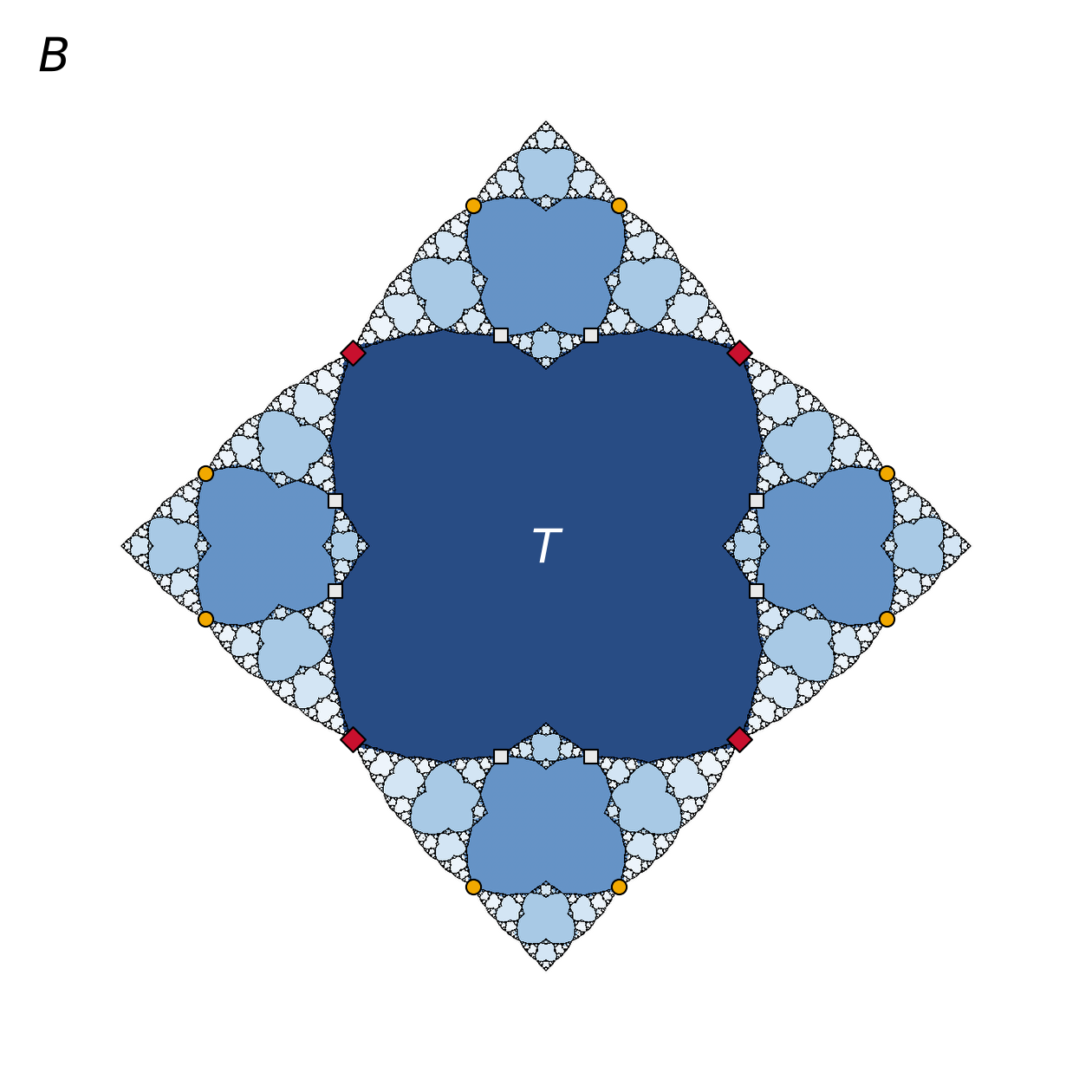}\hfill
\includegraphics[width=0.44\textwidth]{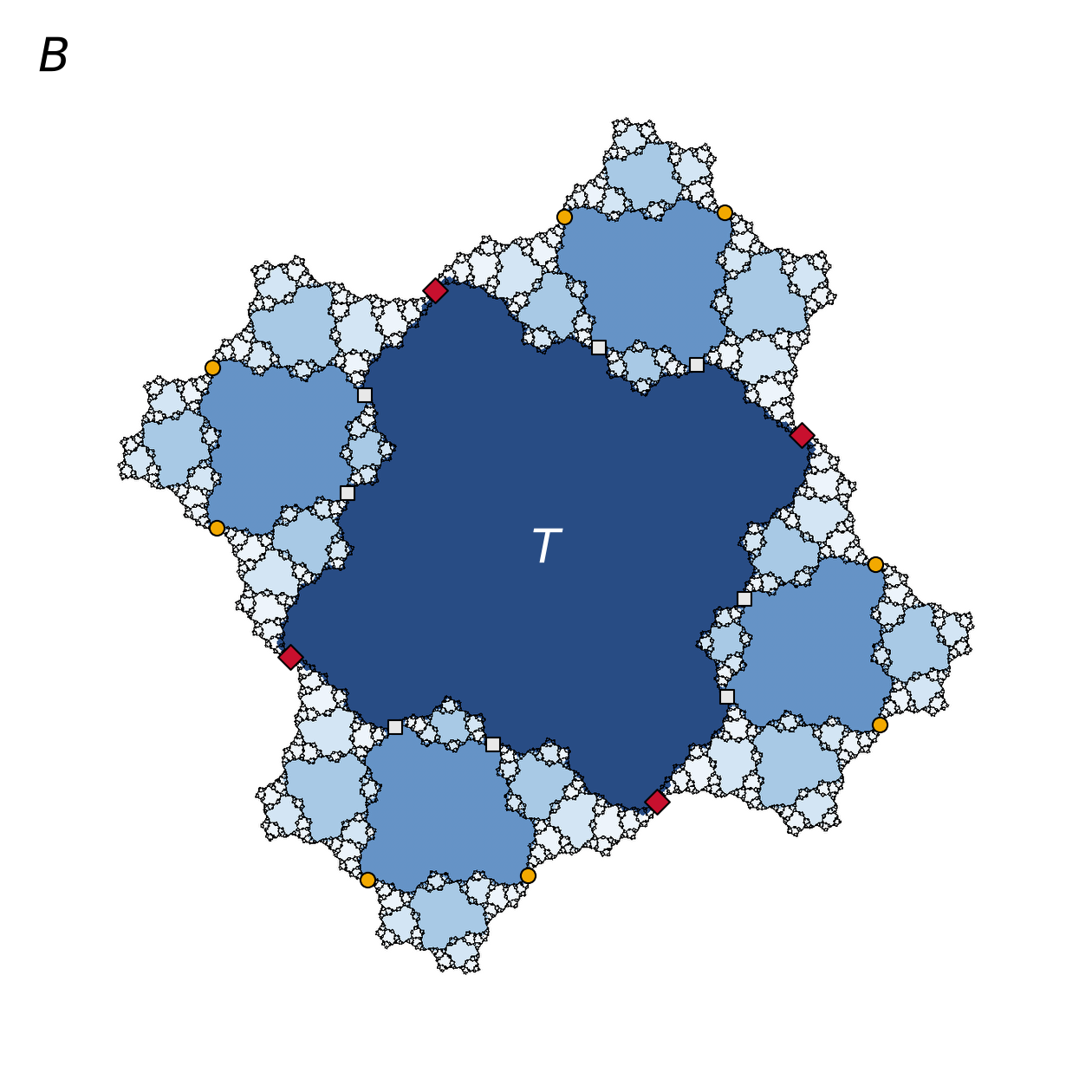}
\caption{Julia sets of $z^2+\lambda/z^2$ for $\lambda=-\tfrac{3+2\sqrt2}{16}$ (left) and
$\lambda\approx-0.01963+0.27538\,i$ (right), compare \cite[Fig.~2]{DRS07}. Here $(n,m)=(2,2)$.
The set on the left is invariant under the reflection $\iota$ in the circle through the four free critical points. Applying $\iota$ to only one of the four pieces and leaving the other three fixed gives the homeomorphism of Example~\ref{ex:flip}. Colours and marks are as in Figure~\ref{fig:deg5}. The parameter on the right was found numerically (Section~\ref{subsec:pictures}).}
\label{fig:F}
\end{figure}

The following example shows this, even for homeomorphisms of the Julia set of an MS map onto itself. In particular, such a homeomorphism need not be the restriction of a homeomorphism of the sphere.

\begin{example}[A homeomorphism of $J$ which does not extend to the sphere]\label{ex:flip}
Let $n=m$ be even and let $\lambda=\lambda_*<0$ be the real MS parameter of Proposition~\ref{prop:real}. For $n=2$ and $n=4$
these are the maps shown on the left of Figures~\ref{fig:F} and~\ref{fig:deg8}, and the first of them is the map $z^2+\lambda/z^2$ with
$\lambda\approx-0.36428$ of \cite[Figs.~2 and~4]{DRS07}. Let $r=|\lambda|^{1/(2n)}$, so that $\lambda=-r^{2n}$, and let
\[
     \iota(z)=r^2/\bar z
\]
be the reflection in the circle $|z|=r$, which passes through all free critical points. Then $\iota$ maps $J$ and every piece $J_j$ onto itself. Fix $j$, and let $h=\iota$ on $J_j$ and $h=\mathrm{id}$ on the other pieces. This is a homeomorphism of $J$ onto itself, but it maps $\beta$ onto a
curve which is not the boundary of a Fatou component. So $h$ is not the restriction of a homeomorphism of the sphere, and in particular it is not the restriction of a M\"obius or anti-M\"obius transformation. Moreover, $J$ has uncountably many homeomorphisms onto itself which do not extend to the sphere.
\end{example}

\begin{proof}
There is a symmetry of $J$ which fixes all critical values. With its help we construct homeomorphisms which move the points of one small piece and fix all other points of $J$ (Blocks~\ref{blk:symmetry}--\ref{blk:flipmany}). Then we show that they do not map the boundaries of Fatou components onto such boundaries.

We have $N=2n\ge4$. Two neighbouring pieces $J_l$ and $J_{l+1}$ have the common point $c_{l+1}$, and other pieces are disjoint (Lemma~\ref{lem:JminusCrit}). As before, $U_w$ is the Fatou component with the boundary $G_w(\tau)$. By Proposition~\ref{prop:sectors}(c), $e_l=\tau\cap J_l$ and $a_l=\beta\cap J_l$. Besides $\iota$ we use the reflection
\[ M(z)=-\bar z . \]

\begin{block}{A symmetry which fixes the critical values}\label{blk:symmetry}
We have $R\circ\iota=M\circ R$. The reflection $\iota$ fixes every free critical point. So $M$ fixes every critical value. Both reflections map $J$ onto itself, and $\iota$ exchanges $\beta$ and $\tau$.
\end{block}
\why $R(r^2/\bar z)=r^{2n}\bar z^{-n}-\bar z^{\,n}=-\overline{R(z)}$. The free critical points satisfy $c^{2n}=\lambda$ by \eqref{eq:crit}, so $|c|=r$ and $\iota(c)=c$. Hence $M(R(c))=R(\iota(c))=R(c)$. As $n$ is even and $\lambda$ is real, $R(M(z))=\overline{R(z)}$, and $R$ commutes with the conjugation. So $|R^k(M(z))|=|R^k(z)|$ for all $k$, and $M$ preserves the basin of $\infty$. By Lemma~\ref{lem:MS} this basin is the Fatou set, so $M$ preserves its complement $J$. Then also $\iota$ preserves $J$, because $\iota(z)\in J$ means $R(\iota(z))=M(R(z))\in J$. Finally $\iota$ exchanges $0$ and $\infty$, hence $T$ and $B$, and $\tau$ and $\beta$.
\eob

\begin{block}{Extension by the identity}\label{blk:transport}
Let $f\colon J\to J$ be a homeomorphism which fixes all critical values, and let $l$ be a letter. The map which is $g_l\circ f\circ R$ on $J_l$ and the identity on the other pieces is a homeomorphism of $J$. If $J_l$ contains no critical value, it fixes all critical values again.
\end{block}
\why On $J_l$ the map is conjugate to $f$ by $g_l\colon J\to J_l$, so it maps $J_l$ homeomorphically onto itself. The piece $J_l$ meets the others only in $c_l$ and $c_{l+1}$, and these points are fixed: for $c=c_l$ or $c=c_{l+1}$ we have $g_l(f(R(c)))=g_l(R(c))=c$. So the two definitions fit together. There are finitely many pieces and they are closed. So the map is continuous, and so is its inverse, which is obtained in the same way from $f^{-1}$. If $J_l$ contains no critical value, then the map is the identity at all critical values.
\eob

\begin{block}{Two pieces without critical values}\label{blk:freeletters}
There are two different letters $l\ne l'$ such that $J_l$ and $J_{l'}$ contain no critical value.
\end{block}
\why From $c^{2n}=\lambda$ we get $R(c)=c^n+\lambda c^{-n}=2c^n$ and $(2c^n)^2=4\lambda$. So there are at most two critical values. A critical value is not a critical point, so it lies in only one piece. There are $N\ge4$ pieces.
\eob

We fix such letters. For $k\ge0$ let $w_k=l^k\,l'$ be the word with $k$ letters $l$ followed by $l'$.

\begin{block}{A homeomorphism supported on one small piece}\label{blk:flipone}
For every $k\ge0$ there is a homeomorphism $f_k$ of $J$ with $f_k(G_{w_k}(y))=G_{w_k}(M(y))$ for all $y\in J$ and $f_k(x)=x$ for all $x\notin J_{w_k}$. It maps $J_{w_k}$ onto itself.
\end{block}
\why Start with $M$, which fixes the critical values by Block~\ref{blk:symmetry}. Apply Block~\ref{blk:transport} first with the letter $l'$, which gives $f_0$, and then $k$ times with the letter $l$. By Block~\ref{blk:freeletters} the hypothesis of Block~\ref{blk:transport} is satisfied in every step. On $J_l$ we have $f_{k+1}(g_l(x))=g_l(f_k(x))$. Since $g_l\circ G_{w_k}=G_{w_{k+1}}$, the formula for $f_{k+1}$ follows from the one for $f_k$, and so does the statement on the fixed points.
\eob

\begin{block}{The pieces $J_{w_k}$ are disjoint and shrink to a point}\label{blk:smallpieces}
The pieces $J_{w_0},J_{w_1},J_{w_2},\dots$ are pairwise disjoint. There is a point $x_0$ which lies in none of them, and every neighbourhood of $x_0$ contains all but finitely many of them.
\end{block}
\why Let $i<k$. Suppose that $J_{l^il'}$ and $J_{l^kl'}$ have a common point. We apply $R^i$: then $J_{l'}$ and $J_{l^{k-i}l'}\subset J_l$ have a common point. It is a critical point $c$, and $R(c)$ lies in $J_{l^{k-i-1}l'}$, which is contained in $J_l$ or equal to $J_{l'}$. But these pieces contain no critical value. By Proposition~\ref{prop:shrink} the diameters of the decreasing pieces $J_{l^k}$ tend to $0$. So these pieces have exactly one common point $x_0$, and every neighbourhood of $x_0$ contains almost all of them. The same holds for the pieces $J_{w_k}\subset J_{l^k}$. Since $R(J_{l^{k+1}})=J_{l^k}$, we have $R(x_0)=x_0$. If $x_0\in J_{w_k}$, then $x_0=R^k(x_0)\in J_{l'}$. As $x_0\in J_l$ too, $x_0$ would be a critical point, and its critical value $R(x_0)=x_0$ would lie in $J_l$, a contradiction.
\eob

\begin{block}{Uncountably many homeomorphisms}\label{blk:flipmany}
Let $A\subset\{0,1,2,\dots\}$. The map $f_A$ which is $f_k$ on $J_{w_k}$ for $k\in A$ and the identity elsewhere is a homeomorphism of $J$. Different sets $A$ give different maps.
\end{block}
\why By Block~\ref{blk:smallpieces} the map is well defined, and it is bijective, since $f_k$ maps $J_{w_k}$ onto itself. If $A$ is finite, $f_A$ is a composition of finitely many $f_k$. By Block~\ref{blk:smallpieces} every point $x\ne x_0$ has a neighbourhood which meets only finitely many of the pieces $J_{w_k}$. There $f_A$ agrees with $f_{A'}$ for a finite set $A'\subset A$, so it is continuous at $x$. For the continuity at $x_0$ let $V$ be a neighbourhood of $x_0$, and let $J_{w_k}\subset V$ for $k\ge K$. The finitely many other pieces $J_{w_k}$ are closed and do not contain $x_0$. So $V$ contains a neighbourhood $V'$ of $x_0$ which is disjoint from them. Then $f_A(V')\subset V$. As $J$ is compact, the continuous bijection $f_A$ is a homeomorphism. If $k\in A$ and $k\notin A'$, then $f_A\ne f_{A'}$ on $J_{w_k}$, because $M$ is not the identity on $J$: the points $c_0,\dots,c_{N-1}$ are the corners of a regular $N$-gon, so they are not all purely imaginary.
\eob

It remains to show that these maps do not extend to the sphere. For this we look at the boundaries of Fatou components.

\begin{block}{$\iota$ exchanges $e_j$ and $a_j$}\label{blk:sides}
Let $j$ be a letter. The reflection $\iota$ maps $J_j$ onto itself and exchanges $e_j$ and $a_j$, and $g_j(M(y))=\iota(g_j(y))$ for all $y\in J$. So if $g_j(y)\in e_j$, then $g_j(M(y))\in a_j$, and conversely.
\end{block}
\why By Block~\ref{blk:symmetry}, $\iota$ is a homeomorphism of $J$ which fixes all free critical points. It maps $J_j$ onto one of the pieces (Lemma~\ref{lem:canonical}(a)). This piece contains $c_j$ and $c_{j+1}$, and two different pieces have at most one common point, so it is $J_j$. As $\iota$ exchanges $\tau$ and $\beta$, it exchanges $e_j=\tau\cap J_j$ and $a_j=\beta\cap J_j$. Now let $y\in J$. Then $x=\iota(g_j(y))$ lies in $J_j$, and $R(x)=M(R(g_j(y)))=M(y)$. Hence $x=g_j(M(y))$.
\eob

So the homeomorphism $h$ of Example~\ref{ex:flip} is the one which Block~\ref{blk:transport} produces from $M$ and the letter $j$.

\begin{block}{Images of boundaries are not boundaries}\label{blk:torn}
Let $l$, $l'$, $w_k$ and $f_A$ be as above, let $k\in A$ and $w=l^k$. Then $f_A(\partial U_w)$ is not the boundary of a Fatou component. For every letter $j$ also $h(\beta)$ is not the boundary of a Fatou component, where $h$ is the homeomorphism of the example.
\end{block}
\why Suppose that $f_A(\partial U_w)=\partial E$. We have $\partial U_w=G_w(\tau)$, and this curve consists of the edges $G_w(e_i)$. Let $i\ne l,l'$ be a further letter, which exists because $N\ge4$. The edge $G_w(e_i)$ lies in $J_{wi}$, and this piece has only finitely many points in common with the pieces $J_{w_s}$, $s\ge0$. To see this, note that two different pieces $J_{up}$ and $J_{uq}$ with letters $p\ne q$ after the same word $u$ have at most one common point, because this is so for $J_p$ and $J_q$. With $u=w$ this applies to $J_{wi}$ and $J_{wl'}=J_{w_k}$, and to $J_{wi}$ and $J_{wl}$, which contains all $J_{w_s}$ with $s>k$. For $s<k$ take $u=l^s$: here $J_{wi}\subset J_{l^sl}$ and $J_{w_s}=J_{l^sl'}$. So $f_A$ fixes all but finitely many points of $G_w(e_i)$, and $E$ and $U_w$ have infinitely many common boundary points. By Theorem~\ref{thm:C}(d), $E=U_w$. Now consider the edge $G_w(e_{l'})\subset J_{w_k}$. Since $f_A=f_k$ on $J_{w_k}$, Blocks~\ref{blk:flipone} and~\ref{blk:sides} give $f_A(G_w(g_{l'}(y)))=G_w(g_{l'}(M(y)))\in G_w(a_{l'})$ for $g_{l'}(y)\in e_{l'}$. So the edge is mapped into $G_w(\beta)$. It is also mapped into $\partial E=G_w(\tau)$. But $G_w(\beta)\cap G_w(\tau)=G_w(\Crit)$ is finite, while the edge is infinite and $f_A$ is injective. This is a contradiction.

For $\beta$ the argument is the same. The homeomorphism $h$ fixes the arcs $a_i$ of $\beta$ with $i\ne j$. So if $h(\beta)=\partial E$, then $E=B$ by Theorem~\ref{thm:C}(d). But the infinite arc $a_j$ is mapped into $e_j\subset\tau$ by Block~\ref{blk:sides}, and $\beta\cap\tau=\Crit$ is finite.
\eob

\begin{block}{No extension to the sphere}\label{blk:noext}
For $A\ne\emptyset$ the homeomorphism $f_A$ is not the restriction of a homeomorphism of the sphere. So $J$ has uncountably many homeomorphisms onto itself which do not extend to the sphere.
\end{block}
\why A homeomorphism of the sphere which maps $J$ onto itself permutes the Fatou components, and hence their boundaries. This contradicts Block~\ref{blk:torn}. By Block~\ref{blk:flipmany} there are as many maps $f_A$ as non-empty sets $A$, that is, uncountably many.
\eob

In the same way the last part of Block~\ref{blk:torn} shows that $h$ does not extend to the sphere.
\end{proof}

\begin{remark}[Classification within a family]\label{rem:classification}
Theorem~\ref{thm:D} compares Julia sets from different families. Within one family the question is whether the homeomorphism type of the Julia set
determines the parameter up to the symmetries of the parameter plane. For maps which satisfy \textup{(G)}, the Julia set as a subset of the sphere determines the parameter itself, as we shall see in Corollary~\ref{cor:determined}. In his survey \cite[Section~8]{Devaney13} Devaney
states this for $n=m$ as a theorem, with reference to \cite{DRS07}: if two MS parameters ``are not symmetrically located in the
parameter plane with respect to rotation by an $(n-1)$-st root of unity or by complex conjugation, then the corresponding Julia
sets are not homeomorphic.'' In \cite{DRS07} this is Theorem~4.3, for $n=m=2$, where complex conjugation is the only symmetry
(compare \cite[Corollary~4.4]{DRS07} and \cite[Section~4]{BDLMSSU06}). There the comparison of the models is carried out
explicitly for all bifurcations up to level three \cite[Theorems~4.2 and~4.5]{DRS07}, in order to explain the ideas for the
general case. The statement has been quoted for general exponents as well, with reference to \cite{DRS07} (see \cite[Section~2]{CHQSS21} and \cite[Section~3]{Silvestri26}).

For $n=m\ge2$, Gao, Yang and Zeng \cite{GYZ26} recently proved a strong rigidity theorem for all postcritically finite maps
$z^n+\lambda/z^n$. In the case relevant here, \cite[Theorem~7.1]{GYZ26} says: if $\xi$ is an orientation preserving
homeomorphism between the Julia sets of two such MS maps, then, after composition with a M\"obius symmetry of the Julia
set, $\xi$ conjugates $R_\lambda$ to $\eta R_\mu$ on the Julia sets, for a root of unity $\eta$. We understand the hypothesis
in the sense of \cite[Section~1]{GYZ26}, namely that $\xi$ is the restriction of an orientation preserving homeomorphism of the sphere, because this is how it enters the proof. For $n=m$ and homeomorphisms which extend to the sphere, the classification follows from this theorem. The details are given after the proof of Theorem~\ref{thm:F}. 

In \cite[Section~1]{GYZ26} these Julia sets are called topologically rigid, with reference to \cite[Theorem~7.1]{GYZ26}.
Example~\ref{ex:flip} shows that not all homeomorphisms between such Julia sets extend to the sphere: for the real MS
maps with $n=m$ the Julia set has uncountably many homeomorphisms onto itself which do not extend, and the theorem does not apply to them. For all exponents and arbitrary homeomorphisms the classification is Theorem~\ref{thm:F}. 
\end{remark}

\section{A symbolic model, a decision procedure, and the classification}\label{sec:model}

We describe the Julia sets of MS maps by sequences of letters. This has two consequences. First, a finite computation with rational numbers decides whether the Julia sets of two MS maps, given by their exponents and by the external angle of one free critical point each, are homeomorphic (Theorem~\ref{thm:E}). It also decides whether there is a homeomorphism with prescribed values at postcritical points. Second, for fixed exponents the homeomorphism type of $J$ depends on $\lambda$ only through a single number $\kappa\in\T$ (Section~\ref{subsec:kappa}). Conversely, the topology of $J$ determines $\kappa$ up to the sign, and hence $\lambda$ up to the symmetries of the parameter plane (Theorem~\ref{thm:F}). All homeomorphisms are arbitrary. They need not extend to the sphere (Example~\ref{ex:flip}).

In Sections~\ref{subsec:addr} and~\ref{subsec:decide} and in Proposition~\ref{prop:rigidity}, $R$ and $R'$ are MS maps. Otherwise hypothesis~(G) suffices, unless MS maps are mentioned.

\subsection{Addresses}\label{subsec:addr}
Let $\Sigma_N=(\Z/N)^{\mathbb N_0}$ be the space of sequences $s=s_0s_1s_2\cdots$ with the product topology. For $s\in\Sigma_N$
the closed Jordan domains $\overline{S_{s_0\cdots s_{k-1}}}$, $k\ge0$, are nested by Lemma~\ref{lem:pieces}(d), and their
diameters tend to $0$ by Proposition~\ref{prop:shrink}. So they intersect in a single point, which lies in $J$ by
\eqref{eq:Jnested}. We call it $\pi(s)$. If $\pi(s)=x$, we call $s$ an \emph{address} of $x$. Since $J_w=J\cap\overline{S_w}$, this means that $x\in J_{s_0\cdots s_{k-1}}$ for all $k\ge0$.

\begin{lemma}[Coding]\label{lem:coding}
Let $R$ be an MS map.
\begin{enumerate}[label=\textup{(\alph*)}]
\item The map $\pi\colon\Sigma_N\to J$ is a continuous surjection, and $\pi(ls)=g_l(\pi(s))$ and $R(\pi(ls))=\pi(s)$ for every
letter $l$ and every $s\in\Sigma_N$. The sequence $ls$ is an address of $x$ if and only if $x\in J_l$ and $s$ is an address of $R(x)$.
\item Every point of $J\setminus\bigcup_{k\ge0}R^{-k}(\Crit)$ has exactly one address. In particular every critical value
$v_j$ has a unique address, which we denote by $\xi_j$.
\item Every point of $R^{-k}(\Crit)$ has exactly two addresses: it is of the form $G_p(c_{j+1})$ with a word $p$ of length $k$,
and its addresses are
\[
       p\,j\,\xi_{j+1}\qquad\text{and}\qquad p\,(j+1)\,\xi_{j+1} .
\]
\item If $x=\gamma(\theta)\in\beta$ is not in $\bigcup_kR^{-k}(\Crit)$, then its address $s$ is the itinerary of $\theta$ under
multiplication by $n$ with respect to the critical angles: $n^k\theta\in(\theta_{s_k},\theta_{s_k+1})$ for all $k\ge0$.
\end{enumerate}
\end{lemma}

\begin{proof}
We find the letters of an address one after the other. Two different pieces $J_i$, $J_l$ of level one have a common point only if they are neighbours $J_j$, $J_{j+1}$, and the common point is then the critical point $c_{j+1}$ (Lemma~\ref{lem:JminusCrit}). For a sequence $s=s_0s_1s_2\cdots$ let $\mathsf Ss=s_1s_2\cdots$.

\begin{block}{Addresses of $x$ and $R(x)$}\label{blk:oneletter}
The sequence $l\,s$ is an address of $x$ if and only if $x\in J_l$ and $s$ is an address of $R(x)$.
\end{block}
\why We have $J_{lw}=g_l(J_w)$, and $g_l$ is the inverse of $R|_{J_l}$. So $x\in J_{lw}$ means that $x\in J_l$ and $R(x)\in J_w$.
\eob

\begin{block}{Every sequence is an address}\label{blk:everyseq}
Every sequence $s$ is an address of exactly one point $\pi(s)$. The map $\pi\colon\Sigma_N\to J$ is a continuous surjection, and $\pi(l\,s)=g_l(\pi(s))$ and $R(\pi(l\,s))=\pi(s)$.
\end{block}
\why The pieces $J_{s_0\cdots s_{k-1}}$ are compact and decreasing, and their diameters tend to $0$. So they have exactly one common point. If two sequences agree in the first $k$ letters, their points lie in the same piece of level $k$. So $\pi$ is continuous. An address of $x$ is found letter by letter with Block~\ref{blk:oneletter}: choose $s_k$ with $R^k(x)\in J_{s_k}$, which is possible because $J$ is the union of the $J_l$ and $R(J)=J$. The formulas are Block~\ref{blk:oneletter}.
\eob

\begin{block}{Two addresses with different first letters}\label{blk:twoaddr}
Let $s$ and $t$ be addresses of the same point $x$ with $s_0\ne t_0$. Then $\{s_0,t_0\}=\{j,j+1\}$ for some $j\in\Z/N$, $x=c_{j+1}$, and $\mathsf Ss=\mathsf St$. This sequence is the only address of the critical value $v_{j+1}$.
\end{block}
\why The point $x$ lies in two different pieces, so it is a critical point $c_{j+1}$ and the pieces are $J_j$ and $J_{j+1}$. By Block~\ref{blk:oneletter}, $\mathsf Ss$ and $\mathsf St$ are addresses of $v_{j+1}$. This point has only one address: two different ones would differ for the first time in a letter with index $k$, and by the first part $R^k(v_{j+1})$ would be a critical point, against Lemma~\ref{lem:norel}.
\eob

Every critical value $v_j$ has an address $t$ by Block~\ref{blk:everyseq}. Since $c_j\in J_{j-1}\cap J_j$, both $(j-1)\,t$ and $j\,t$ are addresses of $c_j$ by Block~\ref{blk:oneletter}. So by Block~\ref{blk:twoaddr}, $t$ is the only address of $v_j$. This is the sequence $\xi_j$ of the lemma.

\begin{block}{Points with two addresses}\label{blk:pairs}
Two different sequences are addresses of the same point if and only if they form a pair
\[ \{\,p\,j\,\xi_{j+1},\ p\,(j+1)\,\xi_{j+1}\,\}\qquad\text{($p$ a word, $j$ a letter)}. \]
The point of this pair is $G_p(c_{j+1})$, and it has no other address. Every point $x$ with $R^k(x)=c_{j+1}$ is of this form, with a word $p$ of length $k$. Every point which is not mapped to a critical point by an iterate $R^k$, $k\ge0$, has exactly one address.
\end{block}
\why Let $s\ne t$ be addresses of $x$, and let $p$ be their common beginning, of length $k$. By Block~\ref{blk:oneletter} the remaining parts of $s$ and $t$ are addresses of $R^k(x)$, and Block~\ref{blk:twoaddr} describes them. In particular $R^k(x)=c_{j+1}$. This also gives the last sentence, since every point has an address by Block~\ref{blk:everyseq}. Conversely, $c_{j+1}$ lies in $J_j$ and in $J_{j+1}$, so by Block~\ref{blk:oneletter} it has the addresses $j\,\xi_{j+1}$ and $(j+1)\,\xi_{j+1}$, and we put $p$ in front of them. If $R^k(x)=c_{j+1}$ and $p$ consists of the first $k$ letters of an address of $x$, then $x=G_p(c_{j+1})$ by Block~\ref{blk:everyseq}. Finally let $s$ be an address of $x=G_p(c_{j+1})$. Every other address forms a pair with $s$. Only one iterate $R^k(x)$ is critical (Lemma~\ref{lem:norel}). This determines $k$ and $j$, and $p$ is the beginning of $s$ of length $k$. So there is only one other address.
\eob

\begin{block}{The address is the itinerary}\label{blk:itinerary}
Let $x=\gamma(\theta)$ be a point of $\beta$ which is not mapped to a critical point by an iterate $R^k$, $k\ge0$. Its address $s$ is given by $n^k\theta\in(\theta_{s_k},\theta_{s_k+1})$ for all $k$.
\end{block}
\why By Block~\ref{blk:oneletter}, $R^k(x)=\gamma(n^k\theta)$ lies in $J_{s_k}\cap\beta$. This is the arc $a_{s_k}$ of the angles between $\theta_{s_k}$ and $\theta_{s_k+1}$, and $R^k(x)$ is none of its endpoints.
\eob

Part~(a) is contained in Blocks~\ref{blk:oneletter} and~\ref{blk:everyseq}, and (d) is Block~\ref{blk:itinerary}. Parts~(b) and~(c) are Block~\ref{blk:pairs}, since the critical values are not in $\bigcup_kR^{-k}(\Crit)$ by Lemma~\ref{lem:norel}.
\end{proof}

A continuous surjection of a compact space onto a Hausdorff space is a quotient map. Thus $J$ is the quotient of $\Sigma_N$
by the equivalence relation which identifies $p\,j\,\xi_{j+1}$ with $p\,(j+1)\,\xi_{j+1}$ for all words $p$ and all
$j\in\Z/N$, and by (d) the sequences $\xi_j$ are the itineraries of the angles $n\theta_j$. Since $\gamma$ is injective and
$R\circ\gamma(\theta)=\gamma(n\theta)$, the angle $\theta_0$ of an MS map has a finite orbit under multiplication by $n$. So
$\theta_0$ is rational, and the homeomorphism type of $J$ is determined by the three numbers
\[
      n,\quad m,\quad \theta_0\in\mathbb Q/\tfrac1N\Z .
\]
For $n=m=2$ this is the coding of \cite[Section~4]{DRS07}: the address $S(c)$ of a critical point used there is, up to the
numbering of the pieces, one of the two addresses of $c$ in (c).

\begin{example}[Addresses for the simplest map]\label{ex:ushikicode}
For the map $z^2-\tfrac{16}{27}z^{-1}$ we have $N=3$ and $\theta_0=\tfrac16$ (Proposition~\ref{prop:real}). The
critical angles are $\tfrac16,\tfrac12,\tfrac56$, the angles of the critical values are $2\theta_j=\tfrac13,0,\tfrac23$, and
their itineraries under doubling are
\[
     \xi_0=\overline{01},\qquad \xi_1=\overline{2},\qquad \xi_2=\overline{10}.
\]
So $J$ is the quotient of $\Sigma_3$ by the identifications $p\,0\,\overline2\sim p\,1\,\overline2$,
$\ p\,1\,\overline{10}\sim p\,2\,\overline{10}$ and $\ p\,2\,\overline{01}\sim p\,0\,\overline{01}$.
\end{example}

\subsection{The decision procedure}\label{subsec:decide}
Let $P=\{R^k(v_j):k\ge0,\ j\in\Z/N\}$ be the set of postcritical points on $\beta$. It is finite, and by Lemma~\ref{lem:norel}
it is disjoint from $\bigcup_kR^{-k}(\Crit)$. In particular every $x\in P$ lies in exactly one of the sets $X_l$ of Lemma~\ref{lem:JminusCrit}. Let $P'$ be the corresponding set for $R'$, and assume $N=N'$. A \emph{constraint set} is a subset
$F\subset P\times P'$. A map $h\colon J\to J'$ \emph{satisfies} $F$ if $h(x)=y$ for all $(x,y)\in F$. Let $\sigma\colon\Z/N\to\Z/N$ be one of the $2N$ maps
$\sigma(l)=\varepsilon l+r$ with $\varepsilon=\pm1$ and $r\in\Z/N$, which occur in Lemma~\ref{lem:canonical}(a). We call them the \emph{automorphisms} of the cycle $\Z/N$. The sign $\varepsilon$ is determined by $\sigma$, because
$N\ge3$. We say that $\sigma$ is \emph{compatible} with $F$ if $y\in X'_{\sigma(l)}$ whenever $(x,y)\in F$ and $x\in X_l$.

An automorphism maps neighbours to neighbours. Let $\hat\sigma(j+1)$ be the index of the common point of the pieces $J'_{\sigma(j)}$ and $J'_{\sigma(j+1)}$, that is,
\[ \{\sigma(j),\sigma(j+1)\}=\{\hat\sigma(j+1)-1,\ \hat\sigma(j+1)\} . \]
So $\hat\sigma(l)=l+r$ if $\varepsilon=1$, and $\hat\sigma(l)=-l+r+1$ if $\varepsilon=-1$. The index is unique because $N\ge3$. For $l\in\Z/N$ we define the \emph{child}
\[ F^{\sigma,l}=\{(R(x),R'(y)):(x,y)\in F,\ x\in X_l\}\ \cup\ \{(v_l,v'_{\hat\sigma(l)}),\ (v_{l+1},v'_{\hat\sigma(l+1)})\} . \]
The definition is made for the following purpose: if a homeomorphism $h\colon J\to J'$ satisfies $F$ and $h(J_l)=J'_{\sigma(l)}$ for all $l$, then the homeomorphism $h_l=R'\circ h\circ g_l|_J$ of Lemma~\ref{lem:canonical} satisfies $F^{\sigma,l}$. The second set records where $h_l$ sends the critical values $v_l$ and $v_{l+1}$.

A family $\mathcal G$ of constraint sets is \emph{consistent} if every $F\in\mathcal G$ has a compatible automorphism
$\sigma$ such that $F^{\sigma,l}\in\mathcal G$ for all $l\in\Z/N$.

\begin{maintheorem}[Decision procedure]\label{thm:E}
Let $R=R_{\lambda,n,m}$ and $R'=R_{\mu,n',m'}$ be MS maps with $n+m=n'+m'$.
\begin{enumerate}[label=\textup{(\alph*)}]
\item Let $F\subset P\times P'$ be a constraint set. There is a homeomorphism $h\colon J\to J'$ which satisfies $F$ if and only if $F$ belongs to a consistent family of constraint sets. In particular, $J$ and $J'$ are homeomorphic if and only if the empty constraint set belongs to a consistent family.
\item Let $\mathcal G_0$ be the family of all constraint sets, and let $\mathcal G_{i+1}$ consist of those $F\in\mathcal G_i$ which have a compatible automorphism $\sigma$ with $F^{\sigma,l}\in\mathcal G_i$ for all $l$. Then $\mathcal G_i=\mathcal G_{i+1}$ for some $i\le2^{|P|\cdot|P'|}$. For every such $i$, $\mathcal G_i$ is the largest consistent family.
\end{enumerate}
\end{maintheorem}

So the finite computation in (b) decides the question in (a).

\begin{proof}
A homeomorphism $J\to J'$ contains an infinite amount of information. But it maps pieces to pieces, and by Lemma~\ref{lem:canonical} it gives a new homeomorphism $h_l\colon J\to J'$ for each piece. We only record the images of postcritical points, and for these there are finitely many possibilities.

\medskip\noindent\emph{From a homeomorphism to a consistent family.}

\begin{block}{$h_l$ satisfies the child $F^{\sigma,l}$}\label{blk:handdown}
Let $h\colon J\to J'$ be a homeomorphism which satisfies $F$, and let $\sigma$ be an automorphism with $h(J_l)=J'_{\sigma(l)}$ for all $l$. Then $\sigma$ is compatible with $F$, and for every $l$ the homeomorphism $h_l=R'\circ h\circ g_l$ satisfies the child $F^{\sigma,l}$.
\end{block}
\why If $(x,y)\in F$ and $x\in J_l$, then $y=h(x)\in J'_{\sigma(l)}$, and as a point of $P'$ it is not critical. This is the compatibility. By Lemma~\ref{lem:canonical}(b), $h_l(R(x))=R'(h(x))$ for $x\in J_l$. This gives the first part of the child, and with $x=c_l$, $c_{l+1}$ also the second one, because $h(c_{j+1})$ is the common point $c'_{\hat\sigma(j+1)}$ of $J'_{\sigma(j)}$ and $J'_{\sigma(j+1)}$.
\eob

\begin{block}{The satisfiable constraint sets form a consistent family}\label{blk:satisfiable}
The family of all constraint sets which are satisfied by some homeomorphism $J\to J'$ is consistent.
\end{block}
\why A homeomorphism $J\to J'$ maps the pieces onto the pieces by an automorphism $\sigma$ (Lemma~\ref{lem:canonical}(a)). Now apply Block~\ref{blk:handdown}.
\eob

\medskip\noindent\emph{From a consistent family to a homeomorphism.}
Let $\mathcal G$ be a consistent family. For every $F\in\mathcal G$ we choose once and for all a compatible automorphism $\sigma_F$ whose children belong to $\mathcal G$, and we write $F_l=F^{\sigma_F,l}\in\mathcal G$. For $F\in\mathcal G$ and a sequence $s=s_0s_1s_2\cdots$ let $F_{(0)}=F$ and $F_{(k+1)}=(F_{(k)})_{s_k}$. We define $\Phi_F(s)$ as the sequence whose letter with the index $k$ is $\sigma_{F_{(k)}}(s_k)$.

In the following blocks $\mathcal G$, $\sigma_F$, $F_l$ and $\Phi_F$ have this meaning.

\begin{block}{The map $\Phi_F$ on sequences}\label{blk:machine}
For all $F\in\mathcal G$, all letters $l$ and all sequences $s$ we have
\[ \Phi_F(l\,s)=\sigma_F(l)\ \Phi_{F_l}(s) , \]
and $\Phi_F\colon\Sigma_N\to\Sigma_N$ is a homeomorphism.
\end{block}
\why The formula follows from the definition. The first $k$ letters of $\Phi_F(s)$ depend only on the first $k$ letters of $s$, so $\Phi_F$ is continuous. Since the automorphisms $\sigma_F$ are bijective, for every sequence $t$ the letters of the only $s$ with $\Phi_F(s)=t$ can be found one after the other. Again the first $k$ letters of $s$ depend only on the first $k$ letters of $\Phi_F(s)$, so the inverse map is continuous, too.
\eob

\begin{block}{$\Phi_F$ respects the constraints}\label{blk:respects}
Let $F\in\mathcal G$ and $(x,y)\in F$. If $s$ is the address of $x$, then $\Phi_F(s)$ is the address of $y$.
\end{block}
\why Let $t=\Phi_F(s)$. We show by induction on $k$, for all $F\in\mathcal G$ and all $(x,y)\in F$ at once, that $y\in J'_{t_0\cdots t_{k-1}}$. Let $s=l\,s'$. Then $x\in X_l$, and compatibility gives $y\in J'_{\sigma_F(l)}=J'_{t_0}$. The pair $(R(x),R'(y))$ belongs to $F_l$, and by Lemma~\ref{lem:coding}(a), $s'$ is the address of $R(x)$. The induction hypothesis for $F_l$ and this pair gives $R'(y)\in J'_{t_1\cdots t_{k-1}}$, since $\Phi_{F_l}(s')=t_1t_2\cdots$ by Block~\ref{blk:machine}. Hence $y=g'_{t_0}(R'(y))\in J'_{t_0t_1\cdots t_{k-1}}$.
\eob

\begin{block}{The addresses of the critical points}\label{blk:corners}
Let $F\in\mathcal G$, $\sigma=\sigma_F$ and $b=\hat\sigma(j+1)$. Then
\[ \Phi_F(j\,\xi_{j+1})=\sigma(j)\,\xi'_b\qquad\text{and}\qquad \Phi_F((j+1)\,\xi_{j+1})=\sigma(j+1)\,\xi'_b . \]
So the two addresses of $c_{j+1}$ become the two addresses of $c'_b$.
\end{block}
\why By Block~\ref{blk:machine} the left-hand sides are $\sigma(j)\,\Phi_{F_j}(\xi_{j+1})$ and $\sigma(j+1)\,\Phi_{F_{j+1}}(\xi_{j+1})$. Both children, $F_j$ and $F_{j+1}$, contain the pair $(v_{j+1},v'_b)$. So by Block~\ref{blk:respects} both maps send $\xi_{j+1}$ to $\xi'_b$. Finally $\{\sigma(j),\sigma(j+1)\}=\{b-1,b\}$.
\eob

\begin{block}{$\Phi_F$ preserves pairs of addresses}\label{blk:pairsgo}
Let $F\in\mathcal G$. Then $\pi(s)=\pi(t)$ if and only if $\pi'(\Phi_F(s))=\pi'(\Phi_F(t))$.
\end{block}
\why Let $s\ne t$. If both begin with the same letter $l$, then $\Phi_F(s)$ and $\Phi_F(t)$ begin with the same letter. By Lemma~\ref{lem:coding}(a) and since $g_l$ and $g'_{\sigma_F(l)}$ are injective, the statement for $F,s,t$ is equivalent to the statement for $F_l$ and the sequences which remain when the first letters are omitted. After finitely many steps the first letters are different. So we may assume that $s$ and $t$ have different first letters. If $\pi(s)=\pi(t)$, then $\{s,t\}=\{j\,\xi_{j+1},(j+1)\,\xi_{j+1}\}$ by Lemma~\ref{lem:coding}(c), and Block~\ref{blk:corners} gives $\pi'(\Phi_F(s))=\pi'(\Phi_F(t))$. Conversely, let $\pi'(\Phi_F(s))=\pi'(\Phi_F(t))$. These two sequences have different first letters. By Lemma~\ref{lem:coding}(c) the first letters are neighbours, hence also those of $s$ and $t$, say $s_0=j$ and $t_0=j+1$. Let $b=\hat\sigma_F(j+1)$. By Lemma~\ref{lem:coding}(c) and Block~\ref{blk:corners} we have $\Phi_F(s)=\sigma_F(j)\,\xi'_b=\Phi_F(j\,\xi_{j+1})$, so $s=j\,\xi_{j+1}$, because $\Phi_F$ is injective. In the same way $t=(j+1)\,\xi_{j+1}$. So $\pi(s)=c_{j+1}=\pi(t)$.
\eob

\begin{block}{The homeomorphism defined by $\Phi_F$}\label{blk:family}
Let $F\subset P\times P'$ belong to a consistent family. Then there is a homeomorphism $h\colon J\to J'$ which satisfies $F$.
\end{block}
\why Let $F\in\mathcal G$, where $\mathcal G$ is consistent. By Block~\ref{blk:pairsgo}, $h(\pi(s))=\pi'(\Phi_F(s))$ defines an injective map $h\colon J\to J'$. It is surjective, because $\pi'$ and $\Phi_F$ are. It is continuous, because $\pi$ is a quotient map as a continuous surjection between compact metric spaces. A continuous bijection between compact metric spaces is a homeomorphism. By Block~\ref{blk:respects}, $h$ satisfies $F$.
\eob

This proves (a): one direction is Block~\ref{blk:satisfiable} and the other one is Block~\ref{blk:family}. The last statement of (a) is the case $F=\emptyset$.

\medskip\noindent\emph{The computation.}

(b) The families decrease, and $\mathcal G_0$ has $2^{|P|\cdot|P'|}$ elements. So they cannot become smaller more often than that. If $\mathcal G_i=\mathcal G_{i+1}$, then $\mathcal G_i$ is consistent by definition. A consistent family is contained in $\mathcal G_0$, and if it is contained in $\mathcal G_i$, it is contained in $\mathcal G_{i+1}$.
\end{proof}

In practice one works within the family of those constraint sets which can be reached from the given
one by forming, repeatedly, children with respect to compatible automorphisms. Whether such a set belongs to $\mathcal G_i$
depends only on sets of this family. Under $\gamma$ the set $P$ corresponds to the set of the angles $n^k\theta_j$, $k\ge1$, and the map $R|_P$ to multiplication by $n$, and $\gamma(\theta)\in X_l$ means that $\theta\in(\theta_l,\theta_{l+1})$, because $\overline{S_l}\cap\beta=a_l$ (Proposition~\ref{prop:sectors}(c)). The same holds for $R'$. All these angles are rational, so the whole
computation takes place in $\mathbb Q/\Z$. If $n+m\ne n'+m'$, there is nothing to compute, because then $J$ and $J'$ are not homeomorphic (Lemma~\ref{lem:canonical}(a)).

The automorphism may also depend on the word $w$ which has been read so far: for every word $w$ choose any automorphism $\sigma_w$ compatible with $F_w$, where $F_\emptyset=F$ and $F_{wl}=F_w^{\sigma_w,l}$. The proof of (a) remains the same, with the pairs $(w,F_w)$ in place of the constraint sets. So every such \emph{choice tree} for $F$ defines a homeomorphism which satisfies $F$. The programs in the ancillary files which count homeomorphisms use this form.

\subsection{The invariant \texorpdfstring{$\kappa$}{kappa}}\label{subsec:kappa}
Let $R_{\lambda,n,m}$ satisfy (G). We put
\[
      \kappa=\kappa(\lambda)=N(n-1)\,\theta_0\in\T .
\]
This is well defined, because $\theta_0$ is determined up to multiples of $\tfrac1N$. The number $\kappa$ has a simple geometric meaning. The critical points divide $\beta$ into $N$ arcs of equal angular length, and $\kappa$, taken in $(0,1)$,
is the relative position of a critical value on its arc, measured in the direction of increasing external angles. It is the same for all critical values. Indeed, $v_l$ has the external angle $n\theta_l$, and $N(n\theta_l-\theta_0)=nl+N(n-1)\theta_0\equiv\kappa$ modulo~$1$. Since critical values are not critical points (Lemma~\ref{lem:norel}), we have $\kappa\ne0$. In Example~\ref{ex:ushikicode} every critical value lies in the middle of its
arc, and $\kappa=\tfrac12$.

\begin{lemma}[Symmetries of the parameter plane]\label{lem:symm}
Let $\lambda\in\C\setminus\{0\}$, and fix the exponents $n,m$.
\begin{enumerate}[label=\textup{(\alph*)}]
\item Let $u^{N(n-1)}=1$ and $\mu=\lambda u^N$. Then $R_\mu^{\,k}(uz)=u^{n^k}R_\lambda^k(z)$ for all $k\ge0$, and the rotation $z\mapsto uz$ maps the basin $B$, the set $\Crit$ and the Julia set of $R_\lambda$ onto those of $R_\mu$. If $R_\lambda$ satisfies \textup{(G)}, so does $R_\mu$, and if $R_\lambda$ is an MS map, so is $R_\mu$. The parameters $\lambda u^N$ which arise in this way are exactly the solutions $\mu$ of $\mu^{n-1}=\lambda^{n-1}$.
\item Let, moreover, $R_\lambda$ satisfy \textup{(G)}, and write $u=e^{2\pi is}$. Then $\gamma_\mu(\theta)=u\,\gamma_\lambda(\theta-s)$. So the critical angles of $R_\mu$ are those of $R_\lambda$ shifted by $s$, and $\kappa(\mu)=\kappa(\lambda)$.
\item Complex conjugation maps $\Crit$ and the Julia set of $R_\lambda$ onto those of $R_{\bar\lambda}$. If $R_\lambda$ satisfies \textup{(G)}, so does $R_{\bar\lambda}$, and $\kappa(\bar\lambda)=-\kappa(\lambda)$. If $R_\lambda$ is an MS map, so is $R_{\bar\lambda}$.
\end{enumerate}
\end{lemma}

\begin{proof}
(a) We have $R_\mu(uz)=u^nz^n+\lambda u^Nu^{-m}z^{-m}=u^nR_\lambda(z)$. The number $u^n$ satisfies the same assumption as $u$, and $\lambda(u^n)^N=\lambda u^N$. So we may repeat the step with $u^n$ in place of $u$, and the formula follows by induction. As $|u|=1$, the orbits of $z$ and $uz$ have the same absolute values. So the rotation maps the basin of $\infty$ of $R_\lambda$ onto that of $R_\mu$, hence also the component which contains $\infty$, and the boundary of the basin, which is the Julia set \cite[Section~4]{Milnor06}. For $\Crit$ we use~\eqref{eq:crit}. So the rotation also maps $\beta$ onto the corresponding curve of $R_\mu$, and (G) carries over. If the orbit of $c\in\Crit$ is finite, so is the orbit of $uc$, because the factors $u^{n^k}$ are roots of unity. A critical point in the Julia set is not periodic. So the property of being an MS map carries over, too. For the last sentence solve $u^N=\mu/\lambda$. Then $u^{N(n-1)}=1$ if and only if $\mu^{n-1}=\lambda^{n-1}$.

(b) Put $\Phi(w)=u\,\varphi_\lambda^{-1}(u^{-1}w)$. By (a) this is a conformal isomorphism of $\Dstar$ onto the basin $B$ of $R_\mu$, and $\Phi(w)/w\to1$ as $w\to\infty$. There is only one such map, by the uniqueness in Lemma~\ref{lem:coord}(a), so $\Phi=\varphi_\mu^{-1}$. On the unit circle this is the formula for $\gamma_\mu$. The rotation $z\mapsto uz$ maps $\Crit$ of $R_\lambda$ onto $\Crit$ of $R_\mu$, and this gives the critical angles. Finally $N(n-1)(\theta_0+s)=N(n-1)\theta_0$, because $N(n-1)s=0$ in $\T$.

(c) We have $R_{\bar\lambda}(\bar z)=\overline{R_\lambda(z)}$. So conjugation maps all objects of $R_\lambda$ to those of $R_{\bar\lambda}$, and the ray with the angle $\theta$ to the ray with the angle $-\theta$. This gives $\kappa(\bar\lambda)=-\kappa(\lambda)$, and (G) and the property of being an MS map carry over.
\end{proof}

\begin{remark}[Maps with the same $\kappa$, and models]\label{rem:kappa}
Let $R_\lambda$ and $R_\mu$ be MS maps with the same exponents. If they have the same critical angles, then their Julia sets are homeomorphic, since they are the
same quotient of $\Sigma_N$ (Section~\ref{subsec:addr}). \emph{If $\kappa(\mu)=\pm\kappa(\lambda)$, then the Julia sets are homeomorphic as well.} Indeed, if $\kappa(\mu)=\kappa(\lambda)$, then the critical angles of $R_\mu$ are those of $R_\lambda$ shifted by some $s$ with $N(n-1)s=0$. By Lemma~\ref{lem:symm}(b) they are the critical angles of $R_{\lambda'}$ with $\lambda'=\lambda e^{2\pi isN}$. So the Julia sets of $R_\mu$, $R_{\lambda'}$ and $R_\lambda$ are homeomorphic. If $\kappa(\mu)=-\kappa(\lambda)$, we replace $\lambda$ by $\bar\lambda$. The $(n-1)$-fold symmetry of the parameter plane is well known: see
\cite[Section~2]{QWY12} and \cite{Devaney13} for $n=m$, and the symmetry lemmas of \cite{BCCDLR13} for general exponents.

The quotient of $\Sigma_N$ and the procedure of Theorem~\ref{thm:E}
use the map only through the numbers $n$, $m$ and $\theta_0$. Both can be formed for all data $(n,m,\theta_0)$ with rational $\theta_0$ for which the
orbits of the angles $n\theta_j$ under multiplication by $n$ avoid the angles $\theta_i=\theta_0+\tfrac iN$. We call such
data \emph{admissible} and the quotient the \emph{model} with these data, whether or not it is realised by an MS map.
Let $E_k=1+n+\dots+n^{k-1}=\tfrac{n^k-1}{n-1}$. Since $n^k\theta_j\equiv n^k\theta_0$ modulo $\tfrac1N$ and $N(n^k-1)\theta_0=E_k\kappa$, the data are admissible if and
only if $E_k\kappa\ne0$ in $\T$ for all $k\ge1$. For $\kappa=\tfrac ab$ in lowest terms this means that $b$ divides none
of the numbers $E_k$. So admissibility depends only on $n$ and on the denominator of $\kappa$.
\end{remark}

So parameters with the same $\lambda^{n-1}$ have the same $\kappa$. The converse is a consequence of Thurston's rigidity theorem. In the following proposition, (a) is a step in the proof of (b). Once (b) is known, (a) holds with $\Psi=\mathrm{id}$. We state (a) separately because its proof does not use Thurston's theorem.

\begin{proposition}[Rigidity]\label{prop:rigidity}
Let $R=R_{\lambda,n,m}$ and $R'=R_{\mu,n,m}$ be MS maps with the same exponents.
\begin{enumerate}[label=\textup{(\alph*)}]
\item If $R$ and $R'$ have the same critical angles, then there is an orientation preserving homeomorphism $\Psi$ of
$\Chat$ with $\Psi\circ R=R'\circ\Psi$ which is conformal on the Fatou set of $R$.
\item If $R$ and $R'$ have the same critical angles, then $\lambda=\mu$. Thus an MS map is determined by its exponents and
by the external angle of one free critical point.
\item $\kappa(\lambda)=\kappa(\mu)$ if and only if $\mu^{\,n-1}=\lambda^{n-1}$.
\end{enumerate}
\end{proposition}

\begin{proof}
First we construct the homeomorphism $\Psi$ of part~(a). On $\overline B\cup\overline T$ it is given by the coordinates $\varphi$ and $\chi$. Every other point is described by the sectors which its orbit visits, and $\Psi$ maps it to the point with the same description. For (b) we apply Thurston's theorem, which replaces $\Psi$ by a M\"obius transformation. We show that this is a rotation.

In Blocks~\ref{blk:begin}--\ref{blk:roles}, $R$ and $R'$ are MS maps with the same exponents and the same critical angles, and we use the same angle $\theta_0$ for both. Let $Z=\overline B\cup\overline T$. By Proposition~\ref{prop:sectors} the sphere is the union of $Z$ and the closed sectors $\overline{S_j}$. The open sectors do not meet $Z$, and two closed sectors meet only in points of $\Crit\subset Z$. Moreover $R(Z)\subset\overline B\subset Z$ and $Z\cap\overline\Omega=\beta\cup\overline T$.

\begin{block}{The conjugacy on $\overline B\cup\overline T$}\label{blk:begin}
With a suitable choice of the coordinate $\chi'$, the maps $\varphi'^{-1}\circ\varphi$ on $\overline B$ and $\chi'^{-1}\circ\chi$ on $\overline T$ define together a homeomorphism $\psi\colon Z\to Z'$ with $\psi\circ R=R'\circ\psi$, $\ \psi\circ\gamma=\gamma'$ and $\psi\circ\delta=\delta'$. It is conformal in $B$ and in $T$, and it maps $\partial S_j$ onto $\partial S'_j$ for every $j$.
\end{block}
\why By Theorem~\ref{thm:A}(b) the two maps are homeomorphisms onto $\overline{B'}$ and $\overline{T'}$, and they conjugate $R$ to $R'$. The coordinate $\chi'$ may be multiplied by any $m$-th root of unity (Remark~\ref{rem:orientation}), which shifts the parameter of $\delta'$ by a multiple of $\frac1m$. Since $mt_0=n\theta_0=mt'_0$ by~\eqref{eq:angles}, we can arrange that $t'_0=t_0$. Then both maps send $c_j=\gamma(\theta_j)=\delta(t_j)$ to $c'_j$. So they agree on $\overline B\cap\overline T=\Crit$ and together define a continuous map $\psi$ of $Z$ onto $Z'$. It is injective, because $\overline{B'}\cap\overline{T'}=\Crit'$. As $Z$ is compact, $\psi$ is a homeomorphism. The arcs $a_j$ and $e_j$, which form $\partial S_j$, are given by the same angles for both maps.
\eob

\begin{block}{Uniqueness}\label{blk:onlyid}
Let $\Theta\colon\Chat\to\Chat$ be a map, continuous or not, with $\Theta=\mathrm{id}$ on $Z$, $\Theta(\overline\Omega)\subset\overline\Omega$, and $\Theta\circ g_j=g_j\circ\Theta$ on $\overline\Omega$ for all $j$. Then $\Theta=\mathrm{id}$.
\end{block}
\why By the last property, $\Theta\circ G_w=G_w\circ\Theta$ on $\overline\Omega$ for all words $w$. Let $x\notin Z$. If the orbit of $x$ enters $Z$, let $k\ge1$ be the first time. Then $x=G_w(y)$ with $|w|=k$ and $y=R^k(x)\in Z$, so $\Theta(x)=G_w(\Theta(y))=G_w(y)=x$. If the orbit never enters $Z$, then for every $k$ there is a word $w$ of length $k$ with $x=G_w(R^k(x))$. So $x$ and $\Theta(x)=G_w(\Theta(R^k(x)))$ lie in the same set $\overline{S_w}$. The diameters of these sets tend to $0$, and hence $\Theta(x)=x$.
\eob

\begin{block}{Extension to the sphere}\label{blk:letters}
There is a continuous map $\Psi\colon\Chat\to\Chat$ with $\Psi=\psi$ on $Z$, $\Psi(\overline\Omega)\subset\overline{\Omega'}$, and $\Psi\circ g_j=g'_j\circ\Psi$ on $\overline\Omega$ for all $j$.
\end{block}
\why \emph{Definition.} On $Z$ put $\Psi=\psi$. A point $x\notin Z$ lies in exactly one closed sector $\overline{S_j}$, and we call $j$ its letter. Write down the letters of $x,R(x),R^2(x),\dots$ as long as the orbit stays outside $Z$. If it enters $Z$ at the time $k$, we have a word $w$ of length $k$ and $x=G_w(R^k(x))$, and we put $\Psi(x)=G'_w(\psi(R^k(x)))$. This is defined, because $R^k(x)\in Z\cap\overline\Omega=\beta\cup\overline T$, and $\psi$ maps this set onto $\beta'\cup\overline{T'}\subset\overline{\Omega'}$. If the orbit never enters $Z$, we have an infinite sequence of letters, and $\Psi(x)$ is the only point which lies in $\overline{S'_w}$ for all initial words $w$ of it. It exists because these sets are compact and nested and their diameters tend to $0$. In all cases $\Psi(\overline\Omega)\subset\overline{\Omega'}$.

\emph{The equation.} Let $x=g_j(y)$ with $y\in\overline\Omega$. If $x\notin Z$, the letters of $x$ are $j$ and then those of $y$, and the equation holds by definition. If $x\in Z$, then $x\in\partial S_j$, since the open sector does not meet $Z$. By Block~\ref{blk:begin}, $\psi(x)\in\partial S'_j$ and $R'(\psi(x))=\psi(R(x))=\psi(y)$. So $\psi(x)=g'_j(\psi(y))$.

\emph{Continuity.} Let $Z_k$ be the closed set of all $x$ with $R^k(x)\in Z$. On $Z_0=Z$ the map $\Psi$ is continuous. The set $Z_{k+1}$ is the union of the finitely many closed sets $Z$ and $g_j(Z_k\cap\overline\Omega)$, and on the latter $\Psi=g'_j\circ\Psi\circ R$. So $\Psi$ is continuous on every $Z_k$ by induction. Now let $x\in\Chat$ and $\varepsilon>0$, and choose $k$ such that all $\overline{S'_w}$ with $|w|=k$ have a diameter less than $\varepsilon$. Since $R(Z)\subset Z$, a point outside $Z_k$ has at least $k$ letters. So the sphere is the union of the finitely many closed sets $Z_k$ and $\overline{S_w}$, $|w|=k$. Every point close to $x$ lies in one of these sets which contains $x$, too. If this set is $Z_k$, we use the continuity on $Z_k$. If it is $\overline{S_w}=G_w(\overline\Omega)$, both images lie in $G'_w(\Psi(\overline\Omega))\subset\overline{S'_w}$, and their distance is less than $\varepsilon$.
\eob

\begin{block}{$\Psi$ is a conjugacy}\label{blk:roles}
$\Psi$ is a homeomorphism of the sphere, $\Psi\circ R=R'\circ\Psi$, and $\Psi$ is conformal on the Fatou set of $R$. In particular it preserves the orientation.
\end{block}
\why The construction of Block~\ref{blk:letters} uses only the properties of $\psi$ in Block~\ref{blk:begin}, and $\psi^{-1}$ has them in the other direction. So there is a map $\Psi'$ which extends $\psi^{-1}$ in the same way. The maps $\Psi'\circ\Psi$ and $\Psi\circ\Psi'$ have the properties of Block~\ref{blk:onlyid}, so both are the identity.
The conjugacy holds on $Z$ by Block~\ref{blk:begin}. If $x\notin Z$, then $x=g_j(R(x))$ for some $j$, and $R'(\Psi(x))=R'(g'_j(\Psi(R(x))))=\Psi(R(x))$.
On $B$ and $T$ the map $\Psi=\psi$ is conformal, and on $U_w$ we have $\Psi=G'_w\circ\psi\circ R^{|w|}$. There are no other Fatou components (Lemma~\ref{lem:fatou}).
\eob

This is (a). For the proof of (b) recall that $P=\{R^k(v_j):k\ge0,\ j\in\Z/N\}$.

\begin{block}{Three postcritical points}\label{blk:threepoints}
Let $R$ be an MS map. Then $P$ has at least three elements.
\end{block}
\why The critical values are the numbers $v_j=\omega^{nj}v_0$. There are $N/\gcd(n,N)=N/\gcd(n,m)$ of them, at least three if $n\neq m$. If $n=m$, there are two. Suppose that $R(v_0)$ is one of them, that is, $R(v_0)=R(c)$ with $c\in\Crit$. From $c^{2n}=\lambda$ we get
\[ R(z)-R(c)=z^{-n}(z^n-c^n)^2 , \]
so $v_0^n=c^n$ and $v_0^{2n}=\lambda$. Then $v_0$ is a critical point, against Lemma~\ref{lem:norel}. So $R(v_0)$ is a third point.
\eob

\begin{block}{M\"obius conjugacies are rotations}\label{blk:moebius}
If $R$ and $R'=R_{\mu,n,m}$ satisfy \textup{(G)} and a M\"obius transformation $M$ satisfies $M\circ R=R'\circ M$, then $M(z)=\zeta z$ with $\zeta^{n-1}=1$, and $\mu=\lambda\zeta^N$.
\end{block}
\why For both maps $\infty$ is the only fixed critical point: $0$ is mapped to $\infty$, and the points of $\Crit$ are not fixed by Lemma~\ref{lem:norel}. So $M(\infty)=\infty$. The other preimage of $\infty$ is $0$, so $M(0)=0$ and $M(z)=\zeta z$. Compare the coefficients in $\zeta R(z)=R'(\zeta z)$: we get $\zeta=\zeta^n$ and $\zeta\lambda=\mu\zeta^{-m}$. So $\mu=\lambda\zeta^{m+1}=\lambda\zeta^{m+1}\zeta^{n-1}=\lambda\zeta^N$.
\eob

\begin{block}{The critical angles determine the map}\label{blk:sameangle}
Two MS maps with the same exponents and the same critical angles are equal.
\end{block}
\why By Block~\ref{blk:roles} the maps $R$ and $R'$ are conjugate by an orientation preserving homeomorphism of the sphere. In particular they are equivalent in the sense of Thurston. Both are postcritically finite. Every point of $P$ is the image of a critical point under an iterate of $R$ and therefore a singular point of the orbifold of $R$ in the sense of \cite{DH93}, and $\infty$, a fixed critical point, is a point of infinite order. So by Block~\ref{blk:threepoints} the Euler characteristic of the orbifold is at most $2-1-3\cdot\frac12<0$, and the orbifold is hyperbolic. By the uniqueness part of Thurston's theorem \cite[Theorem~1]{DH93}, $R$ and $R'$ are conjugate by a M\"obius transformation.
Block~\ref{blk:moebius} gives $\mu=\lambda\zeta^N$ with $\zeta^{n-1}=1$. Write $\zeta=e^{2\pi is}$. By Lemma~\ref{lem:symm}(b) with $u=\zeta$ the critical angles of $R'$ are those of $R$ shifted by $s$. But the two sets of critical angles are equal, and they are $\theta_0+\frac1N\Z$. So $Ns=0$ in $\T$, hence $\zeta^N=1$ and $\mu=\lambda$.
\eob

This is (b).

(c) If $\mu^{\,n-1}=\lambda^{n-1}$, then $\kappa(\mu)=\kappa(\lambda)$ by Lemma~\ref{lem:symm}(a) and~(b). Conversely, let $\kappa(\mu)=\kappa(\lambda)$, and let $\theta$ and $\theta'$ be critical angles of $R$ and $R'$. Then $s=\theta'-\theta$ satisfies $N(n-1)s=0$. By Lemma~\ref{lem:symm}(a) and~(b) the map with the parameter $\lambda e^{2\pi isN}$ is an MS map with the critical angle $\theta+s=\theta'$. By (b) it is $R'$. So $\mu=\lambda e^{2\pi isN}$, and $\mu^{\,n-1}=\lambda^{n-1}$.
\end{proof}

Thus, for fixed exponents, the MS maps up to multiplication of $\lambda$ by $(n-1)$-st roots of unity correspond bijectively
to the values of $\kappa$ which are realised, and the homeomorphism type of the Julia set is a function of $\kappa$. By
Theorem~\ref{thm:F} below, this function is injective up to the sign of $\kappa$.

\subsection{The classification}\label{subsec:classification}
We now show that the homeomorphism type of $J$ determines $\kappa$ up to the sign. For two maps $R=R_{\lambda,n,m}$ and $R'=R_{\mu,n',m'}$ we write $\kappa=\kappa(\lambda)$ and $\kappa'=\kappa(\mu)$, each formed with the exponents of its own map.

\begin{maintheorem}[Classification]\label{thm:F}
\begin{enumerate}[label=\textup{(\alph*)}]
\item Let $R_{\lambda,n,m}$ and $R_{\mu,n',m'}$ satisfy \textup{(G)}. If their Julia sets are homeomorphic, then $(n',m')=(n,m)$ and $\kappa(\mu)=\pm\kappa(\lambda)$. More precisely, $\kappa(\mu)=\varepsilon(h_l)\,\kappa(\lambda)$ for every homeomorphism $h\colon J(R_{\lambda,n,m})\to J(R_{\mu,n',m'})$ and every letter $l$. Here $h_l$ and its sign $\varepsilon(h_l)$ are those of Lemma~\ref{lem:canonical}.
\item Let $R_{\lambda,n,m}$ and $R_{\mu,n,m}$ be MS maps. Their Julia sets are homeomorphic if and only if
\[
      \mu^{\,n-1}=\lambda^{n-1}\qquad\text{or}\qquad\mu^{\,n-1}=\bar\lambda^{\,n-1}.
\]
\end{enumerate}
\end{maintheorem}

For $n=m=2$, part~(b) says that the Julia sets of two different MS maps $R_\lambda$ and $R_\mu$ with $\mu\ne\bar\lambda$ are not homeomorphic. This is \cite[Theorem~4.3]{DRS07}.
The statements of the blocks in the proof of~(a) and the steps of their reasons have also been checked in Lean. For the details, and for small differences in the wording, see Appendix~\ref{sec:lean}, which also follows one block from beginning to end.

\emph{The idea of the proof of} (a). The critical points divide $\beta$ into $N$ arcs of equal length, measured by the external angle, and $R$ stretches each arc to $n$ times its angular length, so that the image meets $n+1$ consecutive arcs. The arc which contains the image of a point is recorded by a digit $d\in\{0,\dots,n\}$. The digits along the orbit of a critical value determine $\kappa$. A homeomorphism $h\colon J\to J'$ does not preserve
angles, but it respects the cyclic order of the pieces up to a reversal, so it respects the digits, up to a reversal: if it reverses the order, we count from the other
end and find $n-d$. The difficulty is that $h$ may respect the order of the $N$ pieces and reverse the order of the smaller pieces inside one of them, or conversely. We have to show that this does not happen along an orbit.
The two ideas used here, digits and signs, are also explained in Section~\ref{subsec:tool-digits}.

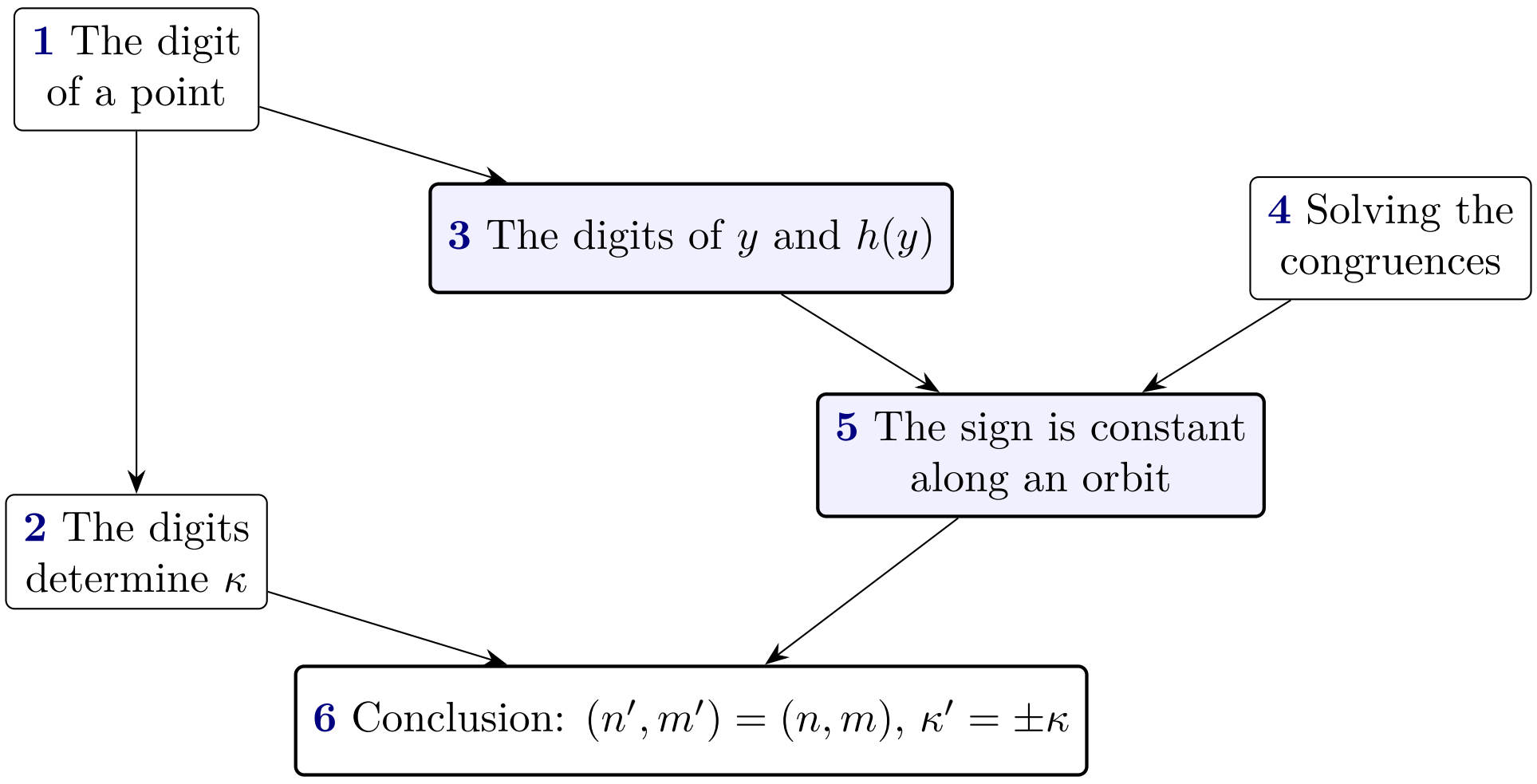
\begin{figure}[t]
\centering
\begin{tikzpicture}[b/.style={draw,rounded corners=2pt,align=center,font=\small,inner sep=4pt,minimum height=9mm},k/.style={b,thick,fill=blue!6},>={Stealth[length=2mm]},x=1mm,y=1mm]
\node[b] (1) at (0,0) {\textbf{\ref{blk:stretch}} The digit\\of a point};
\node[b] (2) at (0,-40) {\textbf{\ref{blk:kappa}} The digits\\determine $\kappa$};
\node[k] (5) at (46,-14) {\textbf{\ref{blk:step}} The digits of $y$ and $h(y)$};
\node[b] (6) at (104,-14) {\textbf{\ref{blk:count}} Solving the\\congruences};
\node[k] (7) at (75,-32) {\textbf{\ref{blk:sign}} The sign is constant\\along an orbit};
\node[b,thick] (8) at (46,-54) {\textbf{\ref{blk:end}} Conclusion: $(n',m')=(n,m)$, $\kappa'=\pm\kappa$};
\draw[->] (1)--(2);\draw[->] (1)--(5);\draw[->] (5)--(7);\draw[->] (6)--(7);\draw[->] (7)--(8);\draw[->] (2)--(8);
\end{tikzpicture}
\caption{The six blocks of the proof of Theorem~\ref{thm:F}(a). An arrow means that a block is used in the reason of the next one. Arrows which follow from others are left out. The two shaded blocks contain the main steps.}
\label{fig:blocks}
\end{figure}

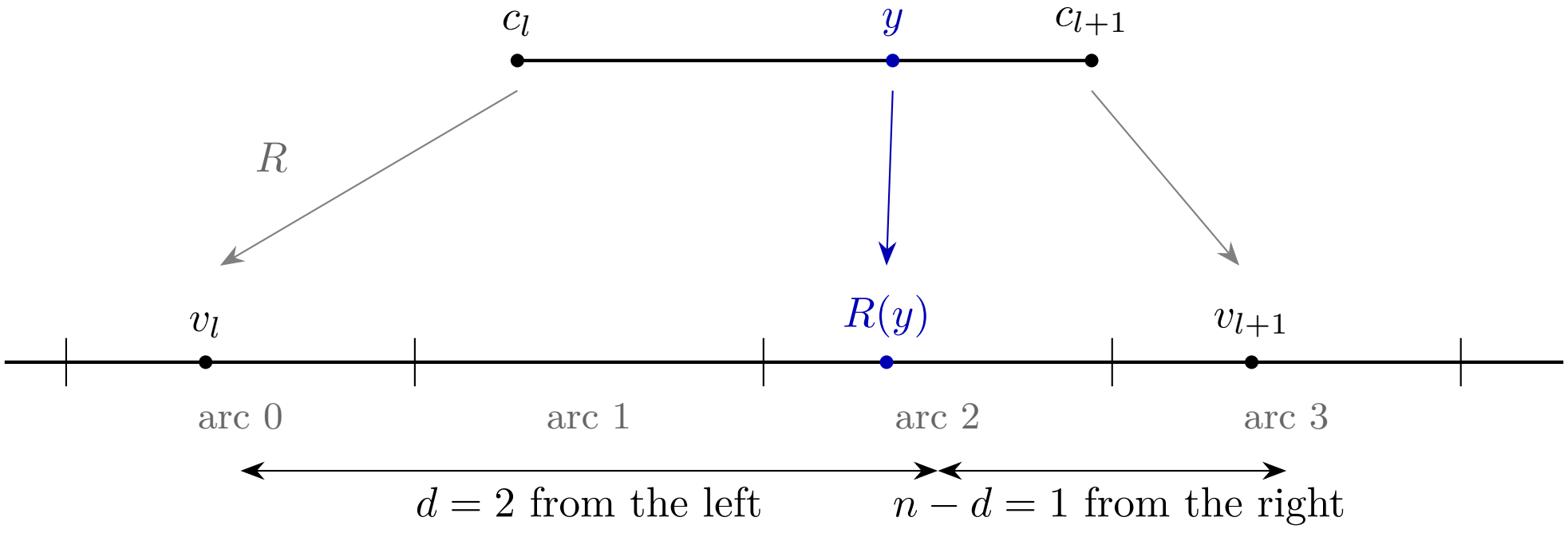
\begin{figure}[t]
\centering
\begin{tikzpicture}[x=17mm,y=1mm,>={Stealth[length=2mm]},font=\small]
\draw[thick] (2.2,25)--(5.0,25);\foreach \x/\t in {2.2/$c_l$,5.0/$c_{l+1}$}{\fill (\x,25) circle (1.6pt) node[above=2pt]{\t};}
\fill[blue!70!black] (4.03,25) circle (1.6pt) node[above=2pt]{$y$};
\draw[thick] (-.3,0)--(7.3,0);
\foreach \i in {0,...,4}{\draw (\i*1.7,-2)--(\i*1.7,2);}
\foreach \i/\t in {0/0,1/1,2/2,3/3}{\node[gray!80!black,font=\footnotesize] at (\i*1.7+.85,-4.5) {arc \t};}
\fill (.68,0) circle (1.6pt) node[above=2pt]{$v_l$};\fill (5.78,0) circle (1.6pt) node[above=2pt]{$v_{l+1}$};
\fill[blue!70!black] (4.0,0) circle (1.6pt) node[above=2pt]{$R(y)$};
\draw[->,gray] (2.2,22.5)--(.75,8);\draw[->,gray] (5.0,22.5)--(5.72,8);\draw[->,blue!70!black] (4.03,22.5)--(4.0,8);
\node[gray!80!black] at (1.0,17){$R$};
\draw[<->] (.85,-9)--(4.25,-9) node[midway,below]{$d=2$ from the left};
\draw[<->] (4.25,-9)--(5.95,-9) node[midway,below]{$\ n-d=1$ from the right};
\end{tikzpicture}
\caption{One step for $n=3$ and $\kappa=0.4$. The ticks are critical points. The image of the upper arc is the part of the lower line from $v_l$ to $v_{l+1}$; the arcs on it are numbered from the one which contains $v_l$, and the digit $d$ counts the ticks between $v_l$ and $R(y)$.}
\label{fig:digit}
\end{figure}

\begin{proof}[Proof of Theorem~\textup{\ref{thm:F}(a)}]
Recall that the piece $J_l$ contains the critical points $c_l$ and $c_{l+1}$, that $v_l=R(c_l)$, and that $\ix(y)=l$ means $y\in X_l=J_l\setminus\{c_l,c_{l+1}\}$. The orbits of critical values never meet $\Crit$ (Lemma~\ref{lem:norel}), so their points have an index. The critical point $c_l$ has the external angle $\theta_0+\frac lN$, $R$ multiplies external angles by $n$, and $\kappa\equiv N(n-1)\theta_0$ modulo~$1$. We represent $\kappa$ by a number in $[0,1)$. Fractions of an arc of $\beta$ are measured by the external angle.

\begin{block}{The digit of a point}\label{blk:stretch}
The critical values all lie at the same fraction $\kappa\in(0,1)$ of their arcs. Let $y$ lie on the arc $J_l\cap\beta$ from $c_l$ to $c_{l+1}$, at the fraction $f\in(0,1)$ of the way, and suppose that $R(y)\notin\Crit$. With $d=\lfloor nf+\kappa\rfloor\in\{0,\dots,n\}$,
\[
   \ix(R(y))-\ix(v_l)=d,\qquad \ix(v_{l+1})-\ix(v_l)=n ,
\]
where the differences are taken in $\Z/N$, and $R(y)$ lies at the fraction $nf+\kappa-d$ of its arc. We call $d$ the \emph{digit} of $y$.
\end{block}
\why Measure positions on $\beta$ by $x=N(\theta-\theta_0)$, so that $c_l$ is at $x=l$. Then $R$ is $x\mapsto nx+s+\kappa$ with a fixed integer $s$, because $N(n-1)\theta_0\equiv\kappa$ modulo~$1$. So $v_l$ is at $nl+s+\kappa$, and
$R(y)$ is at $nl+s+(nf+\kappa)$. As $v_l\notin\Crit$, we have $\kappa\ne0$. Now take integer parts, and note that $0<nf+\kappa<n+1$. As $R(y)\notin\Crit$, the number $nf+\kappa$ is not an integer.
\eob

\emph{Digits.} Let $d_i$ \textup{(}$i\ge1$\textup{)} be the digit of $y=R^{i-1}(v_j)$. By Block~\ref{blk:stretch} it is computed by
\begin{equation}\label{eq:digits}
   f_1=\kappa,\qquad d_i=\lfloor nf_i+\kappa\rfloor,\qquad f_{i+1}=nf_i+\kappa-d_i ,
\end{equation}
so it does not depend on $j$. For example, let $n=2$. For $\kappa=\tfrac12$ the digits are $1,1,1,\dots$, for $\kappa=\tfrac14$ they are $0,1,1,1,\dots$, and for $\kappa=\tfrac34$ they are $2,1,1,1,\dots$. We shall see that for two maps with the same exponents
and homeomorphic Julia sets the sequences of digits agree, or each digit $d_i$ is replaced by $n-d_i$. So the two Julia sets in
Figure~\ref{fig:ushiki}, with $\kappa=\tfrac12$ and $\kappa=\tfrac14$, are not homeomorphic (that the map on the right has $\kappa=\tfrac14$ was found numerically).

\begin{block}{The digits determine $\kappa$}\label{blk:kappa}
Let $n'=n$, and let $d_i$ and $d'_i$ be the digits \eqref{eq:digits} of $R$ and $R'$. If $d'_i=d_i$ for all $i$, then $\kappa'=\kappa$. If $d'_i=n-d_i$ for all $i$, then $\kappa'=1-\kappa$.
\end{block}
\why Put $\delta_i=f'_i-f_i$ in the first case and $\delta_i=f'_i+f_i-1$ in the second. By \eqref{eq:digits}, $\delta_{i+1}=n\delta_i+\delta_1$. So $\delta_i=(1+n+\dots+n^{i-1})\,\delta_1$. But
$|\delta_i|<1$ for all $i$, because all fractions lie in $(0,1)$, while the factors $1+n+\dots+n^{i-1}$ are unbounded. Hence $\delta_1=0$.
\eob

Now we use Lemma~\ref{lem:canonical} and the formulas \eqref{eq:index} and \eqref{eq:nprime}. We call a homeomorphism \emph{derived} if it is of the form $h_l$ for some homeomorphism
$h\colon J\to J'$ and some letter $l$. A derived homeomorphism maps some critical value to a critical value by Lemma~\ref{lem:canonical}(b). So we can follow the orbits of these two points.

\begin{block}{The digits of $y$ and $h(y)$}\label{blk:step}
Let $h\colon J\to J'$ be a homeomorphism, $l\in\Z/N$ and $\eta=\varepsilon(h)\,\varepsilon(h_l)\in\{1,-1\}$. Let $y\in J_l\cap\beta$ and $y'=h(y)\in\beta'$ belong to orbits of critical values of $R$ and of $R'$, respectively, and let $d$ and $d'$ be their digits. Then
\[
   D\equiv\eta\,d\pmod N,\qquad\text{where}\quad D=\begin{cases}d'&\text{if }\varepsilon(h)=1,\\ n'-d'&\text{if }\varepsilon(h)=-1.\end{cases}
\]
\end{block}
\why Let $h(J_l)=J'_a$. By Lemma~\ref{lem:canonical}(b), $h_l$ maps $R(y)$ to $R'(y')$, and it maps $v_l$ to $v'_a$ if $\varepsilon(h)=1$ and to $v'_{a+1}$ if $\varepsilon(h)=-1$. By Block~\ref{blk:stretch} for $R'$,
\[
   \ix'(R'(y'))-\ix'(v'_a)=d',\qquad \ix'(R'(y'))-\ix'(v'_{a+1})=d'-n' .
\]
So in both cases $\ix'(h_l(R(y)))-\ix'(h_l(v_l))=\varepsilon(h)D$. By \eqref{eq:index} for $h_l$ this difference is equal to $\varepsilon(h_l)\bigl(\ix(R(y))-\ix(v_l)\bigr)$, which is $\varepsilon(h_l)\,d$ by Block~\ref{blk:stretch}. We multiply by $\varepsilon(h)$.
\eob

So $D$ is the digit of $y'$, counted from the end which corresponds to the left end of the arc of $y$ (Figure~\ref{fig:digit}). We did not use that $h_l$ maps $\beta$ to $\beta'$, and this is not true in general.

\begin{block}{Solving the congruences}\label{blk:count}
Let $N=n+m=n'+m'$ with positive integers, $\eta\in\{1,-1\}$, $0\le d\le n$, $0\le D\le n'$, and $n'\equiv\eta n$, $D\equiv\eta d$ modulo $N$.
\begin{itemize}[nosep,leftmargin=2em]
\item If $\eta=1$, then $n'=n$ and $D=d$.
\item If $\eta=-1$, then $n'=m$, and $(d,D)$ is $(0,0)$ or $(n,n')$.
\end{itemize}
For given $n$ and $n'$, the number $D$ is determined by $d$ alone, without knowing $\eta$.
\end{block}
\why If $\eta=1$, all four numbers lie in $\{0,\dots,N-1\}$, so congruent means equal. If $\eta=-1$, then $n+n'\equiv0$ and $0<n+n'<2N$, so $n+n'=N$. Moreover $d+D$ is a multiple of $N$ with
$0\le d+D\le n+n'=N$, so $d+D$ is $0$ or $N$. For the last sentence: each sign by itself determines $D$ from $d$. If both signs are possible, then $n'=n$, and both give $D=d$.
\eob

\emph{Following an orbit.} Let $u$ be a derived homeomorphism. By Lemma~\ref{lem:canonical}(b), $u(v_j)=v'_{j'}$ for some $j,j'$. Put $u_1=u$ and $u_{i+1}=(u_i)_l$ with
$l=\ix(R^{i-1}(v_j))$. Then $u_i$ maps $R^{i-1}(v_j)$ to $R'^{\,i-1}(v'_{j'})$ for all $i$, by the same part of the lemma. All $u_i$ are derived. For every $i$ we can apply \eqref{eq:nprime} and Block~\ref{blk:step} to $h=u_i$ and the digits $d_i$ and $d'_i$, and then Block~\ref{blk:count}. The digits do not depend on $u$. Only the signs $\varepsilon(u_i)$ do.

\begin{block}{The sign is constant along an orbit}\label{blk:sign}
Let $u$ be a derived homeomorphism with $u(v_j)=v'_{j'}$, and let $u_1,u_2,\dots$ be the homeomorphisms defined above. Then $\varepsilon(u_{i+1})=\varepsilon(u_i)$ for all $i\ge1$.
\end{block}
\why If all derived homeomorphisms have the same sign, there is nothing to prove, since all $u_i$ are derived. Otherwise we use two homeomorphisms of different signs to compute the digits $d'_i$, which are the same for all $u$. Choose two derived homeomorphisms, $u^+$ with the sign $1$ and $u^-$ with the sign $-1$, and follow an orbit for each of them. We have $\varepsilon(u^+_1)=1$ and $\varepsilon(u^-_1)=-1$. Suppose that
$\varepsilon(u^+_i)=1$ and $\varepsilon(u^-_i)=-1$ for some~$i$. Write $D^+=d'_i$ and $D^-=n'-d'_i$ for the number $D$ of Block~\ref{blk:step} which belongs to $u^+_i$ and to $u^-_i$. By Block~\ref{blk:count} both are determined by the same $d_i$, so they are equal:
\[ d'_i=n'-d'_i=\tfrac{n'}2 . \]
(So this case can only occur for even $n'$.)
Thus $D^+=D^-=\frac{n'}2$ is neither $0$ nor $n'$, and Block~\ref{blk:count} leaves only $\eta=1$: neither sign changes at this step. By induction the two signs stay different for ever, and
$d'_i=\frac{n'}2$ for \emph{all} $i$. But a change of sign at the step $i$, for any derived homeomorphism, needs $D\in\{0,n'\}$ and hence $d'_i\in\{0,n'\}$. This contradicts $d'_i=\frac{n'}2$, so no sign ever changes.
\eob

\begin{block}{Equal exponents, and $\kappa'=\pm\kappa$}\label{blk:end}
Let $u$ be a derived homeomorphism $J\to J'$. Then $(n',m')=(n,m)$. If $\varepsilon(u)=1$, then $\kappa'=\kappa$, and if $\varepsilon(u)=-1$, then $\kappa'=1-\kappa$.
\end{block}
\why We follow an orbit as above. By Block~\ref{blk:sign}, $\eta=1$ at every step. So $n'=n$, hence $m'=N-n'=m$, and $D=d_i$ for all $i$, by Block~\ref{blk:count}. If $\varepsilon(u)=1$, this says $d'_i=d_i$ for
all $i$. If $\varepsilon(u)=-1$, it says $d'_i=n-d_i$ for all $i$. Now apply Block~\ref{blk:kappa}.
\eob

If there is a homeomorphism $h\colon J\to J'$, we apply Block~\ref{blk:end} to the derived homeomorphisms $h_l$. This gives (a).
\end{proof}

\begin{proof}[Proof of Theorem~\textup{\ref{thm:F}(b)}]
MS maps satisfy (G) by Lemma~\ref{lem:MS}. The ``if'' part is Remark~\ref{rem:kappa}. If the Julia sets are homeomorphic, then $\kappa(\mu)=\kappa(\lambda)$ or
$\kappa(\mu)=-\kappa(\lambda)=\kappa(\bar\lambda)$ by~(a), and Proposition~\ref{prop:rigidity}(c) gives $\mu^{\,n-1}=\lambda^{n-1}$ or $\mu^{\,n-1}=\bar\lambda^{\,n-1}$.
\end{proof}

For $n=m$ and homeomorphisms $\xi$ which extend to the sphere, the ``only if'' part of Theorem~\ref{thm:F}(b) also follows from the theorem of Gao, Yang and Zeng quoted in Remark~\ref{rem:classification}, in the reading described there. We use the notation $\xi$, $\eta$ of that remark. These letters are unrelated to the sign $\eta$ in the proof of Theorem~\ref{thm:F}(a) and the addresses $\xi_j$. The theorem gives
$\mu^{\,n-1}=\lambda^{n-1}$, and $\mu^{\,n-1}=\bar\lambda^{\,n-1}$ if $\xi$ extends with reversed orientation; for
quasisymmetric maps compare \cite[Theorem~1.3]{GYZ26}. To derive this from the theorem, we first note that $\eta^N=1$: the rotation $z\mapsto\eta z$ maps $J(R_\mu)$ onto itself, because $R_\mu$ and $\eta R_\mu$ both map $J(R_\mu)$ onto itself. So it permutes the free critical points of $R_\mu$ by Theorem~\ref{thm:D}(a), and these are the solutions of $c^N=\mu$, by \eqref{eq:crit} with $n=m$. Therefore, by Lemma~\ref{lem:symm}(a) with $k=1$ and $u^{n-1}=\eta$, the map $\eta R_\mu$ is conjugate by
a rotation to a map $R_{\mu'}$ with $\mu'^{\,n-1}=\mu^{\,n-1}$. The resulting conjugacy between $R_\lambda$ and $R_{\mu'}$ on
the Julia sets extends to an orientation preserving homeomorphism of the sphere. So it maps $\beta$ onto the corresponding
curve $\beta'$ of $R_{\mu'}$ (by Theorem~\ref{thm:C}(d) the only other possibility is $\tau'$, but $R_\lambda(\beta)=\beta$, whereas $R_{\mu'}(\tau')=\beta'\ne\tau'$), and it induces on $\T$ an orientation preserving homeomorphism which commutes with
$\theta\mapsto n\theta$. Such a homeomorphism is a rotation by a multiple of $\tfrac1{n-1}$: it permutes the fixed points $\tfrac j{n-1}$ of $\theta\mapsto n\theta$, and after composition with a rotation of this kind it fixes $0$. Then, for every $k$, it permutes the solutions of $n^k\theta=0$ and preserves their cyclic order. So it fixes each of them, and these solutions are dense. As the conjugacy maps critical points to critical points (Theorem~\ref{thm:D}(a)), the critical angles are shifted by a multiple of $\tfrac1{n-1}$. Hence $\kappa(\mu')=\kappa(\lambda)$ and Proposition~\ref{prop:rigidity}(c) applies. If $\xi$ reverses the orientation, we apply this to $R_{\bar\lambda}$ and to the composition of $\xi$ with complex conjugation.

For the homeomorphisms of a Julia set onto itself we need two facts on the signs. Let $R$ satisfy (G) and let $h\colon J\to J$ be a homeomorphism.
\begin{enumerate}[label=\textup{(\roman*)}]
\item If $n\ne m$, then $\varepsilon(h_l)=\varepsilon(h)$ for every letter $l$. Indeed, \eqref{eq:nprime} with $n'=n$ says $n\equiv\varepsilon(h)\varepsilon(h_l)n$ modulo $N$, and
$\varepsilon(h)\varepsilon(h_l)=-1$ would give $2n\equiv0$ and hence $n=m$, since $0<2n<2N$.
\item If $\kappa\ne\tfrac12$, then $\varepsilon(h_l)=1$ for every letter $l$. Indeed, Theorem~\ref{thm:F}(a) gives $\kappa=\varepsilon(h_l)\kappa$, and $\varepsilon(h_l)=-1$ would give $2\kappa=0$ in $\T$, hence $\kappa=\tfrac12$, since $\kappa\neq0$.
\end{enumerate}

\begin{corollary}[Homeomorphisms of the Julia set]\label{cor:homeo}
Let $R=R_{\lambda,n,m}$ satisfy \textup{(G)}, and suppose that $n\ne m$ or $\kappa\ne\tfrac12$. Then every homeomorphism of $J$ onto itself is the restriction of a rotation $\rho^k$, possibly
composed with the involution $H(z)=\lambda^{1/n}/z$ \textup{(}if $n=m$\textup{)} or with a reflection in a line through the origin \textup{(}if $\kappa=\tfrac12$\textup{)}. There are $2N$
homeomorphisms if $n=m$ or $\kappa=\tfrac12$, and $N$ otherwise.
\end{corollary}

\begin{proof}
We show that a homeomorphism is determined by the images of two neighbouring critical points. The symmetries of the list already realise every possible choice of these two images.

Let $h$ and $h'$ be homeomorphisms of $J$ onto itself. We use Lemma~\ref{lem:canonical} with $R'=R$. The \emph{signs} of $h$ are the numbers $\varepsilon(h_w)$ for all words $w$. We have $h_\emptyset=h$ and $h_{lw}=(h_l)_w$.

\begin{block}{The type of a homeomorphism}\label{blk:start}
There is exactly one pair $(r,\varepsilon)$ with $r\in\Z/N$ and $\varepsilon=\pm1$ such that $h(c_j)=c_{r+\varepsilon j}$ for all $j$. Here $\varepsilon=\varepsilon(h)$, and $h(J_l)$ is the piece which contains $c_{r+\varepsilon l}$ and $c_{r+\varepsilon(l+1)}$. We call $(r,\varepsilon)$ the \emph{type} of $h$. It is determined by $h(c_0)$ and $h(c_1)$.
\end{block}
\why By Lemma~\ref{lem:canonical}(a), $h$ maps $J_l$ to $J_{\varepsilon l+a}$ with $\varepsilon=\varepsilon(h)$ and some $a$. The point $c_j$ is the common point of $J_{j-1}$ and $J_j$, so $h(c_j)$ is the common point of their images. This is $c_{\varepsilon j+a}$ if $\varepsilon=1$, and $c_{\varepsilon j+a+1}$ if $\varepsilon=-1$. The pair is unique, because $c_r=h(c_0)$, $c_{r+\varepsilon}=h(c_1)$, and $1\ne-1$ in $\Z/N$ for $N\ge3$.
\eob

\begin{block}{The type of $h_l$}\label{blk:starthanded}
If $h$ and $h'$ have the same type and $\varepsilon(h_l)=\varepsilon(h'_l)$, then $h_l$ and $h'_l$ have the same type.
\end{block}
\why By Block~\ref{blk:start}, $h(c_l)=h'(c_l)$. We apply $R$ and get $h_l(v_l)=h'_l(v_l)$ by Lemma~\ref{lem:canonical}(b). So we know one point at which $h_l$ and $h'_l$ agree, and it is not in $\Crit$. By \eqref{eq:index} with $z=v_l$ and the equal signs, $h_l(y)$ and $h'_l(y)$ have the same index for all $y\in J\setminus\Crit$. So $h_l$ and $h'_l$ map each piece to the same piece. Hence they also agree on $\Crit$, because $c_j$ is the only common point of $J_{j-1}$ and $J_j$, and they have the same type.
\eob

\begin{block}{Type and signs determine $h$}\label{blk:decide}
If $h$ and $h'$ have the same type and the same signs, then $h=h'$.
\end{block}
\why We show by induction on $k$, for all such $h$ and $h'$ at once, that they agree on $R^{-k}(\Crit)$. For $k=0$ this is Block~\ref{blk:start}. Let $R^{k+1}(x)\in\Crit$ and $x\in J_l$. By Block~\ref{blk:starthanded}, $h_l$ and $h'_l$ have the same type, and they have the same signs, since $(h_l)_w=h_{lw}$. So $h_l(R(x))=h'_l(R(x))$, that is, $R(h(x))=R(h'(x))$. By Block~\ref{blk:start}, $h(x)$ and $h'(x)$ lie in the same piece, and $R$ is injective there. So $h(x)=h'(x)$.
The set $\bigcup_kR^{-k}(\Crit)$ is dense in $J$, because the backward orbit of every point of $J$ is dense in $J$ \cite[Section~4]{Milnor06}. As $h$ and $h'$ are continuous, they are equal.
\eob

\begin{block}{The type determines $h$}\label{blk:twopoints}
Let $n\neq m$ or $\kappa\ne\frac12$. Then $h$ is determined by its type. A type $(r,-1)$ occurs only if $n=m$ or $\kappa=\frac12$.
\end{block}
\why Let $h$ and $h'$ have the same type. Then $\varepsilon(h)=\varepsilon(h')$. If $n\ne m$, all other signs are equal to this one, by fact~(i) for the maps $h_w$. If $\kappa\neq\frac12$, all other signs are $1$, by fact~(ii). In both cases $h$ and $h'$ have the same signs, and $h=h'$ by Block~\ref{blk:decide}. If $n\ne m$ and $\kappa\ne\frac12$, then
$\varepsilon(h)=\varepsilon(h_0)=1$ by both facts.
\eob

\begin{block}{The types of the rotations and the involution}\label{blk:visible}
The rotation $\rho^k$ maps $J$ onto itself and has the type $(k,1)$. If $n=m$, then the maps $\rho^k\circ H$ map $J$ onto itself, and their types are the $N$ pairs $(r,-1)$, each of them once.
\end{block}
\why The first sentence is clear, since $\rho(c_j)=c_{j+1}$. Let $n=m$. The map $H(z)=\lambda^{1/n}/z$ exchanges the two terms of $R(z)=z^n+\lambda z^{-n}$, so $R\circ H=R$. As $z\in J$ if and only if $R(z)\in J$, we get $H(J)=J$. For $c\in\Crit$ we have $c^{2n}=\lambda$ by~\eqref{eq:crit}, so $H(c)^{2n}=\lambda^2/\lambda=\lambda$ and $H(c)\in\Crit$. Finally $H(\omega z)=\omega^{-1}H(z)$. So $H$ has a type $(r_0,-1)$, and $\rho^k\circ H$ has the type $(r_0+k,-1)$.
\eob

\begin{block}{The types of the reflections}\label{blk:reflections}
If $\kappa=\frac12$, then $J$ is invariant under $N$ reflections in lines through the origin, and their types are the $N$ pairs $(r,-1)$, each of them once.
\end{block}
\why As $N(n-1)\theta_0=\frac12$, the angle $\theta_0$ is rational. So the critical orbits are finite, and by Lemma~\ref{lem:norel} and (G), $R$ is an MS map. By Lemma~\ref{lem:symm}(c), $\kappa(\bar\lambda)=-\kappa(\lambda)=\kappa(\lambda)$, so $\bar\lambda^{\,n-1}=\lambda^{n-1}$ by Proposition~\ref{prop:rigidity}(c). By Lemma~\ref{lem:symm}(a), applied to $\bar\lambda$, there is a $u$ with $|u|=1$ such that $z\mapsto uz$ maps the mirror images of $J$ and $\Crit$ onto $J$ and $\Crit$. So $S(z)=u\bar z$ maps $J$ and $\Crit$ onto themselves, and it is a reflection in a line through the origin. As $S(\omega z)=\omega^{-1}S(z)$, it has a type $(r_0,-1)$. The maps $\rho^k\circ S$ are reflections of the same form, with the types $(r_0+k,-1)$.
\eob

Now we prove the corollary. Let $(r,\varepsilon)$ be the type of $h$. If $\varepsilon=1$, then $\rho^r$ has the same type. If $\varepsilon=-1$, then $n=m$ or $\kappa=\frac12$ by Block~\ref{blk:twopoints}, and Block~\ref{blk:visible} or Block~\ref{blk:reflections} gives a symmetry with the same type. In each case $h$ is equal to this symmetry by Block~\ref{blk:twopoints}. So the homeomorphisms correspond to the types which occur. These are
the $N$ pairs $(r,1)$ and, if $n=m$ or $\kappa=\frac12$, the $N$ pairs $(r,-1)$. The reflections of Block~\ref{blk:reflections} are the compositions of the rotations $\rho^k$ with one of them.
\end{proof}

For $\kappa=\tfrac12$ the number $n$ is even, since for odd $n$ the number $nf_1+\kappa=\tfrac{n+1}2$ would be an integer. So the only case which Corollary~\ref{cor:homeo} does not cover is
$n=m$ even and $\kappa=\tfrac12$, and there the statement is false by Example~\ref{ex:flip}, because for $\kappa=\tfrac12$ the angle $\theta_0$ is rational and the map is an MS map, and by Proposition~\ref{prop:rigidity}(c) and Lemma~\ref{lem:symm}(a) its Julia set is a rotated copy of the one treated in the example. Outside this case a homeomorphism between the Julia sets of two maps which satisfy (G) is unique up to the symmetries
listed in the corollary. In particular, if $n\ne m$ or $\kappa(\lambda)\ne\tfrac12$, then every homeomorphism between the Julia sets of two MS maps $R_{\lambda,n,m}$ and $R_{\mu,n,m}$ is the restriction of a M\"obius or anti-M\"obius transformation.
Indeed, by Theorem~\ref{thm:F}(b) and Lemma~\ref{lem:symm} there is a rotation $S$, possibly composed with complex conjugation, with $S(J(R_\lambda))=J(R_\mu)$. For a homeomorphism $h\colon J(R_\lambda)\to J(R_\mu)$ Corollary~\ref{cor:homeo} applies to $S^{-1}\circ h$. For the polygaskets the corollary says that every homeomorphism of $\mathcal P_N$ onto itself is a symmetry of the regular $N$-gon, because the maps of Theorem~\ref{thm:polygasket} have $n\ne m$ and $\kappa=\tfrac12$, so that there are $2N$ homeomorphisms, and the $2N$ symmetries of the $N$-gon map $\mathcal P_N$ onto itself. For the Sierpi\'nski gasket
this is known (see \cite[Remark~17]{BelkForrest25} and the reference given there).

The ancillary files contain computations with the procedure of Theorem~\ref{thm:E} which are independent of the proofs of Theorem~\ref{thm:F} and Corollary~\ref{cor:homeo}. They agree with both results for more than $200\,000$ pairs of symbolic models
and for more than $6000$ models, respectively.

\subsection{The exponents and the position in the sphere}\label{subsec:sphere}
We now complete the proof of Theorem~\ref{thm:D}. The ordered pair of the exponents is the first statement of Theorem~\ref{thm:F}(a). It remains to look at homeomorphisms of the sphere. Such a homeomorphism, if it maps $J$ onto $J'$, maps Fatou components onto Fatou components. So here we can argue with the contact numbers $c(E,E')$ of
Section~\ref{sec:gasket}. For $n=m$ the idea to recognise the pair $\{B,T\}$ by a maximal number of contacts is due to Gao, Yang and Zeng
\cite[Lemma~7.2]{GYZ26} (see Remark~\ref{rem:classification}).

\begin{proof}[Proof of Theorem~\textup{\ref{thm:D}(b), (c)}]
Part~(b) is contained in Theorem~\ref{thm:F}(a). For (c) we show that $\Phi$ recognises the pair $\{B,T\}$ and the components of depth one.

\begin{block}{A criterion for depth one}\label{blk:depthone}
Let $E$ be a Fatou component different from $B$ and $T$. Then $c(E,B)+c(E,T)=N$ if and only if $E$ has depth one. In this case $c(E,B)=n$ and $c(E,T)=m$.
\end{block}
\why The contacts of $E$ with $B$ and $T$ are corners of $E$ (Theorem~\ref{thm:C}(b)), and no corner of $E$ lies on both $\beta$ and $\tau$, since it would lie on the boundaries of three Fatou components. If $E$ has depth one, then $n$ of its $N$ corners lie on $\beta$ and $m$ on $\tau$ (Lemma~\ref{lem:level1}). If $E$ has larger depth, then $m\ge1$ of its corners lie on its parent, which is neither $B$ nor $T$. These are missing in the sum.
\eob

\begin{block}{The images of $B$ and $T$}\label{blk:sphere}
Let $\Phi$ be a homeomorphism of the sphere with $\Phi(J)=J'$. Then $\Phi$ maps $\{B,T\}$ onto $\{B',T'\}$, and if $n\ne m$, then $\Phi(B)=B'$ and $\Phi(T)=T'$.
\end{block}
\why By Theorem~\ref{thm:F}(a), applied to $\Phi|_J$, we have $(n',m')=(n,m)$. The map $\Phi$ maps the components of $\Chat\setminus J$ onto those of $\Chat\setminus J'$, that is, Fatou components onto Fatou components, and it preserves contact numbers. As $\{B,T\}$ is the only pair with contact number $N$, and the same holds for $\{B',T'\}$, this gives the first statement. So $\Phi$ also preserves the sum $c(E,B)+c(E,T)$, and by Block~\ref{blk:depthone} it maps components of depth one to components of depth one. Now suppose that $\Phi(B)=T'$ and $\Phi(T)=B'$, and let $U$ be a component of depth one. Then
$n=c(U,B)=c(\Phi(U),T')=m'=m$. So for $n\ne m$ this is impossible.
\eob

So (c) follows from Theorem~\ref{thm:F}(a), applied to $\Phi|_J$, and Block~\ref{blk:sphere}.
\end{proof}

\begin{corollary}[The Julia set determines the map]\label{cor:determined}
Let $R_{\lambda,n,m}$ and $R_{\mu,n',m'}$ satisfy \textup{(G)}. If the two maps have the same Julia set, then $(n,m)=(n',m')$ and
$\lambda=\mu$.
\end{corollary}

\begin{proof}
Theorem~\ref{thm:F}(a), applied to the identity, gives $(n,m)=(n',m')$. For both maps the basin $B$ is the component of the
complement of the Julia set which contains $\infty$, and $T$ is the component which contains $0$. By
Corollary~\ref{cor:G} the two maps have the same set $\partial B\cap\partial T$ of free critical points, and
\eqref{eq:crit} gives $\lambda=\tfrac nm c^N=\mu$ for any point $c$ of this set.
\end{proof}

For postcritically finite maps with $n=m$ this is contained in \cite[Corollary~1.4]{GYZ26}.

\begin{remark}[Sharpness]\label{rem:sharp}
For $n=m$ the involution $H(z)=a/z$, $a^n=\lambda$, is a homeomorphism of the sphere which preserves $J$ and exchanges $B$ and
$T$. So the second statement of Theorem~\ref{thm:D}(c) cannot be extended to equal exponents.
\end{remark}

\section{Real parameters and polygaskets}\label{sec:examples}

In this section we show how to recognise an MS map
(Lemma~\ref{lem:pcf}) and determine all real MS parameters. There is exactly one for even $n$, given
by an explicit equation, and none for odd $n$ (Proposition~\ref{prop:real}). Then we show that the real MS maps with suitable exponents are
quasisymmetrically conjugate to piecewise linear maps on the Sierpi\'nski gasket, the pentagasket, the hexagasket and all
further polygaskets built from regular $N$-gons with $N$ not divisible by $4$ (Theorem~\ref{thm:polygasket}).

\subsection{Recognising MS maps}

\begin{lemma}[A criterion]\label{lem:pcf}
Let $c$ be a free critical point of $R=R_{\lambda,n,m}$ whose forward orbit is finite and ends in a repelling cycle. Then every
free critical point is strictly preperiodic and lies in $J$, no free critical value lies in $B$ and $\beta$ is locally connected (hypothesis \eqref{eq:J}), and the following are equivalent:
\begin{enumerate}[label=\textup{(\roman*)}]
\item $R$ is an MS map; \item $c\in\beta$; \item $R(c)\in\beta$.
\end{enumerate}
\end{lemma}

\begin{proof}
We first carry the property of $c$ over to all free critical points, with the help of the rotation $z\mapsto\omega z$.

\begin{block}{All critical points end in repelling cycles}\label{blk:repelling}
Every free critical point is eventually mapped to a repelling cycle. It lies in $J$ and is strictly preperiodic.
\end{block}
\why Let $z_0,\dots,z_{q-1}$ be the given repelling cycle and $M$ the modulus of its multiplier, and let $R^k(c)=z_{k\bmod q}$ for $k\ge p$ (after
renumbering the cycle). Let $a\in\Z$. By \eqref{eq:sym}, $R^k(\omega^ac)=\omega^{an^k}R^k(c)$, so the orbit of $\omega^ac$ is
finite and ends in a cycle. Let $q'$ be the period of this cycle, $M'$ the modulus of its multiplier, and let $R^k(\omega^ac)$ lie on it
for $k\ge p'$. Differentiating \eqref{eq:sym} gives $|R'(\omega^bz)|=|R'(z)|$ for all $b$ (here $R'$ is the derivative of $R$), hence
$|R'(R^k(\omega^ac))|=|R'(z_{k\bmod q})|$ for $k\ge p$. The product of these numbers over $qq'$ consecutive values of
$k\ge\max(p,p')$ equals both $M'^{q}$ and $M^{q'}$.
So $M'>1$, and $\omega^ac$ is eventually mapped to a repelling cycle. Such a point lies in $J$. It is not
periodic, since the multiplier of a cycle containing a critical point is $0$.
\eob

\begin{block}{The three conditions}\label{blk:threeconditions}
Hypothesis \eqref{eq:J} holds, and \textup{(i)}, \textup{(ii)} and \textup{(iii)} are equivalent.
\end{block}
\why By Block~\ref{blk:repelling} all free critical points have a finite orbit and lie in $J$. The proof of Lemma~\ref{lem:MS} uses only this to show that no free critical value lies in $B$ and that $\beta$ is locally connected. These are the two conditions in \eqref{eq:J}. By Theorem~\ref{thm:A}(c), the set $\beta\cap\tau=\{c'\in\Crit:R(c')\in\beta\}$ is empty or equal to $\Crit$.
Hence (iii) implies $\Crit\subset\beta$, which gives (i) by Block~\ref{blk:repelling}. The implications (i)$\Rightarrow$(ii)$\Rightarrow$(iii) are clear, as
$R(\beta)\subset\beta$.
\eob
\end{proof}

The hypothesis of Lemma~\ref{lem:pcf} alone does not imply that $R$ is an MS map, because condition \textup{(ii)} can fail. For $R(z)=z^2-\tfrac{3}{16}z^{-2}$ the free critical points are mapped to
$\pm\tfrac{\sqrt3}{2}i$, then to $-\tfrac12$, which is a repelling fixed point with multiplier $-4$. By
Lemma~\ref{lem:pcf}, hypothesis \eqref{eq:J} holds, so $\gamma$ is injective by Theorem~\ref{thm:A}. Hence the only fixed
point of $R$ on $\beta$ is $\gamma(0)$, because $\gamma(2\theta)=\gamma(\theta)$ forces $\theta=0$, and $\gamma(0)$ is positive
(Lemma~\ref{lem:posfix} below). So $-\tfrac12\notin\beta$, the critical orbits do not lie on
$\beta$, and $R$ is not an MS map.

\subsection{Real parameters}
The best known MS map is $z^2-\tfrac{16}{27}z^{-1}$, whose Julia set is homeomorphic to the Sierpi\'nski triangle. In
\cite[Section~8]{Devaney13} its parameter is characterised as the unique negative parameter for which the critical value
of the real critical point is the positive fixed point of the map. The first example of \cite{DRS07} for $n=m=2$ has the
real parameter $\lambda=-\tfrac{3+2\sqrt2}{16}\approx-0.36428$ \cite[Section~4]{BDLMSSU06}. For even $n$ a similar description gives the only real MS parameter: it is negative, and every free critical value is the image of the positive fixed point under one of the rotations $\rho^j$. For odd $n$ there is no real MS parameter.

We call an angle $\theta$ \emph{critical} if $\gamma(\theta)\in\Crit$. Hypothesis (G) implies hypothesis~\eqref{eq:J}, and under \eqref{eq:J} the map $\gamma\colon\T\to\beta$ is a homeomorphism (Theorem~\ref{thm:A}) and $\gamma(0)$ is a fixed point of $R$ by \eqref{eq:gamma}. The following three lemmas collect what we need about the half-lines through the critical points, about complex conjugation, and about the positive axis.

\begin{lemma}[The half-line through a critical point]\label{lem:halfline}
Let $\lambda\in\mathbb C\setminus\{0\}$, $c\in\Crit$ and $t>0$. Then $R(tc)=s(t)\,R(c)$ with $s(t)=\frac1N\bigl(m\,t^n+n\,t^{-m}\bigr)$, and $s(t)>1$ for $t\ne1$.
\end{lemma}

\begin{proof}
From $c^N=\frac mn\lambda$, see \eqref{eq:crit}, we get $\lambda c^{-m}=\frac nm c^n$. So $R(tc)=\bigl(t^n+\frac nm t^{-m}\bigr)c^n$ and $R(c)=\frac Nm c^n$. The derivative $s'(t)=\frac{nm}N(t^{n-1}-t^{-m-1})$ is negative for $t<1$ and positive for $t>1$, and $s(1)=1$.
\end{proof}

\begin{lemma}[Real parameters]\label{lem:positive}
Let $\lambda$ be real.
\begin{enumerate}[label=\textup{(\alph*)}]
\item If hypothesis~\eqref{eq:J} holds, then $\overline{\gamma(\theta)}=\gamma(-\theta)$ for all $\theta\in\T$. So $\gamma(\theta)$ is real if and only if $\theta\in\{0,\frac12\}$.
\item If $\lambda>0$, or if $n$ is odd, then $R$ does not satisfy \textup{(G)}. In particular it is not an MS map.
\end{enumerate}
\end{lemma}

\begin{proof}
(a) $R$ commutes with complex conjugation. So $z\mapsto\overline{\varphi(\bar z)}$ is again a normalised coordinate on $B$, and by the uniqueness in Lemma~\ref{lem:coord}(a) it is $\varphi$. This gives the formula. Since $\gamma$ is injective, $\gamma(\theta)$ is real if and only if $-\theta=\theta$.

(b) Let $\lambda>0$ and suppose that (G) holds. There is a positive critical point $c$, and by (a) it is $\gamma(0)$ or $\gamma(\frac12)$. The first is impossible, because $\gamma(0)$ is a fixed point and a critical point on $\beta$ is not fixed (Lemma~\ref{lem:norel}). So $c=\gamma(\frac12)$ and $R(c)=\gamma(\frac n2)$. This is $\gamma(0)$ or $\gamma(\frac12)=c$, and the latter is impossible again. So $R(c)=\gamma(0)=:p$, which is a fixed point. It is positive, and $R(p)=p=R(c)$. By Lemma~\ref{lem:halfline}, the function $R$ takes the value $R(c)$ on the positive axis only at $c$. So $p=c$, and $c$ is fixed, a contradiction.
If $n$ is odd and $\lambda<0$, then $(-\lambda)^{n-1}=\lambda^{n-1}$. So by Lemma~\ref{lem:symm}(a), $R_\lambda$ satisfies (G) if and only if $R_{-\lambda}$ does. Since $-\lambda>0$, neither does. MS maps satisfy (G) by Lemma~\ref{lem:MS}.
\end{proof}

\begin{lemma}[The positive fixed point]\label{lem:posfix}
Let $\lambda<0$. Then $R$ has exactly one positive fixed point $p_+$. We have $p_+>1$, $(p_+,\infty)\subset B$ and $p_+\in\beta$. If $n$ is even and hypothesis~\eqref{eq:J} holds, then $\gamma(\frac jN)=\omega^jp_+$ for all $j\in\Z/N$, and in particular $\gamma(0)=p_+$.
\end{lemma}

\begin{proof}
Let $\lambda=-\ell$. For $x>0$ the equation $x^n-\ell x^{-m}=x$ means $x^{m+1}(x^{n-1}-1)=\ell$. The left-hand side is $\le0$ on $(0,1]$ and increases from $0$ to $\infty$ on $[1,\infty)$. This gives $p_+$. Moreover $R(x)>x$ for $x>p_+$. So the orbit of $x>p_+$ increases, and since there is no fixed point beyond $p_+$, it tends to $\infty$. The interval $(p_+,\infty)$ lies in the basin of $\infty$ and reaches $\infty$, so it lies in $B$. The point $p_+$ is fixed and hence not in $B$, but in $\overline B$.

Now let $n$ be even and assume \eqref{eq:J}. Then $p_+=\gamma(\theta)$ for some $\theta$, and by Lemma~\ref{lem:positive}(a), $\theta$ is $0$ or $\frac12$. As $p_+$ is a fixed point, $n\theta=\theta$. But $n\cdot\frac12=0\ne\frac12$ in $\T$, because $n$ is even. So $\theta=0$, and $\gamma(\frac jN)=\omega^j\gamma(0)$ by~\eqref{eq:gamma}.
\end{proof}

\begin{proposition}[Real MS maps]\label{prop:real}
Let $n\ge2$ be even and $m\ge1$, $N=n+m$. Let $y_*$ be the unique positive solution of
\begin{equation}\label{eq:ustar}
     m\,y^N=N\,y^m+n ,
\end{equation}
and put $\lambda_*=-\tfrac nm\bigl(\tfrac mN\,y_*\bigr)^{N/(n-1)}$. Then:
\begin{enumerate}[label=\textup{(\alph*)}]
\item $R=R_{\lambda_*,n,m}$ is an MS map. The free critical values are $v_j=\omega^{nj+n/2}p_+$, $j\in\Z/N$, where $p_+>1$ is the
unique positive fixed point of $R$, and $\gamma(\tfrac lN)=\omega^lp_+$ for all $l\in\Z/N$. The critical angles and the
critical points are
\[
     \theta_j=\frac{1}{2N}+\frac jN,\qquad c_j=\gamma(\theta_j)=\Bigl|\frac{m\lambda_*}n\Bigr|^{1/N}e^{i\pi(2j+1)/N}
     \qquad(j\in\Z/N).
\]
In particular $\kappa=\tfrac12$, and $c_0$ is the principal value of $(m\lambda_*/n)^{1/N}$.
\item $\lambda_*$ is the only real parameter $\lambda$ for which $R_{\lambda,n,m}$ satisfies \textup{(G)}. In particular it is
the only real parameter for which $R_{\lambda,n,m}$ is an MS map.
\end{enumerate}
For $n=2m$ one obtains
\begin{equation}\label{eq:lambdastar2}
     \lambda_*=-2\,\Bigl(\frac{2^{1/m}}3\Bigr)^{3m/(2m-1)} ,
\end{equation}
which is $-\tfrac{16}{27}$ for $(n,m)=(2,1)$ and $-\tfrac49$ for $(4,2)$, and for $n=m$
\begin{equation}\label{eq:lambdastar}
     \lambda_*=-\Bigl(\frac{1+\sqrt2}{2^{\,n}}\Bigr)^{2/(n-1)} ,
\end{equation}
which is $-\tfrac{3+2\sqrt2}{16}$ for $n=m=2$.
\end{proposition}

\begin{proof}
By Lemma~\ref{lem:positive} a real parameter with (G) is negative. We show that the critical values are then points $\omega^jp_+$, and this gives the equation \eqref{eq:ustar} with only one solution. Conversely we show that this solution gives an MS map.

\begin{block}{The critical angles}\label{blk:critangles}
Let $\lambda$ be real, and assume \textup{(G)}. Then the critical angles are $\frac1{2N}+\frac jN$, $j\in\Z/N$.
\end{block}
\why $\Crit\subset\beta$ is one orbit of $z\mapsto\omega z$ and $\gamma$ is injective, so the critical angles form a coset $\theta_0+\frac1N\Z$. As $\lambda$ is real, $\Crit$ is invariant under conjugation. So by Lemma~\ref{lem:positive}(a) this coset is invariant under $\theta\mapsto-\theta$. This means $2\theta_0\in\frac1N\Z$, so $\theta_0$ is $0$ or $\frac1{2N}$ modulo $\frac1N$. The first coset contains $0$. But $\gamma(0)$ is a fixed point, and a critical point on $\beta$ is not periodic.
\eob

\begin{block}{Critical values and the fixed point $p_+$}\label{blk:equation}
Equation \eqref{eq:ustar} has exactly one positive solution $y_*$. Let $n$ be even and $\lambda<0$, and let $p_+$ be the positive fixed point. All free critical values have the form $\omega^jp_+$ if and only if
\[ \lambda=\lambda_*:=-\tfrac nm\bigl(\tfrac mN\,y_*\bigr)^{N/(n-1)} . \]
\end{block}
\why The function $f(y)=my^N-Ny^m-n$ has $f(0)=-n$ and $f'(y)=mNy^{m-1}(y^n-1)$. So it is negative on $(0,1]$ and increases to $\infty$ on $[1,\infty)$.
Let $\lambda=-\ell$ and $b=(m\ell/n)^{1/N}$. The free critical points are $b\,e^{i\pi(2j+1)/N}$, and, as $n$ is even, their values are $\omega^{nj+n/2}x$ with $x=\frac Nmb^n>0$. They all have the form $\omega^ip_+$ if and only if $x=p_+$, that is, if $x$ is a fixed point: $x^{m+1}(x^{n-1}-1)=\ell$. Put $y=\frac Nmb^{n-1}$. Then $x=yb$, $x^{n-1}=\frac mN y^n$ and $\ell=\frac nN y\,b^{m+1}$, and the equation becomes $y^m(my^n-N)=n$. So $y=y_*$, that is, $b^{n-1}=\frac mN y_*$. Since $\ell=\frac nmb^N$, this is equivalent to $\ell=\frac nm\bigl(\frac mN y_*\bigr)^{N/(n-1)}$, that is, to $\lambda=\lambda_*$.
\eob

\begin{block}{At most one parameter}\label{blk:atmostone}
Let $\lambda$ be real, and assume \textup{(G)}. Then $n$ is even and $\lambda=\lambda_*$.
\end{block}
\why By Lemma~\ref{lem:positive}(b), $n$ is even and $\lambda<0$. By Block~\ref{blk:critangles} the critical values are $\gamma\bigl(n(\frac1{2N}+\frac jN)\bigr)=\gamma\bigl(\frac{n/2+nj}N\bigr)$. By Lemma~\ref{lem:posfix} this is $\omega^{n/2+nj}p_+$. So $\lambda=\lambda_*$ by Block~\ref{blk:equation}.
\eob

\begin{block}{$R_{\lambda_*}$ is an MS map}\label{blk:exists}
Let $\lambda<0$, let $p_+$ be the positive fixed point, and let all free critical values have the form $\omega^jp_+$. Then $R$ is an MS map. In particular $R_{\lambda_*,n,m}$ is an MS map for all even $n$ and all $m\ge1$.
\end{block}
\why Let $c\in\Crit$ and $R(c)=\omega^jp_+$. By Lemma~\ref{lem:halfline}, $R$ maps the half-line $\mathcal H=\{tc:t>1\}$ into $\omega^j(p_+,\infty)$, and this lies in $\omega^jB=B$ by Lemma~\ref{lem:posfix}. So $\mathcal H$ lies in the basin of $\infty$. It reaches $\infty$, so $\mathcal H\subset B$ and $c\in\overline B$. The orbit of $c$ stays in the finite set $\{c\}\cup\{\omega^ip_+\}$, because $R(\omega^ip_+)=\omega^{ni}p_+$. So $c\notin B$, and hence $c\in\beta$. As $c$ was arbitrary, $\Crit\subset\beta\subset J$. So by Lemma~\ref{lem:norel}, $c$ is not periodic, and its finite orbit is strictly preperiodic. The last sentence follows from Block~\ref{blk:equation}. 
\eob

\begin{block}{Critical angles and critical points}\label{blk:critpoints}
Let $n$ be even and $R=R_{\lambda_*,n,m}$, and let $p_+$ be the positive fixed point. Then $\theta_j=\frac1{2N}+\frac jN$ are the critical angles, $\kappa=\frac12$, $\gamma(\frac jN)=\omega^jp_+$, the critical values are $R(\gamma(\theta_j))=\omega^{nj+n/2}p_+$, and
\[ \gamma(\theta_j)=\bigl|\tfrac{m\lambda_*}n\bigr|^{1/N}e^{i\pi(2j+1)/N} . \]
\end{block}
\why By Block~\ref{blk:exists} and Lemma~\ref{lem:MS}, (G) holds. Everything but the last formula follows from Block~\ref{blk:critangles} and Lemma~\ref{lem:posfix}, with $\kappa=N(n-1)\theta_0=N(n-1)\frac1{2N}=\frac{n-1}2=\frac12$ in $\T$. For the last formula let $c=\gamma(\frac1{2N})$. By Lemma~\ref{lem:positive}(a), $\omega\bar c=\gamma(\frac1N-\frac1{2N})=c$, so $c=\pm|c|e^{i\pi/N}$. The sign is $+$: by Lemma~\ref{lem:positive}(a), $\operatorname{Im}\gamma$ has no zero on $(0,\frac12)$, and at $\frac1N$ it is positive, since $\gamma(\frac1N)=\omega p_+$ and $N\ge3$. The other points follow by rotation.
\eob

\begin{block}{Closed forms}\label{blk:closed}
$\lambda_*=-2\,(2^{1/m}/3)^{3m/(2m-1)}$ for $n=2m$, and $\lambda_*=-\bigl((1+\sqrt2)/2^n\bigr)^{2/(n-1)}$ for even $n=m$. For $(n,m)=(2,1)$, $(4,2)$, $(2,2)$ this is $-\frac{16}{27}$, $-\frac49$, $-\frac{3+2\sqrt2}{16}$.
\end{block}
\why For $n=2m$ the equation is $y^{3m}=3y^m+2$, that is, $(y^m-2)(y^m+1)^2=0$. So $y_*^m=2$. For $n=m$ it is $y^{2n}=2y^n+1$. So $y_*^n=1+\sqrt2$.
\eob

Part~(a) is contained in Lemma~\ref{lem:posfix} and Blocks~\ref{blk:exists} and~\ref{blk:critpoints}. Since $m\lambda_*/n$ is negative, its $N$-th root with the argument $\tfrac\pi N$ is the principal value. Part~(b) is Block~\ref{blk:atmostone}, since MS maps satisfy (G). The closed forms are Block~\ref{blk:closed}.
\end{proof}

By Lemma~\ref{lem:positive}(b), MS maps with exponents $(3,2)$, such as
(according to numerical computations) the one shown in Figure~\ref{fig:deg5}, necessarily have non-real parameters.

\begin{remark}[Real parameters in the literature]\label{rem:HXYreal}
Proposition~\ref{prop:real} is consistent with \cite[Corollary~2.3]{HXY25}, as we now explain. For even $n=m\ge4$ the parameter $\lambda_*$ of \eqref{eq:lambdastar} is a negative real number for which all free critical
points lie on $\beta$. Figure~\ref{fig:deg8} (left) shows the case $n=m=4$. In the proof of \cite[Corollary~2.3]{HXY25}, real parameters with $\Crit\subset\beta$
are excluded by the observation that such a map would have a fixed critical point. This is the case $\lambda>0$ of
Lemma~\ref{lem:positive}(b), and it is the only real case when the parameter is normalised to the fundamental domain
$0\le\arg\lambda<\tfrac{2\pi}{n-1}$ of \cite{QWY12}: under the symmetry of Lemma~\ref{lem:symm}(a), $\lambda_*$ corresponds to
the parameter $|\lambda_*|e^{i\pi/(n-1)}$ on the bisector of this domain, which is not real.
\end{remark}

\subsection{Polygaskets}\label{subsec:polygaskets}
Let $N\ge3$ be an integer which is not divisible by $4$, and let $\Pi\subset\C$ be the closed regular $N$-gon with the
vertices $\omega^i$, $i\in\Z/N$. Put
\begin{equation}\label{eq:rN}
     k=\Bigl\lfloor\frac N4\Bigr\rfloor+1,\qquad
     r_N=\frac{\sin\frac{\pi}{N}}{\sin\frac{\pi}{N}+\sin\frac{(2k-1)\pi}{N}} ,
\end{equation}
and let $f_i(z)=\omega^i+r_N(z-\omega^i)$ be the homothety with centre $\omega^i$ and ratio $r_N$. The \emph{polygasket}
$\mathcal P_N$ is the attractor of the iterated function system $\{f_i:i\in\Z/N\}$, that is, the unique non-empty compact set
with
\[
     \mathcal P_N=\bigcup_{i\in\Z/N}f_i(\mathcal P_N)
\]
(see \cite{Hutchinson81} for attractors and \cite{Strichartz99} for polygaskets). The ratio $r_N$ is the one for which the
polygons $f_i(\Pi)$ and $f_{i+1}(\Pi)$ touch in a single point (see the remark after Lemma~\ref{lem:polycode}). Thus $\mathcal P_3$ is the Sierpi\'nski gasket
($r_3=\tfrac12$), $\mathcal P_5$ is the pentagasket ($r_5=\tfrac{3-\sqrt5}2$), and $\mathcal P_6$ is the hexagasket
($r_6=\tfrac13$). If $N$ is divisible by $4$, then for the ratio at which $f_i(\Pi)$ and $f_{i+1}(\Pi)$ first meet they have
an edge in common. We do not consider this case.

We use two notions for compact sets $X,Y\subset\C$ with the Euclidean metric, as in \cite[Section~3]{ERS10}. A homeomorphism
$h\colon X\to Y$ is \emph{quasisymmetric} if there is a homeomorphism $\eta$ of $[0,\infty)$ onto itself such that
$|x-a|\le t\,|x-b|$ implies $|h(x)-h(a)|\le\eta(t)\,|h(x)-h(b)|$ for all $a,b,x\in X$ and all $t>0$. The set $X$ is of
\emph{bounded turning} if there is a constant $L$ such that any two points $z_0,z_1\in X$ are joined by a curve in $X$ of
diameter at most $L\,|z_0-z_1|$. So quasisymmetry is understood in the metric sense. An extension of $h$ to the sphere is
neither required nor claimed.

\begin{theorem}[Polygaskets]\label{thm:polygasket}
Let $N\ge3$ be an integer which is not divisible by $4$, let $k$ be as in \eqref{eq:rN}, and put
\[
      n=2k,\qquad m=N-n .
\]
Let $R=R_{\lambda_*,n,m}$ be the real MS map with these exponents \textup{(Proposition~\ref{prop:real})}. Then:
\begin{enumerate}[label=\textup{(\alph*)}]
\item There is a continuous map $q\colon\mathcal P_N\to\mathcal P_N$ whose restriction to each piece $f_i(\mathcal P_N)$ is
the similarity $z\mapsto\omega^{(n-1)i}f_i^{-1}(z)$.
\item There is a homeomorphism $h\colon J(R)\to\mathcal P_N$ with $h\circ R=q\circ h$. It maps the piece $J_j$ onto
$f_{j+1}(\mathcal P_N)$, the critical point $c_j$ to the common point of $f_j(\mathcal P_N)$ and $f_{j+1}(\mathcal P_N)$, and
the point $\gamma(\tfrac lN)=\omega^lp_+$ to the vertex $\omega^l$.
\item The homeomorphism $h$ is quasisymmetric.
\end{enumerate}
In particular the Julia set of $z^n+\lambda_*z^{-m}$ is homeomorphic to the polygasket $\mathcal P_N$.
\end{theorem}

In (b) the index is shifted because $J_j$ contains the point $\gamma(\tfrac{j+1}N)$, which $h$ maps to the vertex $\omega^{j+1}$.

\begin{figure}[t]
\centering
\includegraphics[width=0.34\textwidth]{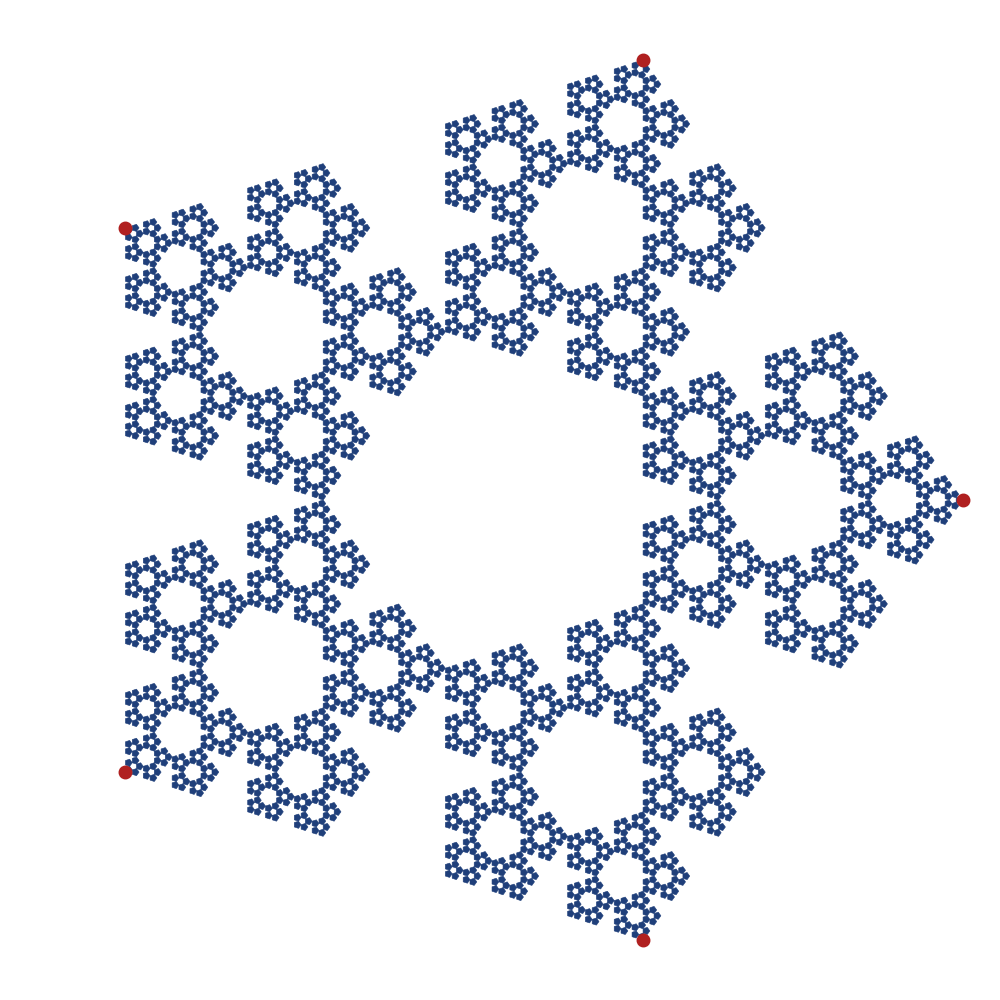}\hspace{0.08\textwidth}
\includegraphics[width=0.34\textwidth]{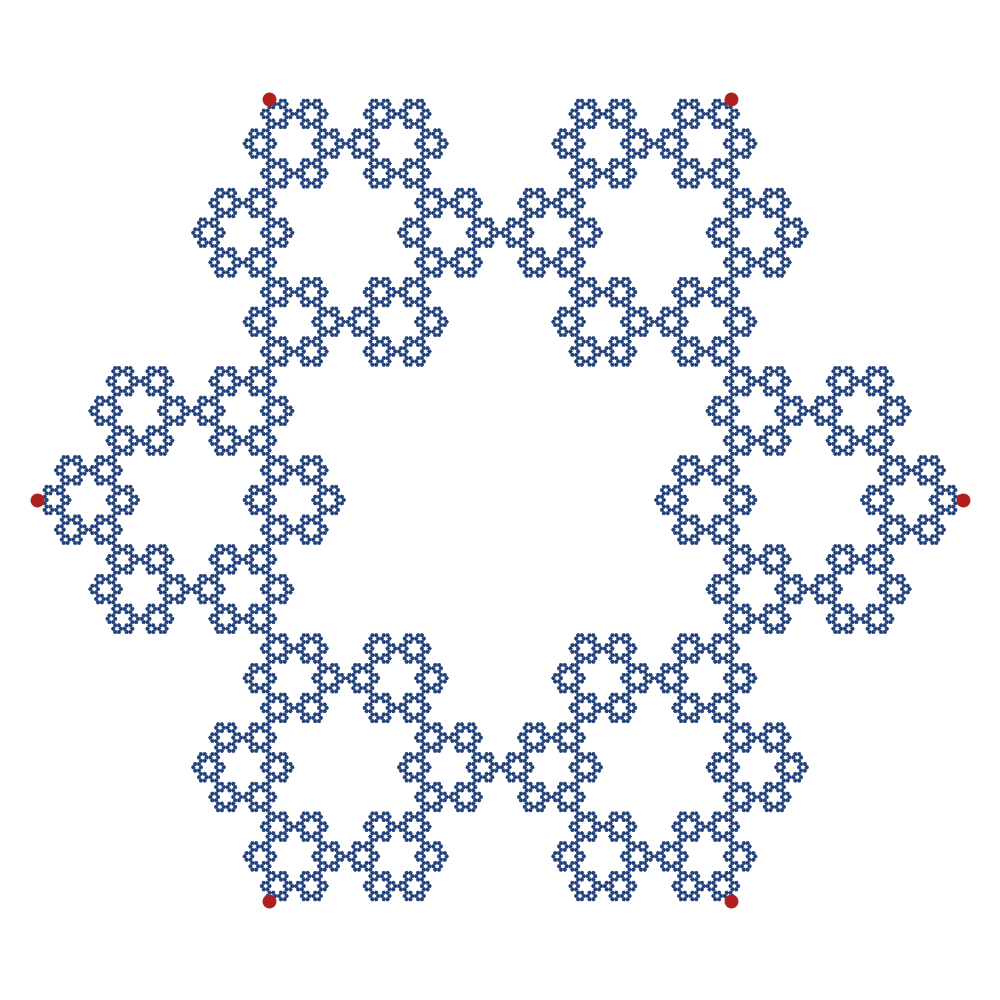}
\caption{The pentagasket $\mathcal P_5$ (left) and the hexagasket $\mathcal P_6$ (right). Shown are the unions of the
polygons $f_{i_1}\circ\dots\circ f_{i_5}(\Pi)$. By Theorem~\ref{thm:polygasket} these sets are homeomorphic to the Julia
sets of the real MS maps with exponents $(4,1)$ and $(4,2)$, which are shown in Figure~\ref{fig:deg5} (top left) and in
Figure~\ref{fig:deg8} (right). The homeomorphism maps the points $\gamma(\tfrac lN)=\omega^lp_+$ of the Julia set to the
vertices $\omega^l$ of $\Pi$, which are marked by dots.}
\label{fig:polygaskets}
\end{figure}

The first cases are
\[
\begin{array}{c|cccccccc}
N & 3 & 5 & 6 & 7 & 9 & 10 & 11 & 13\\ \hline
(n,m) & (2,1) & (4,1) & (4,2) & (4,3) & (6,3) & (6,4) & (6,5) & (8,5)\\
\lambda_* & -\frac{16}{27} & -0.63075 & -\frac49 & -0.34560 & -0.41959 & -0.35337 & -0.30567 & -0.35924
\end{array}
\]
with $\lambda_*$ rounded to five decimals. In general $\lambda_*$ is given by Proposition~\ref{prop:real}. For $N=3$, $6$
and $9$ we have $n=2m$, so that \eqref{eq:lambdastar2} applies, and $\lambda_*=-2^{8/5}3^{-9/5}$ for $N=9$. The cases
$N=3$, $5$ and $6$ are shown in Figures~\ref{fig:ushiki}, \ref{fig:deg5} and~\ref{fig:deg8}. Figure~\ref{fig:polygaskets} shows $\mathcal P_5$
and $\mathcal P_6$.

For the proof we describe the points of the polygasket by sequences of letters and find out which sequences give the same point (Lemma~\ref{lem:polycode}). For the Julia set we know this already (Lemma~\ref{lem:coding}). The two answers look
different, but a simple change of the letters transforms one into the other (Lemma~\ref{lem:twocodes}). This gives (a) and (b). For (c) we show that $\mathcal P_N$ is of bounded turning and apply Theorem~3.1 of \cite{ERS10}.

\emph{Notation.} We write $\mathcal P=\mathcal P_N$, $r=r_N$ and $Y_i=f_i(\mathcal P)$, and we put
\[ \sigma=\sin\tfrac\pi N,\qquad M=\sin\tfrac{(2k-1)\pi}N,\qquad H(z)=\operatorname{Im}(e^{-i\pi/N}z) ,\qquad\text{so that}\quad r=\frac{\sigma}{\sigma+M} . \]
Since $N$ is not divisible by $4$, we have $\tfrac N4<k<\tfrac N4+1$. So $4k-N\in\{1,2,3\}$, and $0<2k<N$. Letters are elements of $\Z/N$. As in Section~\ref{sec:model}, $\Sigma_N$ is the compact space of all sequences of letters, and $p\,s$ is a word $p$ followed by a sequence $s$. We write $\mathsf S$ for the shift, which deletes the first letter, and $l^\infty=l\,l\,l\cdots$. If $c$ is a letter, $s+c$ is the sequence with the letters $s_j+c$. In the same way $-s$ and $c-s$ are formed letter by letter.

A continuous surjection $\pi_X\colon\Sigma_N\to X$ onto a compact metric space $X$ is called a \emph{code} of $X$ with the \emph{pairs}
\[ \{\,p\,i\,s^{(i)},\ p\,(i+1)\,t^{(i)}\,\}\qquad\text{($p$ a word, $i$ a letter)} \]
if two different sequences have the same image exactly when they form such a pair. Here $s^{(i)}$ and $t^{(i)}$ are given sequences. A space is determined by its pairs up to a homeomorphism, because a continuous surjection between compact metric spaces is a quotient map.

\begin{lemma}[The code of the polygasket]\label{lem:polycode}
For $s\in\Sigma_N$ let $\pi_{\mathcal P}(s)=(1-r)\sum_{j\ge0}r^j\omega^{s_j}$.
\begin{enumerate}[label=\textup{(\alph*)}]
\item $\mathcal P$ is the set of all $\pi_{\mathcal P}(s)$, and $\pi_{\mathcal P}(s)$ depends continuously on $s$. For all letters $i$, $c$, $l$,
\[ \pi_{\mathcal P}(i\,s)=f_i(\pi_{\mathcal P}(s)),\qquad \pi_{\mathcal P}(l^\infty)=\omega^l,\qquad \pi_{\mathcal P}(s+c)=\omega^c\pi_{\mathcal P}(s),\qquad \pi_{\mathcal P}(-s)=\overline{\pi_{\mathcal P}(s)} . \]
\item Neighbouring pieces $Y_i$ and $Y_{i+1}$ have exactly one common point $x_i=f_i(\omega^{i+k})=f_{i+1}(\omega^{i+1-k})$. If $j\notin\{i-1,i,i+1\}$, then $Y_i\cap Y_j=\emptyset$.
\item The map $\pi_{\mathcal P}$ is a code of $\mathcal P$ with the pairs $\{\,p\,i\,(i+k)^\infty,\ p\,(i+1)\,(i+1-k)^\infty\,\}$.
\item There is an $\varepsilon>0$ with $|z_0-z_1|\ge\varepsilon\,\bigl(|z_0-x_i|+|z_1-x_i|\bigr)$ for all $i$, $z_0\in Y_i$ and $z_1\in Y_{i+1}$.
\end{enumerate}
\end{lemma}

\begin{proof}
The common points are found with the help of the linear function $H$. We show that $Y_0$ and $Y_1$ lie on different sides of the line $\{H=0\}$.

\begin{block}{The map $\pi_{\mathcal P}$}\label{blk:series}
Part~\textup{(a)} holds.
\end{block}
\why The series converges uniformly, so $\pi_{\mathcal P}(s)$ is continuous in $s$, and the set of all $\pi_{\mathcal P}(s)$ is compact. The four formulas follow by inspecting the series. By the first one, the compact set of all $\pi_{\mathcal P}(s)$ is the union of its images under the $f_i$. The attractor is the only non-empty compact set with this property.
\eob

\begin{block}{The largest value of $H$}\label{blk:highest}
$H(\omega^k)=M$, and $H(\omega^l)<M$ for $l\ne k$. We have $H(f_0(z))=-r\,(M-H(z))$. So $H\le0$ on $Y_0$, and $H(\pi_{\mathcal P}(s))=0$ for a sequence with $s_0=0$ only if $s=0\,k^\infty$.
\end{block}
\why $H(\omega^l)=\sin\frac{(2l-1)\pi}N=\cos\frac{(4l-2-N)\pi}{2N}$. Represent $l$ by an integer with $|4l-2-N|\le2N$. Then the cosine is the larger the smaller $|4l-2-N|$ is. For $l=k$ this number is at most $1$, because $N$ is not divisible by $4$. The numbers $4l-2-N$ are $4$ apart, so for $l\ne k$ the absolute value is at least $3$. The formula for $f_0$ is the choice of $r$: $H(f_0(z))=(1-r)H(1)+rH(z)$, $H(1)=-\sigma$ and $(1-r)\sigma=rM$. Finally $H$ is linear, so $H(\pi_{\mathcal P}(s))$ is the mean value of the numbers $H(\omega^{s_j})\le M$ with the positive weights $(1-r)r^j$. It is $M$ only if all $s_j$ are equal to $k$.
\eob

\begin{block}{The common point of $Y_0$ and $Y_1$}\label{blk:touch}
The pieces $Y_0$ and $Y_1$ have exactly one common point $x_0$. Its only sequences beginning with $0$ or $1$ are $0\,k^\infty$ and $1\,(1-k)^\infty$.
\end{block}
\why The reflection $z\mapsto\omega\bar z$ in the line $\{H=0\}$ changes $s$ into $1-s$ by Block~\ref{blk:series}. So it exchanges $Y_0$ and $Y_1$, and it changes the sign of $H$. By Block~\ref{blk:highest}, $H\le0$ on $Y_0$ and $H\ge0$ on $Y_1$. At a common point $H=0$, and hence its sequence is $0\,k^\infty$ or the reflected one. Conversely, $H(\pi_{\mathcal P}(0\,k^\infty))=0$, so the reflection fixes it and it lies in both pieces.
\eob

\begin{block}{Pieces which are not neighbours}\label{blk:contacts}
If $j\notin\{i-1,i,i+1\}$, then $Y_i\cap Y_j=\emptyset$.
\end{block}
\why First, $0\notin Y_0$. Otherwise $0=\pi_{\mathcal P}(s)=\pi_{\mathcal P}(-s)$ with $s_0=0$, and Block~\ref{blk:highest} gives $s=0\,k^\infty=-s$, so $2k=0$ in $\Z/N$. But $0<2k<N$. By Block~\ref{blk:series}, $Y_0$ is symmetric in the real axis. So it lies in both half-planes $H(z)\le0$ and $H(\bar z)\le0$, that is, in the sector $W_0=\{z\ne0:|\arg z|\le\frac\pi N\}$. Rotating, $Y_i\subset\omega^iW_0$, and these sectors are disjoint unless they are neighbours.
\eob

\begin{block}{The code of the polygasket}\label{blk:polycode}
The map $\pi_{\mathcal P}$ is a code of $\mathcal P$ with the pairs $\{\,p\,i\,(i+k)^\infty,\ p\,(i+1)\,(i+1-k)^\infty\,\}$.
\end{block}
\why Let $\pi_{\mathcal P}(s)=\pi_{\mathcal P}(t)$ and $s\ne t$. The maps $f_i$ are injective, so we may omit a common beginning $p$ and assume $s_0\ne t_0$. By Block~\ref{blk:contacts} the first letters are $i$ and $i+1$. We subtract $i$ from all letters and apply Block~\ref{blk:touch}. The converse follows from Block~\ref{blk:touch} in the same way.
\eob

\begin{block}{Distances in neighbouring pieces}\label{blk:angle}
There is an $\varepsilon>0$ with $|z_0-z_1|\ge\varepsilon\,\bigl(|z_0-x_i|+|z_1-x_i|\bigr)$ for all $i$, $z_0\in Y_i$ and $z_1\in Y_{i+1}$.
\end{block}
\why By symmetry let $i=0$. By Block~\ref{blk:highest} there is an $\varepsilon>0$ with $\varepsilon\,|\omega^l-\omega^k|\le M-H(\omega^l)$ for the finitely many vertices. Since every $w\in\mathcal P$ is a mean value of vertices with positive weights, as in Block~\ref{blk:highest}, we get $\varepsilon\,|w-\omega^k|\le M-H(w)$ for all $w\in\mathcal P$. Multiply by $r$ and put $z_0=f_0(w)$. Since $x_0=f_0(\omega^k)$ and $-H(z_0)=r\,(M-H(w))$ by Block~\ref{blk:highest}, we get $\varepsilon\,|z_0-x_0|\le-H(z_0)$. The reflection of Block~\ref{blk:touch} gives $\varepsilon\,|z_1-x_0|\le H(z_1)$. Add the two inequalities and use $H(z_1)-H(z_0)\le|z_1-z_0|$.
\eob

Part~(a) is Block~\ref{blk:series}, (c) is Block~\ref{blk:polycode}, and (d) is Block~\ref{blk:angle}. The first statement of (b) follows from Block~\ref{blk:touch} by rotation, and the second one is Block~\ref{blk:contacts}.
\end{proof}

In the proof we have seen that $H$, as a real linear function, takes its maximum $M$ on the polygon $\Pi$ only at $\omega^k$, and that $H(f_0(z))=-r(M-H(z))$. So $H\le0$ on $f_0(\Pi)$, with equality only at $f_0(\omega^k)$. The reflection $z\mapsto\omega\bar z$ in the line $\{H=0\}$ maps $f_0(\Pi)$ onto $f_1(\Pi)$. So the polygons $f_0(\Pi)$ and $f_1(\Pi)$ have exactly one common point, as was said after \eqref{eq:rN}.

For the next two lemmas let $N\ge3$ be arbitrary. For a letter $l$ and an integer $n$ let
\[ \langle l\rangle=(l,\ nl,\ n^2l,\ n^3l,\ \dots) . \]

\begin{lemma}[The code of the Julia set]\label{lem:juliacode}
Let $R=R_{\lambda,n,m}$ be an MS map with $n+m=N$ all of whose free critical values have the form $\omega^l\gamma(0)$ with $l\in\Z/N$. Then we can choose $\theta_0\in(0,\frac1N)$, and $n\theta_0=\frac aN$ with an integer $0<a<n$. The Julia set $J$ has a code $\pi_J$ with the pairs
\[ \{\,p\,i\,\langle ni+a\rangle,\ p\,(i+1)\,\langle ni+a\rangle\,\}\qquad\text{($p$ a word, $i\in\Z/N$)} . \]
It satisfies $R\circ\pi_J=\pi_J\circ\mathsf S$, $\ \pi_J(\langle l\rangle)=\gamma(\frac lN)$ and $\pi_J(i\,\langle ni+a\rangle)=c_i$ for all letters $l$ and $i$, and the piece $J_{i-1}$ is the set of all $\pi_J(s)$ with $s_0=i$.
\end{lemma}

\begin{proof}
No critical angle lies in $\frac1N\Z$: the set $\Crit$ is invariant under rotation, it contains no periodic points (Lemma~\ref{lem:norel}), and $\gamma(0)$ is fixed. So we can choose $\theta_0\in(0,\frac1N)$. The critical value $\gamma(n\theta_0)$ has the form $\omega^l\gamma(0)=\gamma(\frac lN)$, and $\gamma$ is injective (Theorem~\ref{thm:A}). So $n\theta_0=\frac aN$ with an integer $a$, and $0<a<n$.

We put $\pi_J(s)=\pi(s-1)$ with the map $\pi$ of Lemma~\ref{lem:coding}, that is, we give the piece $J_{i-1}$ the letter $i$. The angles $\frac{n^jl}N$ are not critical, so $\gamma(\frac lN)$ has only one sequence. The angle $\frac lN$ lies in $(\theta_{l-1},\theta_l)$, so its first letter is $l$. Multiplication by $n$ gives $\frac{nl}N$. So $\gamma(\frac lN)$ has the sequence $\langle l\rangle$. The critical point $c_i$ is the common point of $J_{i-1}$ and $J_i$, which have the letters $i$ and $i+1$, and its image is $\gamma(n\theta_i)=\gamma(\frac{ni+a}N)$. So the pairs in Lemma~\ref{lem:coding}(c) are the ones stated here, and $i\,\langle ni+a\rangle$ is one of the two sequences of $c_i$. The statements on $R\circ\pi_J$ and on the piece $J_{i-1}$ follow from Lemma~\ref{lem:coding}(a).
\end{proof}

\begin{lemma}[Two codes of the same space]\label{lem:twocodes}
Let $n$ be an integer, and let $\mathsf u\colon\Sigma_N\to\Sigma_N$ be the map which replaces each letter $s_j$ of a sequence $s$ by $s_j-(n-1)(s_0+\dots+s_{j-1})$.
\begin{enumerate}[label=\textup{(\alph*)}]
\item $\mathsf u$ is a homeomorphism, and $\mathsf S(\mathsf us)=\mathsf u(\mathsf Ss)-(n-1)s_0$. For all letters $l$, $i$ and $a$,
\[ \mathsf u(\langle l\rangle)=l^\infty,\qquad \mathsf u(i\,\langle ni+a\rangle)=i\,(i+a)^\infty,\qquad \mathsf u\bigl((i+1)\,\langle ni+a\rangle\bigr)=(i+1)\,(i+1-(n-a))^\infty . \]
\item Let $R$, $n$ and $a$ be as in Lemma~\textup{\ref{lem:juliacode}}, let $\pi_J\colon\Sigma_N\to J$ be the code of that lemma, and let $\pi_Y\colon\Sigma_N\to Y$ be a code with the pairs $\{\,p\,i\,(i+a)^\infty,\ p\,(i+1)\,(i+1-(n-a))^\infty\,\}$. Then $h(\pi_J(s))=\pi_Y(\mathsf us)$ defines a homeomorphism $h\colon J\to Y$.
\end{enumerate}
\end{lemma}

\begin{proof}
(a) The letters of $s$ can be found from those of $\mathsf us$ one after the other. So $\mathsf u$ is bijective, and it is continuous. The formula for $\mathsf S(\mathsf us)$ is the definition: compared with $\mathsf u(\mathsf Ss)$, the number $(n-1)s_0$ is subtracted from every letter. In $\langle l\rangle$ the letter with index $j$ is $n^jl$, and $n^jl-(n-1)(1+n+\dots+n^{j-1})l=l$. The other two formulas follow by applying the formula for $\mathsf S(\mathsf us)$ to $s=i\,\langle ni+a\rangle$ and $s=(i+1)\,\langle ni+a\rangle$, because $ni+a-(n-1)i=i+a$ and $ni+a-(n-1)(i+1)=i+1+a-n$.

(b) We must show that $\mathsf u$ maps the pairs of $\pi_J$ onto the pairs of $\pi_Y$. For an empty word $p$ this is contained in (a). By the formula for $\mathsf S(\mathsf us)$, a word $p$ in front of $s$ has the following effect: $\mathsf u(p\,s)=\mathsf u(p)\,(\mathsf us-c)$, where $\mathsf u(p)$ is defined by the same rule and $c$ is $n-1$ times the sum of the letters of $p$. Subtracting $c$ from all letters changes a pair of $\pi_Y$ into a pair of $\pi_Y$, with $i-c$ in place of $i$. So $\mathsf u$ maps pairs to pairs. All of them occur: for the pair of $\pi_Y$ with the word $p'$ and the letter $i'$ take the word $p$ with $\mathsf u(p)=p'$ and $i=i'+c$.
\end{proof}

\begin{proof}[Proof of Theorem~\textup{\ref{thm:polygasket}}]
Now $N$ is again not divisible by $4$, and $n=2k$. The conjugacy $h$ is given by Lemma~\ref{lem:twocodes}. For its quasisymmetry we use that neighbouring pieces of $\mathcal P$ meet at a positive angle, which is expressed by Lemma~\ref{lem:polycode}(d).

\begin{block}{The map $q$}\label{blk:mapq}
The similarities $q_i(z)=\omega^{(n-1)i}f_i^{-1}(z)$ on the pieces $Y_i$ fit together to a continuous map $q\colon\mathcal P\to\mathcal P$. For any other integer in place of $n=2k$ this is true only if it is congruent to $2k$ modulo $N$. In letters, $q(\pi_{\mathcal P}(s))=\pi_{\mathcal P}(\mathsf Ss+(n-1)s_0)$.
\end{block}
\why We must compare $q_i$ and $q_{i+1}$ at $x_i$. They have the values $\omega^{(n-1)i+i+k}=\omega^{ni+k}$ and $\omega^{(n-1)(i+1)+i+1-k}=\omega^{ni+n-k}$. These agree if and only if $n\equiv2k$. The formula follows from Lemma~\ref{lem:polycode}(a): $f_{s_0}^{-1}(\pi_{\mathcal P}(s))=\pi_{\mathcal P}(\mathsf Ss)$, and multiplication by $\omega^c$ adds $c$ to all letters.
\eob

\begin{block}{The conjugacy}\label{blk:conj}
Let $R=R_{\lambda_*,n,m}$ be the real MS map. Then $h(\pi_J(s))=\pi_{\mathcal P}(\mathsf us)$ defines a homeomorphism $h\colon J(R)\to\mathcal P$ with $h\circ R=q\circ h$. It maps $J_j$ onto $Y_{j+1}$, $c_j$ to $x_j$, and $\omega^lp_+=\gamma(\frac lN)$ to the vertex $\omega^l$.
\end{block}
\why By Proposition~\ref{prop:real} the free critical values have the form $\omega^l\gamma(0)$, and $\theta_0=\frac1{2N}$. So Lemma~\ref{lem:juliacode} applies with $a=\frac n2=k$, and $n-a=k$. By Lemma~\ref{lem:polycode}(c), $\pi_{\mathcal P}$ is a code $\pi_Y$ as in Lemma~\ref{lem:twocodes}(b) with $Y=\mathcal P$, and $h$ is a homeomorphism. By Block~\ref{blk:mapq} and Lemma~\ref{lem:twocodes}(a), $q(\pi_{\mathcal P}(\mathsf us))=\pi_{\mathcal P}(\mathsf S(\mathsf us)+(n-1)s_0)=\pi_{\mathcal P}(\mathsf u(\mathsf Ss))$. So $q(h(\pi_J(s)))=h(\pi_J(\mathsf Ss))=h(R(\pi_J(s)))$. The first letter of $\mathsf us$ is that of $s$, and this gives the pieces. Finally $c_j$ has the sequence $j\,\langle nj+k\rangle$, which becomes $j\,(j+k)^\infty$, the sequence of $x_j$, and $\langle l\rangle$ becomes $l^\infty$, the sequence of $\omega^l$.
\eob

\begin{block}{Curves to a vertex}\label{blk:curves}
There is a constant $C$ such that every point $z\in\mathcal P$ is joined to every vertex $\omega^l$ by a curve in $\mathcal P$ of diameter at most $C\,|z-\omega^l|$.
\end{block}
\why $\mathcal P$ is arcwise connected, because it is homeomorphic to $J$, and $J$ is a locally connected continuum, so it is arcwise connected \cite[Section~17]{Milnor06}. Its diameter is at most $2$. By Lemma~\ref{lem:polycode}(c) the vertex $\omega^l$ has only the sequence $l^\infty$, since no constant sequence occurs in a pair (because $0<k<N$). So it lies in no piece $Y_j$ with $j\ne l$. Let $d>0$ be the smallest distance of a vertex $\omega^l$ to a piece $Y_j$ with $j\ne l$. Let $z=\pi_{\mathcal P}(s)\ne\omega^l$, and let $t$ be the number of letters $l$ at the beginning of $s$. Then $z=f_l^t(y)$ with a point $y$ in some $Y_j$, $j\ne l$. A curve in $\mathcal P$ from $y$ to $\omega^l$ has diameter at most $2\le\frac2d|y-\omega^l|$. Apply the similarity $f_l^t$, which fixes $\omega^l$ and maps $\mathcal P$ into itself.
\eob

\begin{block}{Bounded turning}\label{blk:turning}
There is a constant $L$ such that any two points $z_0,z_1\in\mathcal P$ are joined by a curve in $\mathcal P$ of diameter at most $L\,|z_0-z_1|$.
\end{block}
\why Let $z_0\ne z_1$, and choose any sequences with $z_0=\pi_{\mathcal P}(s)$ and $z_1=\pi_{\mathcal P}(t)$. A common beginning of $s$ and $t$ corresponds to a similarity which maps $\mathcal P$ into itself, so we may omit it and assume $s_0\ne t_0$. If the two pieces are neighbours, $Y_i$ and $Y_{i+1}$, we join both points to $x_i$ inside their pieces. By Block~\ref{blk:curves}, applied to the preimages under $f_i$ and $f_{i+1}$, and by Lemma~\ref{lem:polycode}(d), the diameter is at most $C\,(|z_0-x_i|+|z_1-x_i|)\le\frac C\varepsilon|z_0-z_1|$. If they are not neighbours, their distance is at least some $d'>0$, the same for the finitely many pairs of such pieces (Lemma~\ref{lem:polycode}(b)), and any curve in $\mathcal P$ has diameter at most $2$.
\eob

\begin{block}{Quasisymmetry}\label{blk:qs}
The homeomorphism $h$ of Block~\ref{blk:conj} is quasisymmetric.
\end{block}
\why This is \cite[Theorem~3.1]{ERS10}, applied to the similarities $\tilde f_i(z)=f_i(\omega^{-(n-1)i}z)$, which satisfy $q(\tilde f_i(z))=z$ on $\mathcal P$ and have the same ratio. We check its hypotheses. $\mathcal P$ is the attractor of the $\tilde f_i$, since $\tilde f_i(\mathcal P)=Y_i$ by the rotation formula in Lemma~\ref{lem:polycode}(a). The points which lie in two pieces are the finitely many points $x_i$ (Lemma~\ref{lem:polycode}(b)). $\mathcal P$ is connected and of bounded turning (Block~\ref{blk:turning}). The homeomorphism $h$ conjugates $R$ to $q$ (Block~\ref{blk:conj}), and $R$ has no parabolic cycles, because it is postcritically finite.
\eob

Part~(a) is Block~\ref{blk:mapq} for $n=2k$, (b) is Block~\ref{blk:conj}, and (c) is Block~\ref{blk:qs}.
\end{proof}

For $N=3$ the conjugacy is due to Kameyama \cite[Section~2, Example~1, and Corollary~3.4]{Kameyama00}; its quasisymmetry is
deduced in \cite[Section~4]{ERS10} from \cite[Theorem~3.1]{ERS10}. Thus the Julia set of $z^2-\tfrac{16}{27}z^{-1}$ and the Sierpi\'nski gasket, with their Euclidean metrics, are
quasisymmetrically equivalent; \cite[Question~25]{BelkForrest25} asks whether this is the case. For $N=6$, \cite[Section~4]{ERS10}
describes a quasisymmetric conjugacy between the map $z^4+\tfrac49e^{\pi i/3}z^{-2}$ and a piecewise linear map on the hexagasket. By Lemma~\ref{lem:symm}(a) the Julia set of this map is a rotated copy of the Julia set of $z^4-\tfrac49z^{-2}$.
For general $N$, Silvestri \cite[Conjecture~2]{Silvestri26} conjectured that self-similar sets of this kind, generated by
$N$ similarities which have a common real ratio and whose fixed points are the vertices of a regular $N$-gon, carry piecewise linear
maps which are quasisymmetrically conjugate to Misiurewicz maps in the families $R_{\lambda,n,m}$ with $n+m=N$. For $N$ not
divisible by $4$ the conjectured exponents are those of Theorem~\ref{thm:polygasket}, and the parameter is conjectured to be real. For $N$ divisible by $4$ the conjectured exponents are $(\tfrac N2+1,\tfrac N2-1)$. The pairs $(n,m)$ and the
numerical values of the parameters in the table after Theorem~\ref{thm:polygasket} agree with those listed for $N\le13$ in
\cite[Table~1]{Silvestri26}, where, among these, the cases $N=3$ and $N=6$ are described as proved and the others as
guessed.
Theorem~\ref{thm:polygasket} confirms the conjecture for the polygaskets, that is, for all $N$ not divisible by $4$ and the
ratio $r_N$, and Proposition~\ref{prop:real} characterises the parameter. We do not treat other ratios or the case
$4\mid N$. For the latter compare Problem~\ref{prob:qs}(b).

The polygaskets belong to a larger class of fractals, the $N$-gaskets of Boyle, Cekala, Ferrone, Rifkin and Teplyaev
\cite{BCFRT07}. For positive integers $N_1,N_2,N_3$ with $N_1+N_2+N_3=N$, an $(N_1,N_2,N_3)$-gasket is a compact metric space
$F$ which is the union of $N$ pieces $F_i=\psi_i(F)$, $i\in\Z/N$, where the maps $\psi_i\colon F\to F_i$ are contracting homeomorphisms (with a Lipschitz constant less than $1$) with fixed points $y_i$, such that $F_i$ and $F_{i+1}$ have exactly the point
$\psi_i(y_{i+N_3})=\psi_{i+1}(y_{i+1-N_2})$ in common, no other two pieces meet, and $y_i$ lies in no piece other than $F_i$.
For all positive integers $N_1,N_2,N_3$ such a space exists, and it is determined by $(N_1,N_2,N_3)$ up to a
homeomorphism \cite[Section~1]{BCFRT07}. The uniqueness is also part of the following lemma.

\begin{lemma}[The code of an $N$-gasket]\label{lem:gasketcode}
Every $(N_1,N_2,N_3)$-gasket has a code with the pairs
\begin{equation}\label{eq:Ngasket}
    \{\,p\,i\,(i+N_3)^\infty,\ p\,(i+1)\,(i+1-N_2)^\infty\,\}\qquad\text{\textup{(}$p$ a word, $i\in\Z/N$\textup{)}.}
\end{equation}
So it is determined by $(N_1,N_2,N_3)$ up to a homeomorphism. The polygasket is an $(N-2k,k,k)$-gasket.
\end{lemma}

\begin{proof}
Let $\pi_F(s)$ be the only point in all sets $\psi_{s_0}\circ\dots\circ\psi_{s_j}(F)$. The diameters of these sets tend to $0$, so $\pi_F$ is continuous and surjective, and $\pi_F(i\,s)=\psi_i(\pi_F(s))$. The point $y_i$ lies in no other piece than $\psi_i(F)$, and it is fixed by $\psi_i$. So its only sequence is $i^\infty$. Let $\pi_F(s)=\pi_F(t)$, $s\ne t$. As the maps $\psi_i$ are injective, we may assume that the first letters are different. Then they are $i$ and $i+1$ for some $i$. The formula for the common point of these pieces gives the rest of $s$ and $t$, and it also shows that the two sequences of a pair have the same image. For the polygasket take $\psi_i=f_i$ and $y_i=\omega^i$. By Lemma~\ref{lem:polycode}(c) no constant sequence occurs in a pair, so $\omega^i$ has only the sequence $i^\infty$ and lies in $Y_i$ only. The other conditions are Lemma~\ref{lem:polycode}(b).
\end{proof}

For instance the pentagasket is a $(1,2,2)$-gasket and the hexagasket is a $(2,2,2)$-gasket.

\begin{proposition}[$N$-gaskets]\label{prop:Ngasket}
Let $R$ be an MS map all of whose free critical values have the form $\omega^l\gamma(0)$ with $l\in\Z/N$. Equivalently,
$n\theta_0=\tfrac aN$ with an integer $0<a<n$ when $\theta_0$ is chosen in the interval $(0,\tfrac1N)$. Then $J(R)$ is
homeomorphic to the $(m,n-a,a)$-gasket. In particular, for even $n$ the Julia set of the real MS map $R_{\lambda_*,n,m}$ is
homeomorphic to the $(m,\tfrac n2,\tfrac n2)$-gasket.
\end{proposition}

\begin{proof}
If all free critical values have the form $\omega^l\gamma(0)$, then $n\theta_0=\tfrac aN$ with $0<a<n$ by Lemma~\ref{lem:juliacode}. Conversely, if $n\theta_0=\tfrac aN$, then the critical values are $\gamma(n\theta_j)=\gamma(\tfrac{nj+a}N)=\omega^{nj+a}\gamma(0)$ by \eqref{eq:angles} and \eqref{eq:gamma}. By Lemma~\ref{lem:gasketcode} the $(m,n-a,a)$-gasket has a code with
the pairs in Lemma~\ref{lem:twocodes}(b). So $J(R)$ is homeomorphic to it. For the real MS map Proposition~\ref{prop:real} gives $\theta_0=\tfrac1{2N}$, so $a=\tfrac n2$.
\end{proof}

\begin{remark}[Exponents and gaskets]\label{rem:polygasket}
(1) The proof of Theorem~\ref{thm:polygasket} shows how the rule for the exponents arises. The polygons $f_i(\Pi)$ and
$f_{i+1}(\Pi)$ touch in the point which is the image of the $k$-th vertex after $\omega^i$ under $f_i$ and the image of the
$k$-th vertex before $\omega^{i+1}$ under $f_{i+1}$. If $n$ is replaced by another integer in the definition of the maps
$q_i$, then $q_i$ and $q_{i+1}$ agree at this point if and only if $n\equiv2k\bmod N$, as the proof shows.

(2) By Proposition~\ref{prop:Ngasket}, the real MS maps realise exactly the $N$-gaskets with $N_2=N_3$. By
Theorem~\ref{thm:D}(b) and Theorem~\ref{thm:polygasket}, such a gasket is homeomorphic to a polygasket if and only if $N$ is
not divisible by $4$ and $N_2=N_3=\lfloor\tfrac N4\rfloor+1$ (compare \cite[proof of Corollary~5.4]{BCFRT07}). For example,
the Julia sets of the real MS maps with exponents $(2,3)$ and $(4,1)$, shown on the left of Figure~\ref{fig:deg5}, are
homeomorphic to the $(3,1,1)$-gasket and to the pentagasket, respectively. They are not homeomorphic to each other, by Theorem~\ref{thm:D}(a).

(3) We do not know which MS maps with $n\theta_0\in\tfrac1N\Z$ exist besides the real ones (see
Problem~\ref{prob:vertex}). An $(N_1,N_2,N_3)$-gasket is also an $(N_1,N_3,N_2)$-gasket, as one sees by numbering its pieces in the opposite direction. This is in
accordance with the fact that complex conjugation of the parameter replaces $a$ by $n-a$.
\end{remark}

\subsection{Pictures, and parameters which are not real}\label{subsec:pictures}
\begin{figure}[t]
\centering
\includegraphics[width=0.44\textwidth]{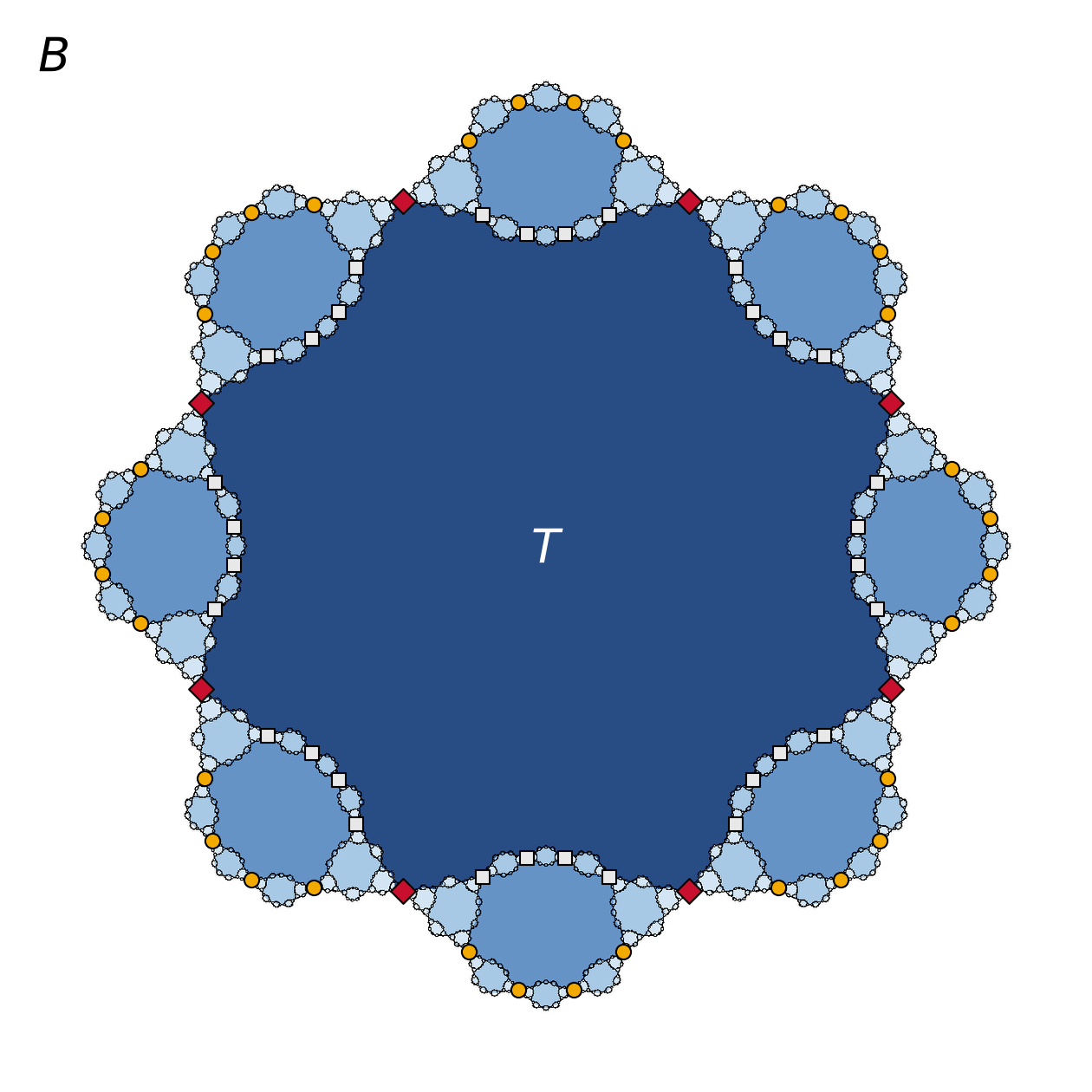}\hfill
\includegraphics[width=0.44\textwidth]{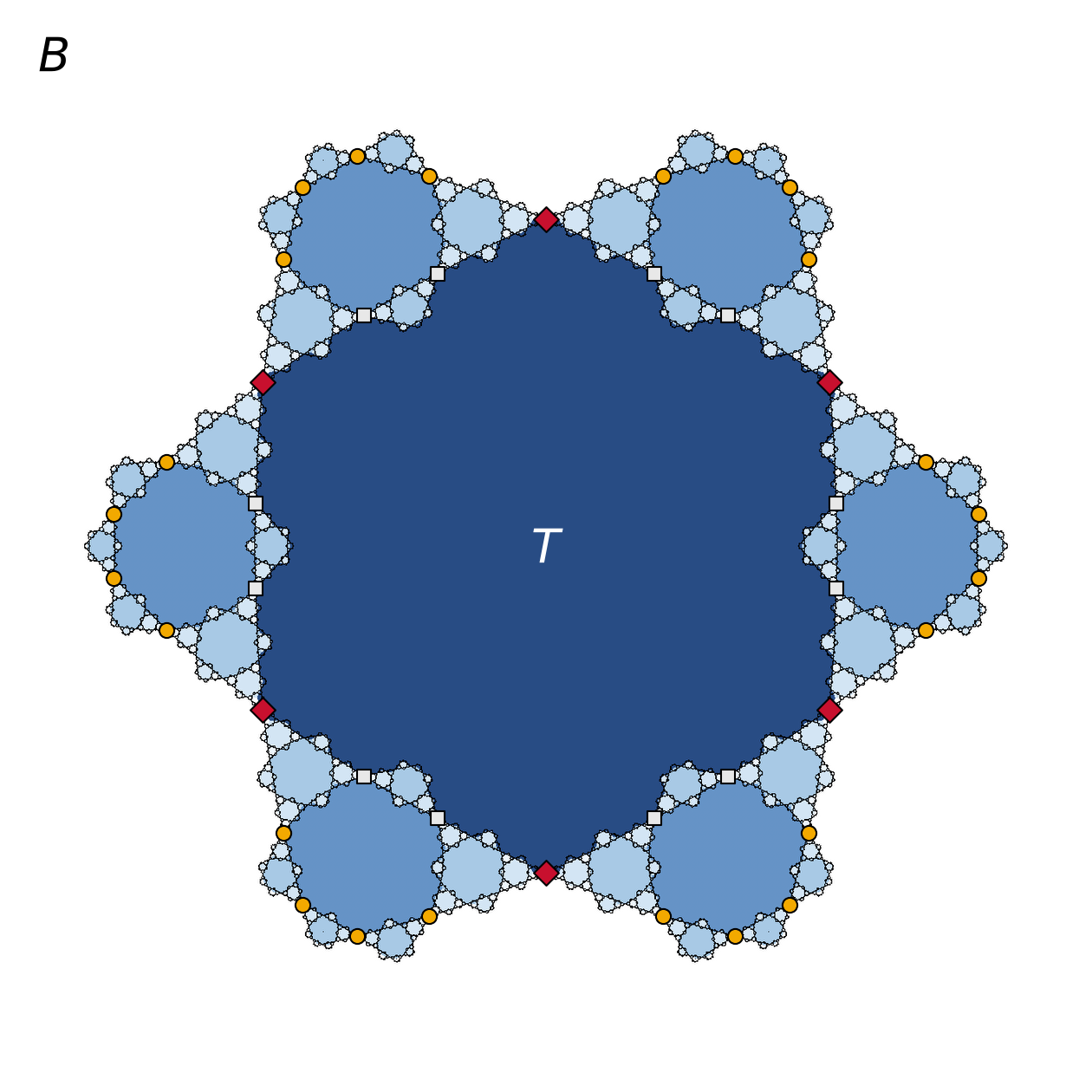}
\caption{The real MS maps with $(n,m)=(4,4)$, $\lambda\approx-0.28342$ (left), and with $(n,m)=(4,2)$,
$\lambda=-\tfrac49$ (right). On the left each octagon of depth one has four corners on $\beta$ and four corners on the trap
door. The Julia set on the right is homeomorphic to the hexagasket. Each hexagon of depth one has four corners on $\beta$
and two on the trap door.}
\label{fig:deg8}
\end{figure}

Figures~\ref{fig:deg5}, \ref{fig:ushiki}, \ref{fig:F} and~\ref{fig:deg8} show Julia sets of real MS maps and of maps with non-real parameters which, according to numerical computations (see below), are MS maps as well. The basin $B$ is white, the trap
door $T$ is dark, and the Fatou components of depth $1,2,3,\dots$ are drawn in successively lighter shades. Diamonds mark
the free critical points, that is, the corners of $T$. Discs mark the corners of the components $U_j$ of depth one which
lie on $\beta$, and squares mark those which lie on $\tau$. In every picture one sees $n$ discs and $m$ squares on each
$U_j$, in accordance with Theorem~\ref{thm:B}. By the same theorem every $U_w$ of greater depth has $m$ corners on its parent and $n$ corners on other components.

Six of the maps in these figures have real parameters and are covered by Proposition~\ref{prop:real}: they have
$\theta_0=\tfrac1{2N}$ and $\kappa=\tfrac12$, so that only the exponents distinguish them. The other
parameters are not real. Such parameters are found numerically: a free critical point $c$ determines the parameter by
\eqref{eq:crit}, $\lambda=\tfrac nmc^N$, and a critical orbit of preperiod $p$ and period $q$ corresponds to a zero of
$c\mapsto R^{p+q}(c)-R^p(c)$. If such a point $c$ lies in $\beta$, then $R$ is an MS map (see the remark after Definition~\ref{def:MS}). So it remains to show that $c\in\beta$. For the maps with non-real parameters in the
figures we checked this only numerically, by following an external ray which seems to land at $c$. The parameters which are not real serve as
illustrations: no theorem depends on them.

The ancillary files contain the programs with which the figures were drawn, an implementation of the procedure of Theorem~\ref{thm:E} in
exact rational arithmetic, and the programs and the output for the computations mentioned in Sections~\ref{sec:model} and~\ref{sec:problems}.

\section{Open problems}\label{sec:problems}

The main open questions are which gaskets occur, whether $\beta$ is locally connected whenever it contains the free critical points, and what can be said about the metric geometry of the Julia sets.

\subsection*{Homeomorphisms of the Julia set}
By Corollary~\ref{cor:homeo}, the Julia sets of the maps with $n=m$ and $\kappa=\tfrac12$ are the only ones which have homeomorphisms onto themselves other than the obvious symmetries. The value
$\kappa=\tfrac12$ occurs only for even $n$, and then exactly for the parameters $\lambda$ with $\lambda^{n-1}=\lambda_*^{\,n-1}$, whose Julia sets are rotated copies of the Julia set of the real
MS map (Propositions~\ref{prop:real} and~\ref{prop:rigidity}). For $n=m$ this Julia set has uncountably many homeomorphisms onto itself (Example~\ref{ex:flip}).

\begin{problem}\label{prob:homeogroup}
Describe the group of homeomorphisms of the Julia set of the real MS map with $n=m$.
\end{problem}

\subsection*{Which gaskets occur?}

\begin{problem}\label{prob:realisation}
Let $n\ne m$ or $n=m=2$. Which admissible data $(n,m,\theta_0)$ are realised by an MS map $R_{\lambda,n,m}$?
\end{problem}

Admissibility (Remark~\ref{rem:kappa}) is necessary by Lemma~\ref{lem:norel}, and we do not know of any other obstruction.
For $n=m\ge3$ the answer is known: every rational parameter angle which is not periodic under multiplication by $n$ gives a postcritically finite parameter
with $\Crit\subset\beta$ on the boundary of the unbounded hyperbolic component of the parameter plane
\cite[Theorems~1.1 and~1.3 and Remark~6.3]{QRWY15}. For $n\ne m$ the existence of MS maps in every family is stated in
\cite[Section~5]{DRS07}, but we do not know of a description of the angles which occur. In this paper the only MS maps whose existence is proved are the real maps of Proposition~\ref{prop:real} and their rotated copies, with even $n$ and $\kappa=\tfrac12$. All other examples in this paper, in particular those with odd $n$, rest on numerical computations (Section~\ref{subsec:pictures}). Since an MS map is postcritically finite, Thurston's characterisation
of rational maps \cite{DH93} applies in principle. A special case leads to the $N$-gaskets of
Section~\ref{subsec:polygaskets}.

\begin{problem}[$N$-gaskets]\label{prob:vertex}
Let $n\ge2$, $m\ge1$ and $0<a<n$. Is there an MS map $R_{\lambda,n,m}$ which has the critical angle
$\theta_0=\tfrac a{nN}$?
\end{problem}

By Proposition~\ref{prop:Ngasket} the Julia set of such a map is homeomorphic to the $(m,n-a,a)$-gasket. So a positive answer for all $a$
would show that every $N$-gasket of \cite{BCFRT07} is homeomorphic to the Julia set of a rational map. Such a map has
$\kappa=-\tfrac an$, so it is unique up to the symmetries of Lemma~\ref{lem:symm}(a), by
Proposition~\ref{prop:rigidity}(c). For even $n$ and $a=\tfrac n2$ it is the real map of Proposition~\ref{prop:real}. In
general there are explicit candidates. Let $p=\gamma(0)$, which is a fixed point of $R$, and $x=p^{\,n-1}$. Then
$\lambda=p^{\,m+1}(1-x)$, and since the free critical values are $\tfrac Nmc^n$ with $c^N=\tfrac{m\lambda}n$, they have the
form $\omega^lp$ if and only if
\begin{equation}\label{eq:vertex}
     x^m(1-x)^n=\frac{m^mn^n}{N^N} .
\end{equation}
The solution $x=\tfrac mN$ is a double one and belongs to a parameter for which $p$ is a critical point. So there are $N-2$
further solutions, counted with multiplicity. For even $n$ and real $x>1$, equation \eqref{eq:vertex} is \eqref{eq:ustar}
with $x=\tfrac mNy^n$. Conversely, let $x\ne\tfrac mN$ be a solution of \eqref{eq:vertex}, let $p^{\,n-1}=x$ and
$\lambda=p^{\,m+1}(1-x)$. Then $p$ is a fixed point of $R_{\lambda,n,m}$ with multiplier $Nx-m$, all free critical values
have the form $\omega^lp$, and by Lemma~\ref{lem:pcf} the map is an MS map if and only if $p$ is repelling and lies on
$\beta$. For $(n,m)=(3,1)$ the solutions are $x=\tfrac14(5\pm i\sqrt2)$, which gives
$\lambda=-\tfrac3{16}\mp\tfrac{3\sqrt2}8\,i$. This is the parameter listed for $N=4$ in \cite[Table~1]{Silvestri26}.
Numerical experiments with external rays for fifteen pairs of exponents (see the ancillary files) suggest that exactly $n-1$
of the $N-2$ solutions give MS maps, one for each $a\in\{1,\dots,n-1\}$.

\subsection*{Beyond postcritically finite maps}
Theorems~\ref{thm:A}--\ref{thm:D} and~\ref{thm:F}(a) are proved under hypothesis~(G). For $n=m\ge3$ this hypothesis is well understood: $\beta$ is a Jordan curve
whenever $J$ is not a Cantor set \cite[Theorem~1.1]{QWY12}, so that (G) holds exactly for the parameters on the boundary of
the unbounded hyperbolic component without a parabolic cycle on $\beta$ \cite[Theorem~1.3]{QRWY15}. For all parameters on
this boundary, $J$ is a generalized Sierpi\'nski gasket in the axiomatic sense
\cite[Theorem~1.1]{HXY25}.

\begin{problem}\label{prob:lc}
Let $n\ne m$ or $n=m=2$, and suppose that the free critical points of $R_{\lambda,n,m}$ lie on $\beta$. Is $\beta$ locally
connected? Is $J$ locally connected?
\end{problem}

If both answers are yes, then $J$ is a generalized Sierpi\'nski gasket in the axiomatic sense, by
Theorem~\ref{thm:C}. So for the parameters with $\Crit\subset\beta$ the guess of \cite{HXY25} that $J$ is a generalized Sierpi\'nski gasket also for $n\ne m$ (Remark~\ref{rem:Cknown}) is reduced to a question of local
connectivity.

\subsection*{Geometry and analysis on the gaskets}
The gaskets of this paper have been studied from several other points of view: Dirichlet forms and diffusions
\cite{CHQSS21}, removability \cite{Ntalampekos20}, and quasisymmetric rigidity \cite{GYZ26}.
Theorems~\ref{thm:A}--\ref{thm:C} provide the topological input for all exponents $n\ge2$, $m\ge1$.

If $n\ne m$ or $\kappa\ne\tfrac12$, every homeomorphism between the Julia sets of two MS maps with the same exponents is the restriction of a M\"obius or anti-M\"obius transformation (Section~\ref{subsec:classification}), and hence quasisymmetric. For $n=m$ and quasisymmetric maps which extend
to the sphere this also follows from \cite[Theorem~1.5]{GYZ26}, after composing with complex conjugation if necessary. The case which remains is $n=m$ even and $\kappa=\tfrac12$. These Julia sets are rotated copies of the one in Example~\ref{ex:flip}.

\begin{problem}\label{prob:qs}
\textup{(a)} Let $n=m$ be even, and let $R$ be the real MS map. Which homeomorphisms of $J$ onto itself are quasisymmetric with
respect to the Euclidean metric on $J$? In particular, are the homeomorphisms of Example~\ref{ex:flip}, which do not extend to the sphere, quasisymmetric? We expect that they are even bi-Lipschitz: the reflection $\iota$ is bi-Lipschitz
on $J$, and near $c_j$ and $c_{j+1}$ the piece $J_j$ should be separated from the rest of $J$ by angular domains contained in $B$
and in $T$, because $B$ contains an angular domain with vertex at the fixed point $\gamma(0)$, whose multiplier is real. We have
not worked out the details.

\textup{(b)} Which Julia sets of MS maps are quasisymmetrically equivalent to self-similar sets? By
Theorem~\ref{thm:polygasket} this holds for the real MS maps with $n=2\lfloor N/4\rfloor+2$ when $N$ is not divisible
by~$4$. All real MS maps have Julia sets homeomorphic to $N$-gaskets with $N_2=N_3$ (Proposition~\ref{prop:Ngasket}). For
$N$ divisible by $4$ see \cite[Conjecture~2 and Table~1]{Silvestri26}.
\end{problem}

\appendix
\section{Formal verification in Lean}\label{sec:lean}
No proof in this paper depends on this appendix, and a reader who does not use Lean can skip it. It records which statements have been checked by a computer, and in which form.

The numbered theorems, propositions, lemmas, corollaries and examples of this paper have been proved in the proof assistant Lean~4 with the library Mathlib, without \texttt{sorry} and without axioms other than those named below. For each of them Table~\ref{tab:lean} names the Lean theorems. Their statements, together with the definitions which they use, express the statement of the paper; where the form differs, the table says so. That a statement in Lean means the same as a statement in this paper cannot be checked by Lean. It was compared by separate runs of an AI system.
The code uses Lean 4.33.0 and Mathlib v4.33.0; it is available at \url{https://github.com/drsiegmund/gasket-julia-sets-lean}.
An automated check of 4782 declarations of the project shows that they use no axioms other than the three standard axioms \texttt{propext}, \texttt{Classical.choice} and \texttt{Quot.sound}.

The paper as a whole is not formalised: most of the remarks, the problems, the pictures, the numerical computations and a few sentences in the blocks are only in the text (see below).

In Lean, $J$ is defined as the boundary of the basin of $\infty$. The theorem \texttt{julia\_eq} says that this is the Julia set, that is, the complement of the set on which the iterates of $R$ form a normal family, for all $\lambda\ne0$, $n\ge2$, $m\ge1$. For all maps with~(G) it is also proved that the basin of $\infty$ is the complement of $J$. So the components of the basin are all the Fatou components.

\subsection*{The theorems from the literature}
The proofs use the following eight results from the literature, which are not in Mathlib. They have been proved in Lean as part of this project, some of them only for the maps to which they are applied. In general form (T4), (T6), (T7) and (T8) are not proved in Lean.
\begin{itemize}[leftmargin=2.6em]
\item[(T1)] B\"ottcher's theorem for a superattracting fixed point, with the statement on the domain to which the inverse of the B\"ottcher map extends \cite[Section~9]{Milnor06}. It is proved for a rational map $P/Q$ with coprime monic polynomials $P$, $Q$ and $\deg P\ge\deg Q+2$, for the fixed point $\infty$; a M\"obius change of the coordinate brings every other case into this form.
\item[(T2)] The Schoenflies theorem: a homeomorphism of a Jordan curve in the sphere onto the unit circle extends to a homeomorphism of the sphere. It is taken from a library, see below, and transferred from the plane to the sphere.
\item[(T3)] Carath\'eodory's theorem on the continuous extension of a conformal map of the disc onto a bounded domain with locally connected boundary \cite[Theorem~2.1]{Pommerenke92}.
\item[(T4)] Ma\~n\'e's theorem, the part on the diameters of the components of preimages \cite[Theorem~II]{Mane93}. It is proved for maps as in (T1) all of whose critical orbits are finite. The paper uses it only for MS maps.
\item[(T5)] A postcritically finite rational map with a superattracting fixed point has no indifferent cycles; all its cycles are repelling or superattracting (see \cite[Theorems~10.15 and~11.17]{Milnor06} and the proof of Lemma~\ref{lem:MS}). It is proved in the normal form of (T1).
\item[(T6)] The uniqueness part of Thurston's theorem \cite[Theorem~1]{DH93}. Proved is only the case which is used for Proposition~\ref{prop:rigidity}: two MS maps with the same exponents and a common critical angle are conjugate by a linear map $z\mapsto\zeta z$ with $\zeta^{n-1}=1$. The proof does not use Teichm\"uller spaces. The conjugacy of Proposition~\ref{prop:rigidity}(a) is conformal outside $J$; it is shown that $J$ has area zero and is removable for this conjugacy.
\item[(T7)] The theorem of Ero\u{g}lu, Rohde and Solomyak on quasisymmetric conjugacies \cite[Theorem~3.1]{ERS10}. Proved is only the case which is used for Theorem~\ref{thm:polygasket}(c): for an MS map and $N\ge3$ not divisible by $4$, every homeomorphism of $J$ onto the polygasket which conjugates $R$ to $q$ is quasisymmetric.
\item[(T8)] Sullivan's theorem with the classification of the periodic Fatou components \cite[Section~16, Section~8, Theorems~10.15 and~11.17, Lemma~15.7]{Milnor06}. Proved is only what is used: for maps with~(G) the basin of $\infty$ is the complement of $J$. That there are no wandering domains is taken from a library, see below; periodic components outside the basin are excluded directly, and the classification is not proved.
\end{itemize}
\begin{sloppypar}
Two libraries by other authors are used besides Mathlib, both under the Apache License~2.0: \texttt{schoenflies-lean} (\url{https://github.com/alonamaloh/schoenflies-lean}) for (T2), and \texttt{no-wandering-domains} by Will (Ziang) Li (\url{https://github.com/will1491/no-wandering-domains}) for (T8); the second one uses the libraries RMT4 and Carleson.
\end{sloppypar}

In most files of the code these eight results are written as hypotheses of the theorems which use them, so that one can see where each of them is needed. The proofs are put in at the end: \texttt{Full.foo} is the theorem \texttt{foo} without these hypotheses. A name without \texttt{Full} in the table belongs to a theorem which has none of them as a hypothesis.

The theorems on MS maps are not empty statements: that $R_{\lambda_*,n,m}$ is an MS map for all even $n\ge2$ and all $m\ge1$ is proved in Lean (\texttt{isMS\_lamstar}).

Some proofs in Lean differ from those in this paper. Besides (T6), (T7) and (T8) an example is the local connectivity of $\beta$ for MS maps: it is deduced from (T4) and not from the theorem on subhyperbolic maps used for Lemma~\ref{lem:MS}.

\subsection*{The numbered statements}

Table~\ref{tab:lean} lists all numbered theorems, propositions, lemmas, corollaries and examples. The remarks and problems are not listed, and most of them are not formalised. An exception is the remark after the proof of Corollary~\ref{cor:homeo}, which is listed with that corollary.

{\small
\begin{longtable}{@{}p{0.16\textwidth}p{0.405\textwidth}>{\raggedright\arraybackslash}p{0.365\textwidth}@{}}
\caption{The statements of this paper in Lean.}\label{tab:lean}\\
\toprule statement & Lean theorems & remarks\\ \midrule
\endfirsthead
\toprule statement & Lean theorems & remarks\\ \midrule
\endhead
\bottomrule
\endfoot
Lemma~\ref{lem:coord} & \mbox{\texttt{Full.lemma\_2\_1}}\newline \mbox{\texttt{normalised\_unique}} & As stated; the uniqueness uses only the normalisation at $\infty$. In Lean the inverse maps are used, in the coordinate $1/z$.\\\tabsep
Lemma~\ref{lem:ext} & \mbox{\texttt{lemma\_2\_3}} & More general than the lemma: $\psi$ is a homeomorphism onto the open set $V$ and $Q$ a continuous map of the sphere with finite fibres; that a rational map of degree at least one has these properties is not stated separately.\\\tabsep
Lemma~\ref{lem:rays} & \mbox{\texttt{Full.lemma\_2\_4}}\newline \mbox{\texttt{DiscCoord.gam\_cont}}\newline \mbox{\texttt{DiscCoord.range\_gam}}\newline \mbox{\texttt{TwoCoords.range\_del}}\newline \mbox{\texttt{DiscCoord.R\_gam}}\newline \mbox{\texttt{DiscCoord.rot\_gam}} & As stated; the formulas for $\delta$ are the fields \mbox{\texttt{conj}} and \mbox{\texttt{rot}} of \mbox{\texttt{TwoCoords}}.\\\tabsep
Lemma~\ref{lem:MS} & \mbox{\texttt{Full.lemma\_2\_7}} & All statements. The proof differs from the one in the paper: local connectivity of $\beta$ is deduced from (T4).\\\tabsep
Lemma~\ref{lem:norel} & \mbox{\texttt{lemma\_2\_8}} & The last sentence of the lemma is a direct consequence and is not stated separately.\\\tabsep
Lemma~\ref{lem:rot} & \mbox{\texttt{no\_rot}} & Stated for $0<k<N$, for curves with the properties of $\gamma$, $\delta$ in Lemma~\ref{lem:rays}, which are proved.\\\tabsep
Lemma~\ref{lem:unlinked} & \mbox{\texttt{Full.DiscCoord.not\_linked}}\newline \mbox{\texttt{Sectors.input}} & For $\gamma$ the first theorem; for $\delta$ the field \mbox{\texttt{rays}} of the second.\\\tabsep
Lemma~\ref{lem:close} & \mbox{\texttt{coland\_close}} & For curves with the properties of $\gamma$, $\delta$ in Lemmas~\ref{lem:rays} and~\ref{lem:unlinked}, which are proved.\\\tabsep
Theorem~\ref{thm:A} & \mbox{\texttt{Full.theoremA\_full}}\newline \mbox{\texttt{Full.theoremA\_G}}\newline \mbox{\texttt{Full.theoremA\_MS}} & \mbox{\texttt{theoremA\_full}} has the hypothesis of the theorem and contains (a), (b), (c). The other two theorems are the case of critical points on $\beta$.\\\tabsep
Corollary~\ref{cor:G} & \mbox{\texttt{Full.theoremA\_G}}\newline \mbox{\texttt{Full.theoremA\_MS}}\newline \mbox{\texttt{Full.theoremC\_G}}\newline \mbox{\texttt{Full.theoremC\_MS}} & As stated.\\\tabsep
Lemma~\ref{lem:arcs} & \mbox{\texttt{Full.sectionFour\_G}}\newline \mbox{\texttt{Full.sectionFour\_MS}} & Fields \mbox{\texttt{arc\_a}}, \mbox{\texttt{arc\_e}}, \mbox{\texttt{arc\_bij}} of \mbox{\texttt{SectionFour}}, for every choice of the angle $\theta_0$ of a free critical point.\\\tabsep
Proposition~\ref{prop:sectors} & \mbox{\texttt{Full.sectionFour\_G}}\newline \mbox{\texttt{Full.sectionFour\_MS}} & (a), (c), (d) are the fields \mbox{\texttt{pre\_}} and \mbox{\texttt{sector\_}} of \mbox{\texttt{SectionFour}}, (b) the fields \mbox{\texttt{cell\_}} and \mbox{\texttt{cells}} for words of length one.\\\tabsep
Lemma~\ref{lem:level1} & \mbox{\texttt{AngleData.count\_\ensuremath{\beta}}}\newline \mbox{\texttt{AngleData.count\_\ensuremath{\tau}}}\newline \mbox{\texttt{GasketSystem.corners\_interior}} & Stated for the combinatorial data of the map, which exist by \mbox{\texttt{Full.model\_G}} and \mbox{\texttt{Full.model\_MS}}.\\\tabsep
Lemma~\ref{lem:pieces} & \mbox{\texttt{Full.sectionFour\_G}}\newline \mbox{\texttt{Full.sectionFour\_MS}} & In \mbox{\texttt{SectionFour}}: (a), (b) are the fields \mbox{\texttt{cell\_}}, \mbox{\texttt{hole\_}}, \mbox{\texttt{cells}}, \mbox{\texttt{preimage}}; (c) is \mbox{\texttt{corners}}; (d) is \mbox{\texttt{child\_}}; (e) is \mbox{\texttt{level\_}}.\\\tabsep
Lemma~\ref{lem:samelevel} & \mbox{\texttt{Full.sectionFour\_G}}\newline \mbox{\texttt{Full.sectionFour\_MS}} & Field \mbox{\texttt{same\_level}} of \mbox{\texttt{SectionFour}}.\\\tabsep
Theorem~\ref{thm:B} & \mbox{\texttt{Full.theoremB\_G}}\newline \mbox{\texttt{Full.theoremB\_MS}}\newline \mbox{\texttt{Input.theoremB}}\newline \mbox{\texttt{Full.Sectors.components}} & The first two theorems are about the actual curves; the third names the edge $e_w$ and the arc $a_w$. $A$ is given as the boundary of a component of the basin with $A\subset\tau^k$, that is as $\partial U_w$.\\\tabsep
Lemma~\ref{lem:fatou} & \mbox{\texttt{Full.fatou\_G}}\newline \mbox{\texttt{Full.theoremC\_full\_G}}\newline \mbox{\texttt{Full.theoremC\_full\_MS}}\newline \mbox{\texttt{Full.Sectors.basin\_compl}}\newline \mbox{\texttt{julia\_connected}} & All statements; the first one in the form that the basin is the complement of $J$. The components, their numbering, that they are Jordan domains, and the two formulas for $J$ are the fields \mbox{\texttt{fatou}}, \mbox{\texttt{fatou\_inj}}, \mbox{\texttt{jordan}}, \mbox{\texttt{julia}}, \mbox{\texttt{nested}} of \mbox{\texttt{StructureC}}.\\\tabsep
Theorem~\ref{thm:C} & \mbox{\texttt{Full.theoremC\_full\_G}}\newline \mbox{\texttt{Full.theoremC\_full\_MS}} & All parts and the final paragraph: \mbox{\texttt{StructureC}} contains (a) to (e), \mbox{\texttt{FinalC}} the final paragraph with the smallest constant $M=n+m$. The two definitions of a generalized gasket are \mbox{\texttt{IsDRSGasket}} and \mbox{\texttt{IsHXYGasket}}, conditions (C4) and (C5) of the first one in the strongest reading.\\\tabsep
Proposition~\ref{prop:shrink} & \mbox{\texttt{Full.Sectors.smallP}}\newline \mbox{\texttt{Full.Sectors.shrink}}\newline \mbox{\texttt{julia\_dense}} & \mbox{\texttt{Full.Sectors.smallP}} says that for every $\varepsilon>0$ there is a level on which all cells are small; as the cells are nested, this gives the statement on diameters.\\\tabsep
Lemma~\ref{lem:sep} & \mbox{\texttt{Full.lemma\_6\_1}} & As stated.\\\tabsep
Proposition~\ref{prop:cut} & \mbox{\texttt{Full.prop\_6\_2\_G}}\newline \mbox{\texttt{Full.prop\_6\_2\_MS}} & All statements; \mbox{\texttt{CutSetsJ}} lists (a), (b), (c).\\\tabsep
Lemma~\ref{lem:JminusCrit} & \mbox{\texttt{Model.lemma\_6\_4}}\newline \mbox{\texttt{Full.model\_G}}\newline \mbox{\texttt{Full.model\_MS}} & As stated, for a structure \mbox{\texttt{Model}} which the maps have by the last two theorems.\\\tabsep
Lemma~\ref{lem:canonical} & \mbox{\texttt{BlocksPieces.lemma\_6\_5\_block1}}\newline \mbox{\texttt{BlocksMore.lemma\_6\_5\_block2}}\newline \mbox{\texttt{Blocks.induced}}\newline \mbox{\texttt{BlocksMore.lemma\_6\_5\_block4}}\newline \mbox{\texttt{Model.lemma\_6\_5}}\newline \mbox{\texttt{Full.model\_G}}\newline \mbox{\texttt{Full.model\_MS}} & (a) is given by the first two theorems and (b) by the third one. (c) is \mbox{\texttt{Model.lemma\_6\_5}}, with \mbox{\texttt{lemma\_6\_5\_block4}} for $h_{wl}=(h_w)_l$. Stated for a system of pieces, which the maps have by the last two theorems. The formulas \eqref{eq:shift}, \eqref{eq:index} and \eqref{eq:nprime} are \mbox{\texttt{BlocksPieces.index\_shift}}, \mbox{\texttt{Blocks.index\_diff}} and \mbox{\texttt{Blocks.exponent\_congruence}}.\\\tabsep
Theorem~\ref{thm:D} & \mbox{\texttt{Full.theoremD\_G}}\newline \mbox{\texttt{Full.theoremD\_a\_G}}\newline \mbox{\texttt{Full.theoremD\_b\_G}}\newline \mbox{\texttt{Full.theoremD\_c\_G}}\newline \mbox{\texttt{Full.theoremD\_MS}}\newline \mbox{\texttt{Full.theoremD\_c\_MS}} & \mbox{\texttt{Full.theoremD\_G}} contains (a) and (b) for any two maps with (G), also if neither of them is an MS map; (b) is deduced from Theorem~\ref{thm:F}(a).\\\tabsep
Example~\ref{ex:flip} & \mbox{\texttt{example\_6\_6\_piece}}\newline \mbox{\texttt{lamstar\_eq\_lamA}}\newline \mbox{\texttt{Full.example\_6\_6\_lamstar}}\newline \mbox{\texttt{Full.example\_6\_6\_MS}}\newline \mbox{\texttt{flipData}} & All statements. The first theorem is about the homeomorphism for a single piece $J_j$, the second one says that it applies to $\lambda_*$; the next two give the uncountably many homeomorphisms which do not extend to the sphere.\\\tabsep
Lemma~\ref{lem:coding} & \mbox{\texttt{BlocksAddr.lemma\_7\_1\_block1}}\newline \mbox{\texttt{pi\_continuous}}\newline \mbox{\texttt{pi\_surjective}}\newline \mbox{\texttt{pi\_scons}}\newline \mbox{\texttt{R\_pi}}\newline \mbox{\texttt{pi\_eq\_iff}}\newline \mbox{\texttt{GasketSystem.addr\_unique}}\newline \mbox{\texttt{GasketSystem.addr\_two}}\newline \mbox{\texttt{GasketSystem.app\_ne}}\newline \mbox{\texttt{AngleData.itinerary}}\newline \mbox{\texttt{Full.model\_MS}} & (a)--(d), (b)--(d) for the addresses of a point. The last sentence of (a) is the first theorem. Stated for a system of pieces, which MS maps have by \mbox{\texttt{Full.model\_MS}}.\\\tabsep
Example~\ref{ex:ushikicode} & \mbox{\texttt{Full.example\_7\_2}} & The map is an MS map, the critical angles, the itineraries and the identifications.\\\tabsep
Theorem~\ref{thm:E} & \mbox{\texttt{Full.theoremE\_at}}\newline \mbox{\texttt{Full.theoremE\_full}}\newline \mbox{\texttt{Full.theoremE\_MS}}\newline \mbox{\texttt{Full.critical\_angle\_rational}} & (a) and (b), for every choice of the critical angles. Also that the critical angles are rational.\\\tabsep
Lemma~\ref{lem:symm} & \mbox{\texttt{BlocksRigid.turn\_parameter}}\newline \mbox{\texttt{BlocksRigid.turn\_parameter\_iff}}\newline \mbox{\texttt{BlocksRigid.angles\_turn}}\newline \mbox{\texttt{BlocksRigid.kappa\_symm}}\newline \mbox{\texttt{BlocksRigid.mirrored}}\newline \mbox{\texttt{crit\_mirror}} & (a) is \mbox{\texttt{turn\_parameter}} and \mbox{\texttt{turn\_parameter\_iff}}. (b) is \mbox{\texttt{angles\_turn}}, with the equality of the numbers $\kappa$ in \mbox{\texttt{kappa\_symm}}. (c) is \mbox{\texttt{kappa\_symm}}, \mbox{\texttt{mirrored}} and \mbox{\texttt{crit\_mirror}}.\\\tabsep
Proposition~\ref{prop:rigidity} & \mbox{\texttt{Full.rigidity\_a}}\newline \mbox{\texttt{Full.rigidity\_a\_conformal}}\newline \mbox{\texttt{Full.rigidity\_b}}\newline \mbox{\texttt{Full.rigidity\_c\_iff}}\newline \mbox{\texttt{Full.exists\_kap}}\newline \mbox{\texttt{Full.IsKap.unique}} & (a), (b), (c). The critical angles are taken with respect to the normalised coordinate $\varphi$, as in Lemma~\ref{lem:coord}. In (a), that the homeomorphism preserves the orientation is not a separate clause; it is conformal on the Fatou set.\\\tabsep
Theorem~\ref{thm:F} & \mbox{\texttt{Full.classification\_G}}\newline \mbox{\texttt{theoremF\_a\_blocks}}\newline \mbox{\texttt{Full.BlocksMore.kappa\_sign\_julia}}\newline \mbox{\texttt{Full.exists\_kappa\_G}}\newline \mbox{\texttt{Full.theoremF\_b}}\newline \mbox{\texttt{classification\_if}} & (a) and (b). The second sentence of (a), on $\varepsilon(h_l)$, is the third theorem. The blocks of the proof of (a) are in \mbox{\texttt{Blocks}}, the steps of their reasons in \mbox{\texttt{BlocksReasons}}. The ``if'' part of (b) holds for all $\lambda,\mu\ne0$.\\\tabsep
Corollary~\ref{cor:homeo} & \mbox{\texttt{Full.corollary\_7\_6\_generic}}\newline \mbox{\texttt{Full.corollary\_7\_6\_half}}\newline \mbox{\texttt{Full.exists\_kappa\_G}}\newline \mbox{\texttt{Full.homeo\_moebius}} & All homeomorphisms, their existence and their number. \mbox{\texttt{Full.homeo\_moebius}} is the remark after the proof: homeomorphisms between the Julia sets of two MS maps with the same exponents are, if $n\ne m$ or $\kappa\ne\frac12$, restrictions of M\"obius or anti-M\"obius transformations.\\\tabsep
Corollary~\ref{cor:determined} & \mbox{\texttt{Full.corollary\_7\_7\_G}}\newline \mbox{\texttt{Full.corollary\_7\_7\_MS}} & As stated.\\\tabsep
Lemma~\ref{lem:pcf} & \mbox{\texttt{Full.lemma\_8\_1}} & As stated; repelling means that the multiplier of the cycle has modulus greater than one.\\\tabsep
Lemma~\ref{lem:halfline} & \mbox{\texttt{BlocksReal.halfline}} & As stated.\\\tabsep
Lemma~\ref{lem:positive} & \mbox{\texttt{Full.BlocksReal.mirror\_symmetry}}\newline \mbox{\texttt{Full.BlocksReal.excluded}}\newline \mbox{\texttt{Full.lemma\_8\_3\_a}}\newline \mbox{\texttt{Full.lemma\_2\_4}}\newline \mbox{\texttt{Full.lemma\_8\_3\_b\_G}} & (a) is \mbox{\texttt{mirror\_symmetry}}, for the normalised coordinate $\varphi$ with its continuous extension, which exists by \mbox{\texttt{Full.lemma\_2\_4}}. \mbox{\texttt{Full.lemma\_8\_3\_a}} is the symmetry of $\varphi$ in $B$. (b) as stated, for $\lambda\ne0$.\\\tabsep
Lemma~\ref{lem:posfix} & \mbox{\texttt{BlocksReal.posfix}}\newline \mbox{\texttt{Full.BlocksReal.rayzero}} & The first theorem is the statement on the fixed point, the second one the statement for even $n$.\\\tabsep
Proposition~\ref{prop:real} & \mbox{\texttt{Full.prop\_8\_5\_a}}\newline \mbox{\texttt{isMS\_lamstar}}\newline \mbox{\texttt{Full.real\_unique}}\newline \mbox{\texttt{Full.real\_MS\_iff}}\newline \mbox{\texttt{all\_critical\_values\_iff}}\newline \mbox{\texttt{lamstar\_two\_mul}}\newline \mbox{\texttt{lamstar\_self}}\newline \mbox{\texttt{BlocksReal.prop\_8\_5\_block6}} & All statements; the numerical values are in the last theorem.\\\tabsep
Theorem~\ref{thm:polygasket} & \mbox{\texttt{theorem\_8\_7\_a}}\newline \mbox{\texttt{Full.theorem\_8\_7\_b}}\newline \mbox{\texttt{Full.theorem\_8\_7\_c}}\newline \mbox{\texttt{Full.theorem\_8\_7}} & (a), (b), (c).\\\tabsep
Lemma~\ref{lem:polycode} & \mbox{\texttt{BlocksPoly.lemma\_8\_8\_block1}}\newline \mbox{\texttt{BlocksPoly.lemma\_8\_8\_block3}}\newline \mbox{\texttt{BlocksPoly.lemma\_8\_8\_block4\_pieces}}\newline \mbox{\texttt{BlocksPoly.lemma\_8\_8\_block5}}\newline \mbox{\texttt{BlocksPoly.lemma\_8\_8\_block6}} & (a) is \mbox{\texttt{lemma\_8\_8\_block1}}. (b) is \mbox{\texttt{lemma\_8\_8\_block3}} and \mbox{\texttt{lemma\_8\_8\_block4\_pieces}}. (c) is \mbox{\texttt{lemma\_8\_8\_block5}}. (d) is \mbox{\texttt{lemma\_8\_8\_block6}}.\\\tabsep
Lemma~\ref{lem:juliacode} & \mbox{\texttt{Full.BlocksMore.juliacode}} & As stated, with the choice of $\theta_0$ and $a$, the code and the formula for $c_i$ in one theorem.\\\tabsep
Lemma~\ref{lem:twocodes} & \mbox{\texttt{BlocksPoly.straight}}\newline \mbox{\texttt{BlocksPoly.twocodes}} & (a) is \mbox{\texttt{straight}} and (b) is \mbox{\texttt{twocodes}}.\\\tabsep
Lemma~\ref{lem:gasketcode} & \mbox{\texttt{BlocksPoly.gasketcode}}\newline \mbox{\texttt{BlocksPoly.gasketcode\_unique}}\newline \mbox{\texttt{BlocksPoly.gasketcode\_poly}} & The code, the uniqueness and the statement on the polygasket, in this order.\\\tabsep
Proposition~\ref{prop:Ngasket} & \mbox{\texttt{prop\_8\_12\_full}}\newline \mbox{\texttt{prop\_8\_12\_real\_full}}\newline \mbox{\texttt{exists\_isNGasket}}\newline \mbox{\texttt{Full.values\_iff}} & All statements. The $(m,n-a,a)$-gasket exists (\mbox{\texttt{exists\_isNGasket}}), and $J(R)$ is homeomorphic to every space which satisfies the definition (\mbox{\texttt{IsNGasket}}).\\
\end{longtable}}

\subsection*{The blocks}
The statement of every block has been proved in Lean, with the differences listed below. The name of the theorem consists of the name of the statement and the number of the block: Block~\ref{blk:onezero} in the proof of Proposition~\ref{prop:sectors} is \texttt{prop\_4\_2\_block3}. In two cases one theorem contains two blocks, and its name has both numbers. Table~\ref{tab:blocks} gives the files. Below the theorems of the blocks it names further theorems, or fields of the structure \texttt{StructureC}, which contain a part of the statement of a block. Some of the theorems have hypotheses from (T1)--(T8), which are proved as explained above.

{\small
\begin{longtable}{@{}p{0.18\textwidth}p{0.21\textwidth}p{0.55\textwidth}@{}}
\caption{The blocks in Lean.}\label{tab:blocks}\\
\toprule proof of & file & theorems\\ \midrule
\endfirsthead
\toprule proof of & file & theorems\\ \midrule
\endhead
\bottomrule
\endfoot
Lemma~\ref{lem:coord} & \texttt{BlocksBase} & \mbox{\texttt{lemma\_2\_1\_block1}, \ldots, \texttt{3}}\\\tabsep
Lemma~\ref{lem:ext} & \texttt{BlocksMore} & \mbox{\texttt{lemma\_2\_3\_block1}, \ldots, \texttt{4}}\\\tabsep
Lemma~\ref{lem:MS} & \texttt{BlocksBase} & \mbox{\texttt{lemma\_2\_7\_block1}, \texttt{2}}\\\tabsep
Lemma~\ref{lem:unlinked} & \texttt{BlocksMore} & \mbox{\texttt{lemma\_3\_2\_block1\_2}}\\\tabsep
\mbox{Theorem~\ref{thm:A}(a), (b)} & \texttt{BlocksABC} & \mbox{\texttt{theoremA\_ab\_block1}, \texttt{2}}\\\tabsep
Theorem~\ref{thm:A}(c) & \texttt{BlocksABC} & \mbox{\texttt{theoremA\_c\_block1}, \texttt{2}}\\\tabsep
Proposition~\ref{prop:sectors} & \texttt{BlocksSectors} & \mbox{\texttt{prop\_4\_2\_block1}, \ldots, \texttt{7}}\newline \mbox{Block 4:~\texttt{prop\_4\_2\_block5}}\newline \mbox{Block 5:~\texttt{prop\_4\_2\_block3}}\\\tabsep
Lemma~\ref{lem:fatou} & \texttt{BlocksBase} & \mbox{\texttt{lemma\_5\_1\_block1}}\newline \mbox{\texttt{lemma\_5\_1\_block2\_3}}\\\tabsep
Theorem~\ref{thm:C} & \texttt{BlocksABC} & \mbox{\texttt{theoremC\_block1}, \ldots, \texttt{4}}\newline \mbox{Block 1:~\texttt{StructureC.contacts}}\newline \mbox{Block 2:~\texttt{StructureC.double}}\newline \mbox{Block 3:~\texttt{StructureC.c\_others}}\newline \mbox{Block 3:~\texttt{StructureC.c\_other}}\\\tabsep
Proposition~\ref{prop:shrink} & \texttt{BlocksMore} & \mbox{\texttt{prop\_5\_6\_block1}, \texttt{2}}\\\tabsep
Lemma~\ref{lem:sep} & \texttt{BlocksSep} & \mbox{\texttt{lemma\_6\_1\_block1}, \ldots, \texttt{6}}\\\tabsep
Proposition~\ref{prop:cut} & \texttt{BlocksMore} & \mbox{\texttt{prop\_6\_2\_block1}}\\\tabsep
Lemma~\ref{lem:canonical} & \texttt{BlocksPieces} (1, 3)\newline \texttt{BlocksMore} (2, 4) & \mbox{\texttt{lemma\_6\_5\_block1}, \ldots, \texttt{4}}\newline \mbox{Block 3:~\texttt{Blocks.induced}}\\\tabsep
Example~\ref{ex:flip} & \texttt{BlocksFlip}\newline \texttt{StepsMore} (7) & \mbox{\texttt{example\_6\_6\_block1}, \ldots, \texttt{9}}\newline \mbox{Block 1:~\texttt{BlocksFlip.data}}\newline \mbox{Block 3:~\texttt{BlocksFlip.data}}\newline \mbox{Block 7:~\texttt{StepsFinal.example\_6\_6\_block7\_exchange}}\\\tabsep
Lemma~\ref{lem:coding} & \texttt{BlocksAddr} & \mbox{\texttt{lemma\_7\_1\_block1}, \ldots, \texttt{5}}\newline \mbox{Block 3:~\texttt{GasketSystem.addr\_unique}}\newline \mbox{Block 4:~\texttt{GasketSystem.G\_cover}}\\\tabsep
Theorem~\ref{thm:E} & \texttt{BlocksAddr} & \mbox{\texttt{theoremE\_block1}, \ldots, \texttt{7}}\\\tabsep
Proposition~\ref{prop:rigidity} & \texttt{BlocksRigid} & \mbox{\texttt{prop\_7\_5\_block1}, \ldots, \texttt{7}}\newline \mbox{Block 1:~\texttt{prop\_7\_5\_block4}}\newline \mbox{Block 4:~\texttt{prop\_7\_5\_block4\_MS}}\newline \mbox{Block 6:~\texttt{BlocksRest.moebius\_G}}\\\tabsep
Theorem~\ref{thm:F}(a) & \texttt{Blocks} & \mbox{\texttt{theoremF\_a\_block1}, \ldots, \texttt{6}}\newline \mbox{Block 3:~\texttt{theoremF\_a\_block3\_digits}}\newline \mbox{Block 4:~\texttt{theoremF\_a\_block4\_unique}}\newline \mbox{Block 5:~\texttt{theoremF\_a\_block5\_half}}\newline \mbox{Block 6:~\texttt{theoremF\_a\_block6\_digits}}\\\tabsep
Corollary~\ref{cor:homeo} & \texttt{BlocksHomeo} & \mbox{\texttt{corollary\_7\_6\_block1}, \ldots, \texttt{6}}\newline \mbox{Block 5:~\texttt{corollary\_7\_6\_block5\_involution}}\newline \mbox{Block 6:~\texttt{kappa\_half}}\\\tabsep
Theorem~\ref{thm:D}(c) & \texttt{BlocksPieces} & \mbox{\texttt{theoremD\_c\_block1}, \texttt{2}}\newline \mbox{Block 2:~\texttt{BlocksRest.theoremD\_c\_block2\_pair\_G}}\newline \mbox{Block 2:~\texttt{Full.theoremD\_c\_G}}\\\tabsep
Lemma~\ref{lem:pcf} & \texttt{BlocksMore} & \mbox{\texttt{lemma\_8\_1\_block1}, \texttt{2}}\\\tabsep
Proposition~\ref{prop:real} & \texttt{BlocksReal} & \mbox{\texttt{prop\_8\_5\_block1}, \ldots, \texttt{6}}\\\tabsep
Theorem~\ref{thm:polygasket} & \texttt{BlocksPoly} & \mbox{\texttt{theorem\_8\_7\_block1}, \ldots, \texttt{5}}\newline \mbox{Block 1:~\texttt{theorem\_8\_7\_block1\_iff}}\\\tabsep
Lemma~\ref{lem:polycode} & \texttt{BlocksPoly} & \mbox{\texttt{lemma\_8\_8\_block1}, \ldots, \texttt{6}}\newline \mbox{Block 4:~\texttt{lemma\_8\_8\_block4\_pieces}}\\
\end{longtable}}

\emph{The proof of Theorem}~\ref{thm:F}(a). Here not only every block, but most steps of the reasons are theorems of their own, in the file \texttt{BlocksReasons.lean}, and the blocks are proved from them once more, in the way of the text. For example, \texttt{theoremF\_a\_block3\_step2} is the second step of the reason of Block~\ref{blk:step}. The definitions of the index, the fraction and the digit are treated in \texttt{ix\_eq}, \texttt{mem\_ix}, \texttt{exists\_onArc}, \texttt{OnArc.unique} and \texttt{digit\_eq}, formula~\eqref{eq:digits} is \texttt{digits}, and the paragraph on following an orbit is \texttt{derived\_v} and \texttt{follow\_orbit}.
Three points are arranged differently.
The sequences $d_i$, $f_i$, $u_i$ are numbered from $0$. The block on the digits of $y$ and $h(y)$ is proved for all $y\in J_l\cap\beta$ with $h(y)\in\beta'$ and $y,R(y)\notin\Crit$ (\texttt{theoremF\_a\_block3\_digits}). The statement of the text is a special case. The sign $\varepsilon(h)$ and the maps $h_l$ are given for all $h$ at once by a structure \texttt{Tree}, which exists by \texttt{exists\_tree} and is unique by \texttt{tree\_unique}.
The theorem \texttt{theoremF\_a\_blocks} is about the combinatorial data of the map. That the Julia sets have such data is proved separately, and \texttt{Full.\allowbreak classification\_G} is the theorem on the Julia sets. The facts (i) and (ii) before Corollary~\ref{cor:homeo} are \texttt{signs\_agree} and \mbox{\texttt{kappa\_half\_of\_reflection}}.

\emph{The steps of the proofs.} Every sentence of the proofs in Sections~\ref{sec:setting}--\ref{sec:examples} was compared with the Lean code in separate runs of an AI system. No sentence was found to be wrong. Of the $1349$ sentences, $600$ are theorems in Lean or parts of theorems, $450$ occur inside the proof of a Lean theorem, and for $56$ Lean uses a different argument for the same statement. The other $243$ sentences refer to earlier results or to the literature, introduce a notation, or announce what follows. This comparison is not a formal check.

\emph{Differences between text and Lean in the statements of the blocks.}
\begin{itemize}[leftmargin=1.6em]
\item Many blocks are proved for abstract data with the properties which the text uses: those of Theorem~\ref{thm:A} for two curves with the properties of $\gamma$ and $\delta$, and those of Theorem~\ref{thm:C}, Lemmas~\ref{lem:canonical} and~\ref{lem:coding}, Theorem~\ref{thm:E}, most of those of Example~\ref{ex:flip}, and the first four of Corollary~\ref{cor:homeo} for a system of pieces. That the maps of the text give such data is proved separately, in \texttt{TwoCoords.\allowbreak rayData}, \texttt{model\_G} and \texttt{model\_MS}, and for Example~\ref{ex:flip} in \texttt{data}.
\item The blocks of Lemma~\ref{lem:MS} are stated for MS maps only. The more general fact which is used for Lemma~\ref{lem:pcf} is proved again in \texttt{BlocksBase.criterion}, under the hypothesis of that lemma.
\item The second and the third block of Lemma~\ref{lem:fatou} are one theorem. It says that there are sets $S_w$ and $U_w$ with these properties. That they are the cells $G_w(\overline\Omega)$ and the domains $G_w(T)$ of the text is the theorem \texttt{Sectors.\allowbreak structureC}.
\item In \texttt{BlocksSectors.\allowbreak lean} the theorems on Blocks~\ref{blk:branches} to~\ref{blk:common} are about inverse branches which are already numbered. That they exist is the theorem \texttt{DiscCoord.\allowbreak exists\_\allowbreak sectors}.
\item In the block on the map $q$ of Theorem~\ref{thm:polygasket}, Lean constructs $q$ for $n=2k$ and for other $n$ only compares the values at the points $x_i$. For the curves in $\mathcal P_N$ Lean uses the pieces directly, without using $J$.
\item Only in the text are the remark on choice trees after the proof of Theorem~\ref{thm:E}, the number $\#Q$ in the proof of Lemma~\ref{lem:sep}, and the equality $\psi(\partial S_j)=\partial S'_j$ in the proof of Proposition~\ref{prop:rigidity}.
\end{itemize}

\subsection*{One block, from beginning to end}
The blocks of the proof of Theorem~\ref{thm:F}(a) came out of an exchange between words and Lean. We show this for a small one, Block~\ref{blk:kappa} (\emph{The digits determine $\kappa$}). Recall that $f_1=\kappa$ and $f_{i+1}=nf_i+\kappa-d_i$, where all $f_i$ lie in $(0,1)$.

\par\smallskip\noindent\emph{Words.}\  The first version of the block solved the recursion for $\kappa$: since the $f_i$ are bounded, $\frac{n}{n-1}\,\kappa=\sum_{i\ge1}d_in^{-i}$. This is correct. But the reader has to sum a series, and to sum another one to see what happens if every $d_i$ is replaced by $n-d_i$.

\par\smallskip\noindent\emph{Lean.}\  The formal proof took another way. It has no series; it compares two maps, and its core is this small theorem (shortened):
\begin{quote}\small\ttfamily
theorem rec\_zero (hn : 2 $\le$ n) (hb : $\forall$ i, |$\delta$ i| < 1)\\
\hspace*{2em}(h : $\forall$ i, $\delta$ (i + 1) = n * $\delta$ i + $\delta$ 0) : $\delta$ 0 = 0
\end{quote}

\par\smallskip\noindent\emph{Back to words.}\  Read aloud, this is a proof which needs no series. If two maps have the same digits, the difference $\delta_i=f'_i-f_i$ is multiplied by~$n$ in every step, and $\delta_1$ is added. A difference which is not zero would grow without bound, but two numbers in $(0,1)$ differ by less than $1$. So there is no difference.
The case $d'_i=n-d_i$ is the same argument with $\delta_i=f'_i+f_i-1$. This became the reason of the block.

\par\smallskip\noindent\emph{Back to Lean.}\  Then every sentence of the reason was stated in Lean by itself, and the block was proved again from these sentences, in the order of the text:
\begin{center}\small
\begin{tabular}{@{}ll@{}}
\toprule sentence & Lean\\\midrule
$\delta_{i+1}=n\delta_i+\delta_1$, in both cases & \texttt{theoremF\_a\_block2\_step1}, \texttt{\_step2}\\[2pt]
$\delta_i=(1+n+\dots+n^{i-1})\,\delta_1$ & \texttt{theoremF\_a\_block2\_step3}\\[2pt]
$|\delta_i|<1$ for all $i$ & \texttt{theoremF\_a\_block2\_step4}\\[2pt]
hence $\delta_1=0$ & \texttt{theoremF\_a\_block2\_step5}\\\bottomrule
\end{tabular}
\end{center}

\par\smallskip\noindent\emph{What the comparison found.}\  No sentence was wrong, but the end was too short. In Lean, the word \emph{hence} needs an argument of its own: the factors $1+n+\dots+n^{i-1}$ are unbounded. And $|\delta_i|<1$ needs a reason: all fractions lie in $(0,1)$. Many readers supply this without noticing. Now the text says it.

\par\smallskip\noindent\emph{What is left to the reader.}\  Lean guarantees that the steps lead to the statement. It does not say which of two correct proofs is the better one, and it does not check that an English sentence means the same as its formal counterpart.

\section{The tools behind the proofs}\label{sec:tools}
This appendix is for readers who know what a Julia set is but do not work with external rays every day. It explains the few methods on which the
proofs rest, in the notation of this paper, together with the theorems which are quoted for them. Nothing here is new, no proof in the paper
depends on it, and each subsection can be read on its own. Table~\ref{tab:tools} lists the quoted theorems and the places where they are used, and Section~\ref{subsec:tool-definitions} gives the definitions of the terms at a glance. Our running example is
\begin{equation}\label{eq:running}
   R(z)=z^2-\tfrac{16}{27}\,z^{-1},\qquad n=2,\quad m=1,\quad N=3,
\end{equation}
the map whose Julia set is homeomorphic to the Sierpi\'nski gasket.

\subsection{Follow the critical points}\label{subsec:tool-critical}
\emph{The idea.} The orbits of finitely many points, the critical points, decide what the Fatou set looks like.

The Fatou set $F$ is open, the Julia set $J=\Chat\setminus F$ is compact, and $R^{-1}(J)=J=R(J)$. The map $R$ sends each Fatou component onto a Fatou component. If $F\neq\emptyset$, then $J$ has no interior points, and the backward orbit of
every point of $J$ is dense in $J$. A cycle is \emph{repelling} if its multiplier has modulus greater than $1$. Such a cycle lies in $J$. A cycle which contains a critical point has multiplier $0$, it is \emph{superattracting}, and it lies in $F$. This last remark is used constantly: \emph{a critical point
in $J$ is never periodic} (Lemma~\ref{lem:norel}).

By Sullivan's theorem every Fatou component is eventually periodic. The periodic ones belong to the basin of an attracting or parabolic
cycle or are rotation domains, and each type needs a critical orbit: a basin contains a critical point, and the boundary of a rotation
domain lies in the closure of the critical orbits. For an MS map the free critical orbits are finite and stay in $J$. So nothing is left for $F$ but the basin of~$\infty$ (Lemma~\ref{lem:MS}).

\subsection{Measure angles instead of points}\label{subsec:tool-angles}
\emph{The idea.} In a suitable coordinate on $B$ the map $R$ is $w\mapsto w^n$. In this coordinate the complicated curve $\beta$ corresponds to a circle, and
the dynamics on it becomes multiplication of angles by~$n$.

This coordinate is the \emph{B\"ottcher coordinate} $\varphi\colon B\to\Dstar$, the conformal isomorphism with
$\varphi\circ R=\varphi^{\,n}$ and $\varphi(z)/z\to1$ at $\infty$ (Lemma~\ref{lem:coord}). It exists on all of $B$ because no critical point other than $\infty$ lies there. Write $\varphi(z)=re^{2\pi i\theta}$ with $r>1$. Then
$R$ replaces $r$ by $r^n$ and $\theta$ by $n\theta$. Angles are measured in full turns, so $\theta\in\T=\R/\Z$. The \emph{external ray} $\Ray(\theta)$ is the curve of all points with
angle $\theta$. It comes from $\infty$, and if $\beta$ is locally connected, it ends at a point $\gamma(\theta)$ of $\beta$, its \emph{landing point}. In short, $\gamma(\theta)$ is the point of $\beta$ which one reaches from $\infty$ in the direction $\theta$, and
\[
   R(\gamma(\theta))=\gamma(n\theta).
\]
For $\lambda=0$ we would have $\varphi(z)=z$ and $\gamma(\theta)=e^{2\pi i\theta}$. The \emph{angular length} of an arc of $\beta$ is measured on the circle of angles. It
is not a length in the plane.

\begin{figure}[t]
\centering
\begin{tikzpicture}[font=\small,>=Stealth]
 \begin{scope}[scale=1.4]
  \fill[black!10] (0,0) circle (1);
  \draw[semithick] (0,0) circle (1);
  \foreach \a/\l in {0/0,120/{\tfrac13},240/{\tfrac23}}{
    \draw[orange!90!black,thick] (\a:1)--(\a:1.65); \fill[orange!90!black] (\a:1) circle (1.6pt); \node[orange!75!black] at (\a:1.9) {$\l$};}
  \foreach \a/\l in {60/{\tfrac16},180/{\tfrac12},300/{\tfrac56}}{
    \draw[red!80!black,thick] (\a:1)--(\a:1.65); \fill[red!80!black] (\a:1) circle (1.6pt); \node[red!80!black] at (\a:1.9) {$\l$};}
  \draw[->,gray] (60:.85) to[bend left=20] (120:.85);
  \draw[->,gray] (180:.85) to[bend left=15] (4:.85);
  \draw[->,gray] (300:.85) to[bend left=20] (244:.85);
  \node at (0,-2.15) {angles $\theta\in\T$};
 \end{scope}
 \draw[->,thick] (3.05,0) -- node[above] {$\varphi^{-1}$} (4.0,0);
 \begin{scope}[xshift=7.2cm,scale=1.4]
  \input{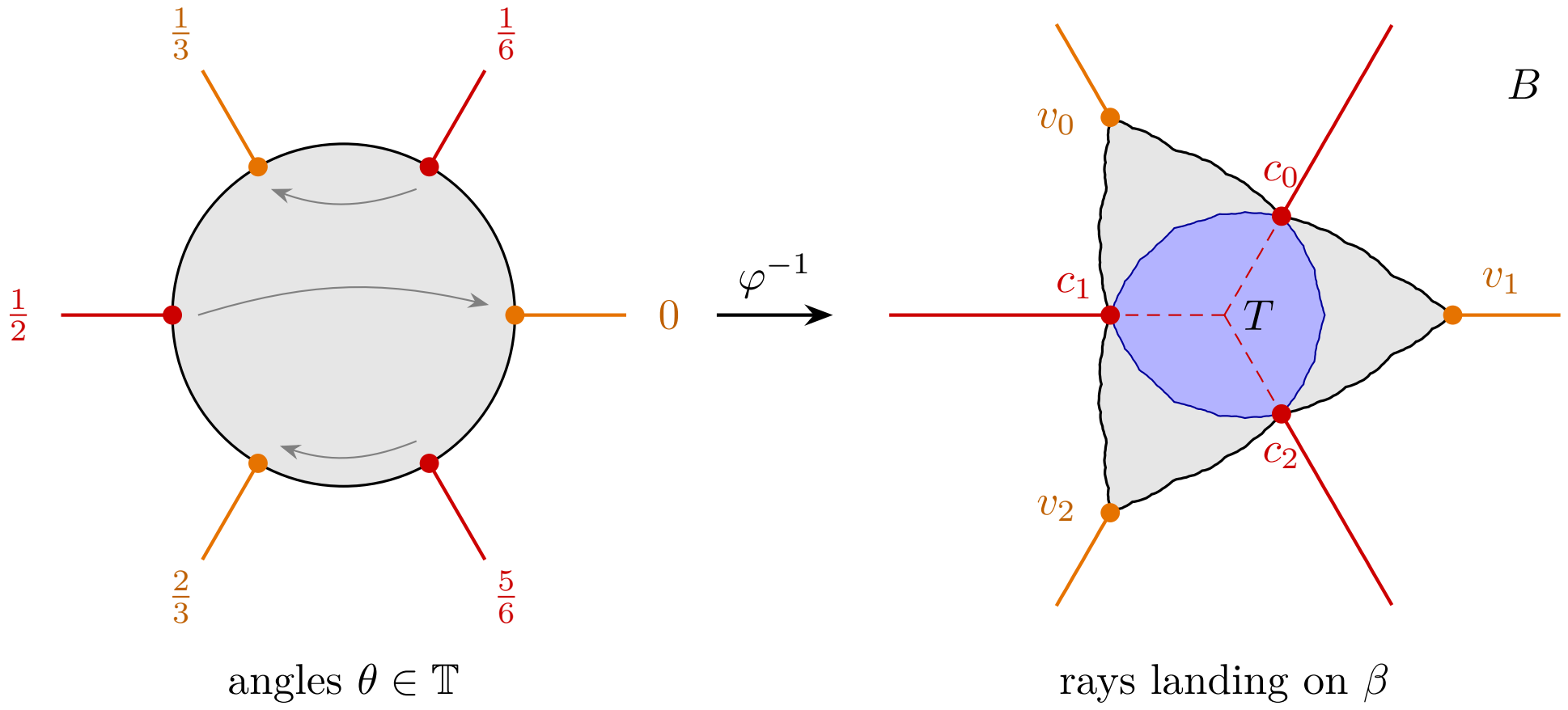}
  \fill[red!80!black] (.3333,.5774) circle (1.6pt) node[above=3pt] {$c_0$};
  \fill[red!80!black] (-.6667,0) circle (1.6pt) node[above left=0pt] {$c_1$};
  \fill[red!80!black] (.3333,-.5774) circle (1.6pt) node[below=3pt] {$c_2$};
  \fill[orange!90!black] (1.3333,0) circle (1.6pt); \node[orange!75!black] at (1.62,.2) {$v_1$};
  \fill[orange!90!black] (-.6667,1.1547) circle (1.6pt); \node[orange!75!black] at (-.98,1.13) {$v_0$};
  \fill[orange!90!black] (-.6667,-1.1547) circle (1.6pt); \node[orange!75!black] at (-.98,-1.13) {$v_2$};
  \node at (1.75,1.35) {$B$};
  \node at (.2,.0) {$T$};
  \node at (0,-2.15) {rays landing on $\beta$};
 \end{scope}
\end{tikzpicture}
\caption{Measuring angles, for the map \eqref{eq:running}. The three critical points $c_j$ have the external angles $\tfrac16,\tfrac12,\tfrac56$ (red). Doubling gives the angles of the critical values (orange), as the grey arrows show. Inside the trap door the
internal rays to the $c_j$ are dashed. The curves on the right were computed numerically.}
\label{fig:tools-angles}
\end{figure}

\emph{The example.} The critical angles are $\tfrac16,\tfrac12,\tfrac56$ (Figure~\ref{fig:tools-angles}). Doubling sends
\[
   \tfrac16\mapsto\tfrac13\mapsto\tfrac23\mapsto\tfrac13\mapsto\cdots,\qquad \tfrac12\mapsto0\mapsto0\mapsto\cdots,\qquad \tfrac56\mapsto\tfrac23\mapsto\tfrac13\mapsto\cdots .
\]
Hence $v_1=\gamma(0)$ is a fixed point, and $v_0=\gamma(\tfrac13)$ and $v_2=\gamma(\tfrac23)$ form a cycle of period two. No point of the plane had to be computed.

\emph{The trap door} has a coordinate $\chi$ of its own, with $\chi^m=\varphi\circ R$. Its \emph{internal angle} $t$ is multiplied by $m$, and the result is an external angle: $R(\delta(t))=\gamma(mt)$. Since $\chi(z)$ behaves like $a/z$ near $0$, internal angles run in the opposite direction.

\emph{Why this is so useful.} Multiplication by $n$ is expanding: it multiplies small distances on $\T$ by~$n$. So two different angles cannot stay close to each other forever, and the proof of Theorem~\ref{thm:A} rests on this. Moreover, the
symmetries of the family turn into translations and a reflection, see Table~\ref{tab:angles}. Its last column is explained in Section~\ref{subsec:tool-digits}.

\begin{table}[!t]
\centering
\caption{The same facts in three languages. The position of $\gamma(\theta)$ is $x=N(\theta-\theta_0)\in\R/N\Z$.}\label{tab:angles}
\smallskip
{\small\renewcommand{\arraystretch}{1.15}
\begin{tabular}{@{}lll@{}}
\toprule
on the curve $\beta$ & external angle & position\\ \midrule
the map $R$ & $\theta\mapsto n\theta$ & $x\mapsto nx+s+\kappa$\\
the rotation $z\mapsto\omega z$ & $\theta\mapsto\theta+\tfrac1N$ & $x\mapsto x+1$\\
complex conjugation, from $R_\lambda$ to $R_{\bar\lambda}$ & $\theta\mapsto-\theta$ & $x\mapsto-x$\\
the critical point $c_j$ & $\theta_j=\theta_0+\tfrac jN$ & $j$\\
the critical value $v_j$ & $n\theta_j$ & $s+nj+\kappa$\\
the arc $a_l=\overline{S_l}\cap\beta$ & $[\theta_l,\theta_{l+1}]$ & $[l,l+1]$\\
\bottomrule
\end{tabular}}
\end{table}

\subsection{Go to the boundary}\label{subsec:tool-boundary}
\emph{The idea.} The coordinates live on open domains, but we are interested in boundary points. Two theorems of Carath\'eodory allow the passage to the
limit $r\to1$.

A conformal isomorphism from the disc onto a domain extends \emph{continuously} to the closed disc if the boundary of the domain is locally connected, and it extends to a \emph{homeomorphism} if
the domain is a Jordan domain. The difference between the two statements is the subject of Section~\ref{sec:jordan}. In the first case all rays land, and $\gamma\colon\T\to\beta$ is continuous and surjective, but
several rays may land at the same point, as the rays $\tfrac13$ and $\tfrac23$ do for the polynomial $z^2-1$. Theorem~\ref{thm:A} shows that this does not happen for our maps.

Where does local connectivity come from? For a postcritically finite map with connected Julia set, $J$ is locally connected, and by Torhorst's
theorem the boundary of each complementary component of a locally connected continuum is locally connected as well. This is why MS maps satisfy hypothesis~(G). In this hypothesis we only ask for what is really needed.

\subsection{Pull back}\label{subsec:tool-pullback}
\emph{The idea.} What we know at level zero, we transport to all levels by inverse branches of $R$.

If $V\subset\Chat$ is a domain and $W$ a component of $R^{-1}(V)$, then $R\colon W\to V$ is onto, and every point of $V$ has the same number of preimages in $W$, counted with multiplicity. If $W$ contains no critical point, $R\colon W\to V$ is a covering. If
moreover $V$ is simply connected, it is a conformal isomorphism, so that $R$ has an \emph{inverse branch} $V\to W$. In our case $V=\Omega=\Chat\setminus\overline B$. All
critical points lie outside $R^{-1}(\Omega)$, so there are $N$ inverse branches $g_0,\dots,g_{N-1}$, one for each sector (Proposition~\ref{prop:sectors}), and they can be
composed without end: $G_w=g_{j_0}\circ\dots\circ g_{j_{k-1}}$. Every cell $S_w=G_w(\Omega)$ is a faithful copy of $\Omega$, and the picture in it, the domain $U_w$ with its $N$ corners, is a copy of the trap door with the
points of $\Crit$. This is how one count of angles at level one gives the corners lemma at all levels.

The copies are faithful topologically, but are they small? This is the content of Ma\~n\'e's theorem: a point $x\in J$ which is not a parabolic periodic point and does not lie in the $\omega$-limit set of a recurrent critical point has a neighbourhood $V_x$ such that the
components of $R^{-k}(V_x)$ have diameters tending to $0$ as $k\to\infty$. For an MS map all points of $J$ are of this kind, and so the cells shrink (Proposition~\ref{prop:shrink}).

Homeomorphisms can be transported in the same way. Let $R$ and $R'$ be MS maps with the same exponents and the same critical angles. On $\overline B\cup\overline T$ the coordinates $\varphi$ and $\chi$ give a conjugacy $\Psi$. Every other point $x$ is described by the closed
sectors which its orbit visits. If the orbit enters $\overline B\cup\overline T$ after $k$ steps, and the letters up to this time form the word $w$, then $x=G_w(R^k(x))$, and one puts $\Psi(x)=G'_w(\Psi(R^k(x)))$. If it never does, then $x$ is the only common point of
a nested sequence of closed cells, and $\Psi(x)$ is the common point of the closed cells of $R'$ with the same words. Here it is used that the cells shrink. The map $\Psi$ is a homeomorphism of the sphere and conjugates $R$ to $R'$ (Proposition~\ref{prop:rigidity}(a)).

\begin{figure}[t]
\centering
\begin{tikzpicture}[font=\small,>=Stealth]
 \begin{scope}[scale=2.0]
  \input{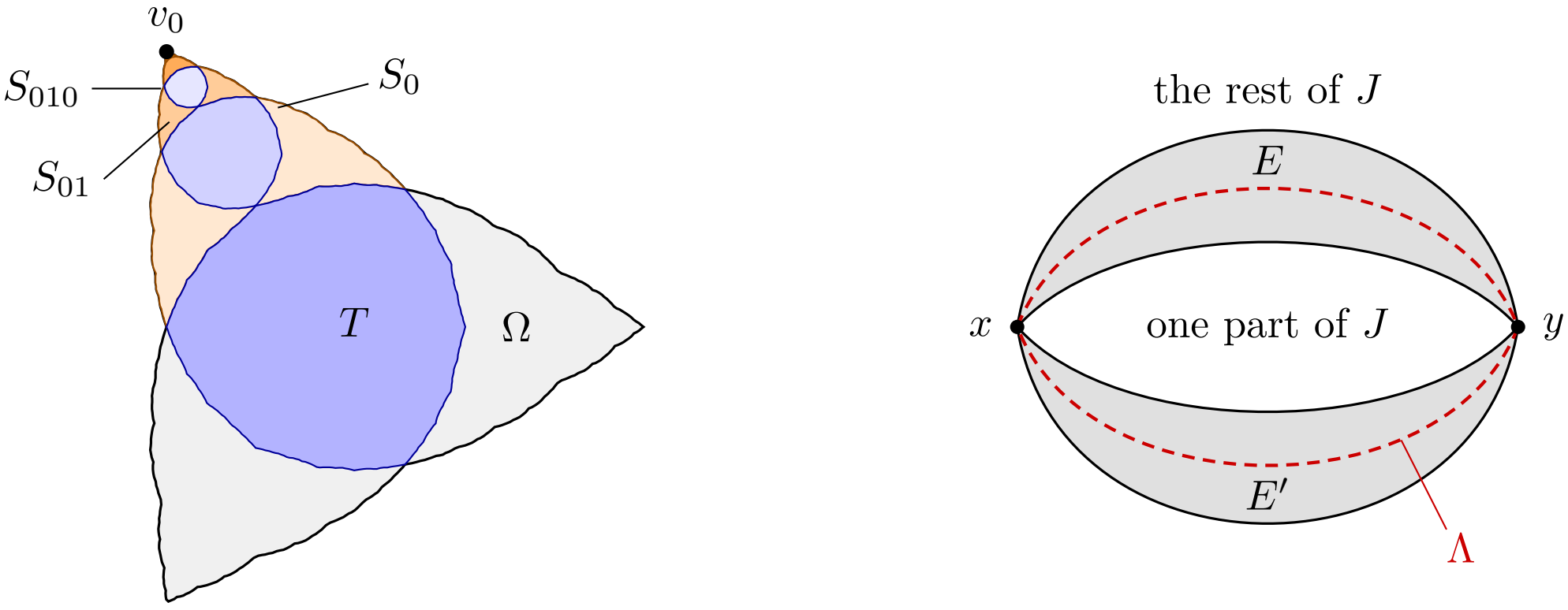}
  \node at (.12,.02) {$T$};
  \node at (.8,0) {$\Omega$};
  \draw[thin] (.18,1.02)--(-.2,.92); \node[right] at (.15,1.05) {$S_0$};
  \draw[thin] (-.93,.62)--(-.655,.86); \node[left] at (-.91,.62) {$S_{01}$};
  \draw[thin] (-.98,1.0)--(-.69,1.0); \node[left] at (-.96,1.0) {$S_{010}$};
  \fill (-.6667,1.1547) circle (.9pt); \node[above] at (-.6667,1.17) {$v_0$};
 \end{scope}
 \begin{scope}[xshift=7.9cm]
  \fill[black!12] (-2.1,0) .. controls (-1.75,2.2) and (1.75,2.2) .. (2.1,0) .. controls (1.25,.95) and (-1.25,.95) .. cycle;
  \fill[black!12] (-2.1,0) .. controls (-1.75,-2.2) and (1.75,-2.2) .. (2.1,0) .. controls (1.25,-.95) and (-1.25,-.95) .. cycle;
  \draw[semithick] (-2.1,0) .. controls (-1.75,2.2) and (1.75,2.2) .. (2.1,0) .. controls (1.25,.95) and (-1.25,.95) .. cycle;
  \draw[semithick] (-2.1,0) .. controls (-1.75,-2.2) and (1.75,-2.2) .. (2.1,0) .. controls (1.25,-.95) and (-1.25,-.95) .. cycle;
  \draw[red!80!black,thick,densely dashed] (-2.1,0) .. controls (-1.5,1.55) and (1.5,1.55) .. (2.1,0) .. controls (1.5,-1.55) and (-1.5,-1.55) .. cycle;
  \fill (-2.1,0) circle (1.7pt) node[left=2pt] {$x$};
  \fill (2.1,0) circle (1.7pt) node[right=2pt] {$y$};
  \node at (0,1.4) {$E$}; \node at (0,-1.4) {$E'$};
  \node at (0,.0) {one part of $J$};
  \node at (0,2.0) {the rest of $J$};
  \node[red!80!black] at (1.62,-1.85) {$\Lambda$}; \draw[red!80!black,thin] (1.5,-1.7)--(1.12,-.95);
 \end{scope}
\end{tikzpicture}
\caption{Left: nested cells $\Omega\supset S_0\supset S_{01}\supset S_{010}\supset\cdots$ of the map \eqref{eq:running}, computed numerically. They shrink to the critical value $v_0$, whose address is $010101\cdots$. Each cell is a copy of $\Omega$
and contains a copy of the trap door (blue). Right: a cut pair. The loop $\Lambda$ runs through two Fatou components $E,E'$ and meets $J$ only in $x$ and $y$.}
\label{fig:tools-cells}
\end{figure}

\subsection{Draw a loop}\label{subsec:tool-loops}
\emph{The idea.} By the Jordan curve theorem a simple closed curve in the sphere has exactly two sides, and it is the full boundary of each of them. So we look for closed curves which meet $J$, or $\beta$, in very few points.

\emph{Two rays with a common landing point} $p$ form a loop through $\infty$ which meets $\beta$ only in $p$. Two further rays which land together at another point cannot lie on different sides. In terms of angles: the
pairs are \emph{not linked} (Lemma~\ref{lem:unlinked}, Figure~\ref{fig:linked}).

\emph{Two Fatou components with two common boundary points} $x$ and $y$ give a loop $\Lambda$ with $\Lambda\cap J=\{x,y\}$ (Figure~\ref{fig:tools-cells}, right). There are points of $J$ on both sides, so
$J\setminus\{x,y\}$ is not connected: $x,y$ form a \emph{cut pair}. Conversely, every cut pair arises in this way (Proposition~\ref{prop:cut}). The point is the change of language. ``Common boundary point of two Fatou components'' speaks about the
position of $J$ in the sphere, whereas ``cut pair'' speaks about the space $J$ alone, and is therefore preserved by every homeomorphism $J\to J'$, whether it extends to the sphere or not. If more than two points
are removed, one goes around the boundaries of the Fatou components and counts which parts of $J$ meet at which of the removed points (Lemma~\ref{lem:sep}).

\subsection{Write points as sequences}\label{subsec:tool-coding}
\emph{The idea.} A point of $J$ is known if we know, for each $k$, in which cell of level $k$ it lies.

This gives the \emph{address} $s_0s_1s_2\cdots$ of a point, a sequence of letters in $\Z/N$ (Figure~\ref{fig:tools-cells}, left). Since the cells shrink, a sequence determines its point $\pi(s)$. In this language $R$ just deletes the first letter. Only the points which are eventually mapped to a critical point lie in two cells of the same level; they have two addresses, all
other points of $J$ have one (Lemma~\ref{lem:coding}). For a point of $\beta$ the address can be read off from the angle: the letter $s_k$ says between which two critical angles $n^k\theta$ lies. In the example
$v_0$ has the angle $\tfrac13\in(\tfrac16,\tfrac12)$, the next angle is $\tfrac23\in(\tfrac12,\tfrac56)$, and so on. The address is $\xi_0=010101\cdots$.

A fact from general topology makes the coding work: a continuous surjection from a compact space onto a Hausdorff space is a quotient map. Hence $J$ \emph{is} the space of sequences with certain pairs identified. To construct a homeomorphism $J\to J'$, it suffices to find a
homeomorphism of the sequence spaces which maps the identified pairs of the one onto the identified pairs of the other. Theorem~\ref{thm:E} and Theorem~\ref{thm:polygasket}(b) are proved in this way.

\subsection{Read off the digits}\label{subsec:tool-digits}
\emph{The idea.} A homeomorphism of Julia sets cannot see angles, but it can count: it maps critical points to critical points and respects their cyclic order up to a reversal. The numbers which are counted along a critical orbit determine $\kappa$, in the way in which its digits determine a real number.

This is the mechanism of Theorem~\ref{thm:F}(a). The proof in Section~\ref{subsec:classification} is divided into six blocks. Here we separate what $R$ does, what a homeomorphism $h$ does, and why the two fit together.

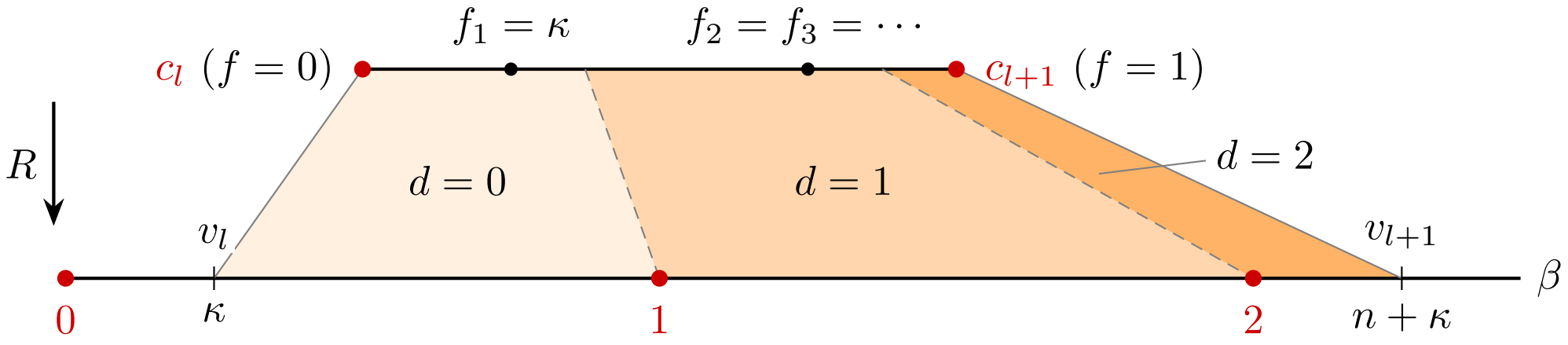
\begin{figure}[t]
\centering
\begin{tikzpicture}[font=\small,>=Stealth,x=5cm,y=1.1cm]
 \fill[orange!12] (.5,1.6)--(.875,1.6)--(1,0)--(.25,0)--cycle;
 \fill[orange!32] (.875,1.6)--(1.375,1.6)--(2,0)--(1,0)--cycle;
 \fill[orange!60] (1.375,1.6)--(1.5,1.6)--(2.25,0)--(2,0)--cycle;
 \draw[thick] (.5,1.6)--(1.5,1.6); \draw[thick] (0,0)--(2.45,0);
 \draw[gray] (.5,1.6)--(.25,0) (1.5,1.6)--(2.25,0);
 \foreach \x in {.875,1.375} \draw[gray,densely dashed] (\x,1.6)--({2*(\x-.5)+.25},0);
 \foreach \x/\l in {0/0,1/1,2/2} {\fill[red!80!black] (\x,0) circle (2pt); \node[below=3pt,red!80!black] at (\x,0) {$\l$};}
 \fill[red!80!black] (.5,1.6) circle (2pt) node[left=3pt] {$c_l$ \textcolor{black}{($f=0$)}};
 \fill[red!80!black] (1.5,1.6) circle (2pt) node[right=3pt] {$c_{l+1}$ \textcolor{black}{($f=1$)}};
 \node at (.66,.75) {$d=0$}; \node at (1.31,.75) {$d=1$}; \node at (2.02,.95) {$d=2$}; \draw[gray] (1.92,.9)--(1.74,.8);
 \draw (.25,-.09)--(.25,.09) node[below=5pt] {$\kappa$} node[above=3pt,fill=white,inner sep=1pt] {$v_l$}; \draw (2.25,-.09)--(2.25,.09) node[below=5pt] {$n+\kappa$} node[above=3pt,fill=white,inner sep=1pt] {$v_{l+1}$};
 \fill (.75,1.6) circle (1.6pt) node[above=2pt] {$f_1=\kappa$};
 \fill (1.25,1.6) circle (1.6pt) node[above=2pt] {$f_2=f_3=\cdots$};
 \draw[->,thick] (-.02,1.35)--node[left] {$R$}(-.02,.4);
 
 \node[right] at (2.45,0) {$\beta$};
\end{tikzpicture}
\caption{All digits at once, for $n=2$ and $\kappa=\tfrac14$ (Figure~\ref{fig:digit} follows a single point). The arc from $c_l$ to $c_{l+1}$ is stretched by the factor $n$, and its image begins at the fraction $\kappa$ of an arc. Critical points are red, and below they are numbered from the last one before $v_l$. The digit $d$ of a point is the number of the interval in which it arrives. The fractions along a critical orbit are $\tfrac14,\tfrac34,\tfrac34,\dots$, so the digits are $0,1,1,1,\dots$}
\label{fig:tools-digits}
\end{figure}

\emph{What $R$ does.} Use the position $x=N(\theta-\theta_0)$ in place of the angle, so that the critical points sit at the integers and $R$ becomes $x\mapsto nx+s+\kappa$, with an integer $s$ and $0<\kappa<1$. The integer part $l$ of a position is the \emph{index} of the point: it lies in the piece $J_l$.
The fractional part $f$ is the fraction of the arc from $c_l$ to $c_{l+1}$ which lies before it. All critical values have the same fraction, and this is~$\kappa$. Now $R$ stretches the arc to $n$ times its angular length, and the image begins at $v_l$, that is, at the fraction $\kappa$ of an arc (Figure~\ref{fig:tools-digits}). The \emph{digit}
$d=\lfloor nf+\kappa\rfloor$ of a point $y$ counts the critical points between $v_l$ and $R(y)$, and the rest $nf+\kappa-d$ is the fraction of $R(y)$. Starting with $f_1=\kappa$ we obtain the digits $d_1,d_2,\dots$ of the critical orbits in \eqref{eq:digits}.

\emph{Why the digits determine $\kappa$.} If two maps with the same $n$ have the same digits, the difference of their fractions is multiplied by $n$ at every step, up to a fixed summand, and would grow without bound. But fractions lie between $0$ and $1$, so there is no difference.
One can also solve \eqref{eq:digits} for $\kappa$ and finds $\frac n{n-1}\,\kappa=\frac{d_1}n+\frac{d_2}{n^2}+\frac{d_3}{n^3}+\cdots$. In Figure~\ref{fig:tools-digits} this reads $2\kappa=\tfrac14+\tfrac18+\cdots=\tfrac12$, so indeed $\kappa=\tfrac14$. In the running example $\kappa=\tfrac12$, and the digits are $1,1,1,\dots$

\emph{What $h$ does.} A homeomorphism $h\colon J\to J'$ maps pieces to pieces and keeps or reverses their cyclic order. This is its sign $\varepsilon(h)$ (Lemma~\ref{lem:canonical}(a)). To follow an orbit, we look at $h$ on one piece: $h_l=R'\circ h\circ g_l$ maps $J$ to $J_l$, applies $h$, and maps the image piece onto $J'$. This is again a homeomorphism
$J\to J'$, and it maps $R(y)$ to $R'(h(y))$ for $y\in J_l$. So it is one step further along the orbit (Lemma~\ref{lem:canonical}(b)). If the signs along an orbit are all $1$, the digits of the two maps agree. If they are all $-1$, then $h$ reverses the order at every step, we count from the other end of the arc, and
the digit $d$ becomes $n-d$ and $\kappa$ becomes $1-\kappa$. This is the sign in $\kappa(\mu)=\pm\kappa(\lambda)$.

\emph{Why the sign does not change along an orbit.} A priori $h_l$ could have another sign than $h$, and then the digits would be counted sometimes from one end and sometimes from the other. Counting modulo $N$ shows that the sign can change only at a point with an extreme digit, $0$ or $n$. On the other hand, suppose that both signs occur among the maps $h_l$, where $h$ runs through all homeomorphisms $J\to J'$ and $l$ through all letters. Then the same digits
can be counted from both ends, so each of them is exactly in the middle, $d=\tfrac n2$. For odd $n$ this is already impossible. The middle is never extreme, so along the orbit of a critical value the sign never changes, and all digits are counted from the same end.

\begin{table}[!t]
\centering
\caption{The main theorems which are quoted. The last column gives the name of the theorem in the list of Appendix~\ref{sec:lean}, where it is said in which form it has been proved in Lean. A dash means that the theorem is not in that list.}\label{tab:tools}
\smallskip
{\small
\begin{tabular}{@{}H{0.42\textwidth}H{0.215\textwidth}H{0.205\textwidth}H{0.07\textwidth}@{}}
\toprule
theorem & source & used for & Lean\\
\midrule
$J$ has no interior points if $F\neq\emptyset$. Backward orbits are dense in $J$. The boundary of the basin of an attracting cycle is $J$ & \cite[Section~4]{Milnor06} & Theorem~\ref{thm:C}, Lemma~\ref{lem:symm}, Corollary~\ref{cor:homeo} & --\\\tabsep
B\"ottcher: near a superattracting fixed point the map is a power map, on the whole immediate basin if there is no other critical point in it & \cite[Section~9]{Milnor06} & Lemma~\ref{lem:coord} & (T1)\\\tabsep
Schoenflies: a homeomorphism of a Jordan curve onto the unit circle extends to the sphere & classical & Lemma~\ref{lem:sep} & (T2)\\\tabsep
Carath\'eodory: continuous extension, if the boundary is locally connected & \cite[Theorem~2.1]{Pommerenke92} & Lemma~\ref{lem:rays} & (T3)\\\tabsep
Carath\'eodory: extension to a homeomorphism, for Jordan domains & \cite[Theorem~2.6]{Pommerenke92} & Proposition~\ref{prop:sectors} & --\\\tabsep
Sullivan, and the classification of periodic Fatou components & \cite[Section~16]{Milnor06} & Lemmas~\ref{lem:MS}, \ref{lem:fatou} & (T8)\\\tabsep
Every attracting or parabolic basin contains a critical point. The boundary of a rotation domain lies in the closure of the critical orbits & \cite[Section~8, Theorems~10.15, 11.17, Lemma~15.7]{Milnor06} & Lemmas~\ref{lem:MS}, \ref{lem:fatou} & (T5), (T8)\\\tabsep
Postcritically finite, $J$ connected: $J$ is locally connected & \cite[Theorems~19.6, 19.7]{Milnor06} & Lemma~\ref{lem:MS} & --\\\tabsep
Torhorst: boundaries of complementary components are locally connected & \cite[Chapter~VI, Theorem~2.2]{Whyburn42} & Lemma~\ref{lem:MS} & --\\\tabsep
Coverings are classified by the fundamental group & \cite[Section~1.3]{Hatcher02} & Lemma~\ref{lem:coord}, Proposition~\ref{prop:sectors} & --\\\tabsep
Ma\~n\'e: small neighbourhoods have small preimages & \cite[Theorem~II]{Mane93} & Proposition~\ref{prop:shrink} & (T4)\\\tabsep
Thurston: conjugate implies M\"obius conjugate & \cite[Theorem~1]{DH93} & Proposition~\ref{prop:rigidity}(b) & (T6)\\\tabsep
A locally connected continuum is arcwise connected & \cite[Section~17]{Milnor06} & Theorem~\ref{thm:polygasket}(c) & --\\\tabsep
Hutchinson: finitely many contractions have exactly one attractor & \cite{Hutchinson81} & Lemma~\ref{lem:polycode} & --\\\tabsep
Ero\u{g}lu, Rohde, Solomyak: the conjugacy is quasisymmetric & \cite[Theorem~3.1]{ERS10} & Theorem~\ref{thm:polygasket}(c) & (T7)\\\tabsep
Boyle et al.: the $(N_1,N_2,N_3)$-gasket exists and is unique up to homeomorphism & \cite[Section~1]{BCFRT07} & Proposition~\ref{prop:Ngasket} & --\\
\bottomrule
\end{tabular}}
\end{table}

\subsection{From topology to geometry}\label{subsec:tool-rigidity}
\emph{The idea.} For postcritically finite maps, topological information is often enough to determine the map itself.

This is \emph{Thurston's rigidity}: if two postcritically finite rational maps are conjugate by an orientation preserving homeomorphism of the sphere, then they are conjugate by a M\"obius transformation, provided that the orbifold of the map is hyperbolic. (The theorem needs less than a conjugacy.) The \emph{orbifold} is the sphere with weights at finitely many points. Each
point $x$ of a critical orbit after the critical point itself gets a weight $\nu(x)\in\{2,3,\dots,\infty\}$, the least common multiple of the local degrees of $R^k$ at $y$ for all $k\ge1$ and all $y$ with $R^k(y)=x$. The orbifold is hyperbolic if
$\sum_x\bigl(1-\tfrac1{\nu(x)}\bigr)>2$. For an MS map $\nu(\infty)=\infty$, and there are at least three further points with weight at least $2$, so the sum is at least $1+\tfrac32$. The M\"obius
transformation which we obtain is a rotation $z\mapsto\zeta z$, and since both maps have the same critical angles, $\zeta^N=1$. This gives $\lambda=\mu$: for given exponents the angle $\theta_0$ determines $\lambda$ (Proposition~\ref{prop:rigidity}(b)).

In Theorem~\ref{thm:polygasket}(c) distances are compared. A homeomorphism is \emph{quasisymmetric} if it distorts ratios of distances in a controlled way: points whose distances from a given point are comparable are mapped to points with the same property. The theorem of Ero\u{g}lu, Rohde and Solomyak
says that a conjugacy between a rational map without parabolic cycles and a piecewise similarity of a self-similar set is automatically of this kind, if the pieces of the set meet in finitely many points and nearby points can be joined by short curves in the set
(\emph{bounded turning}).

\subsection{Definitions at a glance}\label{subsec:tool-definitions}
This list is meant for looking things up. It contains the main terms which are used in the proofs, those of the general theory as well as those introduced in this paper, and at the end four elementary facts. Here $z_0$ is a point of $\Chat$, and derivatives at $\infty$ are taken in the coordinate $1/z$.

{\small
\begin{longtable}{@{}H{0.25\textwidth}H{0.70\textwidth}@{}}
\toprule
\endfirsthead
\toprule
\endhead
\bottomrule
\endfoot
\multicolumn{2}{@{}l}{\textbf{Orbits and cycles}}\\*[2pt]
orbit; cycle & the sequence $z_0,R(z_0),R^2(z_0),\dots$; the finite orbit of a \emph{periodic} point, that is, a point with $R^q(z_0)=z_0$ for some $q\ge1$; the least such $q$ is the \emph{period}\\\addlinespace[3pt]
strictly preperiodic & the orbit is finite, but the point is not periodic\\\addlinespace[3pt]
backward orbit & the set of all $z$ with $R^k(z)=z_0$ for some $k\ge0$\\\addlinespace[3pt]
multiplier & $(R^q)'(z_0)$ for a point $z_0$ of period $q$; it is the same for all points of the cycle\\\addlinespace[3pt]
types of cycles & with the multiplier $\mu_0$: \emph{attracting} if $|\mu_0|<1$, \emph{superattracting} if $\mu_0=0$, \emph{repelling} if $|\mu_0|>1$, \emph{indifferent} if $|\mu_0|=1$, \emph{parabolic} if $\mu_0$ is a root of unity\\\addlinespace[3pt]
$\omega$-limit set; recurrent & the set of all limits of sequences $R^{k_i}(z_0)$ with $k_i\to\infty$; $z_0$ is recurrent if it belongs to its $\omega$-limit set\\\addlinespace[3pt]
local degree; critical point & the number $d$ for which $R$ is $d$-to-one near $z_0$ (except at $z_0$); $z_0$ is critical if $d\ge2$, and simple if $d=2$; then $R(z_0)$ is a \emph{critical value}\\\addlinespace[3pt]
free critical points & the $N$ critical points of $R$ other than $0$ and $\infty$; they form the set $\Crit$\\\addlinespace[3pt]
postcritically finite & every critical point has a finite orbit; the points $R^k(c)$, $k\ge1$, $c$ critical, are the \emph{postcritical} points\\\addlinespace[3pt]
subhyperbolic & every critical orbit is finite or converges to an attracting cycle\\\addlinespace[9pt]
\multicolumn{2}{@{}l}{\textbf{Fatou and Julia set}}\\*[2pt]
Fatou set $F$ & the set of points with a neighbourhood on which the family $(R^k)$ is \emph{normal}: every sequence in it has a subsequence which converges uniformly on compact sets, in the \emph{spherical metric}, the distance on the unit sphere after stereographic projection\\\addlinespace[3pt]
Julia set $J$; Fatou component & $J=\Chat\setminus F$; a connected component of $F$\\\addlinespace[3pt]
basin; immediate basin & for an attracting or parabolic cycle: the points of $F$ with orbits converging to the cycle; the union of the periodic components of the basin\\\addlinespace[3pt]
rotation domain & a periodic Fatou component on which some iterate of $R$ is conformally conjugate to an irrational rotation of a disc or an annulus\\\addlinespace[3pt]
trap door $T$ & the Fatou component of the pole $0$, if it is different from $B$\\\addlinespace[3pt]
hypothesis (G); hypothesis \eqref{eq:J} & $\beta$ is locally connected and contains all free critical points; $\beta$ is locally connected and $B$ contains no free critical value\\\addlinespace[3pt]
MS map & all free critical points lie on $\beta$ and are strictly preperiodic\\\addlinespace[3pt]
generalized Sierpi\'nski gasket & in the constructive sense: Definition~\ref{def:DRS}; in the axiomatic sense: Definition~\ref{def:HXY}\\\addlinespace[9pt]
\multicolumn{2}{@{}l}{\textbf{Curves, domains and maps}}\\*[2pt]
domain; simply connected & a connected open subset of $\Chat$; for a domain in $\Chat$: its complement is connected (or empty)\\\addlinespace[3pt]
arc; Jordan curve; Jordan domain & a homeomorphic image of $[0,1]$; of a circle; one of the two components of the complement of a Jordan curve\\\addlinespace[3pt]
continuum & a compact connected set\\\addlinespace[3pt]
locally connected & every neighbourhood in $K$ of a point $x\in K$ contains a connected neighbourhood of $x$ in $K$\\\addlinespace[3pt]
conformal isomorphism & a bijective holomorphic map between domains (with holomorphic inverse)\\\addlinespace[3pt]
M\"obius transformation & a conformal isomorphism of $\Chat$ onto itself, $z\mapsto\frac{az+b}{cz+d}$ with $ad-bc\ne0$\\\addlinespace[3pt]
proper map; degree & preimages of compact sets are compact; for a holomorphic map of domains, the number of preimages of a point, counted with multiplicity\\\addlinespace[3pt]
covering map & every point of the image has a neighbourhood whose preimage is a disjoint union of open sets, each mapped homeomorphically onto it\\\addlinespace[3pt]
inverse branch & a continuous map $g$ on a set $V$ with $R\circ g=\mathrm{id}$\\\addlinespace[3pt]
quotient map & a surjection $\pi$ such that a set is open if and only if its preimage is open\\\addlinespace[3pt]
conjugacy & a homeomorphism $h$ with $h\circ R=R'\circ h$; it maps orbits to orbits\\\addlinespace[3pt]
cut point; cut pair & a point, or a pair of points, whose removal disconnects a connected space\\\addlinespace[9pt]
\multicolumn{2}{@{}l}{\textbf{Angles}}\\*[2pt]
B\"ottcher coordinate $\varphi$ & conformal isomorphism $B\to\Dstar$ with $\varphi\circ R=\varphi^{\,n}$, $\varphi(z)/z\to1$ at $\infty$\\\addlinespace[3pt]
external ray $\Ray(\theta)$; landing point $\gamma(\theta)$ & the set of all $z\in B\setminus\{\infty\}$ with $\varphi(z)=re^{2\pi i\theta}$, $r>1$; its limit for $r\to1$; then $\theta$ is an \emph{external angle} of this point\\\addlinespace[3pt]
internal ray $\IRay(t)$; $\delta(t)$ & the same for the trap door, with $\chi$ in place of $\varphi$\\\addlinespace[3pt]
angular length & of an arc $\gamma(I)$ of $\beta$: the length of the interval $I$ of angles\\\addlinespace[3pt]
critical angles $\theta_j$ & the external angles of the free critical points, $\theta_j=\theta_0+\tfrac jN$\\\addlinespace[3pt]
linked pairs & $\{a,b\}$ and $\{a',b'\}$ are linked if the four points of $\T$ are distinct and $a'$, $b'$ lie in different arcs of $\T\setminus\{a,b\}$\\\addlinespace[3pt]
invariant $\kappa$ & $N(n-1)\theta_0$ in $\T$; the relative position of every critical value on its arc $a_l$\\\addlinespace[3pt]
position; index $\ix(y)$; fraction & the position of $y=\gamma(\theta)$ is $x=N(\theta-\theta_0)$. The index is the $l$ with $y\in X_l$, for every $y\in J\setminus\Crit$; for $y\in\beta$ it is the integer part of the position, and the fraction $f$ of $y$ on its arc is the fractional part\\\addlinespace[3pt]
digit & $d=\lfloor nf+\kappa\rfloor$, the number of critical points on $\beta$ between $v_l$ and $R(y)$, where $l=\ix(y)$; $d_i$ is the digit of $R^{i-1}(v_j)$, the same for all $j$, see \eqref{eq:digits} and Section~\ref{subsec:tool-digits}\\\addlinespace[9pt]
\multicolumn{2}{@{}l}{\textbf{Cells and pieces}}\\*[2pt]
word $w$; letter & a finite sequence of elements of $\Z/N$, the letters; $|w|$ is its length\\\addlinespace[3pt]
sector $S_j$; cell $S_w$ & a component of $R^{-1}(\Omega)$; of $R^{-k}(\Omega)$, where $k=|w|$ is its \emph{level}\\\addlinespace[3pt]
piece $J_w$; the set $X_j$ & $J\cap\overline{S_w}$, a homeomorphic copy of $J$; the piece $J_j$ without $c_j$ and $c_{j+1}$, a component of $J\setminus\Crit$\\\addlinespace[3pt]
corners; edges & of $U_w$: the $N$ points of $\partial U_w$ which $R^{|w|}$ maps to $\Crit$; the $N$ arcs into which they divide $\partial U_w$\\\addlinespace[3pt]
depth; parent & the depth of $U_w$ is $|w|$; for $w=w'l$ with a letter $l$ the parent of $U_w$ is $U_{w'}$; the parent of $T$ is $B$\\\addlinespace[3pt]
critical time & of a point $x$: the number $k\ge0$ with $R^k(x)\in\Crit$, if it exists; there is at most one\\\addlinespace[3pt]
contact number; contact graph & the number of common boundary points of two Fatou components; the graph with these components as vertices and an edge whenever two touch\\\addlinespace[3pt]
address; itinerary & a sequence $s_0s_1\cdots$ such that the point lies in $\overline{S_{s_0\cdots s_{k-1}}}$ for all $k$; the sequence with $n^k\theta\in(\theta_{s_k},\theta_{s_k+1})$ for all $k$\\\addlinespace[3pt]
$\Sigma_N$; $\pi$ & the space of all sequences in $\Z/N$, where two sequences are close if they agree in many first letters; the map which sends a sequence to the point with this address\\\addlinespace[3pt]
model; admissible data & the quotient of $\Sigma_N$ formed from $n,m,\theta_0$ alone; data for which this is possible, that is, $\theta_0$ is rational and the orbits of the angles $n\theta_j$ avoid the critical angles (Remark~\ref{rem:kappa})\\\addlinespace[9pt]
\multicolumn{2}{@{}l}{\textbf{Homeomorphisms $h\colon J\to J'$}}\\*[2pt]
sign $\varepsilon(h)$ & $h$ permutes the pieces of level one by $h(J_l)=J'_{\varepsilon l+r}$; the sign $\varepsilon=\varepsilon(h)=\pm1$ says whether their cyclic order is kept or reversed (Lemma~\ref{lem:canonical}(a))\\\addlinespace[3pt]
$h_l$; derived & $h_l=R'\circ h\circ g_l$ is $h$ on $J_l$, seen as a map $J\to J'$; such maps are called \emph{derived} (Lemma~\ref{lem:canonical}(b))\\\addlinespace[3pt]
$h_w$; $\tilde w$ & the same for a word $w$: $h_w=(R')^{|w|}\circ h\circ G_w$, so $h_{wl}=(h_w)_l$; $\tilde w$ is the word with $h(J_w)=J'_{\tilde w}$ (Lemma~\ref{lem:canonical}(c))\\\addlinespace[3pt]
automorphism $\sigma$ & of the cycle $\Z/N$: one of the $2N$ maps $\sigma(l)=\varepsilon l+r$ with $\varepsilon=\pm1$, $r\in\Z/N$\\\addlinespace[3pt]
constraint set $F$ & a set of pairs $(x,y)$ of postcritical points on $\beta$ and $\beta'$; it stands for the requirements $h(x)=y$ (Theorem~\ref{thm:E})\\\addlinespace[3pt]
compatible; child & an automorphism $\sigma$ is compatible with $F$ if $x\in X_l$ implies $y\in X'_{\sigma(l)}$ for all $(x,y)\in F$; the child $F^{\sigma,l}$ collects what $F$ and $\sigma$ require of $h_l$\\\addlinespace[3pt]
consistent family & a family of constraint sets, each with a compatible $\sigma$ for which all children belong to the family\\\addlinespace[3pt]
involution $H$ & a map with $H\circ H=\mathrm{id}$; for $n=m$ the map $H(z)=\lambda^{1/n}/z$, which satisfies $R\circ H=R$ and exchanges $B$ and $T$\\\addlinespace[9pt]
\multicolumn{2}{@{}l}{\textbf{Rigidity and metric notions}}\\*[2pt]
orbifold; hyperbolic & the weights $\nu(x)$ of the postcritical points (Section~\ref{subsec:tool-rigidity}); hyperbolic means $\sum_x(1-\tfrac1{\nu(x)})>2$\\\addlinespace[3pt]
Thurston equivalent & postcritically finite maps $f,g$ with postcritical sets $P_f,P_g$ and orientation preserving homeomorphisms $\Psi_0,\Psi_1$ of the sphere which map $P_f$ onto $P_g$, are isotopic relative to $P_f$ and satisfy $\Psi_0\circ f=g\circ\Psi_1$; a conjugacy is the case $\Psi_0=\Psi_1$\\\addlinespace[3pt]
quasisymmetric & a homeomorphism $h$ for which there is a homeomorphism $\eta$ of $[0,\infty)$ such that $|x-a|\le t|x-b|$ implies $|h(x)-h(a)|\le\eta(t)|h(x)-h(b)|$\\\addlinespace[3pt]
bounded turning & any two points $z_0,z_1$ of the set are joined by a curve in the set of diameter at most $L|z_0-z_1|$, with a fixed $L$\\\addlinespace[3pt]
similarity & a map which multiplies all distances by the same factor, its \emph{ratio}\\\addlinespace[3pt]
attractor & of contractions $f_1,\dots,f_N$ (an \emph{iterated function system}): the unique non-empty compact set $X$ with $X=\bigcup_if_i(X)$\\\addlinespace[3pt]
code; pairs & of a compact metric space $X$: a continuous surjection $\Sigma_N\to X$; the pairs of sequences which it maps to the same point (Section~\ref{subsec:polygaskets})\\\addlinespace[3pt]
polygasket $\mathcal P_N$; $N$-gasket & the attractor of $N$ similarities centred at the vertices of a regular $N$-gon, with neighbouring copies touching in one point; a more general space of $N$ pieces arranged in a cycle (Section~\ref{subsec:polygaskets})\\\addlinespace[9pt]
\pagebreak[2]\multicolumn{2}{@{}l}{\textbf{Elementary facts which are used without a reference}}\\*[2pt]
open mapping & non-constant holomorphic maps send open sets to open sets (Proposition~\ref{prop:sectors}(a))\\\addlinespace[3pt]
automorphisms of $\Dstar$ & a conformal isomorphism of $\Dstar$ onto itself which fixes $\infty$ is a rotation (Lemma~\ref{lem:coord}(a))\\\addlinespace[3pt]
nested continua & the intersection of a decreasing sequence of continua is a continuum (Lemmas~\ref{lem:ext} and~\ref{lem:fatou})\\\addlinespace[3pt]
finite sets & a domain in $\Chat$ minus finitely many points is connected (Lemma~\ref{lem:sep})\\
\end{longtable}}

\section*{Acknowledgements}
My stay at Boston University in 2003 was supported by the Deutsche Forschungsgemeinschaft (DFG, German Research Foundation) through an Emmy Noether Grant (Si801).

\section*{Use of generative AI}
I wrote this article with the AI system Claude (Anthropic; models Claude Opus~5.6 and Claude Fable~5.2), on a subject on which I had worked with Bob Devaney and M\'onica Moreno Rocha. I set the aim and the overall plan and directed the work. Under my direction, Claude drafted and revised the text with its statements and proofs, wrote the Lean code apart from the libraries named in Appendix~\ref{sec:lean}, and wrote the programs for the figures and the numerical computations.

The results rest on a verification process which I set up and directed. The proofs were divided into short blocks with explicit reasons, all theorems, propositions, lemmas, corollaries and examples were proved in Lean, and each step of the proofs was compared with the formal proofs in separate runs of the AI system. Where this revealed a gap, it was closed and checked again. I worked through the proofs block by block, decided on their final form, and take full responsibility for the content.

\bibliographystyle{amsplain}
\bibliography{gasket}

\end{document}